\documentclass[a4paper,10pt,reqno]{amsart}

\usepackage{amssymb,amsthm,amsmath,mathrsfs}
\usepackage{mathtools}
\usepackage{bbm}
\usepackage{stackengine}
\usepackage{enumitem}
\usepackage{soul}

\usepackage[foot]{amsaddr}

\usepackage{caption,color,graphicx}
\usepackage[dvipsnames]{xcolor}
\usepackage{soul}

\usepackage{hyperref}
\usepackage{doi}
\hypersetup{colorlinks  = true,
            urlcolor    = blue,
            linkcolor   = red,
            citecolor   = blue}

\usepackage{verbatim}

\usepackage{environ}
\mathtoolsset{showonlyrefs,showmanualtags}

\usepackage{graphicx}

\usepackage[numbers]{natbib}

\usepackage[centering, top=3cm, bottom=2.5cm]{geometry}

\usepackage{tikz}
\usetikzlibrary{arrows.meta}

\newcommand{\Z}{\mathbb{Z}}

\newcommand{\R}{\mathbb{R}}

\newcommand{\E}{\mathbb{E}}
\renewcommand{\P}{\mathbb{P}}

\newcommand{\vertiii}[1]{{\left\vert\kern-0.25ex\left\vert\kern-0.25ex\left\vert #1 \right\vert\kern-0.25ex\right\vert\kern-0.25ex\right\vert}}

\let\oldtocsection=\tocsection
\let\oldtocsubsection=\tocsubsection
\renewcommand{\tocsection}[2]{\hspace{0em}\oldtocsection{#1}{#2}}
\renewcommand{\tocsubsection}[2]{\hspace{1em}\oldtocsubsection{#1}{#2}}

\theoremstyle{plain}
\newtheorem*{theorem*}{Theorem}
\newtheorem{theorem}{Theorem}[section]
\newtheorem{lemma}[theorem]{Lemma}
\newtheorem{proposition}[theorem]{Proposition}
\newtheorem{corollary}[theorem]{Corollary}

\newtheorem{maintheorem}{Theorem}

\theoremstyle{definition}
\newtheorem{definition}[theorem]{Definition}
\newtheorem{remark}[theorem]{Remark}

\newenvironment{stepproof}[1][]{%
  \begin{proof}[#1]%
}{%
  \end{proof}%
}

\newtheorem{manualstep}{\bf Step}
\newenvironment{step}[1][]{%
    \renewcommand\themanualstep{#1}%
    \begin{manualstep}\itshape
}{\end{manualstep}}

\newtheorem{manualhyp}{Hypothesis}

\IfPackageLoadedTF{MnSymbol}{}{}

\newcommand{\norm}[1]{\lVert #1\rVert}
\newcommand{\abs}[1]{\lvert #1\rvert}

\newcommand{\calN}{\mathcal{N}}

\newcommand{\Lip}{\operatorname{Lip}}
\newcommand{\Law}{\operatorname{Law}}

\theoremstyle{plain}
\newtheorem{question}[theorem]{Question}

\author[Matheus M.~Castro]{Matheus M. Castro$^{1}$}
\email{\href{mailto:mmcastro@ime.unicamp.br}{mmcastro@ime.unicamp.br}}

\address{$^{1}$Departamento de Matemática – Universidade Estadual de Campinas (UNICAMP), 13083-859, Campinas, SP, Brazil.}

\newcommand{\vol}{\operatorname{vol}}
\newcommand{\one}{\mathbbm 1}
\newcommand{\calK}{\mathcal K}
\newcommand{\Pes}{\mathcal P}
\newcommand{\pathsp}{\mathcal C_0^0}
\newcommand{\BL}{\mathrm{BL}}
\newcommand{\dBL}{d_{\mathrm{BL}}}
\newcommand{\Cat}{\Gamma}
\newcommand{\Ren}{\mathscr R}
\newcommand{\ev}{\operatorname{ev}}

\newcommand{\calD}{\mathcal D}
\newtheorem{maincorollary}[maintheorem]{Corollary}
\renewcommand{\abs}[1]{\left\lvert #1\right\rvert}
\makeatletter
\newcommand{\namedlabel}[2]{\protected@edef\@currentlabel{\textup{#2}}\phantomsection\label{#1}}
\makeatother
\newcommand{\lean}[1]{{\def\UrlBreaks{\do\.\do\_\do\/}\nolinkurl{#1}}}
\renewenvironment{stepproof}[1][\nopunct]{\begin{proof}[#1]}{\end{proof}}

\definecolor{wblue}{RGB}{20,60,122}       
\definecolor{leafblue}{RGB}{104,172,218}  
\definecolor{borange}{RGB}{232,160,54}    
\definecolor{wred}{RGB}{178,48,48}        
\definecolor{pointgreen}{RGB}{24,130,122} 
\definecolor{bpurple}{RGB}{112,72,136}    
\definecolor{shellred}{RGB}{200,92,76}    
\definecolor{leafgreen}{RGB}{22,112,70}     
\definecolor{midblue}{RGB}{58,120,176}    

\title[Weak invariance principle for exponentially mixing SRB measures]{Exponentially mixing SRB measures satisfy the weak invariance principle: a renormalisation approach}

\date{\today}

\begin{document}

\begin{abstract}
Let $T$ be a $\mathcal C^{1+\beta}$ diffeomorphism of a compact manifold
and let $\mu$ be an SRB measure of $T$. We prove that if $\mu$ is
exponentially mixing for $\mathcal C^\alpha$ observables for some
$\alpha>0$, then every centred H\"older observable satisfies the weak
invariance principle with Green--Kubo variance and hence the central
limit theorem. In particular, the result applies to every exponentially
mixing smooth invariant volume without any additional hypothesis on
its Lyapunov exponents. The main results have been formally verified in Lean~4.
\end{abstract}

\vspace*{-1cm}
\maketitle
\begingroup \small
\setcounter{tocdepth}{1}
\tableofcontents
\endgroup

\section{Introduction}
\label{sec:intro}

The statistics of a transformation $T:M\to M$ are encoded by the Birkhoff sums
$$
S_nf:=\sum_{i=0}^{n-1}f\circ T^i\quad\text{for }n\ge1,
$$
of suitable observables $f:M\to\R$. When $T$ preserves a probability measure $\mu$, the sequence $(f\circ T^i)_{i\ge0}$ is a stationary process on $(M,\mu)$. If $\mu$ is ergodic and $f\in L^1(\mu)$, Birkhoff's ergodic theorem \cite{Birkhoff1931} gives $$\frac{1}{n} S_nf\xrightarrow{n\to\infty}\mu(f):=\int f\,\mathrm d\mu\quad \text{for }\mu\text{-almost every point}.$$ This is the dynamical analogue of the strong law of large numbers. It gives $S_nf-n\mu(f)=o(n)$ almost everywhere, but says nothing about the size or the distribution of this error.

The central limit theorem describes the fluctuations $S_nf-n\mu(f)$. Replacing $f$ by $f-\mu(f)$, we may assume that $\mu(f)=0$. The observable $f$ satisfies the \emph{central limit theorem} (CLT) if there is $\sigma_f^2\ge0$ such that
$$
\frac{S_nf}{\sqrt n}\ \xRightarrow{n\to\infty}\ \calN(0,\sigma_f^2),
$$
where $\Rightarrow$ denotes convergence in distribution when the initial point has law $\mu$. For independent and identically distributed (i.i.d.)\ random variables with finite variance, this is the theorem of Lindeberg and L\'evy (see \cite{Feller1971}). For a dynamical system, the CLT says that, at the scale $\sqrt n$, the Birkhoff sums fluctuate like sums of independent random variables, although each $f\circ T^i$ is a deterministic function of the initial point.

The CLT concerns the partial sum at a single time $n$. Many questions concern the whole history of the partial sums, such as the largest excursion $\max_{k\le n}\abs{S_kf}$. These are answered by the weak invariance principle, which describes the law of the whole path of normalised partial sums. We consider the \emph{polygonal path} $W^{(n)}_\cdot(x)$ given by
\begin{equation}
\label{eq:polygonal}
W^{(n)}_t(x):=\frac{S_{\lfloor nt\rfloor}f(x)+(nt-\lfloor nt\rfloor)\,f(T^{\lfloor nt\rfloor}x)}{\sqrt n},
\quad x\in M,\quad 0\le t\le1.
\end{equation}
These paths lie in
\begin{equation}
\label{eq:pathsp}
\pathsp:=\{w\in\mathcal C^0([0,1],\R)\ ;\ w(0)=0\},
\end{equation}
which we equip with the uniform norm $\norm w_\infty=\sup_{0\le t\le1}\abs{w(t)}$.
We write $W^{(n)}$ for the map $x\mapsto W^{(n)}_\cdot(x)$ into $\pathsp$. The observable $f$ satisfies the \emph{weak invariance principle} (WIP) if $$W^{(n)}\xRightarrow{n\to\infty}\sigma_fB\ \quad\text{in }\pathsp\ \text{under }\mu,$$ where $B$ is a standard Brownian motion (see \cite[Chapter~1]{MortersPeres2010}).

For i.i.d.\ random variables, this is Donsker's invariance principle \cite{Donsker1951} (see \cite[Section~8]{Billingsley1999}). Evaluating the paths at $t=1$ shows that the WIP implies the CLT.

The observations $f\circ T^i$ along an orbit are usually not independent. One way to measure their dependence is the decay of correlations. We say that $(T,\mu)$ is \emph{exponentially mixing for $\mathcal C^{\alpha}$ observables}, where $\alpha>0$,\footnote{For an integer $k\ge0$, $\mathcal C^k(M)$ is the space of $k$ times continuously differentiable functions, and for $\alpha>0$ not an integer, $\mathcal C^\alpha(M)$ is the space of $\mathcal C^{\lfloor\alpha\rfloor}$ functions whose $\lfloor\alpha\rfloor$-th derivative is $(\alpha-\lfloor\alpha\rfloor)$-H\"older, with the usual norms. By interpolation, if \eqref{eq:EM} holds for one $\alpha>0$, then it holds for every $\alpha>0$, with different constants \cite[Lemma~B.1]{DKRH2024}.} if there are constants $C_0<\infty$ and $c>0$ such that
\begin{equation}
\label{eq:EM}\tag{EM}
\abs{\mu(g\,h\circ T^n)-\mu(g)\mu(h)}\le C_0e^{-cn}\norm g_{\mathcal C^{\alpha}}\norm h_{\mathcal C^{\alpha}}\quad\text{for all }g,h\in\mathcal C^{\alpha}(M)\text{ and }n\ge1.
\end{equation}

Our main result is that, for SRB measures, \eqref{eq:EM} implies the WIP, and hence the CLT, for every centred H\"older observable (Theorem~\ref{thm:A}). Before stating it precisely, we review the results closest to ours. This review is not comprehensive, and we refer to the cited surveys for more complete accounts.

\subsection{Central limit theorems in dynamics}
\label{sec:intro-history}

We first recall the CLT for sequences of random variables, and then turn to dynamical systems. Beyond the i.i.d.\ setting, Lyapunov \cite{Lyapunov1901} and Lindeberg \cite{Lindeberg1922} proved the CLT for independent summands that are not identically distributed. For dependent summands, Nagaev \cite{Nagaev1957} proved it for Markov chains with quantitative convergence to equilibrium. For stationary processes, it holds when the $\alpha$-mixing coefficients decay fast enough and suitable moments are finite \cite{Rosenblatt1956,Ibragimov1962,DMR}. Without such rates the CLT may fail, even under strong forms of independence. There are stationary counterexamples which are pairwise independent \cite{Janson1988}, absolutely regular \cite{Bradley1989}, $N$-tuplewise independent for any $N$ \cite{BradleyPruss2009}, and five-tuplewise independent and Bernoulli \cite{Bradley2010}.

In dynamics, the first CLTs are due to Fortet \cite{Fortet1940} and Kac \cite{Kac1946} for expanding maps of the circle, Sinai \cite{Sinai1960} for geodesic flows in constant negative curvature, and Leonov \cite{Leonov1960} for endomorphisms of compact abelian groups. These results already show that the observable must be regular. Ratner \cite{Ratner1973} treated geodesic flows in variable negative curvature. Four general methods then emerged:
\begin{itemize}[leftmargin=*]
\item The spectral method of Nagaev \cite{Nagaev1957}, adapted to dynamics by Guivarc'h and Hardy \cite{GuivarchHardy1988}. A spectral gap of the transfer operator gives the CLT by perturbation of its leading eigenvalue (see \cite{Baladi2000,Gouezel2015} and, e.g., \cite{HofbauerKeller1982,RousseauEgele1983,CoelhoParry1990,Liverani1995Expanding,Broise1996,KellerLiverani1999,AaronsonDenker2001,Gouezel2004,Gouezel2010,AiminoNicolVaienti2015}). It applies to Axiom~A diffeomorphisms with Gibbs measures, through Markov partitions \cite{Bowen1975}, and to piecewise expanding maps (see \cite{Gouezel2015}). Transfer operators acting on anisotropic Banach spaces extend it to hyperbolic maps without Markov partitions (see \cite{Baladi2018} and, e.g., \cite{BlankKellerLiverani2002,Liverani2004,GouezelLiverani2006,BaladiTsujii2007,DemersLiverani2008,DemersZhang2011}).
\item The martingale method of Gordin \cite{Gordin1969} (see also \cite{Liverani1996}), which approximates $S_nf$ by a martingale (see, e.g., \cite{LeBorgne1999,MelbourneTorok2002,FieldMelbourneTorok2003,Dolgopyat2004,MelbourneTorok2004,MelbourneNicol2005,KorepanovKosloffMelbourne2018}).
\item The method of \emph{standard pairs} of Dolgopyat \cite{Dolgopyat2004,Dolgopyat2005Averaging}, developed with Chernov \cite{ChernovDolgopyat2009}, which is based on coupling arguments from probability.
\item Young towers \cite{Young1998}, which give exponential decay of correlations and the CLT for nonuniformly hyperbolic systems with suitable return times (see, e.g., \cite{Chernov1999,Young1999,BenedicksYoung2000,BruinLuzzattoVanStrien2003,AlvesLuzzattoPinheiro2005,Holland2005,MelbourneNicol2005,Gouezel2006,HollandMelbourne2007,AlvesPinheiro2008,BalintMelbourne2008,MelbourneNicol2009}).
\end{itemize}
These methods usually give the WIP as well, and often the almost sure invariance principle, which approximates $S_nf$ almost surely by a Brownian motion \cite{DenkerPhilipp1984,MelbourneNicol2005,Gouezel2010}. They also give local limit theorems, large deviations and rates of convergence (see \cite{Denker1989,AaronsonDenkerSarigZweimuller2004,Gouezel2015}). Limit theorems also pass from an induced map, such as the return map to the base of a Young tower, to the original system \cite{Zweimuller2007,MelbourneZweimuller2015}.

In all these settings the proof uses more than \eqref{eq:EM}, namely a spectral gap, a martingale approximation, standard pairs or a tower. In these settings, exponential mixing and the CLT both follow from this additional structure. None of these proofs derives the CLT from exponential mixing alone.

In this paper we derive the WIP from \eqref{eq:EM} for SRB measures via the renormalisation method. Renormalisation is an alternative route to the CLT, much less explored than the methods above. For a probability $\nu$ on $\R$, the \emph{renormalisation map} $\Ren$ is
\begin{equation}
\label{eq:Ren}
\Ren(\nu):=\Law\Bigl(\frac{X+X'}{\sqrt2}\Bigr),
\quad\text{where $X$ and $X'$ are independent with law }\nu.
\end{equation}
For i.i.d.\ random variables, $\Ren$ sends the law of the normalised sum of $n$ terms to that of $2n$ terms. By a theorem of P\'olya \cite{Polya1923}, the fixed points of $\Ren$ with finite positive variance are the centred Gaussian laws. The map $\Ren$ is a contraction for a metric introduced by Gabetta, Toscani and Wennberg \cite{GabettaToscaniWennberg1995} (see also Carrillo and Toscani \cite{CarrilloToscani2007}), and Ott \cite{Ott2023} used this to give a short proof of the CLT. This is the probabilistic view of the renormalisation group of statistical mechanics, due to Jona-Lasinio \cite{JonaLasinio1975} and Sinai \cite{Sinai1976}. Concatenating paths instead of adding endpoints gives the WIP in the same way (see Section~\ref{sec:renormalisation}, and Considera and Mailybaev \cite{ConsideraMailybaev2026} for a renormalisation group on Wiener space with Brownian motion as fixed point).

In dynamics, renormalisation usually acts on the map $T$ rather than on the laws of Birkhoff sums, as in the CLT of D\'iaz-Espinosa and de la Llave for critical maps with weak noise \cite{DiazEspinosaDeLaLlave2007}. We are not aware of a previous use of renormalisation of the laws of Birkhoff sums for deterministic systems.

\subsection{Exponential mixing and the central limit theorem}
\label{sec:intro-question}

Some criteria deduce the CLT from correlation estimates alone. For noninvertible maps, Gordin's method uses decay of correlations of H\"older observables against bounded measurable ones \cite{Gordin1969,Liverani1996}. This form of decay fails for invertible maps.

For invertible maps, one instead controls the correlations of more than two observations. We say that $(T,\mu)$ is \emph{exponentially mixing of order $s\ge2$} if, for some $C_s<\infty$ and $c_s>0$,
$$
\Bigl|\mu\Bigl(\prod_{i=1}^s g_i\circ T^{n_i}\Bigr)-\prod_{i=1}^s\mu(g_i)\Bigr|\le C_se^{-c_s\min_{i\ne j}\abs{n_i-n_j}}\prod_{i=1}^s\norm{g_i}_{\mathcal C^\alpha}
$$
for all $g_i\in\mathcal C^\alpha(M)$ and $n_i\ge0$, and \emph{of all orders} if this holds for every $s$. Thus \eqref{eq:EM} is exponential mixing of order $2$.

Exponential mixing of all orders has strong consequences. In particular, Bj\"orklund and Gorodnik \cite{BjorklundGorodnik} proved that it implies the CLT for smooth observables. Their theorem is the main general criterion which deduces the CLT from mixing estimates alone, with no further assumption on the system. A particular case of a result of Auer \cite{Auer2026} on random dynamical systems shows that stretched exponential mixing of all orders suffices. These criteria need correlations of arbitrarily many observables, which \eqref{eq:EM} does not control.

Rokhlin's problem \cite{Rokhlin1949Endomorphisms} asks whether mixing implies mixing of all orders. In smooth dynamics, exponential mixing has many additional consequences. Dolgopyat, Kanigowski and Rodriguez-Hertz \cite{DKRH2024} proved that exponentially mixing smooth measures of $\mathcal C^{1+\beta}$ diffeomorphisms are Bernoulli, and Maldonado \cite{Maldonado2025} extended this to SRB measures. The Bernoulli property gives mixing of all orders, but it gives neither rates nor limit theorems.

A quantitative version of Rokhlin's problem asks whether \eqref{eq:EM} implies exponential mixing of all orders \cite{DKRH2024,DDKN}. By the theorem of Bj\"orklund and Gorodnik, a positive answer would give the CLT. Dolgopyat, Dong, Kanigowski and N\'andori also asked directly whether exponential mixing implies the CLT \cite[Appendix~C]{DDKN}.

\begin{question}[\cite{DKRH2024,DDKN}]
\label{q:dolgopyat}
Let $T$ be a smooth diffeomorphism of a compact manifold preserving a smooth probability measure $\mu$, and suppose that $(T,\mu)$ satisfies \eqref{eq:EM}.
\begin{enumerate}[label=\textup{(\arabic*)},leftmargin=*]
\item\label{q:all-orders} Is $(T,\mu)$ exponentially mixing of all orders for smooth observables?
\item\label{q:clt} Does every centred smooth observable satisfy the CLT with respect to $\mu$?
\end{enumerate}
\end{question}

Both questions have a negative answer for general invariant measures. For every $R\ge2$, Bassols Cornudella and Castro \cite{BassolsCastro2026} constructed $\mathcal C^\infty$ diffeomorphisms, including ones with physical measures, which are exponentially mixing of order $R$ but not of all orders, and for which the CLT fails for some smooth observable. Castro \cite{Castro2026Equilibrium} obtained the same for unique equilibrium states, including unique measures of maximal entropy.

Positive results are known for some classes of measures. For measures of maximal entropy of $\mathcal C^\infty$ surface diffeomorphisms, and for equilibrium states at high temperature, exponential mixing follows from strong positive recurrence when the measure is mixing \cite{BuzziCrovisierSarig2025,LuoYang2026}. The CLT is proved in \cite{BuzziCrovisierSarig2025} for measures of maximal entropy, and indicated in \cite[Remark~1.5]{LuoYang2026} for equilibrium states.

The main difficulty is that \eqref{eq:EM} controls correlations of only two observations, while the law of $S_nf$ depends on correlations of all orders. The methods of Section~\ref{sec:intro-history} obtain this higher-order control from additional structure, such as a spectral gap, a martingale approximation or a tower, none of which is available here. The examples of \cite{BassolsCastro2026,Castro2026Equilibrium} show that some structure of $\mu$ beyond \eqref{eq:EM} must be used, but the SRB property only gives absolute continuity on unstable manifolds, with no Markov structure and possibly zero Lyapunov exponents. We overcome this in two steps.

First, we prove Theorem~\ref{thm:C} below. It says that, under \eqref{eq:EM}, the WIP holds if and only if the paths $W^{(m)}\circ T^{-m}$ and $W^{(m)}$ are asymptotically independent as $m\to\infty$. Its proof uses only \eqref{eq:EM}. From \eqref{eq:EM} alone we prove the moment bound $\norm{S_mf}_4\le C\sqrt m$ (Lemma~\ref{prop:moments}), which gives compactness of the laws of $W^{(m)}$ (Corollary~\ref{cor:tight}), and asymptotic independence identifies the limit through renormalisation (Section~\ref{sec:renormalisation}).

Second, we prove that $W^{(m)}\circ T^{-m}$ and $W^{(m)}$ are asymptotically independent for SRB measures (Proposition~\ref{prop:independence}). The strategy is to decompose $\mu$ into its conditional measures on small unstable manifolds $V$, and to show the following two properties. The path $W^{(m)}\circ T^{-m}$ depends only on $V$, up to a small error, and the law of $W^{(m)}$ is almost the same on every $V$. The first property follows from contraction, since $T^{-1}$ contracts $V$. The second one follows from the equidistribution of unstable manifolds under \eqref{eq:EM}.

Equidistribution of unstable manifolds was proved by Dolgopyat, Kanigowski and Rodriguez-Hertz \cite[Proposition~7.3]{DKRH2024} for smooth measures and by Maldonado \cite[Lemma~5.2]{Maldonado2025} for SRB measures, as a step in their proofs of the Bernoulli property. The second property does not follow from their statements, and we need a more quantitative version. We prove it in Appendix~\ref{app:maldonado}, by extending the construction of Maldonado (Theorem~\ref{thm:maldonado}). It gives a coupling of any two of the unstable manifolds $V$ under which their orbits are exponentially close (Lemma~\ref{prop:coupling}), and the second property follows. Theorem~\ref{thm:C} then gives the WIP.

The key step in the proof of the asymptotic independence of $W^{(m)}\circ T^{-m}$ and $W^{(m)}$ is Theorem~\ref{thm:maldonado}, which gives exponential equidistribution of most unstable manifolds under \eqref{eq:EM}. At time $\lfloor\varepsilon n\rfloor$ their images equidistribute among sets whose points stay exponentially close until time $n$. Theorem~\ref{thm:maldonado} may be of independent interest, and its refinements may give other statistical laws for exponentially mixing SRB measures.

The method of this paper does not show that $(T,\mu)$ is exponentially mixing of all orders.

\subsection{Main results}
\label{sec:intro-results}

We answer item~\ref{q:clt} of Question~\ref{q:dolgopyat} positively for SRB measures, and we prove the WIP, which implies the CLT. We first recall the definition of SRB measures (see \cite{LedrappierYoung1985}). 

\begin{definition}
\label{def:srb}
Let $T:M\to M$ be a $\mathcal C^{1+\beta}$ diffeomorphism of a compact Riemannian manifold, where $\beta>0$. A $T$-invariant Borel probability $\mu$ is an \emph{SRB measure} if
\begin{itemize}
\item $\mu$ has a positive Lyapunov exponent at $\mu$-almost every point, or equivalently,
$$
\lim_{n\to\infty}\frac1n\log\norm{\mathrm{D}_xT^n}>0\quad\text{for }\mu\text{-almost every }x\in M;\ \text{and}
$$
\item the conditional measures of $\mu$ on the unstable manifolds of $T$ are absolutely continuous with respect to the Riemannian volumes of these manifolds.
\end{itemize}
\end{definition}

Lyapunov exponents, unstable manifolds and conditional measures are recalled in Section~\ref{sec:srbdef} (Definitions~\ref{def:lyapunov}, \ref{def:unstable} and~\ref{def:subordinate}).

SRB measures are the natural invariant measures of dissipative systems \cite{Young2002}. Smooth invariant volumes with a positive Lyapunov exponent are SRB measures. An SRB measure can also be singular with respect to volume. This is the case for the SRB measure of a hyperbolic attractor, such as the Smale--Williams solenoid \cite{Smale1967,Williams1967} (see \cite{Bowen1975,Young2002}).

\begin{maintheorem}
\label{thm:A}
Let $T$ be a $\mathcal C^{1+\beta}$ diffeomorphism of a compact Riemannian manifold $M$ without boundary, where $\beta>0$, and let $\mu$ be an SRB measure of $T$. Suppose that there are $\alpha>0$, $C_0<\infty$ and $c>0$ such that
$$
\abs{\mu(g\,h\circ T^n)-\mu(g)\mu(h)}\le C_0e^{-cn}\norm g_{\mathcal C^{\alpha}}\norm h_{\mathcal C^{\alpha}}\quad\text{for all }g,h\in\mathcal C^{\alpha}(M)\text{ and }n\ge1.
$$
Let $f\in\mathcal C^\alpha(M)$ with $\mu(f)=0$. Then the following hold:
\begin{enumerate}[label=\textup{(\roman*)},leftmargin=*]
\item\label{A:clt} The central limit theorem holds, that is, $S_nf/\sqrt n\xRightarrow{n\to\infty}\calN(0,\sigma_f^2)$ under $\mu$, where
$$
\sigma_f^2:=\mu(f^2)+2\sum_{i\ge1}\mu(f\,f\circ T^i)\ge0
$$
and the series converges absolutely.
\item\label{A:wip} The weak invariance principle holds, that is, $W^{(n)}\xRightarrow{n\to\infty}\sigma_fB$ in $\pathsp$ under $\mu$, where $B$ is a standard Brownian motion.
\item\label{A:positive} We have $\sigma_f^2=0$ if and only if there is $g\in L^2(\mu)$ with $f=g-g\circ T$ $\mu$-almost everywhere. Moreover, there is a centred $f_0\in\mathcal C^\infty(M)$ with $\sigma_{f_0}^2>0$.
\end{enumerate}
\end{maintheorem}

Items~\ref{A:clt} and~\ref{A:wip} are proved in Section~\ref{sec:independence}. For item~\ref{A:positive}, the coboundary characterisation is proved in Proposition~\ref{prop:coboundary} and the existence of $f_0$ in Proposition~\ref{prop:positive}. Item~\ref{A:positive} holds for every $\mathcal C^1$ diffeomorphism and every non-atomic invariant probability satisfying \eqref{eq:EM}.

\begin{remark}
Since \eqref{eq:EM} for one $\alpha>0$ implies it for every $\alpha>0$ (Lemma~\ref{lem:holdermix}), Theorem~\ref{thm:A} applies to every centred H\"older observable. Along the way we show that \eqref{eq:EM} alone bounds the fourth moment of $S_nf/\sqrt n$ uniformly in $n$ (Lemma~\ref{prop:moments}). The SRB property is used only for the coupling of the unstable manifolds (Lemma~\ref{prop:coupling}) and for the fact that $\mu$ is non-atomic, which we need to obtain an observable with positive variance (Proposition~\ref{prop:positive}). Zero Lyapunov exponents are allowed. We make no assumption on the stable directions, or on $\mu$ transversally to the unstable manifolds.
\end{remark}

An exponentially mixing diffeomorphism preserving a non-atomic probability has a positive Lyapunov exponent \cite[Proposition~1.4]{DKRH2024}. Hence an exponentially mixing smooth invariant measure is an SRB measure, and Theorem~\ref{thm:A} applies to it.

\begin{maincorollary}
\label{cor:B}
Let $T$ be a $\mathcal C^{1+\beta}$ diffeomorphism, with $\beta>0$, of a compact Riemannian manifold $M$ without boundary and of positive dimension. Let $\mu$ be a $T$-invariant probability measure that is absolutely continuous with respect to the Riemannian volume. Suppose that there are $\alpha>0$, $C_0<\infty$, and $c>0$ such that
$$\abs{\mu(g\,h\circ T^n)-\mu(g)\mu(h)}
\le C_0 e^{-cn}\norm{g}_{\mathcal C^\alpha}\norm{h}_{\mathcal C^\alpha}
\quad\text{for all }g,h\in\mathcal C^\alpha(M)\text{ and }n\ge1.$$
Then $\mu$ is an SRB measure, every centred H\"older observable $f$ satisfies the CLT and the WIP with the variance $\sigma_f^2$ of Theorem~\ref{thm:A}, and some centred $f_0\in\mathcal C^\infty(M)$ has $\sigma_{f_0}^2>0$.
\end{maincorollary}

Corollary~\ref{cor:B} is proved in Section~\ref{sec:smooth}. Since \eqref{eq:EM} does not depend on $\alpha$, it is equivalent to exponential mixing for $\mathcal C^k$ observables, for any integer $k\ge1$. Hence Corollary~\ref{cor:B} gives a positive answer to item~\ref{q:clt} of Question~\ref{q:dolgopyat}. It applies to $\mathcal C^{1+\beta}$ diffeomorphisms, and it also gives the WIP. Theorem~\ref{thm:A} extends the answer to SRB measures.

The proof of Theorem~\ref{thm:A} uses a criterion for the WIP in terms of the past and future of an orbit. For $m\ge1$, the polygonal path $W^{(m)}_\cdot(x)$ defined in \eqref{eq:polygonal} uses the future segment $x,\dots,T^{m-1}x$. The path $W^{(m)}_\cdot(T^{-m}x)$ uses the past segment $T^{-m}x,\dots,T^{-1}x$. We write $\mathbb P_m:=\Law_\mu(W^{(m)})$ for the law of $W^{(m)}$ under $\mu$. By invariance, $W^{(m)}\circ T^{-m}$ has the same law.

To compare laws of paths, we use the bounded Lipschitz distance. On $\pathsp\times\pathsp$ we use the metric $\norm{u-u'}_\infty+\norm{v-v'}_\infty$ between $(u,v)$ and $(u',v')$.

\begin{definition}[\cite{FortetMourier1953,Dudley1966}]
\label{def:BL}
Let $(X,\mathrm{dist}_X)$ be a metric space and let
$$
\BL_1(X):=\bigl\{F:X\to\R\ ;\ \norm F_\infty\le1,\ \Lip F\le1\bigr\},
$$
where $\Lip F$ is the Lipschitz constant of $F$ with respect to $\mathrm{dist}_X$. The \emph{bounded Lipschitz distance} between two Borel probabilities $\mathbb P$ and $\mathbb Q$ on $X$ is
$$
\dBL(\mathbb P,\mathbb Q):=\sup_{F\in\BL_1(X)}\abs{\int F\,\mathrm d\mathbb P-\int F\,\mathrm d\mathbb Q}.
$$
\end{definition}

\begin{maintheorem}
\label{thm:C}
Let $M$ be a compact connected Riemannian manifold without boundary. For every $\mathcal C^1$ diffeomorphism $T:M\to M$, every $T$-invariant Borel probability $\mu$ satisfying \eqref{eq:EM} for some $\alpha>0$, $C_0<\infty$ and $c>0$, and every $f\in\mathcal C^\alpha(M)$ with $\mu(f)=0$, the following are equivalent:
\begin{enumerate}[label=\textup{(\roman*)},leftmargin=*]
\item\label{C:indep} The paths $W^{(m)}\circ T^{-m}$ and $W^{(m)}$ are asymptotically independent, i.e.,
$$
\dBL\Bigl(
\Law_\mu\bigl(W^{(m)}\circ T^{-m},\,W^{(m)}\bigr),
\,\mathbb P_m\otimes\mathbb P_m
\Bigr)\xrightarrow{m\to\infty}0.
$$
\item\label{C:wip} The weak invariance principle holds, that is,
$$
W^{(n)}\xRightarrow{n\to\infty}\sigma_f B
\quad\text{in }\pathsp\text{ with the uniform norm},
$$
where $\sigma_f^2$ is the Green--Kubo variance of Theorem~\ref{thm:A} and $B$ is a standard Brownian motion.
\end{enumerate}
In particular, either condition implies the central limit theorem with variance $\sigma_f^2$.
\end{maintheorem}

Theorem~\ref{thm:C} characterises the WIP. Under \eqref{eq:EM}, the WIP holds if and only if $W^{(m)}\circ T^{-m}$ and $W^{(m)}$ become independent as $m\to\infty$. No rate of convergence is required. The idea of splitting a sum into nearly independent pieces dates back to Bernstein \cite{Bernstein1927}, who proved the CLT for dependent sequences by separating long pieces by short gaps and using mixing (see also Ibragimov \cite{Ibragimov1962}). Jakubowski \cite{Jakubowski1991} and Klokov \cite{Klokov2000} approximated $S_nf$ by sums of asymptotically independent components, which determine the possible limit laws. In these works, independence is a tool to prove limit theorems. Theorem~\ref{thm:C} shows that, under \eqref{eq:EM}, the independence of $W^{(m)}\circ T^{-m}$ and $W^{(m)}$ is also necessary for the WIP.

Exponential mixing enters the proof of Theorem~\ref{thm:C} only through the moment bound $\norm{S_nf}_4\le C\sqrt n$ and the convergence $\mu((S_nf)^2)/n\to\sigma_f^2$. Hence Theorem~\ref{thm:C} holds, with the same proof, for every homeomorphism of a compact metric space and every centred continuous observable whose normalised Birkhoff sums have uniformly bounded third moments and for which the limit $\lim_{n\to\infty}\mu((S_nf)^2)/n$ exists (Remark~\ref{rem:theorem-c-without-mixing}).

Theorem~\ref{thm:C} has a counterpart for the CLT, which involves only the endpoints of the paths (Remark~\ref{rem:clt-criterion}). Let $\mathcal L_n:=\Law_\mu(S_nf/\sqrt n)$. Under \eqref{eq:EM}, with $\Ren$ as in \eqref{eq:Ren}, the CLT holds if and only if
$$
\dBL\bigl(\mathcal L_{2m},\Ren(\mathcal L_m)\bigr)\xrightarrow{m\to\infty}0.
$$
This is the case, for instance, when
$$
\dBL\Bigl(\Law_\mu\Bigl(\frac{S_mf\circ T^{-m}}{\sqrt m},\frac{S_mf}{\sqrt m}\Bigr),\,\mathcal L_m\otimes\mathcal L_m\Bigr)\xrightarrow{m\to\infty}0.
$$

Theorem~\ref{thm:C} is proved in Section~\ref{sec:proofC}. For \ref{C:indep}$\Rightarrow$\ref{C:wip}, exponential mixing bounds the fourth moment of $S_nf/\sqrt n$, and asymptotic independence identifies the limit. Proposition~\ref{prop:independence} proves condition~\ref{C:indep} of Theorem~\ref{thm:C} for SRB measures, which gives the CLT and the WIP in Theorem~\ref{thm:A}. The examples of \cite{BassolsCastro2026,Castro2026Equilibrium} satisfy \eqref{eq:EM} but not condition~\ref{C:indep} of Theorem~\ref{thm:C}.

\subsection{Renormalisation strategy}
\label{sec:intro-renormalisation}

We now explain the idea of the proof of Theorem~\ref{thm:A}. Splitting the orbit segment of
length $2n$ into its two halves gives
\begin{equation}
\label{eq:doubling}
\frac{S_{2n}f}{\sqrt{2n}}=\frac{1}{\sqrt2}\left(\frac{S_nf}{\sqrt n}+\frac{S_nf\circ T^n}{\sqrt n}\right),
\end{equation}
and both $S_nf/\sqrt n$ and $S_nf\circ T^n/\sqrt n$ have law $\mathcal L_n$ by the invariance of
$\mu$. If these two halves were independent, we would have
$\mathcal L_{2n}=\Ren(\mathcal L_n)$, with $\Ren$ defined in \eqref{eq:Ren}. Then $\mathcal L_{n_j}\Rightarrow\nu$ along a subsequence would imply $\mathcal L_{2n_j}\Rightarrow\Ren(\nu)$. In particular, a limit $\nu$ of the whole sequence would
satisfy $\Ren(\nu)=\nu$, so $\nu$ would be a centred Gaussian law if its variance is finite and positive \cite{Polya1923}.

\subsubsection{The i.i.d. case}
\label{sec:intro-iid}

We first explain how $\Ren$ gives the CLT for i.i.d.\ random variables. Let $X_1,X_2,\dots$ be independent and identically distributed, centred, with variance $\sigma^2>0$ and finite fourth moment. We want to show that
$$\frac{1}{\sqrt n}(X_1+\dots+X_n)\xRightarrow{n\to\infty}\calN(0,\sigma^2).$$
Let
$$\mathcal L_n:=\Law\Bigl(\frac{1}{\sqrt n}(X_1+\dots+X_n)\Bigr).$$
Since $X_1+\dots+X_n$ and $X_{n+1}+\dots+X_{2n}$ are independent with the same law,
\begin{equation}
\label{eq:exact-relation}
\mathcal L_{2n}=\Ren(\mathcal L_n)\quad\text{for every }n\ge1.
\end{equation}
Hence $\mathcal L_{2^k}=\Ren^k(\mathcal L_1)$ for every $k\ge0$.

The Gaussian law $\gamma:=\calN(0,\sigma^2)$, which is a fixed point of $\Ren$, attracts these forward orbits because $\Ren$ is a contraction for the distance
$$
d_3(\nu,\nu'):=\sup_{s\ne0}\frac{\abs{\widehat\nu(s)-\widehat{\nu'}(s)}}{\abs s^3},
\quad\text{where }\widehat\nu(s):=\int_\R e^{isx}\,\nu(\mathrm dx),
$$
introduced by Gabetta, Toscani and Wennberg \cite{GabettaToscaniWennberg1995} in kinetic theory (see the survey \cite{CarrilloToscani2007}), for centred probabilities with the same variance and finite third moments.

Since $\widehat{\Ren(\nu)}(s)=\widehat\nu(s/\sqrt2)^2$, it is readily verified that
$$
d_3\bigl(\Ren(\nu),\Ren(\nu')\bigr)\le\frac1{\sqrt2}\,d_3(\nu,\nu'),
\quad\text{hence}\quad
d_3\bigl(\Ren^k(\mathcal L_1),\gamma\bigr)\le2^{-k/2}\,d_3(\mathcal L_1,\gamma)\xrightarrow{k\to\infty}0,
$$
which is the CLT along $n=2^k$ (see \cite[Section~1]{Ott2023}).

To obtain $\mathcal L_n\xRightarrow{n\to\infty}\gamma$ along the whole sequence, we follow the orbits of $\Ren$ backwards. Let $n_j\to\infty$. Since the laws $\mathcal L_n$ have bounded fourth moments, by taking a subsequence we can assume that
$$\mathcal L_{\lfloor n_j/2^r\rfloor}\xRightarrow{j\to\infty}\nu_r\ \text{ for every }r\ge0,$$
where the probability measures $\nu_r$ satisfy the following:
\begin{enumerate}[label=\textup{(\roman*)},leftmargin=*]
\item\label{iid:orbit} by \eqref{eq:exact-relation}, $\nu_r=\Ren(\nu_{r+1})$ for every $r\ge0$, since $\lfloor n_j/2^r\rfloor$ is twice $\lfloor n_j/2^{r+1}\rfloor$ up to one negligible summand, hence $\nu_0=\Ren^k(\nu_k)$ for every $k\ge0$; and
\item\label{iid:moments} the $\nu_k$ are centred, with variance $\sigma^2$ and uniformly bounded third moments, so $$d_3(\nu_k,\gamma)\le C$$ for every $k\ge0$.
\end{enumerate}
Therefore
$$
d_3(\nu_0,\gamma)=d_3\left(\Ren^k(\nu_k),\Ren^k(\gamma)\right)
\le2^{-k/2}\,d_3(\nu_k,\gamma)\le C2^{-k/2}\quad\text{for every }k\ge0,
$$
and $\nu_0=\gamma$, because a contraction has only one bounded backward orbit, namely its fixed point. Since $(n_j)$ was arbitrary, we obtain $\mathcal L_n\xRightarrow{n\to\infty}\gamma$.

The same idea gives the WIP, if we follow the whole path of the partial sums instead of its endpoint. Recall from \eqref{eq:pathsp} that $\pathsp$ is the space of continuous functions $w:[0,1]\to\R$ with $w(0)=0$. On $\pathsp$ consider the concatenation map
$$
\Cat(u,v)(t):=\begin{cases}\dfrac1{\sqrt2}\,u(2t),&0\le t\le1/2,\\[8pt]
\dfrac1{\sqrt2}\bigl(u(1)+v(2t-1)\bigr),&1/2\le t\le1,\end{cases}
$$
and the renormalisation map on probabilities $\mathbb P$ on $\pathsp$
$$
\widetilde\Ren(\mathbb P):=\Law\bigl(\Cat(u,v)\bigr),\quad\text{where $u$ and $v$ are independent and }\Law(u)=\Law(v)=\mathbb P .
$$
Arguing as above with $\widetilde\Ren$ in place of $\Ren$, the path of the partial sums converges in law to $\sigma B$, where $B$ is a standard Brownian motion.

\subsubsection{Dynamical systems}
\label{sec:intro-dynamics}
\label{sec:intro-strategy}

To fix ideas, we first explain the argument for the CLT in Theorem~\ref{thm:A}. We follow Section~\ref{sec:intro-iid} with
$$\mathcal L_n=\Law_\mu\Bigl(\frac{S_nf}{\sqrt n}\Bigr)\quad\text{and}\quad\gamma:=\calN(0,\sigma_f^2).$$

For i.i.d.\ random variables, the argument used two facts:
\begin{itemize}[leftmargin=*]
\item the exact relation \eqref{eq:exact-relation}, that is, $\mathcal L_{2n}=\Ren(\mathcal L_n)$;
\item uniform bounds on the moments of the normalised sums, which give the compactness of the laws $\mathcal L_n$.
\end{itemize}
Neither transfers directly to a dynamical system. The two halves $S_nf/\sqrt n$ and $S_nf\circ T^n/\sqrt n$ in \eqref{eq:doubling} are not independent, so in general
$$\mathcal L_{2n}\ne\Ren(\mathcal L_n).$$
Moreover, the moments of $S_nf$ involve correlations of many observations, while \eqref{eq:EM} only controls correlations of two.

We therefore make two adaptations. First, we derive the moment bounds from \eqref{eq:EM}. In the language of renormalisation, these are \emph{a priori bounds}, that is, bounds on the renormalised objects, here the laws $\mathcal L_n$, which are uniform in $n$ and give compactness. Second, we replace the exact relation \eqref{eq:exact-relation} by an asymptotic one, namely that the two halves in \eqref{eq:doubling} become independent as $n\to\infty$. By invariance, the two halves have the same joint law as the past sum $S_nf\circ T^{-n}/\sqrt n$ and the future sum $S_nf/\sqrt n$. This is enough, since the argument of Section~\ref{sec:intro-iid} only uses the relation for the limit laws.

The proof rests on three estimates. The renormalisation argument uses only \ref{it:R1} and \ref{it:R3}, and \ref{it:R2} is used only to prove \ref{it:R3}.
\begin{itemize}[leftmargin=3em]
\item[(R1)]\namedlabel{it:R1}{(R1)} A priori bound (Lemma~\ref{prop:moments}). For all $n\ge1$,
$$\norm{S_nf}_4\le C_*\sqrt n .$$
\item[(R2)]\namedlabel{it:R2}{(R2)} Coupling with exponential precision (Lemma~\ref{prop:coupling}). For two small unstable manifolds $V$ and $V'$, there is a coupling $\Pi_{V,V'}$ of $\mu_V$ and $\mu_{V'}$ such that, for a constant $b>0$ which does not depend on $\varepsilon$ and $m$,
\begin{equation}
\label{eq:coupling-intro}
\Pi_{V,V'}\bigl\{(y,y')\ ;\ d(T^iy,T^iy')\le C_\varepsilon e^{-b\lfloor\varepsilon m\rfloor}\text{ for all }\lfloor\varepsilon m\rfloor\le i\le m\bigr\}\ge1-\varepsilon .
\end{equation}
\item[(R3)]\namedlabel{it:R3}{(R3)} Asymptotic independence of the paths (Proposition~\ref{prop:independence}).
$$\dBL\bigl(\Law_\mu(W^{(m)}\circ T^{-m},W^{(m)}),\,\mathbb P_m\otimes\mathbb P_m\bigr)\xrightarrow{m\to\infty}0 .$$
Since the evaluation of a path at time $1$ is $1$-Lipschitz, this gives
\begin{equation}
\label{eq:endpoint-independence}
\dBL\Bigl(\Law_\mu\Bigl(\frac{S_mf\circ T^{-m}}{\sqrt m},\frac{S_mf}{\sqrt m}\Bigr),\,\mathcal L_m\otimes\mathcal L_m\Bigr)\xrightarrow{m\to\infty}0 .
\end{equation}
\end{itemize}

The coupling \ref{it:R2} implies \ref{it:R3}. Here we sketch how \ref{it:R2} implies \eqref{eq:endpoint-independence}, which is enough to obtain the CLT. The argument for \ref{it:R3} is the same, with the paths in place of the sums (see Section~\ref{sec:independence}). We write $\mu=\int\mu_V\,\zeta(\mathrm dV)$ for the decomposition of $\mu$ into its conditional measures $\mu_V$ on small unstable manifolds $V$, and we choose a point $x_V$ in each $V$. For $F\in\BL_1(\R^2)$, we have
\begin{align*}
\int_MF\left(\frac{S_mf(T^{-m}y)}{\sqrt m},\frac{S_mf(y)}{\sqrt m}\right)\,\mu(\mathrm dy)&=\;\int\int_{V}F\left(\frac{S_mf(T^{-m}y)}{\sqrt m},\frac{S_mf(y)}{\sqrt m}\right)\,\mu_V(\mathrm dy)\,\zeta(\mathrm dV)\\
&\approx\;\int\int_{V}F\left(\frac{S_mf(T^{-m}x_V)}{\sqrt m},\frac{S_mf(y)}{\sqrt m}\right)\,\mu_V(\mathrm dy)\,\zeta(\mathrm dV)\\
&\overset{\makebox[0pt]{\scriptsize\ref{it:R2}}}{\approx}\;\int\int_{M}F\left(\frac{S_mf(T^{-m}x_V)}{\sqrt m},\frac{S_mf(y)}{\sqrt m}\right)\,\mu(\mathrm dy)\,\zeta(\mathrm dV)\\
&\approx\;\int\int_{M}F\left(\frac{S_mf(T^{-m}x)}{\sqrt m},\frac{S_mf(y)}{\sqrt m}\right)\,\mu(\mathrm dy)\,\mu(\mathrm dx),
\end{align*}
where the errors in $\approx$ are small if $\varepsilon$ is small and $m$ is large. The first and the last $\approx$ hold since $T^{-1}$ contracts $V$, so the past sum $S_mf\circ T^{-m}$ is almost constant on each $V$. The second one follows from the coupling \ref{it:R2}, which matches most points of $V$ with points of $V'$ whose future sums $S_mf$ almost coincide, up to the first $\lfloor\varepsilon m\rfloor$ terms, which are negligible by \ref{it:R1}.

The CLT then follows as in Section~\ref{sec:intro-iid}. Given $n_j\to\infty$, by the a priori bounds \ref{it:R1} we may assume that
$$\mathcal L_{\lfloor n_j/2^r\rfloor}\xRightarrow{j\to\infty}\nu_r\quad\text{for every }r\ge0.$$
Since $\mathcal L_{2m}$ is the law of $(S_mf\circ T^{-m}+S_mf)/\sqrt{2m}$, \eqref{eq:endpoint-independence} gives
$$\nu_r=\Ren(\nu_{r+1})\quad\text{for every }r\ge0,$$
and by \ref{it:R1} and Lemma~\ref{lem:variance} the $\nu_r$ are centred, with variance $\sigma_f^2$ and bounded third moments. These are properties \ref{iid:orbit} and \ref{iid:moments} of Section~\ref{sec:intro-iid}, so the contraction property of $\Ren$ for $d_3$ gives $\nu_0=\gamma$. Since $(n_j)$ was arbitrary, $\mathcal L_n\xRightarrow{n\to\infty}\gamma$.

The WIP is proved in the same way, with the polygonal paths of the partial sums in place of their endpoints, \ref{it:R3} in place of \eqref{eq:endpoint-independence}, and $\widetilde\Ren$ in place of $\Ren$. The tightness of the paths follows from \ref{it:R1} (Section~\ref{sec:renormalisation}).

The coupling \ref{it:R2} is the only place where the SRB property is used, besides the fact that $\mu$ is non-atomic. The SRB property cannot be dropped, since the measures of \cite{BassolsCastro2026,Castro2026Equilibrium} satisfy \eqref{eq:EM}, hence \ref{it:R1}, but not the CLT.

The existence of a smooth observable with positive variance uses only \eqref{eq:EM} and the fact that $\mu$ is non-atomic. By the bound on small balls in Lemma~\ref{lem:smallballs}, a centred bump function on a small ball has positive Green--Kubo variance if the measure of this ball is at least a constant times its volume (Proposition~\ref{prop:positive}).

\subsection*{Organisation of the paper}

Section~\ref{sec:prelim} recalls some facts on weak convergence, and proves
the Green--Kubo variance formula and the coboundary characterisation.
Section~\ref{sec:moments} derives the moment and maximal bounds from
\eqref{eq:EM}, and Section~\ref{sec:renormalisation} uses dyadic
renormalisation to prove Theorem~\ref{thm:C}. Section~\ref{sec:pesin}
constructs the coupling of unstable manifolds, which Section~\ref{sec:independence}
uses to prove asymptotic independence for SRB measures and deduce the WIP
and the CLT. Section~\ref{sec:smooth} proves the existence of a smooth
observable with positive variance and deduces Corollary~\ref{cor:B}.
Appendix~\ref{app:maldonado} proves the quantitative version of
\cite[Lemma~5.2]{Maldonado2025} used in the coupling.

\begin{figure}[t]
\centering
\begin{tikzpicture}[
  result/.style={draw, line width=0.4pt, align=center, font=\footnotesize,
                 minimum width=31mm, minimum height=9mm, inner xsep=2pt, inner ysep=3pt},
  hyp/.style={result, dashed},
  dependency/.style={-{Latex[length=1.7mm, width=1.2mm]}, line width=0.4pt,
                     shorten <=1pt, shorten >=1pt}
]
  \node[hyp] (atoms) at (0,0) {$\mu$ is non-atomic};
  \node[result] (EM) at (5.625,0) {Exponential mixing \eqref{eq:EM}};
  \node[hyp] (SRB) at (11.25,0) {$\mu$ is an SRB measure};

  \node[result] (balls) at (0,-2)
    {Lemma~\ref{lem:smallballs}\\[0.5mm]$\bigl(\log\frac1r\bigr)\sup_{z\in M}\mu\bigl(B(z,r)\bigr)$\\[0.5mm]$\xrightarrow{r\to0}0$};
  \node[result] (var) at (3.75,-2)
    {Lemma~\ref{lem:variance}\\[0.5mm]$\sigma_f^2=\sum_{i\in\Z}\mu(f\,f\circ T^i)$};
  \node[result] (mom) at (7.5,-2)
    {Lemma~\ref{prop:moments}\\[0.5mm]$\norm{\max_{k\le n}\abs{S_kf}}_4\le C_*\sqrt n$};
  \node[result] (coup) at (11.25,-2)
    {Lemma~\ref{prop:coupling}\\[0.5mm]coupling $\Pi_{V,V'}$ of $\mu_V$\\[0.5mm]and $\mu_{V'}$ satisfying \eqref{eq:coupling-intro}};

  \node[result] (pos) at (0,-4.4)
    {Proposition~\ref{prop:positive}\\[0.5mm]$\exists f_0\in\mathcal C^\infty(M)$ with\\[0.5mm]$\mu(f_0)=0$ and $\sigma_{f_0}^2>0$};
  \node[result] (cob) at (3.75,-4.4)
    {Proposition~\ref{prop:coboundary}\\[0.5mm]$\sigma_f^2=0\Leftrightarrow f=g-g\circ T$,\\[0.5mm]$g\in L^2(\mu)$};
  \node[result] (thmC) at (7.5,-4.4)
    {Theorem~\ref{thm:C}\\[0.5mm]$W^{(m)}\circ T^{-m}$ and $W^{(m)}$\\asymptotically\\independent $\Leftrightarrow$ WIP};
  \node[result] (indep) at (11.25,-4.4)
    {Proposition~\ref{prop:independence}\\[0.5mm]$W^{(m)}\circ T^{-m}$ and $W^{(m)}$\\asymptotically\\independent};

  \node[result] (A3) at (1.875,-6.7)
    {Theorem~\ref{thm:A}\,\ref{A:positive}\\[0.5mm]coboundaries and $\sigma_{f_0}^2>0$};
  \node[result] (A12) at (9.375,-6.7)
    {Theorem~\ref{thm:A}\,\ref{A:clt}--\ref{A:wip}\\[0.5mm]CLT and WIP};

  \draw[dependency] (atoms) -- (balls);
  \draw[dependency] (EM) -- (balls);
  \draw[dependency] (EM) -- (var);
  \draw[dependency] (EM) -- (mom);
  \draw[dependency] (EM) -- (coup);
  \draw[dependency] (SRB) -- (coup);
  \draw[dependency] (balls) -- (pos);
  \draw[dependency] (var) -- (cob);
  \draw[dependency] (var) -- (thmC);
  \draw[dependency] (mom) -- (thmC);
  \draw[dependency] (mom) -- (indep);
  \draw[dependency] (coup) -- (indep);
  \draw[dependency] (pos) -- (A3);
  \draw[dependency] (cob) -- (A3);
  \draw[dependency] (thmC) -- (A12);
  \draw[dependency] (indep) -- (A12);
\end{tikzpicture}
\caption{Structure of the proof of Theorem~\ref{thm:A}. An arrow from one result to another means that the first is used in the proof of the second. Dashed boxes are hypotheses.}
\label{fig:proof-structure}
\end{figure}
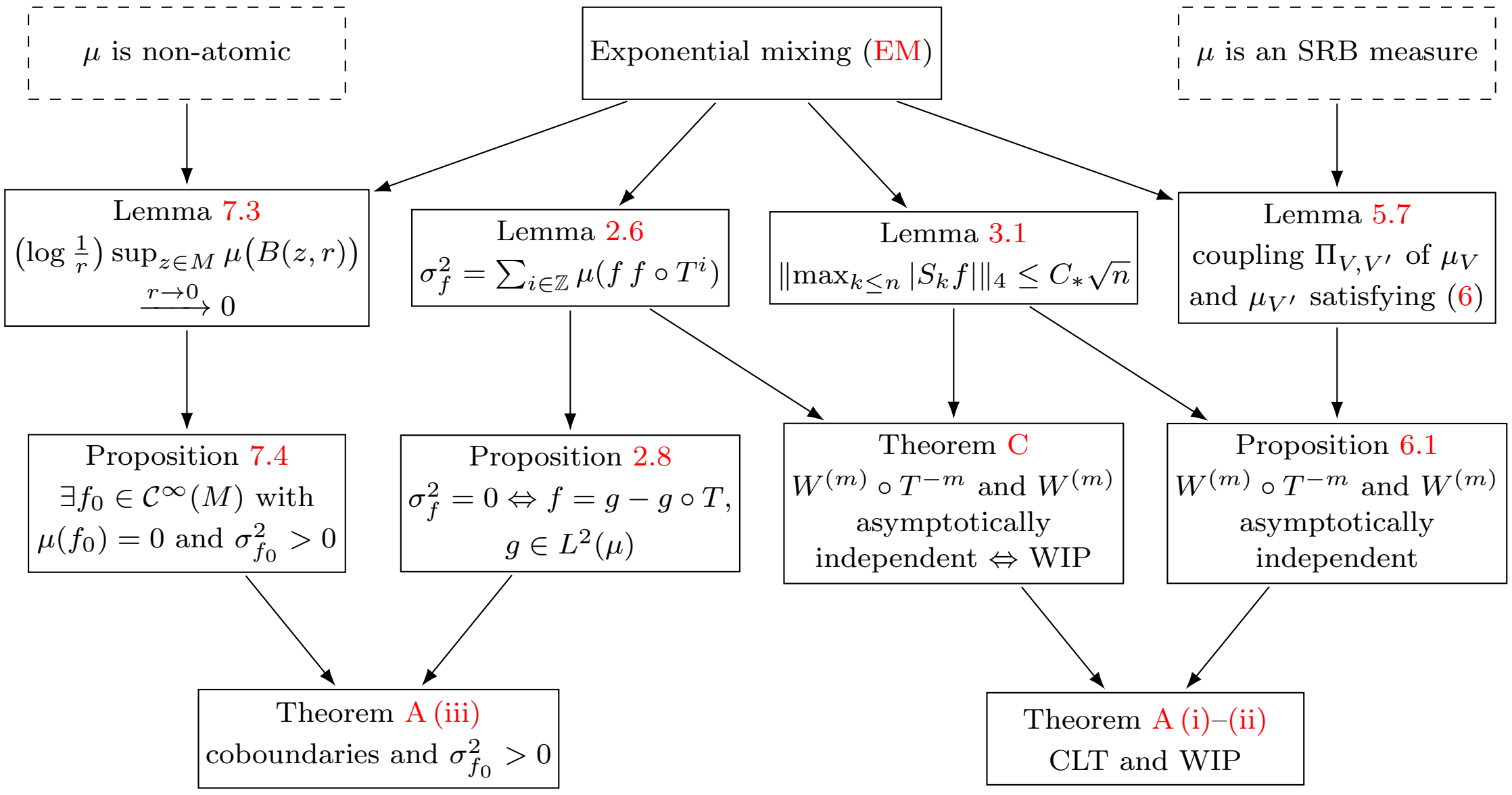

Figure~\ref{fig:proof-structure} shows how these estimates enter the
proof of Theorem~\ref{thm:A}.

\subsection*{Notation}
\begin{enumerate}[label=\textup{(N\arabic*)},leftmargin=3em]
\item For a bounded function $u$ we write $\norm u_\infty:=\sup\abs u$. For $0<\alpha<1$ and $u\in\mathcal C^\alpha(M)$ we write
$$
\abs u_\alpha:=\sup_{x\ne y}\frac{\abs{u(x)-u(y)}}{d(x,y)^\alpha}\quad\text{and}\quad\norm u_{\mathcal C^\alpha}:=\norm u_\infty+\abs u_\alpha ,
$$
where $d$ is the Riemannian distance. For a Lipschitz function $u$ we write $\norm u_{\mathrm{Lip}}:=\norm u_\infty+\Lip u$, where $\Lip u$ is its Lipschitz constant.
\item For $1\le p<\infty$ and an invariant probability $\mu$, we write $\norm h_p:=\mu(\abs h^p)^{1/p}$ for $h\in L^p(\mu)$, where $\mu(g):=\int g\,\mathrm d\mu$.
\item We write $\calN(0,s)$ for the centred Gaussian law of variance $s\ge0$, with $\calN(0,0)$ the Dirac mass at $0$, and $\nu^{\otimes k}$ for the product of $k$ copies of a probability $\nu$. We write $F_*\nu$ for the image of a measure $\nu$ under a map $F$, and $\Law_\mu(Z)$ for the law of a random element $Z$ defined on $(M,\mu)$.
\end{enumerate}
\section{Preliminaries}
\label{sec:prelim}

\subsection{Setting}
\label{sec:standing}
Throughout the paper $M$ is a compact smooth Riemannian manifold without boundary, with Riemannian distance $d$ and Riemannian volume $\vol$. We assume $\mathrm{dim}(M)\ge1$. Since $\mu$ satisfies \eqref{eq:EM}, it is supported on a single connected component of $M$, so we may assume that $M$ is connected. Finally, we assume without loss of generality that $0<\alpha<1$ in \eqref{eq:EM} (see Lemma~\ref{lem:holdermix}).

For a $\mathcal C^1$ diffeomorphism $T:M\to M$, write
$\norm{\mathrm{D}T}_\infty:=\sup_{x\in M}\norm{\mathrm{D}_xT}$, where $\norm{\mathrm{D}_xT}$ is the
operator norm. Since $M$ is connected, $T$ is $\norm{\mathrm{D}T}_\infty$-Lipschitz,
and surjectivity gives $\norm{\mathrm{D}T}_\infty\ge1$.

\subsection{Weak convergence and the bounded Lipschitz distance}
\label{sec:BL}

Let $(X,\mathrm{dist}_X)$ be a separable metric space. All probabilities on $X$ are Borel probabilities. We use $\BL_1(X)$ and $\dBL$ as in Definition~\ref{def:BL}. A sequence $(\mathbb P_n)$ \emph{converges weakly} to $\mathbb P$, written $\mathbb P_n\xRightarrow{n\to\infty}\mathbb P$, if $$\int F\,\mathrm d\mathbb P_n\xrightarrow{n\to\infty}\int F\,\mathrm d\mathbb P$$ for every bounded continuous $F:X\to\R$. On a product $X\times Y$ of two separable metric spaces we use the metric $\mathrm{dist}_X(x,x')+\mathrm{dist}_Y(y,y')$.

We collect some standard facts about weak convergence and the bounded Lipschitz distance, which are used in Sections~\ref{sec:renormalisation} and~\ref{sec:independence}. The first one says that $\dBL$ metrises weak convergence.

\begin{theorem}[{\cite[Proposition~11.3.2 and Theorem~11.3.3]{Dudley2002}}]
\label{thm:dudley}
Let $(X,\mathrm{dist}_X)$ be a separable metric space. Then $\dBL$ is a metric on the set of probabilities on $X$, and for probabilities $\mathbb P_n,\mathbb P$ on $X$ the following are equivalent:
\begin{enumerate}[label=\textup{(\roman*)},leftmargin=*]
\item $\mathbb P_n\xRightarrow{n\to\infty}\mathbb P$.
\item $\int F\,\mathrm d\mathbb P_n\xrightarrow{n\to\infty}\int F\,\mathrm d\mathbb P$ for every bounded Lipschitz function $F:X\to\R$.
\item $\dBL(\mathbb P_n,\mathbb P)\xrightarrow{n\to\infty}0$.
\end{enumerate}
\end{theorem}

The next lemma collects elementary properties of $\dBL$ that we use to compare laws of paths.

\begin{lemma}
\label{lem:BL}
Let $(X,\mathrm{dist}_X)$ and $(Y,\mathrm{dist}_Y)$ be separable metric spaces.
\begin{enumerate}[label=\textup{(\alph*)},leftmargin=*]
\item\label{BL:b} If $\mathbb P_n\xRightarrow{n\to\infty}\mathbb P$ and $\dBL(\mathbb P_n,\mathbb Q_n)\xrightarrow{n\to\infty}0$, then $\mathbb Q_n\xRightarrow{n\to\infty}\mathbb P$.
\item\label{BL:c} If $Z,Z'$ are random elements of $X$ defined on the same probability space $(\Omega,\nu)$, then
$$
\dBL\bigl(\Law_\nu(Z),\Law_\nu(Z')\bigr)\le\int\mathrm{dist}_X(Z,Z')\,\mathrm d\nu .
$$
\item\label{BL:d} If $\mathbb P,\mathbb P'$ are probabilities on $X$ and $\mathbb Q,\mathbb Q'$ are probabilities on $Y$, then
$$
\dBL(\mathbb P\otimes \mathbb Q,\mathbb P'\otimes \mathbb Q')\le\dBL(\mathbb P,\mathbb P')+\dBL(\mathbb Q,\mathbb Q').
$$
\item\label{BL:e} If $(\Omega,\nu)$ is a probability space, $E\subset\Omega$ is measurable with $\nu(E)>0$, $\nu_E:=\nu(\,\cdot\cap E)/\nu(E)$, and $Z:\Omega\to X$ is measurable, then
$$
\dBL\bigl(\Law_\nu(Z),\Law_{\nu_E}(Z)\bigr)\le2\,\nu(\Omega\setminus E).
$$
\end{enumerate}
\end{lemma}

\begin{proof}
Item~\ref{BL:b} follows from Theorem~\ref{thm:dudley} and the triangle inequality. Item \ref{BL:c} follows directly from $\abs{F(Z)-F(Z')}\le\mathrm{dist}_X(Z,Z')$ for $F\in\BL_1(X)$. For \ref{BL:d}, let $F\in\BL_1(X\times Y)$. For each $y\in Y$ the function $F(\,\cdot\,,y)$ lies in $\BL_1(X)$, and for each $x\in X$ the function $F(x,\,\cdot\,)$ lies in $\BL_1(Y)$. Hence, by Fubini's theorem,
$$
\Bigl|\int F\,\mathrm d(\mathbb P\otimes\mathbb Q)-\int F\,\mathrm d(\mathbb P'\otimes\mathbb Q)\Bigr|=\Bigl|\int\!\Bigl(\int\! F(x,y)\,\mathbb P(\mathrm dx)-\int F(x,y)\,\mathbb P'(\mathrm dx)\Bigr)\mathbb Q(\mathrm dy)\Bigr|\le\dBL(\mathbb P,\mathbb P'),
$$
and
$$
\Bigl|\int F\,\mathrm d(\mathbb P'\otimes\mathbb Q)-\int F\,\mathrm d(\mathbb P'\otimes\mathbb Q')\Bigr|=\Bigl|\int\!\Bigl(\int\! F(x,y)\,\mathbb Q(\mathrm dy)-\int F(x,y)\,\mathbb Q'(\mathrm dy)\Bigr)\mathbb P'(\mathrm dx)\Bigr|\le\dBL(\mathbb Q,\mathbb Q').
$$
Adding the two bounds and taking the supremum over $F$ proves \ref{BL:d}. Item \ref{BL:e} follows from $\abs{\int\Phi\,\mathrm d\nu-\int\Phi\,\mathrm d\nu_E}\le2\nu(\Omega\setminus E)$ for any measurable function $\Phi:X\to \mathbb R$ satisfying $\abs\Phi\le1$.
\end{proof}

We also use the following standard facts about weak convergence of probabilities on separable metric spaces $X$ and $Y$:
\begin{enumerate}[label=\textup{(W\arabic*)},leftmargin=3em]
\item\label{W:subseq} We have $\mathbb P_n\xRightarrow{n\to\infty}\mathbb P$ if and only if every subsequence of $(\mathbb P_n)$ has a further subsequence converging weakly to $\mathbb P$ (see \cite[Theorem~2.6]{Billingsley1999}).
\item\label{W:mapping} If $\mathbb P_n\xRightarrow{n\to\infty}\mathbb P$ and $G:X\to Y$ is continuous, then $G_*\mathbb P_n\xRightarrow{n\to\infty}G_*\mathbb P$ (see \cite[Theorem~2.7]{Billingsley1999}).
\item\label{W:product} If $\mathbb P_n\xRightarrow{n\to\infty}\mathbb P$ on $X$ and $\mathbb Q_n\xRightarrow{n\to\infty}\mathbb Q$ on $Y$, then $\mathbb P_n\otimes\mathbb Q_n\xRightarrow{n\to\infty}\mathbb P\otimes\mathbb Q$ on $X\times Y$ (see \cite[Theorem~2.8]{Billingsley1999}).
\item\label{W:prokhorov} If $X$ is complete and separable, every tight sequence of probabilities on $X$ has a weakly convergent subsequence (see \cite[Theorem~5.1]{Billingsley1999}).
\end{enumerate}

\subsection{The path space}
\label{sec:pathspace}
The path space $\pathsp$ defined in \eqref{eq:pathsp} is a closed subspace of the separable Banach space $\mathcal C^0([0,1],\R)$. Hence $\pathsp$ is a complete separable metric space.

For $t\in[0,1]$, we consider the evaluation map
\begin{align*}
\ev_t:\pathsp&\to\R\\
w&\mapsto w(t),
\end{align*}
which is $1$-Lipschitz.

For each integer $r\ge0$, we divide $[0,1]$ into the $2^r$ intervals $[(i-1)2^{-r},i2^{-r}]$, where $1\le i\le2^r$. The \emph{dyadic increments} of $w\in\pathsp$ are
$$
\Delta^r_i(w):=w(i2^{-r})-w((i-1)2^{-r})\quad\text{for }1\le i\le2^r,
$$
and we write
\begin{equation}
\label{eq:dyadic-incr}
\Delta^r(w):=\bigl(\Delta^r_1(w),\dots,\Delta^r_{2^r}(w)\bigr)\in\R^{2^r}.
\end{equation}

The next lemma shows that two probabilities on $\pathsp$ coincide if their dyadic increments have the same laws. In the proof of Theorem~\ref{thm:C}, we use Lemma~\ref{lem:determining} to identify the limiting path as a Brownian motion.

\begin{lemma}
\label{lem:determining}
Let $\mathbb P,\mathbb Q$ be probabilities on $\pathsp$ such that $(\Delta^r)_*\mathbb P=(\Delta^r)_*\mathbb Q$ for every $r\ge0$. Then $\mathbb P=\mathbb Q$.
\end{lemma}

\begin{proof}
Let $\calD:=\{i2^{-r}\ ;\ r\ge0,\ 0\le i\le 2^r\}$ be the set of dyadic times. By \cite[Example~1.3]{Billingsley1999}, it suffices to prove that $(\ev_{t_1},\dots,\ev_{t_k})_*\mathbb P=(\ev_{t_1},\dots,\ev_{t_k})_*\mathbb Q$ for all $k\ge1$ and $t_1,\dots,t_k\in\calD$. Choose $r\ge0$ such that $t_1,\dots,t_k\in\{i2^{-r}\ ;\ 0\le i\le2^r\}$. Since $w(0)=0$ for $w\in\pathsp$,
$$
w(i2^{-r})=\sum_{l=1}^{i}\Delta^r_l(w)\quad\text{for }0\le i\le2^r .
$$
Hence there is a linear map $L:\R^{2^r}\to\R^k$ with $(\ev_{t_1},\dots,\ev_{t_k})=L\circ\Delta^r$ on $\pathsp$, and
$$
(\ev_{t_1},\dots,\ev_{t_k})_*\mathbb P=L_*(\Delta^r)_*\mathbb P=L_*(\Delta^r)_*\mathbb Q=(\ev_{t_1},\dots,\ev_{t_k})_*\mathbb Q .
$$
\end{proof}

For $x\in M$, the path $W^{(n)}_\cdot(x)$ in \eqref{eq:polygonal} is linear on each interval $[(i-1)/n,i/n]$ and has value $S_if(x)/\sqrt n$ at time $i/n$. In particular,
\begin{equation}
\label{eq:polymax}
\norm{W^{(n)}_\cdot(x)-W^{(n)}_\cdot(y)}_\infty=\max_{0\le i\le n}\frac{\abs{S_if(x)-S_if(y)}}{\sqrt n}\quad\text{for all }x,y\in M,
\end{equation}
since the difference is linear between consecutive times $i/n$ and attains its maximum in absolute value at one of those times.

\subsection{Elementary consequences of exponential mixing}
\label{sec:EMconsequences}

In this subsection we derive the consequences of \eqref{eq:EM} used throughout the paper. We first recall that \eqref{eq:EM} does not depend on $\alpha$ (Lemma~\ref{lem:holdermix}) and note that an invariant probability satisfying \eqref{eq:EM} is mixing, hence ergodic. We then prove that the Green--Kubo variance $\sigma_f^2$ is well defined and describes the growth of $\mu((S_nf)^2)$ (Lemma~\ref{lem:variance}), and that it vanishes exactly for $L^2$ coboundaries (Proposition~\ref{prop:coboundary}).

The first bound below follows from $\Lip(T^i)\le\norm{\mathrm{D}T}_\infty^i$, and the second one follows by summing the first one over the times $0,\ldots,i-1$.
\begin{lemma}
\label{lem:derivative}
Let $T:M\to M$ be a $\mathcal C^1$ diffeomorphism, let $0<\alpha<1$ and let $u\in\mathcal C^\alpha(M)$. For every $i\ge1$,
$$
\norm{u\circ T^i}_{\mathcal C^\alpha}\le \norm{\mathrm{D}T}_\infty^{\alpha i}\norm u_{\mathcal C^\alpha}
\quad\text{and}\quad
\norm{S_iu}_{\mathcal C^\alpha}\le (2+\norm{\mathrm{D}T}_\infty)^i\norm u_{\mathcal C^\alpha}.
$$
\end{lemma}

Exponential mixing does not depend on the H\"older exponent, and it also holds for Lipschitz observables. This follows from the interpolation argument in \cite{DKRH2024}, which approximates observables by mollification. The approximation does not depend on the measure, so the argument applies to every invariant Borel probability.

\begin{lemma}[{\cite[Lemma~B.1]{DKRH2024}}]
\label{lem:holdermix}
Let $T:M\to M$ be measurable and let $\mu$ be a $T$-invariant Borel probability satisfying \eqref{eq:EM} for some $\alpha>0$. Then for every $\alpha'>0$ there are $C_0'<\infty$ and $c'>0$, depending only on $\alpha$, $\alpha'$, $M$, $C_0$ and $c$, such that \eqref{eq:EM} holds with $\alpha'$, $C_0'$ and $c'$ in place of $\alpha$, $C_0$ and $c$. The same holds for Lipschitz observables, with $\norm\cdot_{\mathrm{Lip}}$ in place of $\norm\cdot_{\mathcal C^{\alpha}}$.
\end{lemma}

Let $\mu$ be a $T$-invariant Borel probability satisfying \eqref{eq:EM}. Since $\mathcal C^\infty(M)\subset\mathcal C^\alpha(M)$ is dense in $L^2(\mu)$, \eqref{eq:EM} gives $\mu(u\,v\circ T^n)\xrightarrow{n\to\infty}\mu(u)\mu(v)$ for all $u,v\in L^2(\mu)$, that is, $\mu$ is mixing. In particular, $\mu$ is ergodic.

The next lemma shows that the Green--Kubo variance is well defined and gives the growth of $\mu((S_nf)^2)$.

\begin{lemma}
\label{lem:variance}
Let $T:M\to M$ be a $\mathcal C^1$ diffeomorphism, let $\mu$ be a $T$-invariant Borel probability satisfying \eqref{eq:EM} for some $\alpha\in(0,1)$, $C_0<\infty$ and $c>0$, and let $f\in\mathcal C^\alpha(M)$ with $\mu(f)=0$. Then the series $V_f:=\sum_{i\in\Z}\abs{\mu(f\,f\circ T^i)}$ converges, the Green--Kubo variance
$$
\sigma_f^2:=\mu(f^2)+2\sum_{i\ge1}\mu(f\,f\circ T^i)
$$
is well defined and nonnegative, and $\mu((S_nf)^2)\le V_fn$ for all $n\ge1$. Moreover there is $C_f<\infty$ such that
\begin{equation}
\label{eq:varexact}
\abs{\mu((S_nf)^2)-n\sigma_f^2}\le C_f\quad\text{for all }n\ge1,
\end{equation}
and in particular $n^{-1}\mu((S_nf)^2)\xrightarrow{n\to\infty}\sigma_f^2$.
\end{lemma}

\begin{proof}
By \eqref{eq:EM} with $g=h=f$, $\abs{\mu(f\,f\circ T^i)}\le C_0\norm f_{\mathcal C^\alpha}^2e^{-ci}$ for $i\ge1$, and $\mu(f\,f\circ T^{-i})=\mu(f\,f\circ T^i)$ by invariance. Hence $V_f<\infty$ and $\sigma_f^2=\sum_{i\in\Z}\mu(f\,f\circ T^i)$. Expanding the square and using invariance,
$$
\mu\bigl((S_nf)^2\bigr)=\sum_{0\le i,i'\le n-1}\mu(f\circ T^i\,f\circ T^{i'})=\sum_{\abs i<n}(n-\abs i)\,\mu(f\,f\circ T^i),
$$
so $\mu((S_nf)^2)\le nV_f$. Subtracting $n\sigma_f^2=n\sum_{i\in\Z}\mu(f\,f\circ T^i)$ we get
$$
\mu\bigl((S_nf)^2\bigr)-n\sigma_f^2=-2\sum_{i\ge1}\min\{i,n\}\,\mu(f\,f\circ T^i),
$$
and therefore
$$
\abs{\mu\bigl((S_nf)^2\bigr)-n\sigma_f^2}\le2C_0\norm f_{\mathcal C^\alpha}^2\sum_{i\ge1}ie^{-ci}=\frac{2C_0e^{-c}}{(1-e^{-c})^2}\norm f_{\mathcal C^\alpha}^2=:C_f .
$$
This proves \eqref{eq:varexact}. Since $\mu((S_nf)^2)\ge0$, dividing by $n$ gives $\sigma_f^2=\lim_{n\to\infty}n^{-1}\mu((S_nf)^2)\ge0$.
\end{proof}

The following characterisation of degenerate observables is classical and goes back to Leonov \cite{Leonov1961}. We deduce it from Lemma~\ref{lem:variance} and the following $L^2$ version of the Gottschalk--Hedlund theorem, which follows from the work of Butzer and Westphal \cite{ButzerWestphal1971} on the mean ergodic theorem (see also \cite[Remark~6.5]{DDKN}).

\begin{theorem}[{\cite[Proposition~1(b)]{ButzerWestphal1971}}]
\label{thm:ddkn}
Let $(Y,m)$ be a probability space, let $F:Y\to Y$ be a bimeasurable bijection with $F_*m=m$, and let $A\in L^2(m)$ with $\int A\,\mathrm dm=0$. If
$$
\sup_{N\ge1}\Bigl\lVert\sum_{n=0}^{N-1}A\circ F^n\Bigr\rVert_{L^2(m)}<\infty,
$$
then $A=B\circ F-B$ for some $B\in L^2(m)$.
\end{theorem}

\begin{proposition}
\label{prop:coboundary}
Let $T$, $\mu$ and $f$ be as in Lemma~\ref{lem:variance}. Then $\sigma_f^2=0$ if and only if there is $g\in L^2(\mu)$ with $f=g-g\circ T$ $\mu$-almost everywhere.
\end{proposition}

\begin{proof}
By Lemma~\ref{lem:variance}, $\sigma_f^2=0$ if and only if $\sup_n\norm{S_nf}_2<\infty$. If $\sup_n\norm{S_nf}_2<\infty$, then Theorem~\ref{thm:ddkn}, applied with $(Y,m)=(M,\mu)$ and $F=T$, gives $B\in L^2(\mu)$ with $f=B\circ T-B$, so $g:=-B$ satisfies $f=g-g\circ T$. Conversely, if $f=g-g\circ T$ with $g\in L^2(\mu)$, then $S_nf=g-g\circ T^n$, so $\norm{S_nf}_2\le2\norm g_2$ by invariance.
\end{proof}

\section{Moments from exponential mixing of pairs}
\label{sec:moments}

We prove that the fourth moment of $\max_{0\le k\le n}\abs{S_kf}/\sqrt n$ is controlled by exponential mixing of pairs (Lemma~\ref{prop:moments}). These bounds do not use the SRB property. The proof is an induction on the length of blocks of the orbit. A related induction on the block length, under a functional correlation bound for arbitrarily many observables, is used by Fleming-V\'azquez \cite[Section~5]{FlemingVazquez2022}. Here only \eqref{eq:EM} is available, and we apply it to the squares $(S_mf)^2$ of block sums. We mention that once $\norm{S_nf}_4\le C\sqrt n$ is established, the bound on the maximum also follows from maximal inequalities for stationary sequences (see \cite[Corollary~B1]{Serfling1970} and \cite[Proposition~1]{Wu2007}). We give a complete proof for the reader's convenience.

\begin{lemma}
\label{prop:moments}
Let $T:M\to M$ be a $\mathcal C^1$ diffeomorphism, let $\mu$ be a $T$-invariant Borel probability satisfying \eqref{eq:EM} for some $\alpha\in(0,1)$, $C_0<\infty$ and $c>0$, and let $f\in\mathcal C^\alpha(M)$ with $\mu(f)=0$. There is a constant $C_*<\infty$, depending only on $\alpha$, $\norm f_{\mathcal C^\alpha}$, $\norm{\mathrm{D}T}_\infty$, $C_0$ and $c$, such that
$$
\Bigl\lVert\max_{0\le k\le n}\abs{S_kf}\Bigr\rVert_4\le C_*\sqrt n\quad\text{for every }n\ge1.
$$
In particular, $\norm{S_nf}_4\le C_*\sqrt n$ for every $n\ge1$.
\end{lemma}

\begin{proof}
All constants introduced below depend only on $\alpha$, $\norm f_{\mathcal C^\alpha}$, $\norm{\mathrm{D}T}_\infty$, $C_0$ and $c$. For $n\ge1$ write
$$
S_n^*:=\max_{0\le k\le n}\abs{S_kf}.
$$
We prove that $\norm{S_n^*}_4\le C_*\sqrt n$ for every $n\ge1$, which gives the last assertion since $\abs{S_nf}\le S_n^*$. Set
$$
R:=\left\lceil\frac4c\log(2+\norm{\mathrm{D}T}_\infty)\right\rceil+1\quad\text{and}\quad a:=(4R)^4,
$$
hence $$e^{cR}>(2+\norm{\mathrm{D}T}_\infty)^4\quad\text{and}\quad  2Ra^{-1/4}=\frac{1}{2}.$$ For $m\ge1$ and $j\ge1$ write
$$
Y_j:=S_mf\circ T^{(j-1)m}=\sum_{i=(j-1)m}^{jm-1}f\circ T^i
$$
for the sum over the $j$-th block of length $m$.

We divide the proof into three steps.

\begin{step}[1]\label{step:mom-1}
We prove that, for every $m\ge1$ and all integers $1\le i<j$ with $j-i\ge R$,
\begin{equation}
\label{eq:squarepairs}
\mu\left(Y_i^2Y_j^2\right)\le C_2m^2,\quad\text{where }C_2:=V_f^2+C_0\norm f_{\mathcal C^\alpha}^4 .
\end{equation}
\end{step}

\begin{stepproof}
By Lemma~\ref{lem:variance}, $\mu((S_mf)^2)\le V_fm$. The norm $\norm\cdot_{\mathcal C^\alpha}$ is submultiplicative. Hence, by Lemma~\ref{lem:derivative},
$$
\norm{(S_mf)^2}_{\mathcal C^\alpha}\le\norm{S_mf}_{\mathcal C^\alpha}^2\le(2+\norm{\mathrm{D}T}_\infty)^{2m}\norm f_{\mathcal C^\alpha}^2 .
$$
By invariance under $T^{(i-1)m}$ and by \eqref{eq:EM} at time $(j-i)m$,
\begin{align*}
\mu\left(Y_i^2Y_j^2\right)=\mu\left((S_mf)^2\,(S_mf)^2\circ T^{(j-i)m}\right)&\le\mu\left((S_mf)^2\right)^2+C_0e^{-c(j-i)m}\norm{(S_mf)^2}_{\mathcal C^\alpha}^2\\
&\le V_f^2m^2+C_0\norm f_{\mathcal C^\alpha}^4\left(\frac{(2+\norm{\mathrm{D}T}_\infty)^4}{e^{cR}}\right)^m.
\end{align*}
Since $e^{cR}>(2+\norm{\mathrm{D}T}_\infty)^4$ and $m\ge1$, the right-hand side is at most $C_2m^2$.
\end{stepproof}

\begin{step}[2]\label{step:mom-2}
We prove that, for every $m\ge1$,
\begin{equation}
\label{eq:urec}
\frac{\norm{S^*_{am}}_4}{\sqrt{am}}\le\frac12\,\frac{\norm{S^*_m}_4}{\sqrt m}+C_2^{1/4}a^{3/2} .
\end{equation}
\end{step}

\begin{stepproof}
Fix $m\ge1$ and $x\in M$, and choose $j_x\in\{1,\dots,a\}$ such that
$$
\abs{Y_{j_x}(x)}=\max_{1\le j\le a}\abs{Y_j(x)}.
$$
For every $j\in\{1,\dots,a\}$ we have the two bounds
\begin{equation}
\label{eq:blockmax}
\abs{Y_j(x)}=\abs{S_mf\left(T^{(j-1)m}x\right)}\le S_m^*\left(T^{(j-1)m}x\right)\quad\text{and}\quad\abs{Y_j(x)}\le\abs{Y_{j_x}(x)Y_j(x)}^{1/2}.
\end{equation}

We define the set of the indices close to $j_x$,
$$
J_x:=\bigl\{j\in\{1,\dots,a\}\ ;\ \abs{j-j_x}<R\bigr\},\quad\text{so that}\quad\#J_x\le2R-1 .
$$

Let $0\le k\le am$ and write $k=qm+r$ with $0\le q\le a-1$ and $0\le r\le m$. We split the sum over the blocks into the indices in $J_x$, for which we use the first bound in \eqref{eq:blockmax}, and the other indices, for which we use the second one. Hence
\begin{align*}
\abs{S_kf(x)}&\;=\;\left|\sum_{j=1}^{q}Y_j(x)+S_rf\left(T^{qm}x\right)\right|\le\sum_{j\in J_x}\abs{Y_j(x)}+\sum_{\substack{1\le j\le a\\ j\notin J_x}}\abs{Y_j(x)}+S_m^*\left(T^{qm}x\right)\\
&\;\overset{\makebox[0pt]{\scriptsize\eqref{eq:blockmax}}}{\le}\;(2R-1)\max_{1\le j\le a}S_m^*\left(T^{(j-1)m}x\right)+\sum_{\substack{1\le j\le a\\ j\notin J_x}}\abs{Y_{j_x}(x)Y_j(x)}^{1/2}+S_m^*\left(T^{qm}x\right)\\
&\;\le\;2R\max_{1\le j\le a}S_m^*\left(T^{(j-1)m}x\right)+\sum_{\substack{1\le i<j\le a\\ j-i\ge R}}\abs{Y_i(x)Y_j(x)}^{1/2},
\end{align*}
where in the last inequality we used that $\abs{j-j_x}\ge R$ for $j\notin J_x$. The right-hand side does not depend on $k$. Taking the maximum over $0\le k\le am$ gives, for every $x\in M$,
\begin{equation}
\label{eq:Sstarpointwise}
S^*_{am}(x)\le2R\max_{1\le j\le a}S_m^*\left(T^{(j-1)m}x\right)+\sum_{\substack{1\le i<j\le a\\ j-i\ge R}}\abs{Y_i(x)Y_j(x)}^{1/2}.
\end{equation}

Finally we take $L^4$ norms. By invariance,
\begin{equation}
\label{eq:maxinvariance}
\mu\left(\max_{1\le j\le a}(S_m^*)^4\circ T^{(j-1)m}\right)\le\sum_{j=1}^a\mu\left((S_m^*)^4\circ T^{(j-1)m}\right)=a\,\mu\left((S_m^*)^4\right).
\end{equation}
The number of pairs $(i,j)$ with $1\le i<j\le a$ is at most $a^2$. Hence, by \eqref{eq:maxinvariance},
\begin{align*}
\norm{S^*_{am}}_4&\;\;\overset{\makebox[0pt]{\scriptsize\eqref{eq:Sstarpointwise}}}{\le}\;\;2Ra^{1/4}\norm{S_m^*}_4+\sum_{\substack{1\le i<j\le a\\ j-i\ge R}}\mu\left(Y_i^2Y_j^2\right)^{1/4}\\
&\;\;\overset{\makebox[0pt]{\scriptsize\eqref{eq:squarepairs}}}{\le}\;\;2Ra^{1/4}\norm{S_m^*}_4+C_2^{1/4}a^2\sqrt m .
\end{align*}
Dividing by $\sqrt{am}$ and using $2Ra^{-1/4}=1/2$ gives \eqref{eq:urec}.
\end{stepproof}

\begin{step}[3]\label{step:mom-3}
We conclude the proof.
\end{step}

\begin{stepproof}

We prove by induction on $r$ that, for every $r\ge0$,
\begin{equation}
\label{eq:powersofa}
\norm{S^*_{a^r}}_4\le\left(\norm f_{\mathcal C^\alpha}+2C_2^{1/4}a^{3/2}\right)\sqrt{a^r}.
\end{equation}
For $r=0$ we have $\norm{S^*_1}_4=\norm f_4\le\norm f_{\mathcal C^\alpha}$. If \eqref{eq:powersofa} holds for $r$, then
\begin{align*}
\frac{\norm{S^*_{a^{r+1}}}_4}{\sqrt{a^{r+1}}}&\overset{\eqref{eq:urec}}{\le}\frac12\,\frac{\norm{S^*_{a^r}}_4}{\sqrt{a^r}}+C_2^{1/4}a^{3/2}\\
&\overset{\eqref{eq:powersofa}}{\le}\frac12\left(\norm f_{\mathcal C^\alpha}+2C_2^{1/4}a^{3/2}\right)+C_2^{1/4}a^{3/2}\le\norm f_{\mathcal C^\alpha}+2C_2^{1/4}a^{3/2} ,
\end{align*}
which is \eqref{eq:powersofa} for $r+1$.

Let $n\ge1$ and choose $r\ge0$ with $a^{r-1}<n\le a^r$. Since $n\le a^r$, we have $S_n^*\le S^*_{a^r}$. Since $a^{r-1}<n$, we have $a^r=a\cdot a^{r-1}<an$, hence $\sqrt{a^r}<\sqrt a\sqrt n$. Hence, by \eqref{eq:powersofa},
$$
\norm{S_n^*}_4\le\left(\norm f_{\mathcal C^\alpha}+2C_2^{1/4}a^{3/2}\right)\sqrt{a^r}\le C_*\sqrt n,\quad\text{where }C_*:=\left(\norm f_{\mathcal C^\alpha}+2C_2^{1/4}a^{3/2}\right)\sqrt a .
$$
This proves the lemma.
\end{stepproof}
\end{proof}

We record two consequences of Lemma~\ref{prop:moments}, which are used in Section~\ref{sec:renormalisation}.

\begin{corollary}
\label{cor:moments}
Let $T$, $\mu$ and $f$ be as in Lemma~\ref{prop:moments}. Then
\begin{equation}
\label{eq:fourth}
M_4:=\sup_{n\ge1}\mu\left(\left(\frac{S_nf}{\sqrt n}\right)^4\right)<\infty ,
\end{equation}
and the family $\{(S_nf)^2/n\}_{n\ge1}$ is uniformly integrable, that is,
\begin{equation}
\label{eq:UI}
\lim_{R\to\infty}\,\sup_{n\ge1}\,\mu\left(\frac{(S_nf)^2}n\,\one_{\{(S_nf)^2/n>R\}}\right)=0 .
\end{equation}
\end{corollary}

\begin{proof}
By Lemma~\ref{prop:moments}, $M_4=\sup_{n\ge1}n^{-2}\norm{S_nf}_4^4\le C_*^4$, which proves \eqref{eq:fourth}. Since $y\,\one_{\{y>R\}}\le y^2/R$ for all $y\ge0$ and $R>0$,
$$
\sup_{n\ge1}\,\mu\left(\frac{(S_nf)^2}n\,\one_{\{(S_nf)^2/n>R\}}\right)\le\frac1R\,\sup_{n\ge1}\,\mu\left(\left(\frac{S_nf}{\sqrt n}\right)^4\right)=\frac{M_4}R\xrightarrow{R\to\infty}0,
$$
which proves \eqref{eq:UI}.
\end{proof}

\section{Dyadic renormalisation and the proof of Theorem~\ref{thm:C}}
\label{sec:renormalisation}

In this section we prove Theorem~\ref{thm:C}. The proof only uses \eqref{eq:EM}, the a priori bounds of Section~\ref{sec:moments} and, for the implication from \ref{C:indep} to \ref{C:wip}, the hypothesis \ref{C:indep}. We first introduce the concatenation map and the renormalisation map, then prove the tightness of the laws $\mathbb P_n$ and the fixed point equation satisfied by their limits, and finally identify the limits.

\subsection{Concatenation of paths}
\label{sec:concatenation}

The concatenation map is
\begin{align*}
\Cat:\pathsp\times\pathsp&\to\pathsp\\
(u,v)&\mapsto\Cat(u,v),
\end{align*}
where
$$
\Cat(u,v)(t):=\begin{cases}\dfrac1{\sqrt2}\,u(2t),&0\le t\le1/2,\\[8pt] \dfrac1{\sqrt2}\bigl(u(1)+v(2t-1)\bigr),&1/2\le t\le1 .\end{cases}
$$
The two formulas agree at $t=1/2$ because $v(0)=0$, and $\Cat(u,v)(0)=0$, so $\Cat(u,v)\in\pathsp$.

For $u,u',v,v'\in\pathsp$,
$$
\norm{\Cat(u,v)-\Cat(u',v')}_\infty\le\frac1{\sqrt2}\bigl(\norm{u-u'}_\infty+\norm{v-v'}_\infty\bigr),
$$
since on $[1/2,1]$ the difference is at most $(\abs{u(1)-u'(1)}+\norm{v-v'}_\infty)/\sqrt2$. In particular $\Cat$ is continuous. Moreover $\Cat$ is a bijection, with inverse $\Cat^{-1}(w)=(u,v)$, where
\begin{equation}
\label{eq:catinv}
u(t):=\sqrt2\,w(t/2)\quad\text{and}\quad v(s):=\sqrt2\,w\Bigl(\frac{1+s}2\Bigr)-\sqrt2\,w\Bigl(\frac12\Bigr),\quad\text{where }0\le t,s\le1,
\end{equation}
and $\Cat^{-1}$ is continuous, since $\norm{u-u'}_\infty+\norm{v-v'}_\infty\le3\sqrt2\,\norm{w-w'}_\infty$ for $(u,v)=\Cat^{-1}(w)$ and $(u',v')=\Cat^{-1}(w')$.

For $f:M\to\R$, real $t\ge0$ and $x\in M$, define
\begin{equation}
\label{eq:real-sums}
S_tf(x):=S_{\lfloor t\rfloor}f(x)+(t-\lfloor t\rfloor)\,f(T^{\lfloor t\rfloor}x) .
\end{equation}
Recall from \eqref{eq:polygonal} that the polygonal process is given by
$$
W^{(m)}_t(x)=\frac{S_{mt}f(x)}{\sqrt m},\quad m\ge1,\quad x\in M,\quad t\in[0,1].
$$%
Also, recall that $\mathbb P_m:=\Law_\mu(W^{(m)})$ is the law on $\pathsp$ of the path $W^{(m)}_\cdot(x)$ when $x$ has law $\mu$. 

\begin{lemma}
\label{lem:concat}
Let $T:M\to M$ be a diffeomorphism and let $f:M\to\R$ be a bounded Borel function. For every $m\ge1$ and $x\in M$,
$$
W^{(2m)}_\cdot(T^{-m}x)=\Cat\bigl(W^{(m)}_\cdot(T^{-m}x),W^{(m)}_\cdot(x)\bigr).
$$
Hence $\mathbb P_{2m}=\Cat_*\Law_\mu(W^{(m)}\circ T^{-m},W^{(m)})$ for every $T$-invariant Borel probability $\mu$.
\end{lemma}

\begin{proof}
For $0\le t\le1/2$,
$$
W^{(2m)}_t(T^{-m}x)=\frac{S_{2mt}f(T^{-m}x)}{\sqrt{2m}}=\frac1{\sqrt2}\,W^{(m)}_{2t}(T^{-m}x).
$$
By \eqref{eq:real-sums}, $S_{m+r}f(T^{-m}x)=S_mf(T^{-m}x)+S_rf(x)$ for every real $r\ge0$. Hence, for $1/2\le t\le1$,
$$
W^{(2m)}_t(T^{-m}x)=\frac{S_mf(T^{-m}x)+S_{m(2t-1)}f(x)}{\sqrt{2m}}=\frac1{\sqrt2}\left(W^{(m)}_1(T^{-m}x)+W^{(m)}_{2t-1}(x)\right).
$$
By the definition of $\Cat$, this proves the first claim. The equality of the laws then follows from $T$-invariance of $\mu$.
\end{proof}

\begin{lemma}
\label{lem:odd}
Let $T:M\to M$ be a diffeomorphism and let $f:M\to\R$ be a bounded Borel function. For every $n\ge2$ and $x\in M$,
$$
\norm{W^{(n)}_\cdot(x)-W^{(2\lfloor n/2\rfloor)}_\cdot(x)}_\infty\le\frac{2\norm f_\infty}{\sqrt n}.
$$
Hence, $\dBL(\mathbb P_n,\mathbb P_{2\lfloor n/2\rfloor})\le2\norm f_\infty/\sqrt n$ for every $T$-invariant Borel probability $\mu$.
\end{lemma}

\begin{proof}
If $n$ is even there is nothing to prove. Assume that $n$ is odd, so that $2\lfloor n/2\rfloor=n-1$. For every $t\in[0,1]$,
\begin{align*}
\abs{W^{(n)}_t(x)-W^{(n-1)}_t(x)}&\le\frac{\abs{S_{nt}f(x)-S_{(n-1)t}f(x)}}{\sqrt n}+\left(\frac1{\sqrt{n-1}}-\frac1{\sqrt n}\right)\abs{S_{(n-1)t}f(x)}\\
&\le\frac{\norm f_\infty}{\sqrt n}+\left(\frac1{\sqrt{n-1}}-\frac1{\sqrt n}\right)(n-1)\norm f_\infty\le\frac{2\norm f_\infty}{\sqrt n},
\end{align*}
where the last inequality uses $\sqrt{n-1}\,\bigl(\sqrt n-\sqrt{n-1}\bigr)\le1$. The second claim follows from Lemma~\ref{lem:BL}\ref{BL:c}.
\end{proof}

\subsection{Tightness}
\label{sec:tightness}

In this subsection we show that the laws $\mathbb P_n$ are tight in $\pathsp$. This allows us, for any sequence $n_\ell\to\infty$, to extract a single
subsequence $(n'_\ell)$ such that $\mathbb P_{\lfloor n'_\ell/2^r\rfloor}$ converges weakly for every $r\ge0$. We use these limits in the next subsection
to obtain the dyadic renormalisation equation.

\begin{lemma}
\label{lem:increments}
Let $T$, $\mu$ and $f$ be as in Lemma~\ref{prop:moments}. There is $C<\infty$ such that for all $n\ge1$ and $0\le s\le t\le1$,
$$
\int\abs{W^{(n)}_t(x)-W^{(n)}_s(x)}^4\,\mu(\mathrm dx)\le C(t-s)^2 .
$$
\end{lemma}

\begin{proof}
For every real $r\ge0$,
\begin{align}
\int_0^1S_{\lfloor r+u\rfloor}f\,\mathrm du&=\int_0^{\lfloor r\rfloor+1-r}S_{\lfloor r\rfloor}f\,\mathrm du+\int_{\lfloor r\rfloor+1-r}^1S_{\lfloor r\rfloor+1}f\,\mathrm du\notag\\
&=(\lfloor r\rfloor+1-r)\,S_{\lfloor r\rfloor}f+(r-\lfloor r\rfloor)\bigl(S_{\lfloor r\rfloor}f+f\circ T^{\lfloor r\rfloor}\bigr)\overset{\eqref{eq:real-sums}}{=}S_rf .\label{eq:average}
\end{align}
The same computation with $f$ replaced by the constant function $1$ gives $\int_0^1\lfloor r+u\rfloor\,\mathrm du=r$.

Let $n\ge1$ and $0\le s\le t\le1$. Then
\begin{align*}
\left\lVert W^{(n)}_t-W^{(n)}_s\right\rVert_4&\;=\;\frac1{\sqrt n}\norm{S_{nt}f-S_{ns}f}_4\overset{\eqref{eq:average}}{\le}\frac1{\sqrt n}\int_0^1\left\lVert S_{\lfloor nt+u\rfloor}f-S_{\lfloor ns+u\rfloor}f\right\rVert_4\,\mathrm du\\
&\;\overset{\makebox[0pt]{\scriptsize\eqref{eq:fourth}}}{\le}\;\frac{M_4^{1/4}}{\sqrt n}\int_0^1\bigl(\lfloor nt+u\rfloor-\lfloor ns+u\rfloor\bigr)^{1/2}\,\mathrm du\\
&\;\le\;\frac{M_4^{1/4}}{\sqrt n}\left(\int_0^1\bigl(\lfloor nt+u\rfloor-\lfloor ns+u\rfloor\bigr)\,\mathrm du\right)^{1/2}=M_4^{1/4}\sqrt{t-s},
\end{align*}
where the second inequality also uses invariance and the third one is Jensen's inequality. Hence the lemma holds with $C:=M_4$.
\end{proof}

We use the following tightness criterion.

\begin{theorem}[{\cite[Theorem~12.3]{Billingsley1968}}]
\label{thm:tightness}
Let $(X_n)_{n\ge1}$ be random elements of $\mathcal C^0([0,1],\R)$ defined on a probability space $(\Omega,\P)$. Suppose that $(X_n(0))_{n\ge1}$ is tight and that there are $\kappa\ge0$, $\theta>1$ and a nondecreasing continuous function $F:[0,1]\to\R$ such that
$$
\P\bigl\{\abs{X_n(t_2)-X_n(t_1)}\ge\lambda\bigr\}\le\lambda^{-\kappa}\abs{F(t_2)-F(t_1)}^\theta
$$
for all $t_1,t_2\in[0,1]$, $n\ge1$ and $\lambda>0$. Then $(X_n)_{n\ge1}$ is tight.
\end{theorem}

\begin{corollary}
\label{cor:tight}
Let $T$, $\mu$ and $f$ be as in Lemma~\ref{prop:moments}. The family $\{\mathbb P_n\ ;\ n\ge1\}$ is tight in $\pathsp$. In particular, for every sequence $(k_\ell)_{\ell\ge1}$ of positive integers, the sequence $(\mathbb P_{k_\ell})_{\ell\ge1}$ has a weakly convergent subsequence.
\end{corollary}

\begin{proof}
For $\lambda>0$, Markov's inequality and Lemma~\ref{lem:increments} give
$$
\mu\bigl\{x\in M\ ;\ \abs{W^{(n)}_t(x)-W^{(n)}_s(x)}\ge\lambda\bigr\}
\le \lambda^{-4}\int\abs{W^{(n)}_t(x)-W^{(n)}_s(x)}^4\,\mu(\mathrm dx)
\le \lambda^{-4}C(t-s)^2.
$$
All the paths start at zero, so Theorem~\ref{thm:tightness} with $\kappa=4$, $\theta=2$ and $F(t)=C^{1/2}t$ shows that $(\mathbb P_n)$ is tight. Since $\pathsp$ is complete and separable, the last assertion follows from \ref{W:prokhorov} (Prokhorov's theorem).
\end{proof}

\subsection{The fixed point equation}
\label{sec:fixedpoint}

In this subsection we show that the limits of the path laws at successive
dyadic scales satisfy a renormalisation equation. Tightness lets us
extract a single subsequence along which the laws converge at every
scale. By Lemma~\ref{lem:concat} and condition~\ref{C:indep} of Theorem~\ref{thm:C},
the limit at scale $r$ is the law of $\Cat(u,v)$ when $u$ and $v$ are
independent paths with the limiting law at scale $r+1$.

\begin{proposition}
\label{prop:fixedpoint}
Let $T:M\to M$ be a $\mathcal C^1$ diffeomorphism, let $\mu$ be a
$T$-invariant Borel probability satisfying \eqref{eq:EM} for some
$\alpha\in(0,1)$, $C_0<\infty$ and $c>0$, and let
$f\in\mathcal C^\alpha(M)$ with $\mu(f)=0$. Assume condition~\ref{C:indep} of Theorem~\ref{thm:C}, that is,
\begin{equation}
\label{eq:fixedpoint-hyp}
\dBL\left(
\Law_\mu\left(W^{(m)}\circ T^{-m},\,W^{(m)}\right),
\,\mathbb P_m\otimes\mathbb P_m
\right)\xrightarrow{m\to\infty}0.
\end{equation}
Let $(n_\ell)_{\ell\ge1}$ be a sequence of positive integers with
$n_\ell\to\infty$. There are a subsequence $(n'_\ell)$ of $(n_\ell)$
and probabilities $\mathbb P^{(r)}$ on $\pathsp$, for $r\ge0$, such that
\begin{equation}
\label{eq:diagonal}
\mathbb P_{\lfloor n'_\ell/2^r\rfloor}\xRightarrow{\ell\to\infty}\mathbb P^{(r)}\quad\text{for every }r\ge0,
\end{equation}
and
\begin{equation}
\label{eq:limitrec}
\mathbb P^{(r)}=\Cat_*\bigl(\mathbb P^{(r+1)}\otimes \mathbb P^{(r+1)}\bigr)\quad\text{for every }r\ge0 .
\end{equation}
\end{proposition}

\begin{proof}
For each fixed $r\ge0$, the integers $\lfloor n_\ell/2^r\rfloor$
are positive for $\ell$ large and tend to infinity. By
Corollary~\ref{cor:tight} and a diagonal extraction, there is a
subsequence $(n'_\ell)$ along which \eqref{eq:diagonal} holds for
every $r\ge0$.

Set $m_{\ell,r}:=\lfloor n'_\ell/2^r\rfloor$ for $r\ge0$.
Fix $r\ge0$. Then $m_{\ell,r}\in\{2m_{\ell,r+1},2m_{\ell,r+1}+1\}$.
By \eqref{eq:diagonal},
$\mathbb P_{m_{\ell,r+1}}\xRightarrow{\ell\to\infty}\mathbb P^{(r+1)}$,
so \ref{W:product} gives
\begin{equation}
\label{eq:dyadic-product-limit}
\mathbb P_{m_{\ell,r+1}}\otimes\mathbb P_{m_{\ell,r+1}}
\xRightarrow{\ell\to\infty}
\mathbb P^{(r+1)}\otimes\mathbb P^{(r+1)}.
\end{equation}
Combining \eqref{eq:dyadic-product-limit} with
\eqref{eq:fixedpoint-hyp} and Lemma~\ref{lem:BL}\ref{BL:b},
we obtain
\begin{equation}
\label{eq:dyadic-joint-limit}
\Law_\mu\left(W^{(m_{\ell,r+1})}\circ T^{-m_{\ell,r+1}},
W^{(m_{\ell,r+1})}\right)
\xRightarrow{\ell\to\infty}
\mathbb P^{(r+1)}\otimes\mathbb P^{(r+1)}.
\end{equation}
By Lemma~\ref{lem:concat} and continuity of $\Cat$ (see \ref{W:mapping}),
\eqref{eq:dyadic-joint-limit} implies
\begin{equation}
\label{eq:dyadic-even-limit}
\mathbb P_{2m_{\ell,r+1}}
=\Cat_*\Law_\mu\left(W^{(m_{\ell,r+1})}\circ T^{-m_{\ell,r+1}},
W^{(m_{\ell,r+1})}\right)
\xRightarrow{\ell\to\infty}
\Cat_*\left(\mathbb P^{(r+1)}\otimes\mathbb P^{(r+1)}\right).
\end{equation}

Since $2\lfloor m_{\ell,r}/2\rfloor=2m_{\ell,r+1}$,
Lemma~\ref{lem:odd} gives
\begin{equation}
\label{eq:dyadic-odd-distance}
\dBL\left(\mathbb P_{m_{\ell,r}},\mathbb P_{2m_{\ell,r+1}}\right)
\le\frac{2\norm f_\infty}{\sqrt{m_{\ell,r}}}
\xrightarrow{\ell\to\infty}0.
\end{equation}
By \eqref{eq:dyadic-even-limit}, \eqref{eq:dyadic-odd-distance}
and Lemma~\ref{lem:BL}\ref{BL:b}, we have
\begin{equation}
\label{eq:dyadic-full-limit}
\mathbb P_{m_{\ell,r}}
\xRightarrow{\ell\to\infty}
\Cat_*\left(\mathbb P^{(r+1)}\otimes\mathbb P^{(r+1)}\right).
\end{equation}
By \eqref{eq:diagonal}, the same sequence converges weakly to
$\mathbb P^{(r)}$. Comparing this with \eqref{eq:dyadic-full-limit}
gives \eqref{eq:limitrec}.
\end{proof}

\subsection{Renormalisation map and the \texorpdfstring{$d_3$}{d3} metric}
\label{sec:fourier}

In this subsection we define a suitable space $\mathcal M_{\sigma^2}$ of probabilities on $\R$ and recall that the renormalisation map $\Ren$ is a contraction on $\mathcal M_{\sigma^2}$ for the metric $d_3$. Evaluating
the recursion of Proposition~\ref{prop:fixedpoint} at time $1$ gives a recursion for the endpoint laws
under $\Ren$. In Section~\ref{sec:identification}, we use this contraction
to identify the limiting endpoint laws as Gaussian.

\begin{definition}
For a probability $\nu$ on $\R$, its characteristic function is
$$
\widehat\nu(s):=\int_\R e^{isx}\,\nu(\mathrm dx),\quad s\in\R.
$$
The renormalisation map sends $\nu$ to
$\Ren(\nu):=\Law\left(\frac{X+X'}{\sqrt2}\right)$, where $X$ and $X'$
are independent random variables with law $\nu$.
\end{definition}

By independence,
\begin{equation}
\label{eq:renfourier}
\widehat{\Ren(\nu)}(s)=\widehat\nu\left(\frac{s}{\sqrt2}\right)^2
\quad\text{for all }s\in\R.
\end{equation}

\begin{definition}
For $\sigma\ge0$, let
$$
\mathcal M_{\sigma^2}:=
\left\{\nu\text{ a Borel probability on }\R\ ;\
\int_\R x\,\nu(\mathrm dx)=0,\ 
\int_\R x^2\,\nu(\mathrm dx)=\sigma^2,\ 
\int_\R\abs{x}^3\,\nu(\mathrm dx)<\infty
\right\}.
$$
For $\nu,\nu'\in\mathcal M_{\sigma^2}$, following Gabetta, Toscani and
Wennberg \cite{GabettaToscaniWennberg1995}, we define
$$
d_3(\nu,\nu'):=\sup_{s\ne0}
\frac{\abs{\widehat\nu(s)-\widehat{\nu'}(s)}}{\abs{s}^3}.
$$
\end{definition}

If $\nu\in\mathcal M_{\sigma^2}$, then $\Ren(\nu)\in\mathcal M_{\sigma^2}$, since the
mean and variance are preserved and $(X+X')/\sqrt2$ has finite
third absolute moment.

The following lemma collects well-known properties of $d_3$ and $\Ren$.

\begin{lemma}
\label{lem:contraction}
Let $\sigma\ge0$ and $\nu,\nu'\in\mathcal M_{\sigma^2}$. Then the following hold:
\begin{enumerate}[label=\textup{(\alph*)},leftmargin=*]
\item\label{con:a} $d_3(\nu,\nu')\le\frac16\bigl(\int\abs x^3\,\mathrm d\nu+\int\abs x^3\,\mathrm d\nu'\bigr)$.
\item\label{con:b} $d_3(\Ren(\nu),\Ren(\nu'))\le\frac1{\sqrt2}\,d_3(\nu,\nu')$.
\item\label{con:c} If $d_3(\nu,\nu')=0$, then $\nu=\nu'$.
\item\label{con:d} The Gaussian law $\calN(0,\sigma^2)$ lies in $\mathcal M_{\sigma^2}$ and satisfies $\Ren\bigl(\calN(0,\sigma^2)\bigr)=\calN(0,\sigma^2)$.
\end{enumerate}
\end{lemma}

\begin{proof}
For \ref{con:a}, set $R(y):=e^{iy}-1-iy+y^2/2$. Taylor's formula gives
$\abs{R(y)}\le\frac12\int_0^{\abs{y}}u^2\,\mathrm du=\abs{y}^3/6$
\cite[Theorem~6.4.2]{Chung2001}. Since the moments through order two agree,
$$
\abs{\widehat\nu(s)-\widehat{\nu'}(s)}
=\abs{\int_\R R(sx)\,(\nu-\nu')(\mathrm dx)}
\le\frac{\abs{s}^3}{6}\int_\R\abs{x}^3\,(\nu+\nu')(\mathrm dx).
$$
Divide by $\abs{s}^3$ and take the supremum over $s\ne0$.

For \ref{con:b}, let $s\ne0$. Since characteristic functions are bounded by $1$,
\begin{align*}
\frac{\abs{\widehat{\Ren(\nu)}(s)-\widehat{\Ren(\nu')}(s)}}{\abs s^3}
&\overset{\eqref{eq:renfourier}}{=}\frac{\abs{\widehat\nu(s/\sqrt2)-\widehat{\nu'}(s/\sqrt2)}\,\abs{\widehat\nu(s/\sqrt2)+\widehat{\nu'}(s/\sqrt2)}}{\abs s^3}\\
&\le\frac2{2^{3/2}}\,\frac{\abs{\widehat\nu(s/\sqrt2)-\widehat{\nu'}(s/\sqrt2)}}{\abs{s/\sqrt2}^3}\le\frac1{\sqrt2}\,d_3(\nu,\nu').
\end{align*}
Taking the supremum over $s\ne0$ proves \ref{con:b}. For $\sigma=1$, this is \cite[Theorem~1.3]{Ott2023}.

Item~\ref{con:c} follows from the uniqueness of characteristic
functions \cite[Appendix~A]{Ott2023}.
For \ref{con:d}, if $X$ and $X'$ are independent with law $\calN(0,\sigma^2)$,
then $(X+X')/\sqrt2$ also has law $\calN(0,\sigma^2)$. The converse is P\'olya's characterisation of the Gaussian law \cite{Polya1923} (see also Sinai's discussion of the Gaussian fixed points
of the dyadic map \cite[Section~2, Equations~(1)--(2)]{Sinai2007}).
\end{proof}

\subsection{Identification of the limit}
\label{sec:identification}

We first show that the endpoint laws of the limits in
Proposition~\ref{prop:fixedpoint} are centred Gaussian with variance
$\sigma_f^2$. We then use the recursion of Proposition~\ref{prop:fixedpoint} to identify
the joint laws of the dyadic increments, which determine the law of
the limiting path.

To pass to the limit in the first two moments and bound the fourth
moment, we use the following standard results.

\begin{theorem}[{\cite[Theorems~3.4 and~3.5]{Billingsley1999}}]
\label{thm:billingsley-moments}
Let $(X_n)_{n\ge1}$ and $X$ be real random variables. Suppose that
$X_n\xRightarrow{n\to\infty}X$. Then the following hold:
\begin{enumerate}[label=\textup{(\alph*)},leftmargin=*]
\item\label{billingsley:liminf}
$\E\abs{X}\le\liminf_{n\to\infty}\E\abs{X_n}$.
\item\label{billingsley:UI}
If, in addition, $(X_n)_{n\ge1}$ is uniformly integrable, then $X$
is integrable and $\E X_n\xrightarrow{n\to\infty}\E X$.
\end{enumerate}
\end{theorem}

\begin{lemma}
\label{lem:endpoints}
Let $T$ be a $\mathcal C^1$ diffeomorphism and let $\mu$ be a
$T$-invariant Borel probability satisfying \eqref{eq:EM} for some
$\alpha\in(0,1)$. Let $f\in\mathcal C^\alpha(M)$ with $\mu(f)=0$.
Suppose that $(n'_\ell)$ is a sequence of positive integers tending to
infinity and that the probabilities $\mathbb P^{(r)}$ on $\pathsp$
satisfy
\begin{equation}
\label{eq:endpoints-path-limit}
\mathbb P_{\lfloor n'_\ell/2^r\rfloor}
\xRightarrow{\ell\to\infty}\mathbb P^{(r)}
\quad\text{for every }r\ge0
\end{equation}
and
\begin{equation}
\label{eq:endpoints-path-recursion}
\mathbb P^{(r)}
=\Cat_*\bigl(\mathbb P^{(r+1)}\otimes\mathbb P^{(r+1)}\bigr)
\quad\text{for every }r\ge0.
\end{equation}
Set $\nu_r:=(\ev_1)_*\mathbb P^{(r)}$. Then
$$
\nu_r=\calN(0,\sigma_f^2)\quad\text{for every }r\ge0,
$$
where $\sigma_f^2$ is the Green--Kubo variance from Lemma~\ref{lem:variance}.
\end{lemma}

\begin{proof}
We start by showing that $\nu_r\in\mathcal M_{\sigma_f^2}$ for every $r\ge0$. Fix $r$ and write $m_{\ell,r}:=\lfloor n'_\ell/2^r\rfloor$.
For $\ell$ sufficiently large, set $X_\ell:=S_{m_{\ell,r}}f/\sqrt{m_{\ell,r}}$.
Since $W^{(m)}_1(x)=S_mf(x)/\sqrt m$, applying the continuous map
$\ev_1$ to \eqref{eq:endpoints-path-limit} gives
$$
\Law_\mu(X_\ell)
=(\ev_1)_*\mathbb P_{m_{\ell,r}}\xRightarrow{\ell\to\infty}\nu_r.
$$
By Corollary~\ref{cor:moments}, $(X_\ell^2)$ is uniformly integrable. The sequence
$(X_\ell)$ is also uniformly integrable, since
$$
\mu\bigl(\abs{X_\ell}\one_{\{\abs{X_\ell}>R\}}\bigr)
\le R^{-1}\mu(X_\ell^2)
\quad\text{for }R>0
$$
and the second moments are uniformly bounded by Lemma~\ref{lem:variance}.

Let $X$ have law $\nu_r$. Then $X_\ell\xRightarrow{\ell\to\infty}X$,
and the continuity of $x\mapsto x^2$ gives
$X_\ell^2\xRightarrow{\ell\to\infty}X^2$. Since both sequences are
uniformly integrable, Theorem~\ref{thm:billingsley-moments}\ref{billingsley:UI}
applied to $(X_\ell)$ and $(X_\ell^2)$ gives, respectively,
$$
\lim_{\ell\to\infty}\mu(X_\ell)=\int_\R x\,\nu_r(\mathrm dx)
\quad\text{and}\quad
\lim_{\ell\to\infty}\mu(X_\ell^2)=\int_\R x^2\,\nu_r(\mathrm dx).
$$
Since $\mu(f)=0$, invariance and Lemma~\ref{lem:variance} give
$$
\int x\,\mathrm d\nu_r=0,\quad
\int x^2\,\mathrm d\nu_r
=\lim_{\ell\to\infty}\mu(X_\ell^2)
=\sigma_f^2.
$$
By continuity of $x\mapsto x^4$, we have
$X_\ell^4\xRightarrow{\ell\to\infty}X^4$. Thus
Theorem~\ref{thm:billingsley-moments}\ref{billingsley:liminf}
and Corollary~\ref{cor:moments} give
$$
\int x^4\,\mathrm d\nu_r
\le\liminf_{\ell\to\infty}\mu(X_\ell^4)
\le M_4.
$$
Thus $\int\abs{x}^3\,\mathrm d\nu_r\le M_4^{3/4}$ and
$\nu_r\in\mathcal M_{\sigma_f^2}$.

We now prove that $\nu_r=\calN(0,\sigma_f^2)$. Since $\ev_1(\Cat(u,v))=(u(1)+v(1))/\sqrt2$, applying $\ev_1$ to
\eqref{eq:endpoints-path-recursion} gives $\nu_r=\Ren(\nu_{r+1})$.
Let $\gamma:=\calN(0,\sigma_f^2)$. By Lemma~\ref{lem:contraction}\ref{con:d},
$\Ren(\gamma)=\gamma$. Iterating the two identities and applying
Lemma~\ref{lem:contraction}\ref{con:a}--\ref{con:b} gives
\begin{align*}
d_3(\nu_r,\gamma)
&=d_3(\Ren^k(\nu_{r+k}),\Ren^k(\gamma))\\
&\le 2^{-k/2}d_3(\nu_{r+k},\gamma)
\le 2^{-k/2}\frac{M_4^{3/4}+\int\abs{x}^3\,\gamma(\mathrm dx)}{6}.
\end{align*}
Letting $k\to\infty$ gives $d_3(\nu_r,\gamma)=0$, so $\nu_r=\gamma$
by Lemma~\ref{lem:contraction}\ref{con:c}.
\end{proof}

\begin{lemma}
\label{lem:increments-dyadic}
Let $(\mathbb P^{(j)})_{j\ge0}$ be a family of Borel probabilities on
$\pathsp$ such that
\begin{equation}
\label{eq:dyadic-rec}
\mathbb P^{(j)}
=\Cat_*\bigl(\mathbb P^{(j+1)}\otimes\mathbb P^{(j+1)}\bigr)
\quad\text{for every }j\ge0,
\end{equation}
and assume that there is $\sigma\ge0$ with $(\ev_1)_*\mathbb P^{(j)}=\calN(0,\sigma^2)$ for every $j\ge0$. Let $\Delta^r$ be the dyadic increments defined in \eqref{eq:dyadic-incr}. Then
$$
(\Delta^r)_*\mathbb P^{(j)}=\calN(0,2^{-r}\sigma^2)^{\otimes2^r}\quad\text{for every }j,r\ge0.
$$
\end{lemma}

\begin{proof}
We argue by induction on $r$. For $r=0$ we have $\Delta^0(w)=w(1)=\ev_1(w)$, so $(\Delta^0)_*\mathbb P^{(j)}=(\ev_1)_*\mathbb P^{(j)}=\calN(0,\sigma^2)$ for every $j\ge0$.

Assume that, for some $r\ge0$, $(\Delta^r)_*\mathbb P^{(j)}=\calN(0,2^{-r}\sigma^2)^{\otimes2^r}$ for every $j\ge0$. We first compute the increments of a concatenation. Let $u,v\in\pathsp$ and $1\le i\le2^r$. By the definition of $\Cat$,
$$
\Cat(u,v)(i2^{-r-1})=\frac1{\sqrt2}\,u(i2^{-r})\quad\text{and}\quad\Cat(u,v)\bigl((2^r+i)2^{-r-1}\bigr)=\frac1{\sqrt2}\bigl(u(1)+v(i2^{-r})\bigr).
$$
Taking differences of consecutive values, the term $u(1)$ cancels in the second formula, and we obtain
$$
\Delta^{r+1}_i(\Cat(u,v))=\frac1{\sqrt2}\,\Delta^r_i(u)\quad\text{and}\quad\Delta^{r+1}_{2^r+i}(\Cat(u,v))=\frac1{\sqrt2}\,\Delta^r_i(v).
$$
In other words,
\begin{equation}
\label{eq:incrcat}
\Delta^{r+1}(\Cat(u,v))=\frac1{\sqrt2}\bigl(\Delta^r(u),\Delta^r(v)\bigr)\in\R^{2^{r+1}}\quad\text{for all }u,v\in\pathsp .
\end{equation}

Now fix $j\ge0$. By \eqref{eq:dyadic-rec}, $(\Delta^{r+1})_*\mathbb P^{(j)}$ is the image of $\mathbb P^{(j+1)}\otimes\mathbb P^{(j+1)}$ under the map $(u,v)\mapsto\Delta^{r+1}(\Cat(u,v))$. By \eqref{eq:incrcat}, it is therefore the image under multiplication by $1/\sqrt2$ of
$$
(\Delta^r)_*\mathbb P^{(j+1)}\otimes(\Delta^r)_*\mathbb P^{(j+1)}=\calN(0,2^{-r}\sigma^2)^{\otimes2^r}\otimes\calN(0,2^{-r}\sigma^2)^{\otimes2^r}=\calN(0,2^{-r}\sigma^2)^{\otimes2^{r+1}},
$$
where we used the induction hypothesis with $j+1$ in place of $j$. Multiplication by $1/\sqrt2$ sends $\calN(0,2^{-r}\sigma^2)$ to $\calN(0,2^{-r-1}\sigma^2)$ in each coordinate. Hence
$$
(\Delta^{r+1})_*\mathbb P^{(j)}=\calN(0,2^{-r-1}\sigma^2)^{\otimes2^{r+1}},
$$
which is the claim for $r+1$.
\end{proof}

\subsection{Proof of Theorem~\ref{thm:C}}
\label{sec:proofC}

Let $T$, $\mu$ and $f$ be as in Theorem~\ref{thm:C}. By Section~\ref{sec:standing} we may assume that $\alpha<1$.

Assume \ref{C:indep}. By Lemma~\ref{lem:variance}, the series defining
$\sigma_f^2$ converges absolutely and $\sigma_f^2\ge0$. Let $B$ be
a standard Brownian motion.

Take any sequence $n_\ell\to\infty$. Proposition~\ref{prop:fixedpoint}
gives a subsequence $(n'_\ell)$ and limit laws $\mathbb P^{(r)}$
such that $\mathbb P_{\lfloor n'_\ell/2^r\rfloor}\xRightarrow{\ell\to\infty}\mathbb P^{(r)}$ and $\mathbb P^{(r)}=\Cat_*(\mathbb P^{(r+1)}\otimes\mathbb P^{(r+1)})$ for every $r\ge0$. In particular,
$$
\mathbb P_{n'_\ell}\xRightarrow{\ell\to\infty}\mathbb P^{(0)}.
$$

We prove that $\mathbb P^{(0)}=\Law(\sigma_fB)$. Let $r\ge0$. By Lemma~\ref{lem:endpoints}, $(\ev_1)_*\mathbb P^{(j)}=\calN(0,\sigma_f^2)$ for every $j\ge0$. Hence, by Lemma~\ref{lem:increments-dyadic} with $\sigma=\sigma_f$ and $j=0$,
$$
(\Delta^r)_*\mathbb P^{(0)}=\calN(0,2^{-r}\sigma_f^2)^{\otimes2^r}.
$$
The Brownian increments $B(i2^{-r})-B((i-1)2^{-r})$, for $1\le i\le2^r$, are independent with law $\calN(0,2^{-r})$. Hence
$$
(\Delta^r)_*\Law(\sigma_fB)=\calN(0,2^{-r}\sigma_f^2)^{\otimes2^r}=(\Delta^r)_*\mathbb P^{(0)}.
$$
Since $r\ge0$ was arbitrary, Lemma~\ref{lem:determining} gives $\mathbb P^{(0)}=\Law(\sigma_fB)$.

The subsequence criterion \ref{W:subseq} now gives \ref{C:wip}.
Applying the continuous map $\ev_1$ yields the CLT, since
$W^{(n)}_1(x)=S_nf(x)/\sqrt n$ and $\sigma_fB(1)$ has law
$\calN(0,\sigma_f^2)$.

We now prove that \ref{C:wip} implies \ref{C:indep}. Let $\mathbb W:=\Law(\sigma_fB)$. Lemma~\ref{lem:concat} and the continuity of $\Cat^{-1}$ give
$$
\Law_\mu(W^{(m)}\circ T^{-m},W^{(m)})=(\Cat^{-1})_*\mathbb P_{2m}\xRightarrow{m\to\infty}(\Cat^{-1})_*\mathbb W .
$$
If $w=\sigma_fB$ and $(u,v)=\Cat^{-1}(w)$, then by \eqref{eq:catinv}
$$
u(t)=\sigma_f\sqrt2\,B(t/2)\quad\text{and}\quad v(s)=\sigma_f\sqrt2\,\Bigl(B\Bigl(\frac{1+s}2\Bigr)-B\Bigl(\frac12\Bigr)\Bigr).
$$
These two paths are independent by the independence of the increments of Brownian motion, and each has law $\mathbb W$ by Brownian scaling and stationarity of increments. Thus $\Law_\mu(W^{(m)}\circ T^{-m},W^{(m)})$ converges weakly to $\mathbb W\otimes\mathbb W$. The product $\mathbb P_m\otimes\mathbb P_m$ has the same weak limit by \ref{C:wip} and \ref{W:product}. By Theorem~\ref{thm:dudley} and the triangle inequality, the $\dBL$ distance between these two sequences tends to zero, which is \ref{C:indep}. \qed

\begin{remark}
\label{rem:clt-criterion}
The same argument applied to the endpoints gives the corresponding result for the CLT. Under the hypotheses of Theorem~\ref{thm:C}, with $\mathcal L_n:=\Law_\mu(S_nf/\sqrt n)$ and $\Ren$ as in \eqref{eq:Ren},
$$
\mathcal L_n\xRightarrow{n\to\infty}\calN(0,\sigma_f^2)
\quad\Longleftrightarrow\quad
\dBL\bigl(\mathcal L_{2m},\Ren(\mathcal L_m)\bigr)\xrightarrow{m\to\infty}0.
$$
By invariance, $\mathcal L_{2m}$ and $\Ren(\mathcal L_m)$ are the images of $\Law_\mu\bigl(S_mf\circ T^{-m}/\sqrt m,\,S_mf/\sqrt m\bigr)$ and of $\mathcal L_m\otimes\mathcal L_m$ under the $(1/\sqrt2)$-Lipschitz map $(x,y)\mapsto(x+y)/\sqrt2$. Hence
$$
\dBL\bigl(\mathcal L_{2m},\Ren(\mathcal L_m)\bigr)\le\dBL\Bigl(\Law_\mu\Bigl(\frac{S_mf\circ T^{-m}}{\sqrt m},\frac{S_mf}{\sqrt m}\Bigr),\,\mathcal L_m\otimes\mathcal L_m\Bigr),
$$
and in particular
$$
\dBL\Bigl(\Law_\mu\Bigl(\frac{S_mf\circ T^{-m}}{\sqrt m},\frac{S_mf}{\sqrt m}\Bigr),\,\mathcal L_m\otimes\mathcal L_m\Bigr)\xrightarrow{m\to\infty}0
\quad\Longrightarrow\quad
\mathcal L_n\xRightarrow{n\to\infty}\calN(0,\sigma_f^2).
$$
\end{remark}

\begin{remark}
\label{rem:theorem-c-without-mixing}
In the proof of Theorem~\ref{thm:C}, \eqref{eq:EM} enters only through the moment bound of Corollary~\ref{cor:moments} and the variance asymptotics of Lemma~\ref{lem:variance}. Hence the equivalence in Theorem~\ref{thm:C} also holds for every homeomorphism $T$ of a compact metric space, every $T$-invariant Borel probability $\mu$ and every centred continuous observable $f$ such that
\begin{equation}
\label{eq:theorem-c-third-moment-variance}
K:=\sup_{n\ge1}\mu\left(\abs{\frac{S_nf}{\sqrt n}}^3\right)<\infty
\quad\text{and}\quad
\sigma_f^2:=\lim_{n\to\infty}\frac{1}{n}\mu\bigl((S_nf)^2\bigr)\ \text{exists}.
\end{equation}
In this case the limiting path is $\sigma_fB$. If the correlations of $f$ are absolutely summable, the variance identity in the proof of Lemma~\ref{lem:variance} shows that $\sigma_f^2$ is the Green--Kubo variance.

The proof is the same, except that third moments replace fourth moments in two places. In Lemma~\ref{lem:increments}, the same proof gives $\mu(\abs{W^{(n)}_t-W^{(n)}_s}^3)\le C(t-s)^{3/2}$, so Theorem~\ref{thm:tightness} applies with $\kappa=3$ and $\theta=3/2$. In Lemma~\ref{lem:endpoints}, the bound $K$ gives uniform integrability of the squares of the endpoints and bounds the third absolute moments of their limits by $K$, as required in Lemma~\ref{lem:contraction}.
\end{remark}

\section{SRB measures and the coupling of unstable manifolds}
\label{sec:pesin}

This section recalls the facts from Pesin theory that we use and derives, from the construction of Maldonado \cite{Maldonado2025}, the coupling of unstable manifolds. Maldonado's construction extends the one of Dolgopyat, Kanigowski and Rodriguez-Hertz \cite{DKRH2024} from smooth measures to SRB measures. In both works, exponential mixing gives the equidistribution of unstable manifolds on exponentially small boxes covering most of the space. Fake centre-stable foliations on these boxes give absolutely continuous holonomies between unstable manifolds. The resulting coupling of unstable manifolds is used to prove the Bernoulli property. Lemma~\ref{prop:coupling} and its use in Section~\ref{sec:independence} follow the same scheme. The difference is that here the coupled orbits must stay exponentially close, so that the Birkhoff sums along them are close. In Section~\ref{sec:independence} this coupling is used to prove condition~\ref{C:indep} of Theorem~\ref{thm:C} for SRB measures.

\subsection{Pesin theory and SRB measures}
\label{sec:srbdef}
We recall the definitions and results from Pesin theory that we use.

\begin{theorem}[{Oseledets \cite{Oseledets1968}}]
\label{thm:oseledets}
Let $T:M\to M$ be a $\mathcal C^1$ diffeomorphism and let $\nu$ be a $T$-invariant probability. For $\nu$-almost every $x\in M$ and every $v\in T_xM\setminus\{0\}$ the limit
$$
\chi(x,v):=\lim_{n\to\infty}\frac1n\log\norm{\mathrm{D}_xT^n\,v}
$$
exists, where $\norm{\cdot}$ is the Riemannian norm. As $v$ ranges over $T_xM\setminus\{0\}$, $\chi(x,v)$ takes finitely many values
$$
\chi_1(x)<\chi_2(x)<\dots<\chi_{k(x)}(x),
$$
with $k(x)\le \mathrm{dim}(M)$, and the functions $k$ and $\chi_1,\dots,\chi_k$ are measurable and $T$-invariant.
\end{theorem}

\begin{definition}
\label{def:lyapunov}
The numbers $\chi_1(x),\dots,\chi_{k(x)}(x)$ of Theorem~\ref{thm:oseledets} are the \emph{Lyapunov exponents} of $T$ at $x$. If $\nu$ is ergodic, the functions $k$ and $\chi_1,\dots,\chi_k$ are constant $\nu$-almost everywhere, and their values are the \emph{Lyapunov exponents} of $\nu$. We say that $\nu$ has a \emph{positive Lyapunov exponent} if $\chi_{k(x)}(x)>0$ for $\nu$-almost every $x$.
\end{definition}

If $\mu$ is a $T$-invariant probability satisfying \eqref{eq:EM}, then $\mu$ is mixing, hence ergodic, so its Lyapunov exponents are defined.

\begin{definition}
\label{def:unstable}
For $x\in M$, the \emph{global unstable manifold} of $x$ is
$$
V^u(x):=\left\{y\in M\ ;\ \limsup_{n\to\infty}\frac1n\log d(T^{-n}x,T^{-n}y)<0\right\}.
$$
When $V^u(x)$ is an immersed submanifold, we write $m^u_x$ for its Riemannian volume, and we define its \emph{intrinsic distance}
$$
d^u_x(y,y'):=\inf\left\{\operatorname{length}(\gamma)\ ;\ \gamma\text{ is a }\mathcal C^1\text{ curve in }V^u(x)\text{ from }y\text{ to }y'\right\},
$$
for $y,y'\in V^u(x)$,
where the length is computed with the Riemannian metric of $M$. We write $B^u(x,r):=\{y\in V^u(x)\ ;\ d^u_x(x,y)<r\}$ for the ball of radius $r$ about $x$ in this distance, and for $A\subset V^u(x)$ we define the \emph{intrinsic diameter} of $A$ as $\sup_{y,y'\in A}d^u_x(y,y')$.
\end{definition}

The following theorem collects the facts of Pesin theory on unstable manifolds that we use. In Section~\ref{sec:independence}, the backward contraction in item \ref{pes:contraction} makes the past path almost constant on small unstable manifolds.

\begin{theorem}[{Pesin \cite{Pesin1977}; see \cite[Chapters~7 and~8]{BarreiraPesin2007} and \cite[(2.13)--(2.15)]{DKRH2024}}]
\label{thm:pesin}
Let $T:M\to M$ be a $\mathcal C^{1+\beta}$ diffeomorphism, where $\beta>0$, and let $\mu$ be an ergodic $T$-invariant probability with a positive Lyapunov exponent. Let $\lambda>0$ be the smallest of the positive exponents. Then for $\mu$-almost every $x$ the global unstable manifold $V^u(x)$ is an injectively immersed $\mathcal C^{1+\beta}$ submanifold. Moreover, for every small $\tau>0$ there are a measurable set $\Pes_\tau\subset M$ and constants $\xi(\tau)>0$ and $C_\tau<\infty$ with the following properties:
\begin{enumerate}[label=\textup{(\roman*)},leftmargin=*]
\item\label{pes:measure} $\Pes_\tau\subset\Pes_{\tau'}$ for $\tau'<\tau$, and $\mu(\Pes_\tau)\xrightarrow{\tau\to0}1$.
\item\label{pes:disc} For $x\in\Pes_\tau$, $B^u(x,\xi(\tau))$ is an embedded $\mathcal C^{1+\beta}$ disc.
\item\label{pes:contraction} For $x\in\Pes_\tau$, $y\in B^u(x,\xi(\tau))$ and $i\ge0$,
$$
d(T^{-i}x,T^{-i}y)\le C_\tau e^{-\lambda i/2}.
$$
\end{enumerate}
\end{theorem}

\begin{definition}
\label{def:subordinate}
Let $T:M\to M$ be a $\mathcal C^{1+\beta}$ diffeomorphism, where $\beta>0$, and let $\mu$ be a $T$-invariant Borel probability. Let $K\subset M$ be a measurable set with $\mu(K)>0$. A measurable partition $\{V(x)\}_{x\in K}$ of $K$ is \emph{subordinate to the unstable manifolds} if for $\mu$-almost every $x\in K$:
\begin{itemize}
\item $V(x)\subset V^u(x)$; and
\item $V(x)$ contains a neighbourhood of $x$ in the intrinsic topology of $V^u(x)$.
\end{itemize}
For such a partition, the \emph{conditional measures} $\{\mu_{V(x)}\}_{x\in K}$ of $\mu$ are given by the disintegration of $\mu|_K$ with respect to it, which exists and is unique up to null sets by Rokhlin's theorem \cite{Rokhlin1949}.
\end{definition}

In Definition~\ref{def:srb}, the absolute continuity of the conditional measures means that $\mu_{V(x)}\ll m^u_x$ for $\mu$-almost every $x$, for a partition $\{V(x)\}_{x\in K}$ subordinate to the unstable manifolds with $\mu(K)=1$. This property does not depend on the choice of the partition (see \cite{LedrappierYoung1985} and \cite[(2.29)--(2.30)]{Maldonado2025}).

Since $m^u_x$ is non-atomic, the conditional measures $\mu_{V(x)}$ of an SRB measure are non-atomic, and in particular $\mu$ is non-atomic. We make no assumption on $\mu$ in the directions transverse to the unstable manifolds, or on the remaining Lyapunov exponents, which may vanish.

\subsection{The coupling of conditional measures}
\label{sec:coupling}

\begin{figure}[t]
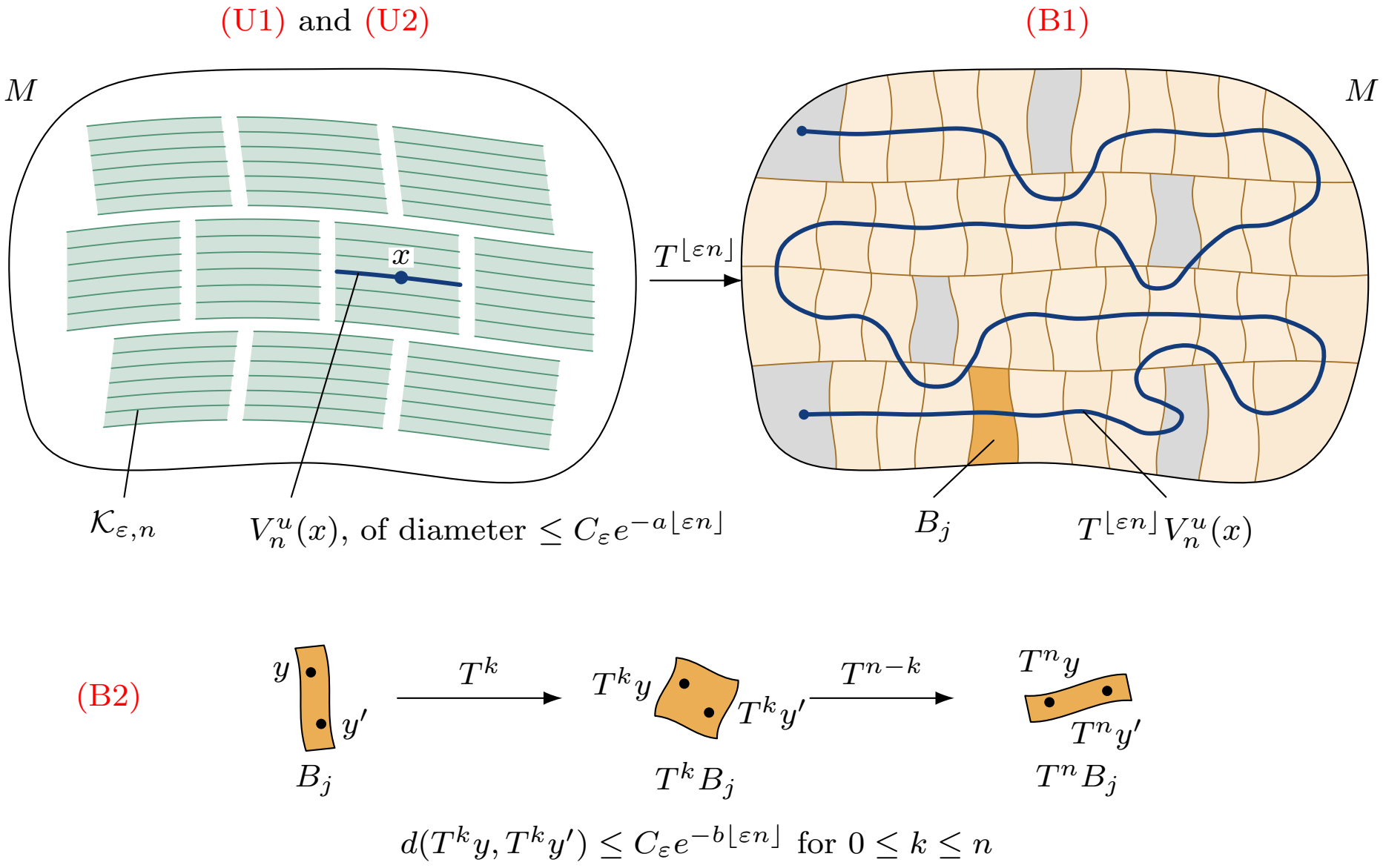

\centering

\caption{The set $\calK_{\varepsilon,n}$, the unstable manifolds $V_n^u(x)$, where $x\in\mathcal T_{\varepsilon,n}$, and the sets $B_j$, where $j\in J_n$, of Theorem~\ref{thm:maldonado}, with their properties \ref{it:U1}--\ref{it:B2}. In \ref{it:B1}, $\mu_{V_n^u(x)}(T^{-\lfloor\varepsilon n\rfloor}B_j)\approx\mu(B_j)$ for all the sets $B_j$ except a few (grey).}
\label{fig:effective}
\end{figure}

Theorem~\ref{thm:maldonado} below is the main technical ingredient of the proof of Theorem~\ref{thm:A}. The geometry of SRB measures enters here, through the absolute continuity of the conditional measures on unstable manifolds. Theorem~\ref{thm:maldonado} is essential for the construction of the coupling in Lemma~\ref{prop:coupling}. The theorem is a quantitative version of \cite[Lemma~5.2]{Maldonado2025}, in which the unstable manifolds $V_n^u(x)$ have an explicit intrinsic diameter and the orbits starting in the same set $B_j$ stay exponentially close (see Figure~\ref{fig:effective}). Its proof uses the good boxes and the fake centre-stable foliations of \cite{Maldonado2025} and is given in Appendix~\ref{app:maldonado}.

\begin{theorem}[{Quantitative version of \cite[Lemma~5.2]{Maldonado2025}}]
\label{thm:maldonado}
Let $T:M\to M$ be a $\mathcal C^{1+\beta}$ diffeomorphism, where $\beta>0$, and let $\mu$ be an SRB measure of $T$. Assume that there are $C_{\mathrm{Lip}}<\infty$ and $c>0$ such that
$$
\abs{\mu(g\,h\circ T^n)-\mu(g)\mu(h)}\le C_{\mathrm{Lip}}e^{-cn}\norm g_{\mathrm{Lip}}\norm h_{\mathrm{Lip}}
$$
for all Lipschitz functions $g,h:M\to\R$ and $n\ge1$. Let $\lambda>0$ be the smallest positive Lyapunov exponent of $\mu$, which is ergodic since it is mixing, and let
$$
0<a<\min\left\{\frac{c}{4\mathrm{dim}(M)+2},\frac\lambda4\right\}\quad\text{and}\quad b:=\frac{a}{4\mathrm{dim}(M)+4}.
$$
There is $\varepsilon_1\in(0,1]$ such that the following holds for every $\varepsilon\in(0,\varepsilon_1)$. There are $C_\varepsilon<\infty$ and an integer $n_0=n_0(\varepsilon)$ such that for every $n>n_0$ there are
\begin{itemize}
\item a measurable set $\calK_{\varepsilon,n}\subset M$;
\item a measurable partition $\mathcal V_{\varepsilon,n}^u=\{V_{\varepsilon,n}^u(x)\}_{x\in\mathcal T_{\varepsilon,n}}$ of $\calK_{\varepsilon,n}$ subordinate to the unstable manifolds, with conditional measures $\mu_{V_{\varepsilon,n}^u(x)}$, where $\mathcal T_{\varepsilon,n}\subset\calK_{\varepsilon,n}$ contains exactly one point of each element of $\mathcal V_{\varepsilon,n}^u$; and
\item a finite measurable partition $\mathcal B_{\varepsilon,n}=\{B_{\varepsilon,n,j}\}_{j\in J_{\varepsilon,n}}$ of $M$.
\end{itemize}
To simplify the notation, we write
$$
V_n^u(x):=V_{\varepsilon,n}^u(x),\quad J_n:=J_{\varepsilon,n},\quad B_j:=B_{\varepsilon,n,j}\quad\text{and}\quad\mathcal B_n:=\mathcal B_{\varepsilon,n}=\{B_j\}_{j\in J_n}.
$$
These objects satisfy the following properties:
\begin{itemize}[leftmargin=3em]
\item[(U1)]\namedlabel{it:U1}{(U1)} $\mu(\calK_{\varepsilon,n})>1-\varepsilon$.
\item[(U2)]\namedlabel{it:U2}{(U2)} Each $V_n^u(x)$ is a connected subset of $V^u(x)$ of intrinsic diameter at most $C_\varepsilon e^{-a\lfloor\varepsilon n\rfloor}$.
\item[(B1)]\namedlabel{it:B1}{(B1)} For every $x\in\mathcal T_{\varepsilon,n}$,
$$
\sum_{j\in J_n}\Bigl|\mu_{V_n^u(x)}\bigl(T^{-\lfloor\varepsilon n\rfloor}B_j\bigr)-\mu(B_j)\Bigr|\le\varepsilon .
$$
\item[(B2)]\namedlabel{it:B2}{(B2)} For all $j\in J_n$, $y,y'\in B_j$ and $0\le k\le n$,
$$
d(T^ky,T^ky')\le C_\varepsilon e^{-b\lfloor\varepsilon n\rfloor} .
$$
\end{itemize}
\end{theorem}

In \cite[Lemma~5.2]{Maldonado2025}, \textup{(U2)} only says that the unstable manifolds have size comparable to $\xi_{\lfloor\varepsilon n\rfloor}$ for a given sequence $(\xi_k)$, and \textup{(B2)} only says that $d(T^ky,T^ky')<\varepsilon$. Moreover, in \cite{Maldonado2025} the sets $B_j$ are pairwise disjoint, and \textup{(B1)} compares $\mu_{V_n^u(x)}(T^{-\lfloor\varepsilon n\rfloor}B_j)$ with $\mu(B_j)$ for most of the indices $j$. Here the sets $B_j$ form a partition of $M$, and \ref{it:B1} bounds the sum of the differences over all $j\in J_n$.

We now use Theorem~\ref{thm:maldonado} to couple the conditional measures of any two of the unstable manifolds $V_n^u(x)$, so that the coupled orbits stay exponentially close after time $\lfloor\varepsilon n\rfloor$ (see Figure~\ref{fig:coupling}).

\begin{lemma}
\label{prop:coupling}
Let $T$, $\mu$, $c$, $a$ and $b$ be as in Theorem~\ref{thm:maldonado}, let $\varepsilon_1$ be given by Theorem~\ref{thm:maldonado}, let $0<\varepsilon<\varepsilon_1$, and let $C_\varepsilon$ and $n_0$ be given by Theorem~\ref{thm:maldonado}. Let $n>n_0$ and $x,x'\in\mathcal T_{\varepsilon,n}$, and write $V:=V_n^u(x)$ and $V':=V_n^u(x')$, with conditional measures $\mu_V$ and $\mu_{V'}$. There is a probability $\Pi_{V,V'}$ on $V\times V'$ satisfying the following conditions:
\begin{enumerate}[label=\textup{(\roman*)},leftmargin=*]
\item\label{coup:marginals} Its first marginal is $\mu_V$ and its second marginal is $\mu_{V'}$.
\item\label{coup:orbits} The coupled orbits satisfy
\begin{equation}
\label{eq:sharp}
\Pi_{V,V'}\left\{(y,y')\in V\times V'\ ;\
d(T^iy,T^iy')\le C_\varepsilon e^{-b\lfloor\varepsilon n\rfloor}
\ \text{for all }\lfloor\varepsilon n\rfloor\le i\le n\right\}
\ge1-\varepsilon.
\end{equation}
\end{enumerate}
\end{lemma}

\begin{proof}
For $j\in J_n$ let
$$
m_j:=\min\bigl\{\mu_V(T^{-\lfloor\varepsilon n\rfloor}B_j),\,\mu_{V'}(T^{-\lfloor\varepsilon n\rfloor}B_j)\bigr\}.
$$
The sets $T^{-\lfloor\varepsilon n\rfloor}B_j$, $j\in J_n$, form a partition of $M$. Hence
\begin{align}
&\sum_{j\in J_n}m_j=1-\frac12\sum_{j\in J_n}\bigl|\mu_V(T^{-\lfloor\varepsilon n\rfloor}B_j)-\mu_{V'}(T^{-\lfloor\varepsilon n\rfloor}B_j)\bigr|\notag\\
&\quad\ge1-\frac12\sum_{j\in J_n}\Bigl(\bigl|\mu_V(T^{-\lfloor\varepsilon n\rfloor}B_j)-\mu(B_j)\bigr|+\bigl|\mu_{V'}(T^{-\lfloor\varepsilon n\rfloor}B_j)-\mu(B_j)\bigr|\Bigr)\overset{\ref{it:B1}}{\ge}1-\varepsilon .
\label{eq:coupling-common-mass}
\end{align}
We define the measures
\begin{equation}
\label{eq:coupling-residuals}
\begin{aligned}
\rho&:=\mu_V-\sum_{j\in J_n}\frac{m_j}{\mu_V(T^{-\lfloor\varepsilon n\rfloor}B_j)}\,\mu_V|_{T^{-\lfloor\varepsilon n\rfloor}B_j},\\
\rho'&:=\mu_{V'}-\sum_{j\in J_n}\frac{m_j}{\mu_{V'}(T^{-\lfloor\varepsilon n\rfloor}B_j)}\,\mu_{V'}|_{T^{-\lfloor\varepsilon n\rfloor}B_j}.
\end{aligned}
\end{equation}
Here and below the terms with $m_j=0$ are omitted. These measures are nonnegative, since $m_j\le\mu_V(T^{-\lfloor\varepsilon n\rfloor}B_j)$, $m_j\le\mu_{V'}(T^{-\lfloor\varepsilon n\rfloor}B_j)$ and the sets $T^{-\lfloor\varepsilon n\rfloor}B_j$ are pairwise disjoint. Their common mass is $\rho(V)=\rho'(V')=1-\sum_{j\in J_n}m_j$. Define
\begin{equation}
\label{eq:coupling-measure}
\Pi_{V,V'}:=\sum_{j\in J_n}m_j\,\frac{\mu_V|_{T^{-\lfloor\varepsilon n\rfloor}B_j}}{\mu_V(T^{-\lfloor\varepsilon n\rfloor}B_j)}\otimes\frac{\mu_{V'}|_{T^{-\lfloor\varepsilon n\rfloor}B_j}}{\mu_{V'}(T^{-\lfloor\varepsilon n\rfloor}B_j)}+\frac{\rho\otimes\rho'}{\rho(V)},
\end{equation}
where the last term is omitted if $\rho(V)=0$. By \eqref{eq:coupling-residuals}, the first marginal of $\Pi_{V,V'}$ is
$$
\sum_{j\in J_n}\frac{m_j}{\mu_V(T^{-\lfloor\varepsilon n\rfloor}B_j)}\,\mu_V|_{T^{-\lfloor\varepsilon n\rfloor}B_j}+\rho=\mu_V ,
$$
and likewise the second marginal is $\mu_{V'}$.

\begin{figure}[t]
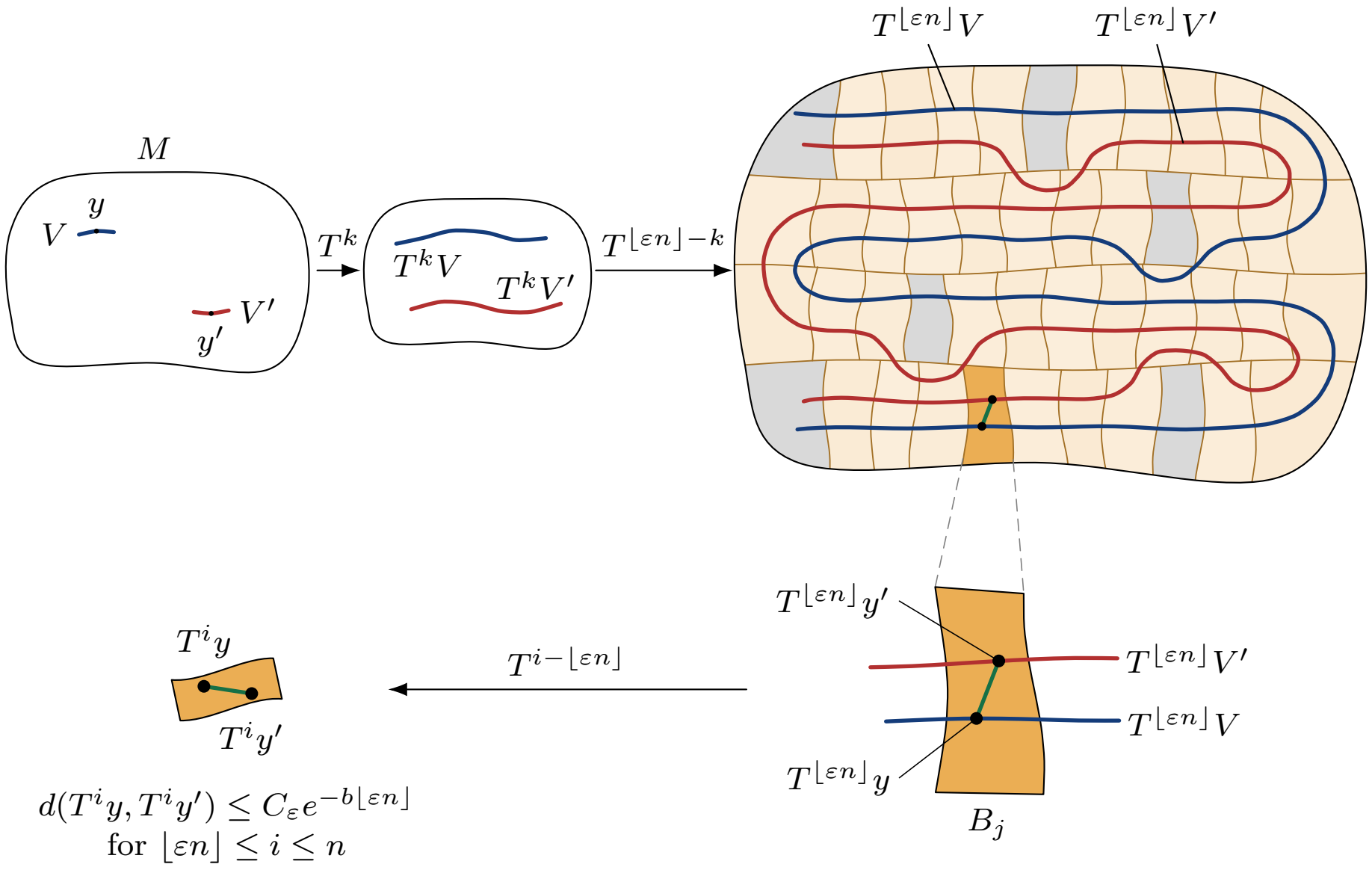

\centering

\caption{The coupling $\Pi_{V,V'}$ of Lemma~\ref{prop:coupling}. Up to mass $\varepsilon$ (grey), it matches points $y\in V$ and $y'\in V'$ whose images (green) at time $\lfloor\varepsilon n\rfloor$ lie in the same set $B_j$.}
\label{fig:coupling}
\end{figure}

We now prove \eqref{eq:sharp}. Let $E$ be the set in \eqref{eq:sharp}, let $j\in J_n$ and let $y\in V\cap T^{-\lfloor\varepsilon n\rfloor}B_j$ and $y'\in V'\cap T^{-\lfloor\varepsilon n\rfloor}B_j$. Then $T^{\lfloor\varepsilon n\rfloor}y$ and $T^{\lfloor\varepsilon n\rfloor}y'$ belong to $B_j$, so
$$
d(T^iy,T^iy')\overset{\ref{it:B2}}{\le}C_\varepsilon e^{-b\lfloor\varepsilon n\rfloor}\quad\text{for }\lfloor\varepsilon n\rfloor\le i\le n+\lfloor\varepsilon n\rfloor .
$$
Hence $(y,y')\in E$, and therefore
\begin{equation*}
\Pi_{V,V'}(E)\ge\sum_{j\in J_n}\Pi_{V,V'}\bigl(T^{-\lfloor\varepsilon n\rfloor}B_j\times T^{-\lfloor\varepsilon n\rfloor}B_j\bigr)\overset{\eqref{eq:coupling-measure}}{\ge}\sum_{j\in J_n}m_j\overset{\eqref{eq:coupling-common-mass}}{\ge}1-\varepsilon .\qedhere
\end{equation*}
\end{proof}

\section{Asymptotic independence for SRB measures}
\label{sec:independence}

Recall from \eqref{eq:polygonal} and \eqref{eq:real-sums} that for $x\in M$ and $0\le t\le1$,
$$
W^{(m)}_t(x)=\frac{S_{mt}f(x)}{\sqrt m},\quad\text{where }S_rf(x)=S_{\lfloor r\rfloor}f(x)+(r-\lfloor r\rfloor)f(T^{\lfloor r\rfloor}x)\text{ for real }r\ge0 .
$$%
We write $\mathbb P_m=\Law_\mu(W^{(m)})$ for the law of this path, that is,
$$
\mathbb P_m(A)=\mu\bigl\{x\in M\ ;\ W^{(m)}_\cdot(x)\in A\bigr\}
\quad\text{for every Borel set } A\subset\pathsp.
$$

We prove that the past path $W^{(m)}_\cdot(T^{-m}x)$ and the future path $W^{(m)}_\cdot(x)$ are asymptotically independent under an exponentially mixing SRB measure. The main tool is Lemma~\ref{prop:coupling}. The argument follows the last step of the proofs of the Bernoulli property in \cite{DKRH2024,Maldonado2025}. Here the independence is measured by the bounded Lipschitz distance between the laws of the paths. After proving Proposition~\ref{prop:independence}, we use it to deduce Theorem~\ref{thm:A}\,\ref{A:clt} and~\ref{A:wip}.

\begin{proposition}
\label{prop:independence}
Let $T:M\to M$ be a $\mathcal C^{1+\beta}$ diffeomorphism, where $\beta>0$, let $\mu$ be an SRB measure of $T$ satisfying \eqref{eq:EM} for some $\alpha\in(0,1)$, $C_0<\infty$ and $c>0$, and let $f\in\mathcal C^\alpha(M)$ with $\mu(f)=0$. Then condition~\ref{C:indep} of Theorem~\ref{thm:C}
holds, i.e.,
$$
\dBL\Bigl(
\Law_\mu\bigl(W^{(m)}\circ T^{-m},W^{(m)}\bigr),
\mathbb P_m\otimes\mathbb P_m
\Bigr)\xrightarrow{m\to\infty}0.
$$
\end{proposition}

\begin{proof}
By \eqref{eq:EM}, the hypothesis of Theorem~\ref{thm:maldonado} holds with the same $c$ and some $C_{\mathrm{Lip}}<\infty$. Let $\lambda>0$ be the smallest positive Lyapunov exponent of $\mu$, and set
$$
a:=\min\left\{\frac{c}{8\mathrm{dim}(M)+4},\frac\lambda8\right\}\quad\text{and}\quad b:=\frac{a}{4\mathrm{dim}(M)+4}.
$$
Let $\varepsilon_1$ be given by Theorem~\ref{thm:maldonado} and fix $0<\varepsilon<\varepsilon_1$. Let $C_\varepsilon$ and $n_0$ be given by the same theorem, and fix $m>n_0$.

Let $\calK_{\varepsilon,m}$ and its partition $\mathcal V_{\varepsilon,m}^u$ be given by Theorem~\ref{thm:maldonado} with $n=m$. We write $\mu_V$ for the conditional measure of $\mu$ on $V\in\mathcal V_{\varepsilon,m}^u$, and $\Pi_{V,V'}$ for the coupling of $\mu_V$ and $\mu_{V'}$ given by Lemma~\ref{prop:coupling}, where $V,V'\in\mathcal V_{\varepsilon,m}^u$. Let $\zeta_m$ be the quotient measure of $\mu|_{\calK_{\varepsilon,m}}$ on $\mathcal V_{\varepsilon,m}^u$, so that
\begin{equation}
\label{eq:disint}
\mu(E\cap\calK_{\varepsilon,m})=\int_{\mathcal V_{\varepsilon,m}^u}\mu_V(E)\,\zeta_m(\mathrm dV)\quad\text{for every Borel set }E\subset M.
\end{equation}

We divide the proof into five steps.

\begin{step}[1]\label{step:ind-1}
By Theorem~\ref{thm:pesin}\ref{pes:measure}, $\mu(\Pes_\tau)\to1$ as
$\tau\to 0$. We can fix $\tau=\tau(\varepsilon)$
such that $\mu(M\setminus\Pes_\tau)\le\varepsilon$. Define
$$
G:=\bigcup_{\substack{V\in\mathcal V_{\varepsilon,m}^u\\
                     \mu_V(\Pes_\tau)>0}} V\subset\calK_{\varepsilon,m}.
$$
For every $V\in\mathcal V_{\varepsilon,m}^u$ contained in $G$, we have
$\mu_V(V\cap\Pes_\tau)=\mu_V(\Pes_\tau)>0$, so $V\cap\Pes_\tau\ne\varnothing$.

\begin{enumerate}[label=\textup{(\roman*)},leftmargin=*]
\item\label{ind1:G} We show that $G$ is measurable and $\mu(M\setminus G)\le2\varepsilon$.
\item\label{ind1:past} We show that there is $C_\varepsilon'<\infty$ such that, for all sufficiently
large $m$ and every $V\in\mathcal V_{\varepsilon,m}^u$ contained in $G$,
\begin{equation}
\label{eq:pastconstant}
\norm{W^{(m)}_\cdot(T^{-m}y)-W^{(m)}_\cdot(T^{-m}z)}_\infty
\le\frac{C_\varepsilon'}{\sqrt m}\quad\text{for all }y,z\in V.
\end{equation}
Here $m$ is taken large enough that $C_\varepsilon e^{-a\lfloor\varepsilon m\rfloor}<\xi(\tau)$, which is possible
because $\varepsilon$ and $\tau=\tau(\varepsilon)$ are fixed.
\end{enumerate}
\end{step}

\begin{stepproof}

For \ref{ind1:G}, the map $V\mapsto\mu_V(\Pes_\tau)$ is measurable, so $G$ is measurable, and by \eqref{eq:disint}
\begin{align*}
\mu(\calK_{\varepsilon,m}\setminus G)&=\int_{\{\mu_V(\Pes_\tau)=0\}}\mu_V(V)\,\zeta_m(\mathrm dV)\le\int\mu_V(M\setminus\Pes_\tau)\,\zeta_m(\mathrm dV)\le\mu(M\setminus\Pes_\tau)\le\varepsilon.
\end{align*}
Together with $\mu(M\setminus\calK_{\varepsilon,m})\le\varepsilon$, which is \ref{it:U1}, this gives $\mu(M\setminus G)\le2\varepsilon$.

For \ref{ind1:past}, let $V\in\mathcal V_{\varepsilon,m}^u$ with $V\subset G$ and choose $x_0\in V\cap\Pes_\tau$, which exists since $\mu_V(\Pes_\tau)>0$. By \ref{it:U2}, $V$ is a connected subset of the unstable manifold $V^u(x_0)$ of intrinsic diameter at most $C_\varepsilon e^{-a\lfloor\varepsilon m\rfloor}<\xi(\tau)$, so $V\subset B^u(x_0,\xi(\tau))$, where $B^u(x_0,\xi(\tau))$ is the ball of radius $\xi(\tau)$ about $x_0$ in $V^u(x_0)$ (see Definition~\ref{def:unstable}). By Theorem~\ref{thm:pesin}\ref{pes:contraction}, for $y,z\in V$ and $i\ge1$,
$$
d(T^{-i}y,T^{-i}z)\le d(T^{-i}y,T^{-i}x_0)+d(T^{-i}x_0,T^{-i}z)\le2C_\tau e^{-\lambda i/2}.
$$
For $0\le k\le m$ we have $S_kf(T^{-m}y)=\sum_{i=m-k+1}^{m}f(T^{-i}y)$, hence
$$
\frac{\abs{S_kf(T^{-m}y)-S_kf(T^{-m}z)}}{\sqrt m}\le\frac{\abs f_\alpha}{\sqrt m}\sum_{i=1}^m(2C_\tau)^\alpha e^{-\alpha\lambda i/2}\le\frac{C_\varepsilon'}{\sqrt m},\quad\text{where }C_\varepsilon':=\frac{\abs f_\alpha(2C_\tau)^\alpha}{1-e^{-\alpha\lambda/2}} .
$$
By \eqref{eq:polymax} applied to the points $T^{-m}y$ and $T^{-m}z$, this proves \eqref{eq:pastconstant}.
\end{stepproof}

\begin{step}[2]\label{step:ind-2}
Let $W^{(m,\lfloor\varepsilon m\rfloor)}_\cdot(x)\in\pathsp$ be the path
$$
W^{(m,\lfloor\varepsilon m\rfloor)}_t(x):=\frac{S_{mt}f(x)-S_{\min\{mt,\lfloor\varepsilon m\rfloor\}}f(x)}{\sqrt m},\quad\text{where }0\le t\le1 .
$$
We prove that
\begin{equation}
\label{eq:pathburn}
\int\norm{W^{(m)}-W^{(m,\lfloor\varepsilon m\rfloor)}}_\infty\,\mathrm d\mu\le\frac{C_*\sqrt{\lfloor\varepsilon m\rfloor}}{\sqrt m}\le C_*\sqrt\varepsilon.
\end{equation}
\end{step}

\begin{stepproof}
For every $x\in M$,
$$
\norm{W^{(m)}_\cdot(x)-W^{(m,\lfloor\varepsilon m\rfloor)}_\cdot(x)}_\infty
=\sup_{0\le t\le1}\frac{\abs{S_{\min\{mt,\lfloor\varepsilon m\rfloor\}}f(x)}}{\sqrt m}
=\frac1{\sqrt m}\max_{0\le j\le\lfloor\varepsilon m\rfloor}\abs{S_jf(x)} ,
$$
where the last equality holds since $r\mapsto S_rf(x)$ is linear on $[j,j+1]$ for every integer $j\ge0$. Therefore \eqref{eq:pathburn} follows from Lemma~\ref{prop:moments} and H\"older's inequality.
\end{stepproof}

\begin{step}[3]\label{step:ind-3}
For each $V\in\mathcal V_{\varepsilon,m}^u$, define
$$
\mathbb Q_V(A):=
\mu_V\bigl\{y\in V\ ;\ W^{(m,\lfloor\varepsilon m\rfloor)}_\cdot(y)\in A\bigr\},
\qquad A\subset\pathsp\text{ Borel}.
$$
Assume, in addition, that $m$ is large enough that
\begin{equation}
\label{eq:m-large-coupling}
\sqrt m\,\abs f_\alpha C_\varepsilon^\alpha e^{-\alpha b\lfloor\varepsilon m\rfloor}\le\varepsilon ,
\end{equation}
which is possible because $\varepsilon$ and $b$ are fixed. We prove that for all
$V,V'\in\mathcal V_{\varepsilon,m}^u$ and every $F\in\BL_1(\pathsp)$,
$$
\left|
\int_V F\bigl(W^{(m,\lfloor\varepsilon m\rfloor)}_\cdot(y)\bigr)\,\mu_V(\mathrm dy)
-
\int_{V'} F\bigl(W^{(m,\lfloor\varepsilon m\rfloor)}_\cdot(y')\bigr)\,\mu_{V'}(\mathrm dy')
\right|
\le3\varepsilon .
$$
Equivalently, $\dBL(\mathbb Q_V,\mathbb Q_{V'})\le3\varepsilon$.
\end{step}

\begin{stepproof}
Let $V,V'\in\mathcal V_{\varepsilon,m}^u$, let $\Pi:=\Pi_{V,V'}$ be the coupling of Lemma~\ref{prop:coupling}, and define
$$
E:=\bigl\{(y,y')\in V\times V'\ ;\ 
d(T^iy,T^iy')\le C_\varepsilon e^{-b\lfloor\varepsilon m\rfloor}
\text{ for all }\lfloor\varepsilon m\rfloor\le i\le m\bigr\}.
$$
Let $F\in\BL_1(\pathsp)$. Since $\Pi$ has marginals $\mu_V$ and $\mu_{V'}$, $\norm F_\infty\le1$ and $\Lip F\le1$,
\begin{align*}
&\Bigl|\int F\,\mathrm d\mathbb Q_V-\int F\,\mathrm d\mathbb Q_{V'}\Bigr|=\Bigl|\int\bigl(F(W^{(m,\lfloor\varepsilon m\rfloor)}_\cdot(y))-F(W^{(m,\lfloor\varepsilon m\rfloor)}_\cdot(y'))\bigr)\,\Pi(\mathrm dy,\mathrm dy')\Bigr|\\
&\quad\le\underbrace{2\,\Pi(V\times V'\setminus E)}_{=:I_1}+\underbrace{\int_E\norm{W^{(m,\lfloor\varepsilon m\rfloor)}_\cdot(y)-W^{(m,\lfloor\varepsilon m\rfloor)}_\cdot(y')}_\infty\,\Pi(\mathrm dy,\mathrm dy')}_{=:I_2}.
\end{align*}

We first bound $I_1$. By Lemma~\ref{prop:coupling}\ref{coup:orbits}, $\Pi(E)\ge1-\varepsilon$, so $I_1\le2\varepsilon$.

We now bound $I_2$. For $y\in M$ and $\lfloor\varepsilon m\rfloor/m\le t\le1$,
$$
W^{(m,\lfloor\varepsilon m\rfloor)}_t(y)=\frac{S_{mt}f(y)-S_{\lfloor\varepsilon m\rfloor}f(y)}{\sqrt m}\overset{\eqref{eq:real-sums}}{=}\frac{S_{mt-\lfloor\varepsilon m\rfloor}f(T^{\lfloor\varepsilon m\rfloor}y)}{\sqrt m} ,
$$
and $W^{(m,\lfloor\varepsilon m\rfloor)}_t(y)=0$ for $0\le t\le\lfloor\varepsilon m\rfloor/m$. Since $\Pi(E)\le1$, by the definition of $E$
\begin{align*}
I_2&\le\sup_{\substack{(y,y')\in E\\ 0\le r\le m-\lfloor\varepsilon m\rfloor}}\frac{\abs{S_rf(T^{\lfloor\varepsilon m\rfloor}y)-S_rf(T^{\lfloor\varepsilon m\rfloor}y')}}{\sqrt m}\\
&\le\frac{m-\lfloor\varepsilon m\rfloor}{\sqrt m}\,\abs f_\alpha C_\varepsilon^\alpha e^{-\alpha b\lfloor\varepsilon m\rfloor}\le\sqrt m\,\abs f_\alpha C_\varepsilon^\alpha e^{-\alpha b\lfloor\varepsilon m\rfloor}\overset{\eqref{eq:m-large-coupling}}{\le}\varepsilon .
\end{align*}%

Therefore $I_1+I_2\le3\varepsilon$, which proves the claim.
\end{stepproof}

\begin{step}[4]\label{step:ind-4}
We prove that the joint law of the past path and of the shortened future path under $\mu$ restricted to $G$ is close to the product of its marginals. Explicitly, let $\mu_G:=\mu(\,\cdot\cap G)/\mu(G)$. We prove that, for $m$ as in Steps~\ref{step:ind-1} and~\ref{step:ind-3},
\begin{align}
&\dBL\Bigl(\Law_{\mu_G}\bigl(W^{(m)}\circ T^{-m},W^{(m,\lfloor\varepsilon m\rfloor)}\bigr),\ \Law_{\mu_G}(W^{(m)}\circ T^{-m})\otimes\Law_{\mu_G}\bigl(W^{(m,\lfloor\varepsilon m\rfloor)}\bigr)\Bigr)\nonumber\\
&\quad\le\frac{C_\varepsilon'}{\sqrt m}+3\varepsilon .\label{eq:Gindependence}
\end{align}
\end{step}

\begin{stepproof}
Define the probability $\zeta_G$ on $\mathcal V_{\varepsilon,m}^u$ by
$$
\zeta_G(A):=\frac{\zeta_m\bigl(\{V\in A\ ;\ V\subset G\}\bigr)}{\mu(G)}\quad\text{for every measurable }A\subset\mathcal V_{\varepsilon,m}^u .
$$
Since $G$ is a union of elements of $\mathcal V_{\varepsilon,m}^u$, by \eqref{eq:disint}, for every Borel set $E\subset M$,
$$
\mu_G(E)=\frac{\mu(E\cap G)}{\mu(G)}=\frac1{\mu(G)}\int_{\{V\subset G\}}\mu_V(E)\,\zeta_m(\mathrm dV)=\int_{\mathcal V_{\varepsilon,m}^u}\mu_V(E)\,\zeta_G(\mathrm dV).
$$
Hence, for every $F\in\BL_1(\pathsp\times\pathsp)$,
\begin{align*}
&\int F\,\mathrm d\Law_{\mu_G}\bigl(W^{(m)}\circ T^{-m},W^{(m,\lfloor\varepsilon m\rfloor)}\bigr)=\int_MF\bigl(W^{(m)}_\cdot(T^{-m}x),W^{(m,\lfloor\varepsilon m\rfloor)}_\cdot(x)\bigr)\,\mu_G(\mathrm dx)\\
&\quad=\int\int_VF\bigl(W^{(m)}_\cdot(T^{-m}y),W^{(m,\lfloor\varepsilon m\rfloor)}_\cdot(y)\bigr)\,\mu_V(\mathrm dy)\,\zeta_G(\mathrm dV)\\
&\quad\overset{\ref{ind4:a}}{\le}\int\int_V\int_VF\bigl(W^{(m)}_\cdot(T^{-m}z),W^{(m,\lfloor\varepsilon m\rfloor)}_\cdot(y)\bigr)\,\mu_V(\mathrm dy)\,\mu_V(\mathrm dz)\,\zeta_G(\mathrm dV)+\frac{C_\varepsilon'}{\sqrt m}\\
&\quad\overset{\ref{ind4:b}}{\le}\int\int_V\int_MF\bigl(W^{(m)}_\cdot(T^{-m}z),W^{(m,\lfloor\varepsilon m\rfloor)}_\cdot(x)\bigr)\,\mu_G(\mathrm dx)\,\mu_V(\mathrm dz)\,\zeta_G(\mathrm dV)+\frac{C_\varepsilon'}{\sqrt m}+3\varepsilon\\
&\quad=\int_M\int_MF\bigl(W^{(m)}_\cdot(T^{-m}x'),W^{(m,\lfloor\varepsilon m\rfloor)}_\cdot(x)\bigr)\,\mu_G(\mathrm dx)\,\mu_G(\mathrm dx')+\frac{C_\varepsilon'}{\sqrt m}+3\varepsilon\\
&\quad=\int F\,\mathrm d\Bigl(\Law_{\mu_G}\bigl(W^{(m)}\circ T^{-m}\bigr)\otimes\Law_{\mu_G}\bigl(W^{(m,\lfloor\varepsilon m\rfloor)}\bigr)\Bigr)+\frac{C_\varepsilon'}{\sqrt m}+3\varepsilon .
\end{align*}
We now justify the two inequalities.
\begin{enumerate}[label=\textup{(\alph*)},leftmargin=*]
\item\label{ind4:a} Let $V\in\mathcal V_{\varepsilon,m}^u$ be contained in $G$ and let $y,z\in V$. Since $\Lip F\le1$, by \eqref{eq:pastconstant},
$$
F\bigl(W^{(m)}_\cdot(T^{-m}y),W^{(m,\lfloor\varepsilon m\rfloor)}_\cdot(y)\bigr)\le F\bigl(W^{(m)}_\cdot(T^{-m}z),W^{(m,\lfloor\varepsilon m\rfloor)}_\cdot(y)\bigr)+\frac{C_\varepsilon'}{\sqrt m}.
$$
Integrating over $y$ and $z$ with respect to $\mu_V$ and over $V$ with respect to $\zeta_G$ gives \ref{ind4:a}.
\item\label{ind4:b} For $z\in V$, the function $F_z(v):=F\bigl(W^{(m)}_\cdot(T^{-m}z),v\bigr)$ lies in $\BL_1(\pathsp)$. By Step~\ref{step:ind-3}, for all $V,V'\in\mathcal V_{\varepsilon,m}^u$ and every $z\in V$,
$$
\int_VF_z\bigl(W^{(m,\lfloor\varepsilon m\rfloor)}_\cdot(y)\bigr)\,\mu_V(\mathrm dy)\le\int_{V'}F_z\bigl(W^{(m,\lfloor\varepsilon m\rfloor)}_\cdot(x)\bigr)\,\mu_{V'}(\mathrm dx)+3\varepsilon .
$$
Integrating over $V'$ with respect to $\zeta_G$, over $z$ with respect to $\mu_V$ and over $V$ with respect to $\zeta_G$ gives \ref{ind4:b}, because $\mu_G=\int\mu_{V'}\,\zeta_G(\mathrm dV')$.
\end{enumerate}
Applying the same bound to $-F$ and taking the supremum over $F$ proves \eqref{eq:Gindependence}.
\end{stepproof}

\begin{step}[5]\label{step:ind-5}
Finally we prove that, for all $m$ large enough,
\begin{equation}
\label{eq:independence-bound}
\dBL\Bigl(\Law_\mu\bigl(W^{(m)}\circ T^{-m},W^{(m)}\bigr),\,\mathbb P_m\otimes\mathbb P_m\Bigr)\le15\varepsilon+2C_*\sqrt\varepsilon+\frac{C_\varepsilon'}{\sqrt m} .
\end{equation}
Letting $m\to\infty$ and then $\varepsilon\to0$, this proves Proposition~\ref{prop:independence}.
\end{step}

\begin{stepproof}
To simplify the notation in this step, we write $X:=W^{(m)}\circ T^{-m}$ and $Y:=W^{(m,\lfloor\varepsilon m\rfloor)}$. By the $T$-invariance of $\mu$, $\mathbb P_m=\Law_\mu(W^{(m)})=\Law_\mu(X)$. Recall that
\begin{equation}
\label{eq:ind5-recall}
\int\norm{W^{(m)}-Y}_\infty\,\mathrm d\mu\overset{\eqref{eq:pathburn}}{\le}C_*\sqrt\varepsilon\quad\text{and}\quad2\mu(M\setminus G)\overset{\text{Step~\ref{step:ind-1}\ref{ind1:G}}}{\le}4\varepsilon .
\end{equation}
By \eqref{eq:ind5-recall} and the triangle inequality, we obtain the following bounds:
\begin{enumerate}[label=\textup{(\roman*)},leftmargin=*]
\item\label{ind5:pair} $\dBL\bigl(\Law_\mu(X,W^{(m)}),\,\Law_{\mu_G}(X,Y)\bigr)\le C_*\sqrt\varepsilon+4\varepsilon$ (see Lemma~\ref{lem:BL}\ref{BL:c} and \ref{BL:e}).
\item\label{ind5:past} $\dBL\bigl(\Law_{\mu_G}(X),\,\mathbb P_m\bigr)\le4\varepsilon$ (see Lemma~\ref{lem:BL}\ref{BL:e}).
\item\label{ind5:future} $\dBL\bigl(\Law_{\mu_G}(Y),\,\mathbb P_m\bigr)\le C_*\sqrt\varepsilon+4\varepsilon$ (see Lemma~\ref{lem:BL}\ref{BL:c} and \ref{BL:e}).
\end{enumerate}
By the triangle inequality and Lemma~\ref{lem:BL}\ref{BL:d},
\begin{align*}
\dBL\Bigl(\Law_\mu\bigl(W^{(m)}\circ T^{-m},W^{(m)}\bigr),\,\mathbb P_m\otimes\mathbb P_m\Bigr)
&\le\underbrace{C_*\sqrt\varepsilon+4\varepsilon}_{\ref{ind5:pair}}+\underbrace{\frac{C_\varepsilon'}{\sqrt m}+3\varepsilon}_{\eqref{eq:Gindependence}}+\underbrace{4\varepsilon\vphantom{\sqrt\varepsilon}}_{\ref{ind5:past}}+\underbrace{C_*\sqrt\varepsilon+4\varepsilon}_{\ref{ind5:future}}\\
&=15\varepsilon+2C_*\sqrt\varepsilon+\frac{C_\varepsilon'}{\sqrt m}.\qedhere
\end{align*}
\end{stepproof}
\end{proof}

We now prove Theorem~\ref{thm:A}\,\ref{A:clt} and~\ref{A:wip}.

\begin{proof}[Proof of Theorem~\ref{thm:A}\,\ref{A:clt} and~\ref{A:wip}]
Let $\mu$ be an exponentially mixing SRB measure of a $\mathcal C^{1+\beta}$ diffeomorphism $T$, and let $f$ be a centred H\"older observable. Choose $0<\alpha<1$ such that $f\in\mathcal C^\alpha(M)$. By Lemma~\ref{lem:holdermix}, \eqref{eq:EM} holds for this exponent. Proposition~\ref{prop:independence} gives condition~\ref{C:indep} of Theorem~\ref{thm:C}. Theorem~\ref{thm:C} then gives the WIP and the CLT with variance
$$
\sigma_f^2=\mu(f^2)+2\sum_{i\ge1}\mu(f\,f\circ T^i),
$$
where the series converges absolutely by Lemma~\ref{lem:variance}.
\end{proof}

\section{Positive variance and the proof of Corollary~\ref{cor:B}}
\label{sec:smooth}

For smooth invariant measures satisfying \eqref{eq:EM}, Dolgopyat,
Dong, Kanigowski and N\'andori proved the existence of an observable
with positive Green--Kubo variance \cite[Theorem~6.4]{DDKN}. We prove
the existence of a smooth observable with positive variance for
arbitrary non-atomic invariant probabilities satisfying \eqref{eq:EM},
as in Theorem~\ref{thm:A}\,\ref{A:positive}, and then deduce
Corollary~\ref{cor:B}.

The proof follows the scheme of \cite[Theorem~6.4]{DDKN}, which splits the Green--Kubo series of a bump function at a time of order $\log(1/r)$ and bounds the tail by \eqref{eq:EM}. In \cite{DDKN}, the intermediate correlations are controlled by the slow recurrence of a typical point \cite[Lemma~4.13]{DolgopyatFayadLiu2022}. Here we use instead that the bump functions are nonnegative, and we choose a ball whose measure is at least a constant times its volume. This only requires the bound on small balls of Lemma~\ref{lem:smallballs}.

\begin{definition}
\label{def:injectivity}
Let $M$ be a compact Riemannian manifold with distance $d$.
\begin{itemize}
\item For $z\in M$ and $r>0$, the \emph{open ball} of radius $r$ about $z$ is $B(z,r):=\{y\in M\ ;\ d(y,z)<r\}$.
\item The \emph{injectivity radius} of $M$ is the supremum of the $r>0$ such that, for every $z\in M$, the exponential map $\exp_z$ is a diffeomorphism from the ball of radius $r$ about $0$ in $T_zM$ onto its image.
\end{itemize}
\end{definition}
Since $M$ is compact, the injectivity radius of $M$ is positive. We use the following smooth bump functions, whose H\"older norms are controlled by the inverse of their radius.

\begin{lemma}[{\cite[Appendix~B, proof of Lemma~3.1]{DKRH2024}}]
\label{lem:bump}
Let $0<\alpha<1$ and let $\rho_M\in(0,1]$ be such that $4\rho_M$ is smaller than the injectivity radius of $M$. For every $z\in M$ and $\rho\in(0,\rho_M]$ there is $\varphi_{z,\rho}\in\mathcal C^\infty(M)$ with $0\le\varphi_{z,\rho}\le1$, $\varphi_{z,\rho}=1$ on $B(z,\rho)$, $\varphi_{z,\rho}=0$ outside $B(z,2\rho)$ and $\norm{\varphi_{z,\rho}}_{\mathcal C^{\alpha}}\le3/\rho$.
\end{lemma}

The next lemma shows that, under \eqref{eq:EM}, the measure of small balls decays faster than $1/\log(1/r)$. This is the key input in the construction of an observable with positive variance.

\begin{lemma}
\label{lem:smallballs}
Let $T:M\to M$ be a $\mathcal C^1$ diffeomorphism and let $\mu$ be a non-atomic $T$-invariant Borel probability satisfying \eqref{eq:EM} for some $\alpha\in(0,1)$, $C_0<\infty$ and $c>0$. Then
$$
\lim_{r\to0}\left(\log\frac1r\right)\sup_{z\in M}\mu\bigl(B(z,r)\bigr)=0 .
$$
\end{lemma}

\begin{proof}
Let $\rho_M$ be as in Lemma~\ref{lem:bump}, and let
$$
L:=\log\left(2+\norm{\mathrm{D}T}_\infty\right)\quad\text{and}\quad \kappa:=2+\frac{3L}c .
$$

We divide the proof into three steps.

\begin{step}[1]\label{step:ball-1}
We prove that $\sup_{z\in M}\mu(B(z,r))\to0$ as $r\to0$.
\end{step}

\begin{stepproof}
For every $n\ge1$ choose $z_n\in M$ with
$$
\mu\left(B\left(z_n,\frac1n\right)\right)\ge\sup_{y\in M}\mu\left(B\left(y,\frac1n\right)\right)-\frac1n .
$$
Since $M$ is compact, there is a subsequence with $z_{n_k}\to z\in M$. For every $\rho>0$, we have $B(z_{n_k},1/n_k)\subset B(z,\rho)$ for $k$ large. Since the supremum is nondecreasing in $r$, we obtain
$$
\lim_{r\to0}\sup_{y\in M}\mu\bigl(B(y,r)\bigr)\le\limsup_{k\to\infty}\left(\mu\left(B\left(z_{n_k},\frac1{n_k}\right)\right)+\frac1{n_k}\right)\le\mu\bigl(B(z,\rho)\bigr)\xrightarrow{\rho\to0}\mu(\{z\})=0 ,
$$
where the last equality holds since $\mu$ is non-atomic.
\end{stepproof}

\begin{step}[2]\label{step:ball-2}
We prove that, for every $t$ large enough,
\begin{equation}
\label{eq:ball-recursion}
\sup_{z\in M}\mu\bigl(B(z,e^{-\kappa t})\bigr)\le\Bigl(\sup_{z\in M}\mu\bigl(B(z,e^{-t})\bigr)\Bigr)^2+36C_0e^{-t}.
\end{equation}
\end{step}

\begin{stepproof}
Let $t\ge\log2+L$ be such that $\rho:=e^{-t}/2\le\rho_M$, let $N:=\lceil3t/c\rceil$ and let $z\in M$. We start by showing that
\begin{equation}
\label{eq:ball-inclusion}
B(z,e^{-\kappa t})\subset B(z,\rho)\cap T^{-N}B(T^Nz,\rho).
\end{equation}
Since $NL\le3Lt/c+L$, for every $x\in B(z,e^{-\kappa t})$
$$
d(T^Nx,T^Nz)\le e^{NL}d(x,z)<e^{NL-\kappa t}\le e^{L-2t}\le\frac{e^{-t}}2=\rho\quad\text{and}\quad d(x,z)<e^{-2t}\le\rho ,
$$
which proves \eqref{eq:ball-inclusion}.

We now prove \eqref{eq:ball-recursion}. We have
\begin{align*}
\mu\bigl(B(z,e^{-\kappa t})\bigr)&\overset{\eqref{eq:ball-inclusion}}{\le}\mu\bigl(B(z,\rho)\cap T^{-N}B(T^Nz,\rho)\bigr)\overset{\text{Lem.~\ref{lem:bump}}}{\le}\mu\bigl(\varphi_{z,\rho}\cdot\varphi_{T^Nz,\rho}\circ T^N\bigr)\\
&\overset{\eqref{eq:EM}}{\le}\mu(\varphi_{z,\rho})\,\mu(\varphi_{T^Nz,\rho})+C_0e^{-cN}\norm{\varphi_{z,\rho}}_{\mathcal C^\alpha}\norm{\varphi_{T^Nz,\rho}}_{\mathcal C^\alpha}\\
&\overset{\text{Lem.~\ref{lem:bump}}}{\le}\Bigl(\sup_{y\in M}\mu\bigl(B(y,2\rho)\bigr)\Bigr)^2+\frac{9C_0}{\rho^2}e^{-cN}\le\Bigl(\sup_{y\in M}\mu\bigl(B(y,e^{-t})\bigr)\Bigr)^2+36C_0e^{2t-3t}.
\end{align*}
Taking the supremum over $z\in M$ gives \eqref{eq:ball-recursion}.
\end{stepproof}

\begin{step}[3]
We prove Lemma~\ref{lem:smallballs}.
\end{step}

\begin{stepproof}
For $t>0$ let
$$
H(t):=t\,\sup_{z\in M}\mu\bigl(B(z,e^{-t})\bigr).
$$
By Steps~\ref{step:ball-1} and~\ref{step:ball-2}, there is $t_0\ge1$ such that \eqref{eq:ball-recursion} holds for every $t\ge t_0$ and
\begin{equation}
\label{eq:ball-half}
\kappa\sup_{z\in M}\mu\bigl(B(z,e^{-t})\bigr)\le\frac12\quad\text{for every }t\ge t_0 .
\end{equation}
Hence, for every $t\ge t_0$,
\begin{align}
H(\kappa t)&\overset{\eqref{eq:ball-recursion}}{\le}\kappa t\Bigl(\sup_{z\in M}\mu\bigl(B(z,e^{-t})\bigr)\Bigr)^2+36C_0\kappa\,te^{-t}\notag\\
&=\kappa\Bigl(\sup_{z\in M}\mu\bigl(B(z,e^{-t})\bigr)\Bigr)H(t)+36C_0\kappa\,te^{-t}\overset{\eqref{eq:ball-half}}{\le}\frac12H(t)+36C_0\kappa\,te^{-t}.
\label{eq:H-recursion}
\end{align}

We now prove that $H$ is bounded on $[t_0,\infty)$. Since $te^{-t}\le1$, \eqref{eq:H-recursion} gives
\begin{equation}
\label{eq:H-simple}
H(\kappa t)\le\frac12H(t)+36C_0\kappa\quad\text{for every }t\ge t_0 .
\end{equation}
Let $t\ge t_0$. Since $\kappa\ge2$, there is an integer $k\ge0$ with $\kappa^kt_0\le t<\kappa^{k+1}t_0$. Let $s:=t/\kappa^k\in[t_0,\kappa t_0)$. Applying \eqref{eq:H-simple} at the times $\kappa^{k-1}s,\kappa^{k-2}s,\dots,s$, which are all at least $t_0$, we obtain
\begin{align*}
H(t)=H(\kappa^ks)&\le\frac12H(\kappa^{k-1}s)+36C_0\kappa\le\frac14H(\kappa^{k-2}s)+36C_0\kappa\left(1+\frac12\right)\\
&\le\dots\le\frac1{2^k}H(s)+36C_0\kappa\sum_{j=0}^{k-1}\frac1{2^j}\le\kappa t_0+72C_0\kappa ,
\end{align*}
where the last inequality holds since $H(s)\le s\le\kappa t_0$. Hence $\limsup_{t\to\infty}H(t)<\infty$. Taking the upper limit in \eqref{eq:H-recursion}, we obtain
$$
\limsup_{t\to\infty}H(t)=\limsup_{t\to\infty}H(\kappa t)\le\frac12\limsup_{t\to\infty}H(t),
$$
so $\limsup_{t\to\infty}H(t)=0$. Since $\log(1/r)\sup_{z\in M}\mu(B(z,r))=H(\log(1/r))$ for $0<r<1$, this proves the lemma.
\end{stepproof}
\end{proof}

We now construct a centred smooth observable with positive variance, using a bump function on a small ball whose measure is at least a constant times its volume.

\begin{proposition}
\label{prop:positive}
Let $T:M\to M$ be a $\mathcal C^1$ diffeomorphism and let $\mu$ be a non-atomic $T$-invariant Borel probability satisfying \eqref{eq:EM} for some $\alpha\in(0,1)$, $C_0<\infty$ and $c>0$. There is $f_0\in\mathcal C^\infty(M)$ with $\mu(f_0)=0$ and $\sigma_{f_0}^2>0$.
\end{proposition}

\begin{proof}
Let $\rho_M$ be as in Lemma~\ref{lem:bump}. For $0<r\le\rho_M$ and $z\in M$ define
$$
f_z:=\varphi_{z,r}-\mu(\varphi_{z,r}),
$$
where $\varphi_{z,r}$ is given by Lemma~\ref{lem:bump}. Each $f_z$ lies in  $\mathcal C^\infty(M)$ and satisfies $\mu(f_z)=0$. Recall from Lemma~\ref{lem:variance} that the Green--Kubo variance of $f_z$ is
\begin{equation}
\label{eq:GK-fz}
\sigma_{f_z}^2=\mu(f_z^2)+2\sum_{i\ge1}\mu(f_z\,f_z\circ T^i).
\end{equation}%

We divide the proof into two steps.

\begin{step}[1]\label{step:pos-2}
We prove that, for every $0<r\le\rho_M$, $z\in M$ and integer $N\ge1$,
\begin{equation}
\label{eq:sigma-fz}
\sigma_{f_z}^2\ge\mu(\varphi_{z,r}^2)-(2N-1)\,\mu(\varphi_{z,r})^2-\frac{18C_0}{1-e^{-c}}\,\frac{e^{-cN}}{r^2}.
\end{equation}
\end{step}

\begin{stepproof}
Since $f_z=\varphi_{z,r}-\mu(\varphi_{z,r})$, we have
\begin{align*}
\sigma_{f_z}^2&\overset{\eqref{eq:GK-fz}}{=}\mu(\varphi_{z,r}^2)-\mu(\varphi_{z,r})^2+2\sum_{i\ge1}\bigl(\mu(\varphi_{z,r}\,\varphi_{z,r}\circ T^i)-\mu(\varphi_{z,r})^2\bigr)\\
&\ge\mu(\varphi_{z,r}^2)-\mu(\varphi_{z,r})^2-2(N-1)\,\mu(\varphi_{z,r})^2-2C_0\norm{\varphi_{z,r}}_{\mathcal C^\alpha}^2\sum_{i\ge N}e^{-ci}\\
&\overset{\text{Lem.~\ref{lem:bump}}}{\ge}\mu(\varphi_{z,r}^2)-(2N-1)\,\mu(\varphi_{z,r})^2-\frac{18C_0}{1-e^{-c}}\,\frac{e^{-cN}}{r^2}.
\end{align*}
In the first inequality we split the sum at $i=N$. For $1\le i\le N-1$ we used that $\varphi_{z,r}\ge0$, and for $i\ge N$ we used \eqref{eq:EM}.
\end{stepproof}

\begin{step}[2]\label{step:pos-3}
We prove that, for every $r>0$ small enough, there is $z\in M$ with $\sigma_{f_z}^2>0$.
\end{step}

\begin{stepproof}
Since $M$ is compact, there is $K_1<\infty$, depending only on $M$, such that
\begin{equation}
\label{eq:vol-lower}
\vol\bigl(B(x,r)\bigr)\ge\frac{r^{\mathrm{dim}(M)}}{K_1}\vol(M)\quad\text{for all }x\in M\text{ and }0<r\le\rho_M .
\end{equation}
Hence
$$
\int_M\mu\bigl(B(z,r)\bigr)\,\vol(\mathrm dz)\overset{\text{Fubini}}{=}\int_M\vol\bigl(B(x,r)\bigr)\,\mu(\mathrm dx)\overset{\eqref{eq:vol-lower}}{\ge}\frac{r^{\mathrm{dim}(M)}}{K_1}\vol(M),
$$
so there is $z\in M$ with $\mu(B(z,r))\ge r^{\mathrm{dim}(M)}/K_1$. Since $\varphi_{z,r}=1$ on $B(z,r)$,
\begin{equation}
\label{eq:bump-lower}
\mu(\varphi_{z,r}^2)\ge\mu\bigl(B(z,r)\bigr)\ge\frac{r^{\mathrm{dim}(M)}}{K_1}.
\end{equation}
Since $\varphi_{z,r}=0$ outside $B(z,2r)$, by the Cauchy--Schwarz inequality
\begin{equation}
\label{eq:bump-CS}
\mu(\varphi_{z,r})^2\le\mu\bigl(B(z,2r)\bigr)\,\mu(\varphi_{z,r}^2)\le\mu(\varphi_{z,r}^2)\,\sup_{y\in M}\mu\bigl(B(y,2r)\bigr) .
\end{equation}
Let $N:=\lceil(\mathrm{dim}(M)+3)\log(1/r)/c\rceil$, so that $e^{-cN}\le r^{\mathrm{dim}(M)+3}$. Then
\begin{align*}
\sigma_{f_z}^2&\overset{\eqref{eq:sigma-fz}}{\ge}\mu(\varphi_{z,r}^2)-(2N-1)\,\mu(\varphi_{z,r})^2-\frac{18C_0}{1-e^{-c}}\,r^{\mathrm{dim}(M)+1}\\
&\overset{\eqref{eq:bump-lower},\eqref{eq:bump-CS}}{\ge}\mu(\varphi_{z,r}^2)\left(1-(2N-1)\sup_{y\in M}\mu\bigl(B(y,2r)\bigr)-\frac{18C_0K_1}{1-e^{-c}}\,r\right).
\end{align*}
Since $2N-1\le2(\mathrm{dim}(M)+3)\log(1/r)/c+1$, by Lemma~\ref{lem:smallballs} the expression in parentheses tends to $1$ as $r\to0$. Since $\mu(\varphi_{z,r}^2)>0$, this proves the claim.
\end{stepproof}

By Step~\ref{step:pos-3}, there exist $0<r\le\rho_M$ and $z\in M$ with $\sigma_{f_z}^2>0$. Since $f_z\in\mathcal C^\infty(M)$ and $\mu(f_z)=0$, the function $f_0:=f_z$ has the required properties.
\end{proof}

We now prove Theorem~\ref{thm:A}\,\ref{A:positive}.

\begin{proof}[Proof of Theorem~\ref{thm:A}\,\ref{A:positive}]
This follows immediately from Propositions~\ref{prop:coboundary} and~\ref{prop:positive}, since SRB measures are non-atomic (see Section~\ref{sec:srbdef}). This completes the proof of Theorem~\ref{thm:A}.
\end{proof}

It remains to prove Corollary~\ref{cor:B}. For this we use the following result of Dolgopyat, Kanigowski and Rodriguez-Hertz \cite{DKRH2024}.

\begin{theorem}[{\cite[Proposition~1.4]{DKRH2024}}]
\label{thm:dkrh}
Let $T$ be a $\mathcal C^{1+\beta}$ diffeomorphism of a compact manifold which is exponentially mixing for $\mathcal C^k$ observables, for some integer $k\ge1$, with respect to a non-atomic invariant probability $\mu$. Then $\mu$ has a positive Lyapunov exponent.
\end{theorem}

\begin{proof}[Proof of Corollary~\ref{cor:B}]
Since $\mu$ is absolutely continuous with respect to volume, it is non-atomic. By Lemma~\ref{lem:holdermix}, $\mu$ is exponentially mixing for $\mathcal C^1$ observables, so Theorem~\ref{thm:dkrh} gives a positive Lyapunov exponent. By Pesin's absolute continuity theorem (see \cite[Chapter~8]{BarreiraPesin2007} and \cite[Lemma~2.13]{DKRH2024}), the conditional measures of $\mu$ on the unstable manifolds are then absolutely continuous, so $\mu$ is an SRB measure and Theorem~\ref{thm:A} applies.
\end{proof}

\section*{Lean formalisation}
\label{sec:lean}

Theorems~\ref{thm:A} and~\ref{thm:C} and Corollary~\ref{cor:B} have been formally verified in the proof assistant Lean~4, using the Mathlib library. The formalisation is available at \url{https://github.com/Manzatto/exponencial_mixing_implies_wip_for_SRB_measures} and builds with Lean and Mathlib version~4.36.0. The file \lean{Paper.lean} contains the statements of these three results and of the other key results of this paper, with the same names and numbers as here. They are listed in Table~\ref{tab:lean}.

\begin{table}[!ht]
\centering
\small
\begin{tabular}{|l|l|}
\hline
Result in this paper & Lean declaration\\
\hline
Theorem~\ref{thm:A} & \lean{Theorem_A}\\
Corollary~\ref{cor:B} & \lean{Corollary_B}\\
Theorem~\ref{thm:C} & \lean{Theorem_C}\\
\hline
Lemma~\ref{lem:variance} & \lean{Lemma_2_6}\\
Proposition~\ref{prop:coboundary} & \lean{Proposition_2_8}\\
Lemma~\ref{prop:moments} & \lean{Lemma_3_1}\\
Theorem~\ref{thm:maldonado} & \lean{Theorem_5_6}\\
Lemma~\ref{prop:coupling} & \lean{Lemma_5_7}\\
Proposition~\ref{prop:independence} & \lean{Proposition_6_1}\\
Proposition~\ref{prop:positive} & \lean{Proposition_7_4}\\
\hline
Remark~\ref{rem:clt-criterion} & \lean{Remark_4_13}\\
Remark~\ref{rem:theorem-c-without-mixing} & \lean{Remark_4_14}\\
\hline
Theorem~\ref{thm:M-lyapreg} & \lean{Theorem_A_3}\\
Lemma~\ref{lem:M-charts} & \lean{Lemma_A_5}\\
Theorem~\ref{thm:M-unstable} & \lean{Theorem_A_6}\\
Lemma~\ref{lem:M-boxes} & \lean{Lemma_A_7}\\
Lemma~\ref{lem:M-P6} & \lean{Lemma_A_9}\\
Proposition~\ref{prop:M-fake} & \lean{Proposition_A_11}\\
Lemma~\ref{lem:holonomy} & \lean{Lemma_A_13}\\
Lemma~\ref{lem:volume-to-mu} & \lean{Lemma_A_14}\\
\hline
\end{tabular}
\caption{Key results of this paper and the corresponding declarations of the file \texttt{Paper.lean}, in the namespace \texttt{RenormalisationCLT.Paper}.}
\label{tab:lean}
\end{table}

The results quoted from the literature are also proved in the formalisation, in the versions used in this paper, which are in some cases weaker than the original statements. The multiplicative ergodic theorem behind Theorem~\ref{thm:oseledets} is taken from the Lean library \url{https://github.com/marcmorningstar/lean4-ergodic-theory}.

The file \lean{Audit.lean} checks that these declarations, and every declaration of the formalisation, including the cited and auxiliary results, depend only on the standard axioms \lean{propext}, \lean{Classical.choice} and \lean{Quot.sound} of Lean. The file \lean{docs/StatementAudit.md} compares the hypotheses and conclusions of the Lean statements with those of this paper.

\vspace{1em}
\paragraph{\textbf{Statement on AI use.}} OpenAI's ChatGPT 6.2 (Astra) and Anthropic's Claude (Opus 5.5 and 5.6) were used as research assistants during the development of this work.
AI assistance was also used to develop and revise the Lean formalisation of the main results. The resulting proofs were checked by Lean's kernel, with the axiom dependencies described above.
The author takes full responsibility for the correctness of all mathematical statements and proofs, the accuracy of the references, and the final content of the manuscript.

\appendix

\section{Proof of Theorem~\ref{thm:maldonado}}
\label{app:maldonado}

In this appendix we prove Theorem~\ref{thm:maldonado}. It is not a direct consequence of the statement of \cite[Lemma~5.2]{Maldonado2025}, but it follows from the constructions of the same paper, namely the good boxes of \cite[Section~3]{Maldonado2025} and the fake centre-stable foliations of \cite[Section~4]{Maldonado2025}. We first state the results of \cite{Maldonado2025} that we use (Section~\ref{sec:maldonado-results}). We then compare the conditional measures of $\mu$ with the Riemannian volumes of the unstable manifolds (Section~\ref{sec:volumes}), and finally we prove Theorem~\ref{thm:maldonado} (Section~\ref{sec:maldonado-proof}).

\subsection{Results and estimates of \texorpdfstring{\cite{Maldonado2025}}{Maldonado} used in the proof}
\label{sec:maldonado-results}

We state the results in our notation, and we keep only the properties used below. In \cite{Maldonado2025} the map is denoted by $f$, the dimension of $M$ by $d$ and the rate of exponential mixing for Lipschitz observables by $\beta$. We write $T$, $\mathrm{dim}(M)$ and $c$.

\begin{definition}
\label{def:scales-notation}
Let $(x_m)_{m\ge1}$ and $(y_m)_{m\ge1}$ be sequences of positive numbers. We write
$$
x_m\ll y_m\quad\text{if}\quad\frac{x_m}{y_m}\xrightarrow{m\to\infty}0.
$$
\end{definition}

Throughout this appendix, we use the following notation:
\begin{itemize}[leftmargin=*]
\item $T$, $\mu$ and $c$ are as in Theorem~\ref{thm:maldonado}. In particular, $c>0$ is the rate of exponential mixing of $\mu$ for Lipschitz observables.
\item $\lambda>0$ is the smallest positive Lyapunov exponent of $\mu$.
\item $\alpha_0\in(0,\min\{1,\beta\}]$, where $\beta>0$ is such that $T$ is of class $\mathcal C^{1+\beta}$ (see Theorem~\ref{thm:maldonado}). In particular, $T$ is of class $\mathcal C^{1+\alpha_0}$.
\item $\eta\in(0,1)$ is a small parameter, whose value is fixed in Section~\ref{sec:maldonado-proof}, and $\delta:=\eta^{100^{100}}$.
\end{itemize}

We write $\R^{\mathrm{dim}(M)}=\R^u\times\R^{cs}$, where the dimension of $\R^u$ is the number of positive Lyapunov exponents of $\mu$, counted with multiplicity. For $p^u\in\R^u$, $p^{cs}\in\R^{cs}$ and $\xi,r>0$, we define the open cubes
\begin{align*}
Q^u_\xi(p^u)&:=\Bigl\{v\in\R^u\ ;\ \abs{v_j-p^u_j}<\frac{\xi}{\sqrt{\mathrm{dim}(M)}}\text{ for every }j\Bigr\}\quad\text{and}\\
Q^{cs}_r(p^{cs})&:=\Bigl\{w\in\R^{cs}\ ;\ \abs{w_j-p^{cs}_j}<\frac{r}{\sqrt{\mathrm{dim}(M)}}\text{ for every }j\Bigr\}.
\end{align*}
These cubes are contained in the Euclidean balls of radii $\xi$ and $r$, that is,
\begin{equation}
\label{eq:cube-ball}
\abs{v-p^u}<\xi\ \text{ for every }v\in Q^u_\xi(p^u)\quad\text{and}\quad\abs{w-p^{cs}}<r\ \text{ for every }w\in Q^{cs}_r(p^{cs}).
\end{equation}

The boxes of \cite{Maldonado2025} are products of cubes (see \cite[Lemma~3.4]{Maldonado2025}), but without the factor $\mathrm{dim}(M)^{-1/2}$. We introduce this factor so that no constant depending on $\mathrm{dim}(M)$ appears in the estimates below. Hence, when we quote a result of \cite{Maldonado2025}, it is applied with the widths $\xi$ and $r$ multiplied by $\mathrm{dim}(M)^{-1/2}$. This does not affect the hypotheses, which are relations of the form $\ll$ between sequences. The sizes of unstable manifolds are normalised in the same way, and the factor is omitted in the figures.

For a subset $A$ of a metric space $(X,\mathrm{dist}_X)$ with boundary $\partial A$, and for $\ell>0$, let
$$
\partial_\ell A:=\bigl\{x\in X\ ;\ \mathrm{dist}_X(x,\partial A)<\ell\bigr\}.
$$

\begin{definition}[{\cite[Definition~2.6]{Maldonado2025}}]
\label{def:M-lyapreg}
Let $\lambda,\delta>0$. A point $x\in M$ is \emph{$(\lambda,\delta)$-Lyapunov regular} if, for every $k\in\Z$, there are a splitting
$$
T_{T^kx}M=E^u(T^kx)\oplus E^{cs}(T^kx)
$$
and a number $R_\delta(T^kx)>0$ such that the following hold for all $k,n\in\Z$:
\begin{enumerate}[label=\textup{(\arabic*)},leftmargin=*]
\item $R_\delta(T^{k+n}x)\le e^{\delta\abs k}R_\delta(T^nx)$.
\item $\mathrm{D}_xT^k\,E^i(x)=E^i(T^kx)$ for $i\in\{cs,u\}$.
\item If $v\in E^{cs}(T^kx)$ and $n\ge0$, then $\norm{\mathrm{D}T^nv}\le e^{\delta n}R_\delta(T^kx)\norm v$.
\item If $v\in E^u(T^kx)$ and $n\ge0$, then $\norm{\mathrm{D}T^{-n}v}\le R_\delta(T^{k-n}x)\,e^{(-\lambda+\delta)n}\norm v$.
\item The angle between $E^{cs}(T^kx)$ and $E^u(T^kx)$ is at least $R_\delta(T^kx)^{-1}$.
\end{enumerate}
\end{definition}

Recall that $\mu$ is ergodic and has a positive Lyapunov exponent, and that $\lambda$ is its smallest positive Lyapunov exponent.

\begin{theorem}[{\cite[Theorem~2.7]{Maldonado2025}}]
\label{thm:M-lyapreg}
For every $\delta>0$, the set of $(\lambda,\delta)$-Lyapunov regular points has full $\mu$-measure, and the function $R_\delta$ can be chosen to be measurable on this set.
\end{theorem}

\begin{definition}[{\cite[Section~2.2]{Maldonado2025}}]
\label{def:M-pesin}
We write $\mathrm{LyapReg}(\delta)$ for the set of $(\lambda,\delta/4)$-Lyapunov regular points. Let $r_\delta:\mathrm{LyapReg}(\delta)\to(0,\infty)$ be the measurable function defined in \cite[Section~2.2, before (2.3)]{Maldonado2025} by an explicit formula in terms of $\delta$, $\alpha_0$, the functions of Theorem~\ref{thm:M-lyapreg} and a constant depending only on $T$. For $\tau>0$, the \emph{Pesin set} is
$$
\mathcal P_\tau:=\{x\in\mathrm{LyapReg}(\delta)\ ;\ r_\delta(x)\ge\tau\}.
$$
\end{definition}

By Theorem~\ref{thm:M-lyapreg}, the set $\mathrm{LyapReg}(\delta)$ has full $\mu$-measure. Since $r_\delta>0$, the sets $\mathcal P_\tau$ increase to $\mathrm{LyapReg}(\delta)$ as $\tau\to0$, hence $\mu(\mathcal P_\tau)\to1$ as $\tau\to0$. For $\delta$ small enough, the sets $\mathcal P_\tau$ satisfy the properties of Theorem~\ref{thm:pesin} (see \eqref{eq:unstable-contraction}). We use $r_\delta$ only through the next two results.

\begin{lemma}[{\cite[Lemma~2.8]{Maldonado2025}}]
\label{lem:M-charts}
Suppose that $\eta$ is small enough. For every $x\in\mathrm{LyapReg}(\delta)$ there is a linear isomorphism $A_x:\R^{\mathrm{dim}(M)}\to T_xM$, sending $\R^u$ and $\R^{cs}$ to $E^u(x)$ and $E^{cs}(x)$, such that the \emph{Lyapunov chart} $h_x:=\exp_x\circ A_x$ satisfies $h_x(0)=x$ and
$$
\max\bigl\{\Lip(h_x),\Lip(h_x^{-1})\bigr\}\le r_\delta(x)^{-1}.
$$
In particular, $h_x$ is $\tau^{-1}$-Lipschitz for every $x\in\mathcal P_\tau$.
\end{lemma}

\begin{figure}[t]
\centering
\begin{tikzpicture}[x=0.92cm, y=0.92cm, font=\footnotesize, line cap=round, line join=round,
  wall/.style={line width=0.4pt},
  one/.style={line width=1.1pt, wblue},
  two/.style={line width=1.1pt, wred},
  axis/.style={-{Latex[length=1.5mm, width=1.1mm]}, line width=0.3pt},
  to/.style={-{Latex[length=1.7mm, width=1.2mm]}, line width=0.4pt},
  dim/.style={{Latex[length=1.3mm, width=1mm]}-{Latex[length=1.3mm, width=1mm]}, line width=0.3pt},
  guide/.style={line width=0.3pt, densely dotted}]
  \draw[wall, fill=leafblue!18] (-2,-1.15) rectangle (2,1.15);
  \draw[axis] (-2.5,0) -- (2.6,0) node[below, inner sep=4pt] {$\R^u$};
  \draw[axis] (0,-1.45) -- (0,1.7) node[left, inner sep=3pt] {$\R^{cs}$};
  \draw[one] plot[smooth] coordinates {(-2.000,0.227) (-1.833,0.198) (-1.667,0.170) (-1.500,0.143) (-1.333,0.119) (-1.167,0.096) (-1.000,0.075) (-0.833,0.056) (-0.667,0.039) (-0.500,0.025) (-0.333,0.013) (-0.167,0.004) (0.000,0.000) (0.167,0.003) (0.333,0.010) (0.500,0.020) (0.667,0.031) (0.833,0.045) (1.000,0.060) (1.167,0.077) (1.333,0.095) (1.500,0.115) (1.667,0.136) (1.833,0.158) (2.000,0.182)};
  \draw[two] plot[smooth] coordinates {(-2.000,0.576) (-1.833,0.570) (-1.667,0.564) (-1.500,0.559) (-1.333,0.555) (-1.167,0.552) (-1.000,0.550) (-0.833,0.549) (-0.667,0.548) (-0.500,0.549) (-0.333,0.551) (-0.167,0.554) (0.000,0.560) (0.167,0.569) (0.333,0.581) (0.500,0.594) (0.667,0.608) (0.833,0.624) (1.000,0.640) (1.167,0.657) (1.333,0.675) (1.500,0.694) (1.667,0.714) (1.833,0.735) (2.000,0.756)};
  \fill (0,0) circle (1.5pt) node[below left, inner sep=3pt] {$0$};
  \fill (-0.8,0.548) circle (1.5pt) node[above, inner sep=3.5pt] {$h_x^{-1}(y)$};
  \draw[guide] (0,-1.45) -- (0,-1.75) (2,-1.15) -- (2,-1.75);
  \draw[dim] (0,-1.65) -- node[below, inner sep=2pt] {$\tau/2$} (2,-1.65);
  \node[anchor=west, inner sep=3pt, text=wred] at (2,0.776) {graph of $\psi_{x,y}$};
  \node[anchor=west, inner sep=3pt, text=wblue] at (2,0.352) {graph of $\psi_x$};
  \draw[to] (4.35,0) -- node[above] {$h_x$} (5.15,0);
  \begin{scope}[shift={(5.6,-1.38)}, scale=0.76]
    \draw[wall] plot[smooth cycle, tension=0.6] coordinates
      {(-0.28,1.0) (0.25,-0.02) (2.6,-0.02) (4.9,-0.15) (5.65,1.1) (5.55,2.75) (4.6,3.65) (2.6,3.8) (0.55,3.62) (-0.28,2.6)};
    \coordinate (Mb) at (0.75,3.68);
    \begin{scope}[shift={(2.6,1.8)}, scale=0.52]
      \draw[wall, fill=leafblue!18] plot coordinates {(-1.894,-1.446) (-1.472,-1.424) (-1.052,-1.387) (-0.635,-1.335) (-0.221,-1.269) (0.192,-1.192) (0.604,-1.107) (1.015,-1.018) (1.426,-0.927) (1.836,-0.835) (2.247,-0.742) (2.208,-0.504) (2.170,-0.265) (2.132,-0.027) (2.093,0.211) (2.055,0.450) (2.016,0.688) (1.978,0.927) (1.939,1.165) (1.901,1.403) (1.862,1.642) (1.452,1.549) (1.041,1.458) (0.630,1.367) (0.219,1.277) (-0.192,1.192) (-0.605,1.115) (-1.020,1.049) (-1.437,0.997) (-1.857,0.960) (-2.279,0.938) (-2.240,0.700) (-2.202,0.461) (-2.163,0.223) (-2.125,-0.015) (-2.086,-0.254) (-2.048,-0.492) (-2.009,-0.731) (-1.971,-0.969) (-1.932,-1.208)} -- cycle;
      \draw[one] plot[smooth] coordinates {(-2.124,-0.018) (-1.943,-0.041) (-1.763,-0.060) (-1.583,-0.075) (-1.404,-0.086) (-1.226,-0.092) (-1.049,-0.093) (-0.872,-0.090) (-0.696,-0.082) (-0.521,-0.069) (-0.346,-0.052) (-0.173,-0.029) (0.000,0.000) (0.171,0.038) (0.341,0.081) (0.511,0.128) (0.680,0.177) (0.849,0.229) (1.018,0.282) (1.186,0.338) (1.354,0.395) (1.522,0.453) (1.690,0.513) (1.857,0.575) (2.024,0.638)};
      \draw[two] plot[smooth] coordinates {(-2.183,0.343) (-2.005,0.344) (-1.829,0.349) (-1.653,0.356) (-1.477,0.367) (-1.302,0.381) (-1.128,0.399) (-0.954,0.421) (-0.781,0.446) (-0.608,0.474) (-0.436,0.506) (-0.265,0.541) (-0.094,0.580) (0.076,0.625) (0.246,0.673) (0.415,0.723) (0.584,0.775) (0.753,0.829) (0.921,0.883) (1.089,0.939) (1.257,0.996) (1.425,1.054) (1.593,1.113) (1.761,1.173) (1.928,1.234)};
      \fill (0,0) circle (3pt) coordinate (x);
      \fill (-0.920,0.425) circle (3pt) coordinate (y);
      \coordinate (Vx) at (2.024,0.638);
      \coordinate (Vy) at (1.928,1.234);
    \end{scope}
  \end{scope}
  \node[above, inner sep=3pt] at (Mb) {$M$};
  \node[inner sep=2pt] (xl) at ([shift={(-0.1,-0.95)}]x) {$x$}; \draw[line width=0.3pt] (xl) -- (x);
  \node[inner sep=2pt] (yl) at ([shift={(-0.15,0.65)}]y) {$y$}; \draw[line width=0.3pt] (yl) -- (y);
  \node[anchor=west, inner sep=2pt, text=wblue] (Vxl) at (10.2,-0.05) {$V^u_{\mathrm{loc}}(x)$};
  \draw[line width=0.3pt] (Vxl.west) -- (Vx);
  \node[anchor=west, inner sep=2pt, text=wred] (Vyl) at (10.2,0.75) {$V^u_{\mathrm{loc}}(y)$};
  \draw[line width=0.3pt] (Vyl.west) -- (Vy);
\end{tikzpicture}
\caption{The graphs of $\psi_x$ and $\psi_{x,y}$ in the chart $h_x$, and the local unstable manifolds $V^u_{\mathrm{loc}}(x)$ and $V^u_{\mathrm{loc}}(y)$ of Theorem~\ref{thm:M-unstable}.}
\label{fig:localunstable}
\end{figure}
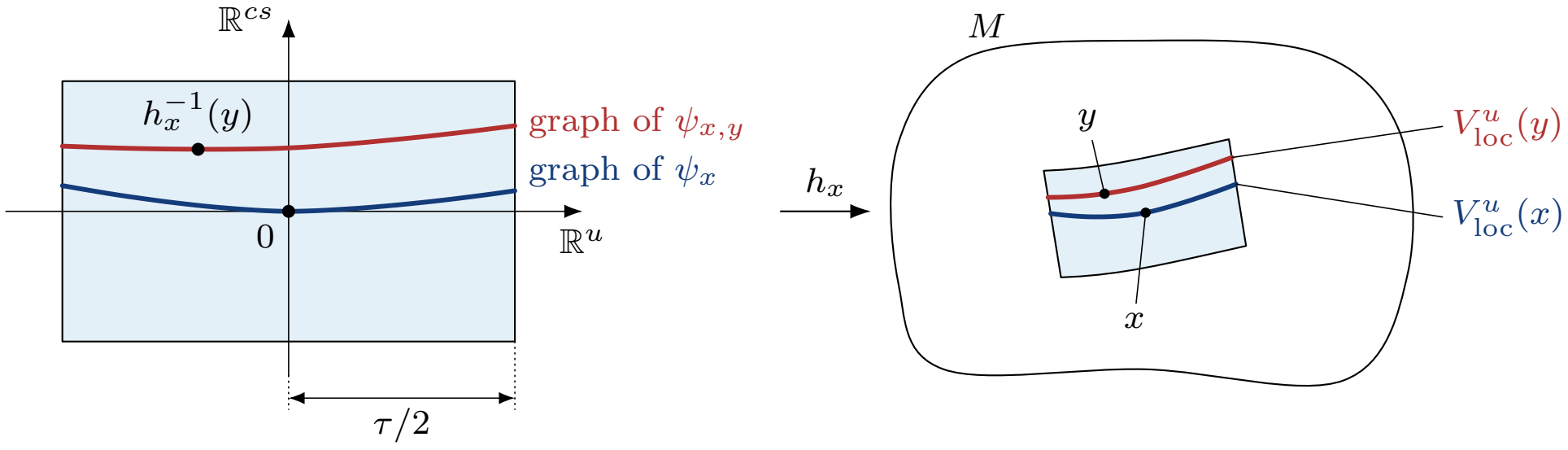

The next theorem gives the local unstable manifolds. In the chart $h_x$, the local unstable manifolds of $x$ and of the points $y$ close to $x$ are graphs of functions from $\R^u$ to $\R^{cs}$ (see Figure~\ref{fig:localunstable}).

\begin{theorem}[{\cite[Theorem~2.12, Lemma~2.13 and (2.14)]{Maldonado2025}}]
\label{thm:M-unstable}
Suppose that $\eta$ is small enough. There are $C_{\mathrm{loc}}<\infty$ and $\alpha_1>0$ such that the following hold:
\begin{enumerate}[label=\textup{(\roman*)},leftmargin=*]
\item\label{it:M-unstable-i} For every $x\in\mathrm{LyapReg}(\delta)$, there is a $\mathcal C^{1+\alpha_1}$ function $\psi_x:\R^u\to\R^{cs}$ with $$\psi_x(0)=0,\quad\mathrm{D}_0\psi_x=0\quad\text{and}\quad\norm{\psi_x}_{\mathcal C^{1+\alpha_1}}\le C_{\mathrm{loc}}.$$ For $R>0$, define the \emph{local unstable manifolds}
$$
V^u_{\mathrm{loc},R}(x):=h_x\bigl(\{(v,\psi_x(v))\ ;\ \abs v<R\}\bigr)\quad\text{and}\quad V^u_{\mathrm{loc}}(x):=V^u_{\mathrm{loc},r_\delta(x)}(x).
$$
Then, for every $y\in V^u_{\mathrm{loc}}(x)$ and $i\ge0$,
\begin{equation}
\label{eq:unstable-contraction}
d(T^{-i}x,T^{-i}y)\le r_\delta(x)^{-1}e^{-(\lambda-\sqrt\delta)i}d(x,y).
\end{equation}
\item\label{it:M-unstable-ii} For every small $\tau>0$ there are $\theta(\tau)>0$ and $C(\tau)<\infty$ such that, for all $x,y\in\mathcal P_\tau$ with $d(x,y)<\theta(\tau)$, there is a $\mathcal C^{1+\alpha_1}$ function
\begin{equation}
\label{eq:psi-norm}
\psi_{x,y}:\left\{v\in\R^u\ ;\ \abs v<\frac{\tau}{2}\right\}\to\R^{cs}\quad\text{with}\quad\norm{\psi_{x,y}}_{\mathcal C^{1+\alpha_1}}\le C(\tau)
\end{equation}
and
$$
h_x^{-1}\bigl(V^u_{\mathrm{loc}}(y)\bigr)\cap\Bigl\{(v,w)\in\R^u\times\R^{cs}\ ;\ \abs v<\frac\tau2\Bigr\}=\Bigl\{\bigl(v,\psi_{x,y}(v)\bigr)\ ;\ \abs v<\frac\tau2\Bigr\}.
$$
Moreover, for $\abs v<\tau/2$,
\begin{equation}
\label{eq:psi-holder}
\norm{\mathrm{D}_v\psi_x-\mathrm{D}_v\psi_{x,y}}\le C(\tau)\abs{\psi_x(v)-\psi_{x,y}(v)}^{\alpha_1}.
\end{equation}
\end{enumerate}
\end{theorem}

Recall that $\alpha_0\in(0,1]$ is the regularity of $T$, that is, $T$ is of class $\mathcal C^{1+\alpha_0}$. Decreasing $\alpha_0$ if necessary, we assume from now on that
\begin{equation}
\label{eq:alpha04}
0<\alpha_0<\alpha_1 .
\end{equation}
We need \eqref{eq:alpha04} in Lemma~\ref{lem:M-boxes} below. The proof of its Property~\ref{it:P6} in \cite{Maldonado2025} uses that $\xi_m^{1+\alpha_1}\ll\ell_m$, and by \eqref{eq:alpha04} this follows from the hypothesis $\xi_m^{1+\alpha_0}\ll\ell_m$ of the lemma. We use the strict inequality in the proof of Lemma~\ref{lem:holonomy}.

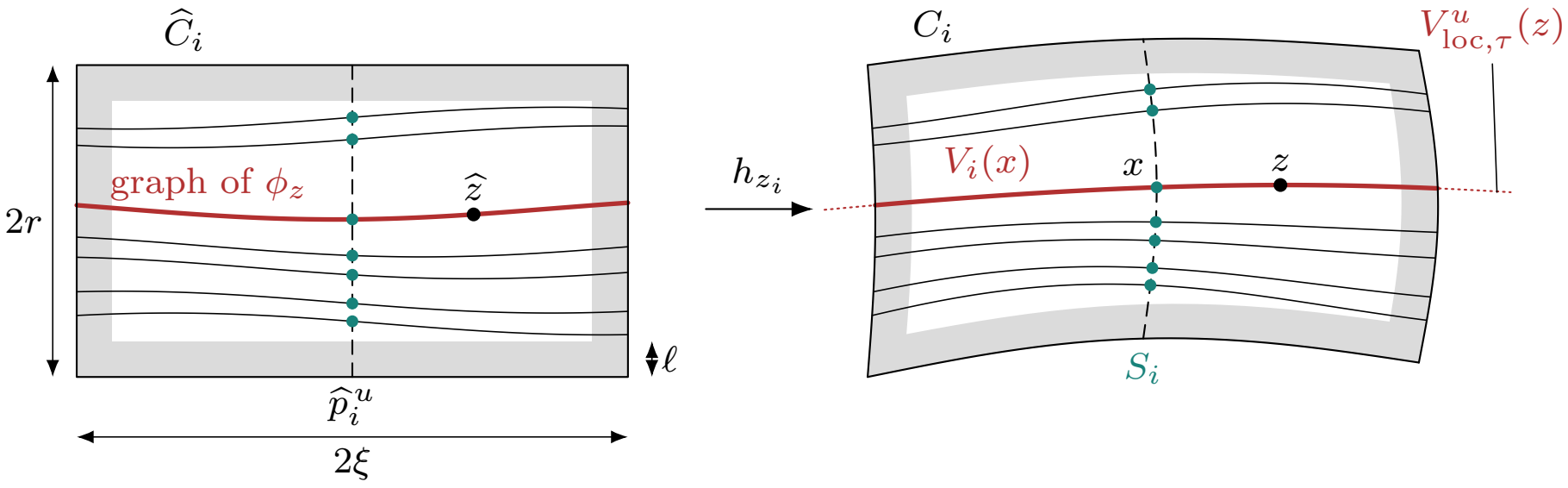
\begin{figure}[t]
\centering
\begin{tikzpicture}[x=0.92cm, y=0.92cm, font=\footnotesize, line cap=round, line join=round,
  plaque/.style={line width=0.3pt},
  wall/.style={line width=0.4pt},
  image/.style={line width=1pt, wred},
  to/.style={-{Latex[length=1.7mm, width=1.2mm]}, line width=0.4pt},
  dim/.style={{Latex[length=1.3mm, width=1mm]}-{Latex[length=1.3mm, width=1mm]}, line width=0.3pt}]
  \begin{scope}
    \fill[black!14] (0,0) rectangle (4.6,2.6);
    \fill[white] (0.3,0.3) rectangle (4.3,2.3);
    \draw[plaque] plot[smooth] coordinates {(0,0.5127) (0.1533,0.5197) (0.3067,0.5253) (0.46,0.5295) (0.6133,0.532) (0.7667,0.533) (0.92,0.5323)
      (1.0733,0.53) (1.2267,0.5262) (1.38,0.5208) (1.5333,0.514) (1.6867,0.506) (1.84,0.4968) (1.9933,0.4866) (2.1467,0.4756) (2.3,0.464) (2.4533,0.452) (2.6067,0.4399) (2.76,0.4278) (2.9133,0.4159) (3.0667,0.4045) (3.22,0.3938) (3.3733,0.3839) (3.5267,0.3751) (3.68,0.3675) (3.8333,0.3612) (3.9867,0.3563) (4.14,0.353) (4.2933,0.3513) (4.4467,0.3512) (4.6,0.3527)};
    \draw[plaque] plot[smooth] coordinates {(0,0.7105) (0.1533,0.7135) (0.3067,0.7149) (0.46,0.7147) (0.6133,0.7128) (0.7667,0.7093) (0.92,0.7043)
      (1.0733,0.6979) (1.2267,0.6902) (1.38,0.6813) (1.5333,0.6713) (1.6867,0.6605) (1.84,0.6491) (1.9933,0.6372) (2.1467,0.6251) (2.3,0.6129) (2.4533,0.601) (2.6067,0.5894) (2.76,0.5785) (2.9133,0.5684) (3.0667,0.5593) (3.22,0.5513) (3.3733,0.5447) (3.5267,0.5394) (3.68,0.5357) (3.8333,0.5336) (3.9867,0.533) (4.14,0.5341) (4.2933,0.5368) (4.4467,0.5411) (4.6,0.5468)};
    \draw[plaque] plot[smooth] coordinates {(0,0.9979) (0.1533,0.994) (0.3067,0.9885) (0.46,0.9817) (0.6133,0.9736) (0.7667,0.9643) (0.92,0.9541)
      (1.0733,0.9431) (1.2267,0.9315) (1.38,0.9195) (1.5333,0.9074) (1.6867,0.8952) (1.84,0.8834) (1.9933,0.872) (2.1467,0.8613) (2.3,0.8515) (2.4533,0.8427) (2.6067,0.8352) (2.76,0.8289) (2.9133,0.8241) (3.0667,0.8209) (3.22,0.8192) (3.3733,0.8192) (3.5267,0.8208) (3.68,0.824) (3.8333,0.8287) (3.9867,0.8349) (4.14,0.8424) (4.2933,0.8511) (4.4467,0.8609) (4.6,0.8715)};
    \draw[plaque] plot[smooth] coordinates {(0,1.1656) (0.1533,1.1578) (0.3067,1.1489) (0.46,1.1389) (0.6133,1.128) (0.7667,1.1166) (0.92,1.1047)
      (1.0733,1.0925) (1.2267,1.0804) (1.38,1.0684) (1.5333,1.0569) (1.6867,1.046) (1.84,1.036) (1.9933,1.0269) (2.1467,1.019) (2.3,1.0124) (2.4533,1.0072) (2.6067,1.0036) (2.76,1.0015) (2.9133,1.001) (3.0667,1.0022) (3.22,1.005) (3.3733,1.0093) (3.5267,1.0151) (3.68,1.0223) (3.8333,1.0307) (3.9867,1.0402) (4.14,1.0507) (4.2933,1.0619) (4.4467,1.0736) (4.6,1.0857)};
    \draw[plaque] plot[smooth] coordinates {(0,1.9313) (0.1533,1.9243) (0.3067,1.9187) (0.46,1.9145) (0.6133,1.912) (0.7667,1.911) (0.92,1.9117)
      (1.0733,1.914) (1.2267,1.9178) (1.38,1.9232) (1.5333,1.93) (1.6867,1.938) (1.84,1.9472) (1.9933,1.9574) (2.1467,1.9684) (2.3,1.98) (2.4533,1.992) (2.6067,2.0041) (2.76,2.0162) (2.9133,2.0281) (3.0667,2.0395) (3.22,2.0502) (3.3733,2.0601) (3.5267,2.0689) (3.68,2.0765) (3.8333,2.0828) (3.9867,2.0877) (4.14,2.091) (4.2933,2.0927) (4.4467,2.0928) (4.6,2.0913)};
    \draw[plaque] plot[smooth] coordinates {(0,2.073) (0.1533,2.0695) (0.3067,2.0674) (0.46,2.0671) (0.6133,2.0683) (0.7667,2.0711) (0.92,2.0755)
      (1.0733,2.0814) (1.2267,2.0886) (1.38,2.0971) (1.5333,2.1067) (1.6867,2.1172) (1.84,2.1284) (1.9933,2.1401) (2.1467,2.1522) (2.3,2.1643) (2.4533,2.1764) (2.6067,2.1881) (2.76,2.1993) (2.9133,2.2098) (3.0667,2.2193) (3.22,2.2277) (3.3733,2.2349) (3.5267,2.2407) (3.68,2.245) (3.8333,2.2478) (3.9867,2.249) (4.14,2.2485) (4.2933,2.2464) (4.4467,2.2428) (4.6,2.2376)};
    \draw[image] plot[smooth] coordinates {(0,1.4321) (0.1533,1.4203) (0.3067,1.4082) (0.46,1.3961) (0.6133,1.384) (0.7667,1.3724) (0.92,1.3613)
      (1.0733,1.3509) (1.2267,1.3416) (1.38,1.3333) (1.5333,1.3263) (1.6867,1.3207) (1.84,1.3165) (1.9933,1.314) (2.1467,1.313) (2.3,1.3137) (2.4533,1.316) (2.6067,1.3198) (2.76,1.3252) (2.9133,1.332) (3.0667,1.34) (3.22,1.3492) (3.3733,1.3594) (3.5267,1.3704) (3.68,1.382) (3.8333,1.394) (3.9867,1.4061) (4.14,1.4182) (4.2933,1.4301) (4.4467,1.4415) (4.6,1.4522)};
    \draw[wall] (0,0) rectangle (4.6,2.6);
    \draw[wall, densely dashed] (2.3,0) -- (2.3,2.6);
    \fill[pointgreen] (2.3,0.464) circle (1.3pt);
    \fill[pointgreen] (2.3,0.6129) circle (1.3pt);
    \fill[pointgreen] (2.3,0.8515) circle (1.3pt);
    \fill[pointgreen] (2.3,1.0124) circle (1.3pt);
    \fill[pointgreen] (2.3,1.3137) circle (1.3pt);
    \fill[pointgreen] (2.3,1.98) circle (1.3pt);
    \fill[pointgreen] (2.3,2.1643) circle (1.3pt);
    \fill (3.312,1.3552) circle (1.5pt) coordinate (hz);
    \node[above, inner sep=3pt] at (1.104,1.349) {\color{wred}graph of $\phi_z$};
    \draw[dim] (0,-0.5) -- node[below, inner sep=2pt] {$2\xi$} (4.6,-0.5);
    \draw[dim] (-0.2,0) -- node[left, inner sep=2pt] {$2r$} (-0.2,2.6);
    \draw[dim] (4.8,0) -- node[right, inner sep=2pt] {$\ell$} (4.8,0.3);
    \node[above, inner sep=3pt] at (0.9,2.6) {$\widehat C_i$};
    \node[below, inner sep=2pt] at (2.3,0) {$\widehat p_i^{\,u}$};
  \end{scope}
  \draw[to] (5.25,1.4) -- node[above] {$h_{z_i}$} (6.15,1.4);
  \begin{scope}[shift={(6.6,0)}]
    \fill[black!14] plot coordinates {(0,0) (0.23,0.0467) (0.46,0.0923) (0.69,0.136) (0.92,0.1768) (1.15,0.2138) (1.38,0.2463) (1.61,0.2737)
      (1.84,0.2953) (2.07,0.3108) (2.3,0.32) (2.53,0.3228) (2.76,0.3193) (2.99,0.3097) (3.22,0.2943) (3.45,0.2738) (3.68,0.2488) (3.91,0.22) (4.14,0.1883) (4.37,0.1547) (4.6,0.12)}
      -- plot coordinates {(4.6,0.12) (4.625,0.25) (4.6494,0.38) (4.6726,0.51) (4.694,0.64) (4.7131,0.77) (4.7294,0.9) (4.7426,1.03) (4.7522,1.16)
        (4.758,1.29) (4.76,1.42) (4.758,1.55) (4.7522,1.68) (4.7426,1.81) (4.7294,1.94) (4.7131,2.07) (4.694,2.2) (4.6726,2.33) (4.6494,2.46) (4.625,2.59) (4.6,2.72)}
      -- plot coordinates {(4.6,2.72) (4.37,2.7384) (4.14,2.7562) (3.91,2.7728) (3.68,2.7877) (3.45,2.8003) (3.22,2.8102) (2.99,2.817) (2.76,2.8204)
        (2.53,2.8201) (2.3,2.816) (2.07,2.8081) (1.84,2.7964) (1.61,2.781) (1.38,2.7622) (1.15,2.7403) (0.92,2.7157) (0.69,2.6888) (0.46,2.6602) (0.23,2.6304) (0,2.6)}
      -- plot coordinates {(0,2.6) (0.01,2.47) (0.0198,2.34) (0.0291,2.21) (0.0376,2.08) (0.0453,1.95) (0.0518,1.82) (0.057,1.69) (0.0609,1.56)
        (0.0632,1.43) (0.064,1.3) (0.0632,1.17) (0.0609,1.04) (0.057,0.91) (0.0518,0.78) (0.0453,0.65) (0.0376,0.52) (0.0291,0.39) (0.0198,0.26) (0.01,0.13) (0,0)} -- cycle;
    \fill[white] plot coordinates {(0.3238,0.3571) (0.5254,0.3949) (0.727,0.4312) (0.9286,0.4654) (1.1301,0.4969) (1.3317,0.5253) (1.5333,0.55)
      (1.7349,0.5708) (1.9364,0.5874) (2.138,0.5995) (2.3396,0.607) (2.5412,0.6099) (2.7427,0.6083) (2.9443,0.6021) (3.1459,0.5918) (3.3475,0.5775) (3.549,0.5595) (3.7506,0.5385) (3.9522,0.5148) (4.1538,0.4889) (4.3554,0.4615)}
      -- plot coordinates {(4.3554,0.4615) (4.3723,0.5608) (4.3882,0.6601) (4.4029,0.7594) (4.416,0.8587) (4.4275,0.9579) (4.4371,1.0572)
        (4.4447,1.1565) (4.4503,1.2558) (4.4536,1.3551) (4.4548,1.4544) (4.4536,1.5537) (4.4503,1.653) (4.4447,1.7522) (4.4371,1.8515) (4.4275,1.9508) (4.416,2.0501) (4.4029,2.1494) (4.3882,2.2487) (4.3723,2.348) (4.3554,2.4473)}
      -- plot coordinates {(4.3554,2.4473) (4.1538,2.4641) (3.9522,2.48) (3.7506,2.4943) (3.549,2.5069) (3.3475,2.5174) (3.1459,2.5254)
        (2.9443,2.5307) (2.7427,2.5332) (2.5412,2.5326) (2.3396,2.529) (2.138,2.5222) (1.9364,2.5123) (1.7349,2.4994) (1.5333,2.4836) (1.3317,2.4652) (1.1301,2.4443) (0.9286,2.4213) (0.727,2.3964) (0.5254,2.3702) (0.3238,2.3429)}
      -- plot coordinates {(0.3238,2.3429) (0.3316,2.2436) (0.3388,2.1443) (0.3455,2.045) (0.3515,1.9457) (0.3568,1.8464) (0.3612,1.7471)
        (0.3647,1.6478) (0.3672,1.5486) (0.3687,1.4493) (0.3692,1.35) (0.3687,1.2507) (0.3672,1.1514) (0.3647,1.0521) (0.3612,0.9528) (0.3568,0.8535) (0.3515,0.7543) (0.3455,0.655) (0.3388,0.5557) (0.3316,0.4564) (0.3238,0.3571)} -- cycle;
    \draw[plaque] plot[smooth] coordinates {(0.0372,0.5127) (0.1928,0.5487) (0.3484,0.583) (0.5039,0.6153) (0.6594,0.6451) (0.8147,0.6723)
      (0.9699,0.6966) (1.125,0.7178) (1.2799,0.7358) (1.4346,0.7503) (1.5892,0.7614) (1.7436,0.769) (1.8978,0.7731) (2.0519,0.7739) (2.2058,0.7713) (2.3596,0.7655) (2.5132,0.7566) (2.6667,0.745) (2.8201,0.7308) (2.9734,0.7142) (3.1268,0.6957) (3.2801,0.6754) (3.4335,0.6537) (3.5869,0.631) (3.7405,0.6076) (3.8942,0.5839) (4.0481,0.5603) (4.2022,0.537) (4.3566,0.5144) (4.5112,0.4929) (4.6661,0.4727)};
    \draw[plaque] plot[smooth] coordinates {(0.0484,0.7105) (0.2044,0.7417) (0.3602,0.771) (0.5159,0.7982) (0.6716,0.8229) (0.8271,0.8451)
      (0.9826,0.8646) (1.1379,0.8812) (1.293,0.8949) (1.4481,0.9056) (1.6029,0.9132) (1.7577,0.9179) (1.9123,0.9197) (2.0668,0.9186) (2.2212,0.9148) (2.3756,0.9084) (2.5298,0.8996) (2.684,0.8887) (2.8382,0.8758) (2.9925,0.8611) (3.1467,0.8451) (3.3011,0.8278) (3.4555,0.8097) (3.6101,0.791) (3.7649,0.7719) (3.9199,0.7529) (4.0751,0.7341) (4.2305,0.7159) (4.3861,0.6984) (4.542,0.682) (4.6982,0.6668)};
    \draw[plaque] plot[smooth] coordinates {(0.0598,0.9979) (0.216,1.021) (0.3721,1.0424) (0.5282,1.0619) (0.6842,1.0795) (0.8402,1.0951)
      (0.996,1.1085) (1.1518,1.1198) (1.3075,1.129) (1.4632,1.1361) (1.6187,1.1411) (1.7742,1.144) (1.9297,1.1451) (2.0851,1.1442) (2.2405,1.1416) (2.396,1.1374) (2.5514,1.1318) (2.7069,1.1248) (2.8624,1.1167) (3.0181,1.1075) (3.1738,1.0976) (3.3297,1.0871) (3.4857,1.0761) (3.6418,1.0648) (3.7981,1.0534) (3.9546,1.0421) (4.1112,1.031) (4.268,1.0203) (4.4249,1.0101) (4.5819,1.0005) (4.739,0.9915)};
    \draw[plaque] plot[smooth] coordinates {(0.0632,1.1656) (0.2195,1.1842) (0.3759,1.2014) (0.5322,1.2171) (0.6885,1.2314) (0.8447,1.2442)
      (1.0009,1.2555) (1.157,1.2653) (1.3131,1.2735) (1.4692,1.2802) (1.6252,1.2855) (1.7812,1.2893) (1.9372,1.2918) (2.0932,1.293) (2.2493,1.293) (2.4053,1.2919) (2.5614,1.2897) (2.7176,1.2866) (2.8738,1.2827) (3.0301,1.278) (3.1865,1.2727) (3.343,1.2668) (3.4995,1.2605) (3.6562,1.2539) (3.8129,1.2471) (3.9698,1.2401) (4.1267,1.2331) (4.2836,1.226) (4.4406,1.2191) (4.5976,1.2123) (4.7547,1.2057)};
    \draw[plaque] plot[smooth] coordinates {(0.0463,1.9313) (0.2023,1.9474) (0.3583,1.9648) (0.5142,1.9832) (0.6701,2.0026) (0.8258,2.0228)
      (0.9815,2.0436) (1.137,2.0647) (1.2924,2.086) (1.4477,2.1073) (1.6028,2.1283) (1.7578,2.1487) (1.9126,2.1684) (2.0673,2.1872) (2.2219,2.2047) (2.3763,2.2208) (2.5306,2.2353) (2.6847,2.248) (2.8388,2.2588) (2.9929,2.2675) (3.1469,2.274) (3.3009,2.2782) (3.4549,2.2801) (3.609,2.2795) (3.7632,2.2765) (3.9176,2.2712) (4.0721,2.2635) (4.2268,2.2535) (4.3817,2.2414) (4.5369,2.2273) (4.6923,2.2113)};
    \draw[plaque] plot[smooth] coordinates {(0.0381,2.073) (0.1935,2.092) (0.3489,2.1123) (0.5042,2.1338) (0.6593,2.1564) (0.8144,2.1797)
      (0.9693,2.2036) (1.124,2.2277) (1.2786,2.2518) (1.433,2.2756) (1.5872,2.2989) (1.7413,2.3213) (1.8952,2.3427) (2.049,2.3627) (2.2027,2.3811) (2.3563,2.3978) (2.5098,2.4124) (2.6632,2.4248) (2.8166,2.4349) (2.97,2.4425) (3.1235,2.4476) (3.277,2.45) (3.4307,2.4497) (3.5845,2.4467) (3.7386,2.4411) (3.8928,2.4328) (4.0472,2.4221) (4.202,2.4091) (4.357,2.3938) (4.5123,2.3766) (4.6678,2.3576)};
    \draw[wall, densely dotted, wred] plot[smooth] coordinates {(-0.3597,1.3939) (-0.2164,1.4071) (-0.0731,1.4201) (0.0702,1.4327) (0.2136,1.445)
      (0.3569,1.457) (0.5002,1.4686) (0.6435,1.4798) (0.7868,1.4906) (0.9301,1.501) (1.0734,1.511) (1.2167,1.5205) (1.36,1.5296) (1.5033,1.5383) (1.6465,1.5465) (1.7897,1.5541) (1.933,1.5613) (2.0762,1.5679) (2.2195,1.5739) (2.3627,1.5794) (2.5059,1.5843) (2.6491,1.5885) (2.7923,1.5921) (2.9355,1.5951) (3.0787,1.5974) (3.2219,1.599) (3.365,1.6) (3.5082,1.6002) (3.6513,1.5998) (3.7943,1.5986) (3.9373,1.5967) (4.0803,1.5941) (4.2233,1.5908) (4.3662,1.5868) (4.5091,1.5821) (4.6519,1.5766) (4.7948,1.5706) (4.9376,1.5638) (5.0805,1.5565) (5.2233,1.5486) (5.3662,1.5402)};
    \draw[image] plot[smooth] coordinates {(0.0632,1.4321) (0.2198,1.4456) (0.3765,1.4586) (0.5331,1.4712) (0.6897,1.4833) (0.8464,1.4949)
      (1.003,1.5061) (1.1596,1.5168) (1.3162,1.5269) (1.4727,1.5365) (1.6293,1.5455) (1.7858,1.5539) (1.9424,1.5617) (2.0989,1.5689) (2.2555,1.5753) (2.412,1.5811) (2.5685,1.5862) (2.725,1.5905) (2.8815,1.5941) (3.038,1.5968) (3.1945,1.5988) (3.351,1.5999) (3.5074,1.6002) (3.6638,1.5997) (3.8201,1.5983) (3.9764,1.5961) (4.1327,1.593) (4.2889,1.589) (4.445,1.5843) (4.6012,1.5786) (4.7573,1.5722)};
    \draw[wall] plot[smooth] coordinates {(0,0) (0.23,0.0467) (0.46,0.0923) (0.69,0.136) (0.92,0.1768) (1.15,0.2138) (1.38,0.2463) (1.61,0.2737)
      (1.84,0.2953) (2.07,0.3108) (2.3,0.32) (2.53,0.3228) (2.76,0.3193) (2.99,0.3097) (3.22,0.2943) (3.45,0.2738) (3.68,0.2488) (3.91,0.22) (4.14,0.1883) (4.37,0.1547) (4.6,0.12)};
    \draw[wall] plot[smooth] coordinates {(0,2.6) (0.23,2.6304) (0.46,2.6602) (0.69,2.6888) (0.92,2.7157) (1.15,2.7403) (1.38,2.7622) (1.61,2.781)
      (1.84,2.7964) (2.07,2.8081) (2.3,2.816) (2.53,2.8201) (2.76,2.8204) (2.99,2.817) (3.22,2.8102) (3.45,2.8003) (3.68,2.7877) (3.91,2.7728) (4.14,2.7562) (4.37,2.7384) (4.6,2.72)};
    \draw[wall] plot[smooth] coordinates {(0,0) (0.01,0.13) (0.0198,0.26) (0.0291,0.39) (0.0376,0.52) (0.0453,0.65) (0.0518,0.78) (0.057,0.91)
      (0.0609,1.04) (0.0632,1.17) (0.064,1.3) (0.0632,1.43) (0.0609,1.56) (0.057,1.69) (0.0518,1.82) (0.0453,1.95) (0.0376,2.08) (0.0291,2.21) (0.0198,2.34) (0.01,2.47) (0,2.6)};
    \draw[wall] plot[smooth] coordinates {(4.6,0.12) (4.625,0.25) (4.6494,0.38) (4.6726,0.51) (4.694,0.64) (4.7131,0.77) (4.7294,0.9) (4.7426,1.03)
      (4.7522,1.16) (4.758,1.29) (4.76,1.42) (4.758,1.55) (4.7522,1.68) (4.7426,1.81) (4.7294,1.94) (4.7131,2.07) (4.694,2.2) (4.6726,2.33) (4.6494,2.46) (4.625,2.59) (4.6,2.72)};
    \draw[wall, densely dashed] plot[smooth] coordinates {(2.3,0.32) (2.3175,0.4448) (2.3346,0.5696) (2.3508,0.6944) (2.3658,0.8192) (2.3792,0.944)
      (2.3906,1.0688) (2.3998,1.1936) (2.4065,1.3184) (2.4106,1.4432) (2.412,1.568) (2.4106,1.6928) (2.4065,1.8176) (2.3998,1.9424) (2.3906,2.0672) (2.3792,2.192) (2.3658,2.3168) (2.3508,2.4416) (2.3346,2.5664) (2.3175,2.6912) (2.3,2.816)};
    \fill[pointgreen] (2.3596,0.7655) circle (1.3pt);
    \fill[pointgreen] (2.3756,0.9084) circle (1.3pt);
    \fill[pointgreen] (2.396,1.1374) circle (1.3pt);
    \fill[pointgreen] (2.4053,1.2919) circle (1.3pt);
    \fill[pointgreen] (2.412,1.5811) circle (1.3pt);
    \fill[pointgreen] (2.3763,2.2208) circle (1.3pt);
    \fill[pointgreen] (2.3563,2.3978) circle (1.3pt);
    \coordinate (x) at (2.412,1.5811);
    \fill (3.4448,1.6002) circle (1.5pt) coordinate (z);
    \coordinate (Wx) at (1.003,1.5061);
    \coordinate (ext) at (5.3662,1.5402);
    \coordinate (S) at (2.3,0.32);
    \node[above, inner sep=3pt] at (0.552,2.6718) {$C_i$};
  \end{scope}
  \node[above, inner sep=3pt] at (hz) {$\widehat z$};
  \node[above, inner sep=3pt] at (z) {$z$};
  \node[above left, inner sep=2.5pt] at (x) {$x$};
  \node[above, inner sep=3pt, text=wred] at (Wx) {$V_i(x)$};
  \node[below, inner sep=3pt, text=pointgreen] at (S) {$S_i$};
  \node[above, inner sep=2pt] (Wl) at ([xshift=-4pt,yshift=28pt]ext) {\color{wred}$V^u_{\mathrm{loc},\tau}(z)$};
  \draw[line width=0.3pt] (Wl.south) -- ([xshift=-3pt]ext);
\end{tikzpicture}
\caption{A good box $C_i$ of Lemma~\ref{lem:M-boxes} and its unstable manifolds. The grey region is the part of $\partial_\ell\widehat C_i$ inside $\widehat C_i$ on the left, and its image on the right. The green points on the right are points of $S_i$. The point $z$ is as in \ref{it:P6}, and $\widehat z:=h_{z_i}^{-1}(z)$.}
\label{fig:goodbox}
\end{figure}

If $\sqrt\delta<\lambda$, then \eqref{eq:unstable-contraction} gives $V^u_{\mathrm{loc}}(x)\subset V^u(x)$, where $V^u(x)$ is the global unstable manifold of Definition~\ref{def:unstable}. For $z\in\mathcal P_\tau$ we have $\tau\le r_\delta(z)$, hence $V^u_{\mathrm{loc},\tau}(z)\subset V^u_{\mathrm{loc}}(z)$. The next lemma gives a family of pairwise disjoint sets $C_i$ which, up to a small proportion of their measure, are unions of sets of the form $V^u_{\mathrm{loc},\tau}(z)\cap C_i$. Figure~\ref{fig:goodbox} shows one of the sets $C_i$, with the notation of the lemma.

\begin{lemma}[{\cite[Lemma~3.1]{Maldonado2025}}]
\label{lem:M-boxes}
Suppose that $\eta$ is small enough. Let $\kappa>0$ and let $(\ell_m)$, $(r_m)$ and $(\xi_m)$ be sequences of positive numbers with
$$
\xi_m^{1+\alpha_0}\ll \ell_m\ll r_m\ll\xi_m .
$$
There are $m_1\ge1$ and $\tau=\tau(\kappa)>0$ such that, for every $m>m_1$, there is a family $\{C_i\}_{i\in I_m}$ of pairwise disjoint subsets of $M$ with the following properties, where $\xi=\xi_m$, $r=r_m$ and $\ell=\ell_m$:
\begin{itemize}[leftmargin=3em]
\item[(P1)]\namedlabel{it:P1}{(P1)} $C_i=h_{z_i}(\widehat C_i)$, where $z_i\in\mathcal P_\tau$ and $\widehat C_i=Q^u_\xi(\widehat p_i^{\,u})\times Q^{cs}_r(\widehat p_i^{\,cs})$ for some $\widehat p_i=(\widehat p_i^{\,u},\widehat p_i^{\,cs})$ with ${\abs{\widehat p_i}<2\tau^{-2}\xi}$.
\item[(P2)]\namedlabel{it:P2}{(P2)} $\mu(C_i)\ge c_\kappa\,\xi^{2\mathrm{dim}(M)}$, where $c_\kappa>0$ does not depend on $i$ and $m$.
\item[(P3)]\namedlabel{it:P3}{(P3)} $\mu\bigl(\bigcup_{i\in I_m}C_i\bigr)>1-\kappa$.
\item[(P4)]\namedlabel{it:P4}{(P4)} $\mu\bigl(h_{z_i}(\partial_\ell\widehat C_i)\bigr)\le\kappa\,\mu(C_i)$.
\item[(P5)]\namedlabel{it:P5}{(P5)} $\mu(C_i\setminus\mathcal P_\tau)\le\kappa\,\mu(C_i)$.
\item[(P6)]\namedlabel{it:P6}{(P6)} If $z\in h_{z_i}(\widehat C_i\setminus\partial_\ell\widehat C_i)\cap\mathcal P_\tau$, then $h_{z_i}^{-1}\bigl(V^u_{\mathrm{loc},\tau}(z)\cap C_i\bigr)$ is the graph of a $\mathcal C^1$ function $\phi_z$ defined on the cube $Q^u_\xi(\widehat p_i^{\,u})$, with values in $\R^{cs}$. In particular, $V^u_{\mathrm{loc},\tau}(z)\cap C_i$ is a connected component of $V^u(z)\cap C_i$, in the topology of the unstable manifold $V^u(z)$.
\item[(P7)]\namedlabel{it:P7}{(P7)} Let $S_i$ be the set of points of the form $h_{z_i}(\widehat p_i^{\,u},w)$, with $(\widehat p_i^{\,u},w)\in\widehat C_i$, which lie in $V^u_{\mathrm{loc},\tau}(z)$ for some $z$ as in \ref{it:P6}. For $x\in S_i$ and such a $z$, let $V_i(x):=V^u_{\mathrm{loc},\tau}(z)\cap C_i$, and let $\Lambda_i^u:=\bigcup_{x\in S_i}V_i(x)$. Then $\mu(C_i\setminus \Lambda_i^u)\le\kappa\,\mu(C_i)$.
\end{itemize}
\end{lemma}

\begin{definition}
\label{def:M-goodbox}
Let $\kappa>0$, let $(\ell_m)$, $(r_m)$ and $(\xi_m)$ be as in Lemma~\ref{lem:M-boxes}, and let $m>m_1$. The sets $\{C_i\}_{i\in I_m}$ given by this lemma are called \emph{good boxes} for $(\ell_m,r_m,\xi_m,\kappa)$. We use the following names:
\begin{itemize}[leftmargin=*]
\item The map $h_{z_i}$ of \ref{it:P1} is the \emph{chart} of $C_i$. It is $\tau^{-1}$-Lipschitz by Lemma~\ref{lem:M-charts}.
\item The numbers $\xi_m$ and $r_m$ are the \emph{unstable width} and the \emph{centre-stable width} of $C_i$.
\item The sets $V_i(x)$, $x\in S_i$, defined in \ref{it:P7} are the \emph{unstable manifolds} of $C_i$.
\end{itemize}
The good boxes satisfy one more property, called (P8) in \cite[Lemma~3.1]{Maldonado2025}, on the conditional measures of $\mu$ on their unstable manifolds. We do not state it, since we use it directly only to show that the family $\mathcal V^u_N$, defined in Section~\ref{sec:volumes}, is a measurable partition. Otherwise it is only used indirectly, in the proofs of the results of \cite{Maldonado2025} quoted below.
\end{definition}

The next lemma bounds the derivatives of the functions $\phi_z$ of Lemma~\ref{lem:M-boxes}\,\ref{it:P6}.

\begin{lemma}[{\cite[proof of Lemma~3.1, Property~(P6)]{Maldonado2025}}]
\label{lem:M-P6}
Suppose that $\eta$ is small enough. Let $\kappa>0$, let $(\ell_m)$, $(r_m)$, $(\xi_m)$ and $\tau=\tau(\kappa)$ be as in Lemma~\ref{lem:M-boxes}, and let $\{C_i\}_{i\in I_m}$ be good boxes for $(\ell_m,r_m,\xi_m,\kappa)$, with $C_i=h_{z_i}(\widehat C_i)$ as in \ref{it:P1}. There are $C_1(\tau)<\infty$ and $m_0\ge1$ such that, for all $m\ge m_0$, $i\in I_m$ and $z\in h_{z_i}(\widehat C_i\setminus\partial_{\ell_m}\widehat C_i)\cap\mathcal P_\tau$, the function $\phi_z$ of Lemma~\ref{lem:M-boxes}\,\ref{it:P6}, whose graph is $h_{z_i}^{-1}(V^u_{\mathrm{loc},\tau}(z)\cap C_i)$, satisfies
\begin{equation}
\label{eq:P6-bound}
\norm{\mathrm{D}_v\phi_z}\le C_1(\tau)\,\xi_m^{\alpha_1}\quad\text{for every }v\in Q^u_{\xi_m}(\widehat p_i^{\,u}).
\end{equation}
\end{lemma}

\begin{proof}
We follow the proof of Property~(P6) in \cite[Lemma~3.1]{Maldonado2025}. Let $i\in I_m$ and $z\in h_{z_i}(\widehat C_i\setminus\partial_{\ell_m}\widehat C_i)\cap\mathcal P_\tau$. Throughout the proof we write
$$
\widehat z:=h_{z_i}^{-1}(z)\in\widehat C_i
$$
for the point $z$ in the chart $h_{z_i}$. Thus $z=h_{z_i}(\widehat z)$, and $z_i=h_{z_i}(0)$ by Lemma~\ref{lem:M-charts}. Below, the lower bound on $m$ depends only on $\tau$ and on the sequences $(\ell_m)$, $(r_m)$ and $(\xi_m)$.

We divide the proof into two steps.

\begin{step}[1]
We show that, for $m$ large, $\phi_z$ is a restriction of the function $\psi_{z_i,z}$ given by Theorem~\ref{thm:M-unstable}\,\ref{it:M-unstable-ii}, that is,
\begin{equation}
\label{eq:phi-psi}
\phi_z(v)=\psi_{z_i,z}(v)\quad\text{for every }v\in Q^u_{\xi_m}(\widehat p_i^{\,u}).
\end{equation}
\end{step}

\begin{stepproof}
We start by estimating the distance between $z_i=h_{z_i}(0)$ and $z=h_{z_i}(\widehat z)$. Since $h_{z_i}$ is $\tau^{-1}$-Lipschitz by Lemma~\ref{lem:M-charts} and $\widehat z\in\widehat C_i$, for $m$ large we have
\begin{align}
d(z_i,z)&=d\bigl(h_{z_i}(0),h_{z_i}(\widehat z)\bigr)\le\tau^{-1}\abs{\widehat z}\le\tau^{-1}\bigl(\abs{\widehat p_i}+\abs{\widehat z-\widehat p_i}\bigr)\notag\\
&\overset{\ref{it:P1},\eqref{eq:cube-ball}}{\le}\tau^{-1}\bigl(2\tau^{-2}\xi_m+\xi_m+r_m\bigr)\le2\tau^{-1}\bigl(\tau^{-2}+1\bigr)\xi_m<\theta(\tau),
\label{eq:bound-p}
\end{align}
where $\theta(\tau)>0$ is given by Theorem~\ref{thm:M-unstable}\,\ref{it:M-unstable-ii}, and in the last two inequalities we have used that $r_m\ll\xi_m$ and that $\xi_m\to0$.

We now apply Theorem~\ref{thm:M-unstable}\,\ref{it:M-unstable-ii} with $x=z_i$ and $y=z$. We obtain a function $\psi_{z_i,z}$, defined for $\abs v<\tau/2$, whose graph is the part of $h_{z_i}^{-1}(V^u_{\mathrm{loc}}(z))$ over $\{\abs v<\tau/2\}$. The function $\phi_z$ is defined on $Q^u_{\xi_m}(\widehat p_i^{\,u})$. This cube is contained in the domain of $\psi_{z_i,z}$, since for $v\in Q^u_{\xi_m}(\widehat p_i^{\,u})$ and $m$ large
\begin{equation}
\label{eq:bound-v}
\abs v\le\abs{\widehat p_i^{\,u}}+\abs{v-\widehat p_i^{\,u}}\overset{\eqref{eq:cube-ball}}{\le}\bigl(2\tau^{-2}+1\bigr)\xi_m<\frac\tau2 .
\end{equation}
Since $V^u_{\mathrm{loc},\tau}(z)\subset V^u_{\mathrm{loc}}(z)$, the graph of $\phi_z$ is contained in that of $\psi_{z_i,z}$, which proves \eqref{eq:phi-psi}.
\end{stepproof}

\begin{step}[2]
We prove \eqref{eq:P6-bound}.
\end{step}

\begin{stepproof}
By Theorem~\ref{thm:M-unstable}\,\ref{it:M-unstable-i}, $\psi_{z_i}(0)=0$ and $\mathrm{D}_0\psi_{z_i}=0$. Hence
$$
\norm{\mathrm{D}_0\psi_{z_i,z}}=\norm{\mathrm{D}_0\psi_{z_i}-\mathrm{D}_0\psi_{z_i,z}}\overset{\eqref{eq:psi-holder}}{\le}C(\tau)\abs{\psi_{z_i}(0)-\psi_{z_i,z}(0)}^{\alpha_1}=C(\tau)\abs{\psi_{z_i,z}(0)}^{\alpha_1}.
$$
Let $v\in Q^u_{\xi_m}(\widehat p_i^{\,u})$. Then
\begin{align}
\norm{\mathrm{D}_v\phi_z}&\overset{\eqref{eq:phi-psi}}{=}\norm{\mathrm{D}_v\psi_{z_i,z}}\le\norm{\mathrm{D}_v\psi_{z_i,z}-\mathrm{D}_0\psi_{z_i,z}}+\norm{\mathrm{D}_0\psi_{z_i,z}}\notag\\
&\overset{\eqref{eq:psi-norm}}{\le}C(\tau)\bigl(\abs v^{\alpha_1}+\abs{\psi_{z_i,z}(0)}^{\alpha_1}\bigr)\overset{\eqref{eq:bound-v}}{\le}C(\tau)\Bigl(\bigl(2\tau^{-2}+1\bigr)^{\alpha_1}\xi_m^{\alpha_1}+\abs{\psi_{z_i,z}(0)}^{\alpha_1}\Bigr).
\label{eq:Dphi-terms}
\end{align}

We now bound $\abs{\psi_{z_i,z}(0)}$. Since $z\in V^u_{\mathrm{loc},\tau}(z)\cap C_i$ and $h_{z_i}^{-1}(V^u_{\mathrm{loc},\tau}(z)\cap C_i)$ is the graph of $\phi_z$, we have
$$
\widehat z=h_{z_i}^{-1}(z)=\bigl(v_0,\phi_z(v_0)\bigr)\overset{\eqref{eq:phi-psi}}{=}\bigl(v_0,\psi_{z_i,z}(v_0)\bigr)\quad\text{for some }v_0\in Q^u_{\xi_m}(\widehat p_i^{\,u}).
$$
Hence
\begin{align}
\abs{\psi_{z_i,z}(0)}&\le\abs{\psi_{z_i,z}(v_0)}+\abs{\psi_{z_i,z}(0)-\psi_{z_i,z}(v_0)}\overset{\eqref{eq:psi-norm}}{\le}\abs{\psi_{z_i,z}(v_0)}+C(\tau)\abs{v_0}\notag\\
&\le\bigl(1+C(\tau)\bigr)\abs{\widehat z}\overset{\eqref{eq:bound-p}}{\le}2\bigl(1+C(\tau)\bigr)\bigl(\tau^{-2}+1\bigr)\xi_m .
\label{eq:bound-psi0}
\end{align}
Inserting \eqref{eq:bound-psi0} in \eqref{eq:Dphi-terms}, we obtain \eqref{eq:P6-bound} with
\begin{equation*}
C_1(\tau):=C(\tau)\Bigl(\bigl(2\tau^{-2}+1\bigr)^{\alpha_1}+2^{\alpha_1}\bigl(1+C(\tau)\bigr)^{\alpha_1}\bigl(\tau^{-2}+1\bigr)^{\alpha_1}\Bigr).\qedhere
\end{equation*}
\end{stepproof}
\end{proof}

To prove Theorem~\ref{thm:maldonado}, we compare the conditional measures of $\mu$ on different unstable manifolds of the same good box. To do so, we use the holonomy along the leaves of a \emph{fake centre-stable foliation}. Such foliations were introduced by Burns and Wilkinson \cite[Section~3]{BurnsWilkinson2010} for partially hyperbolic diffeomorphisms, and adapted to the nonuniform setting by Dolgopyat, Kanigowski and Rodriguez-Hertz \cite[Section~5]{DKRH2024}. We use the version of Maldonado \cite[Section~4]{Maldonado2025}. Since $\mu$ may have zero Lyapunov exponents, centre-stable manifolds may not exist. The fake centre-stable leaves play the role of these manifolds up to a finite time. We now define the holonomy, and then we state the properties of these foliations in Proposition~\ref{prop:M-fake}.

\begin{figure}[t]
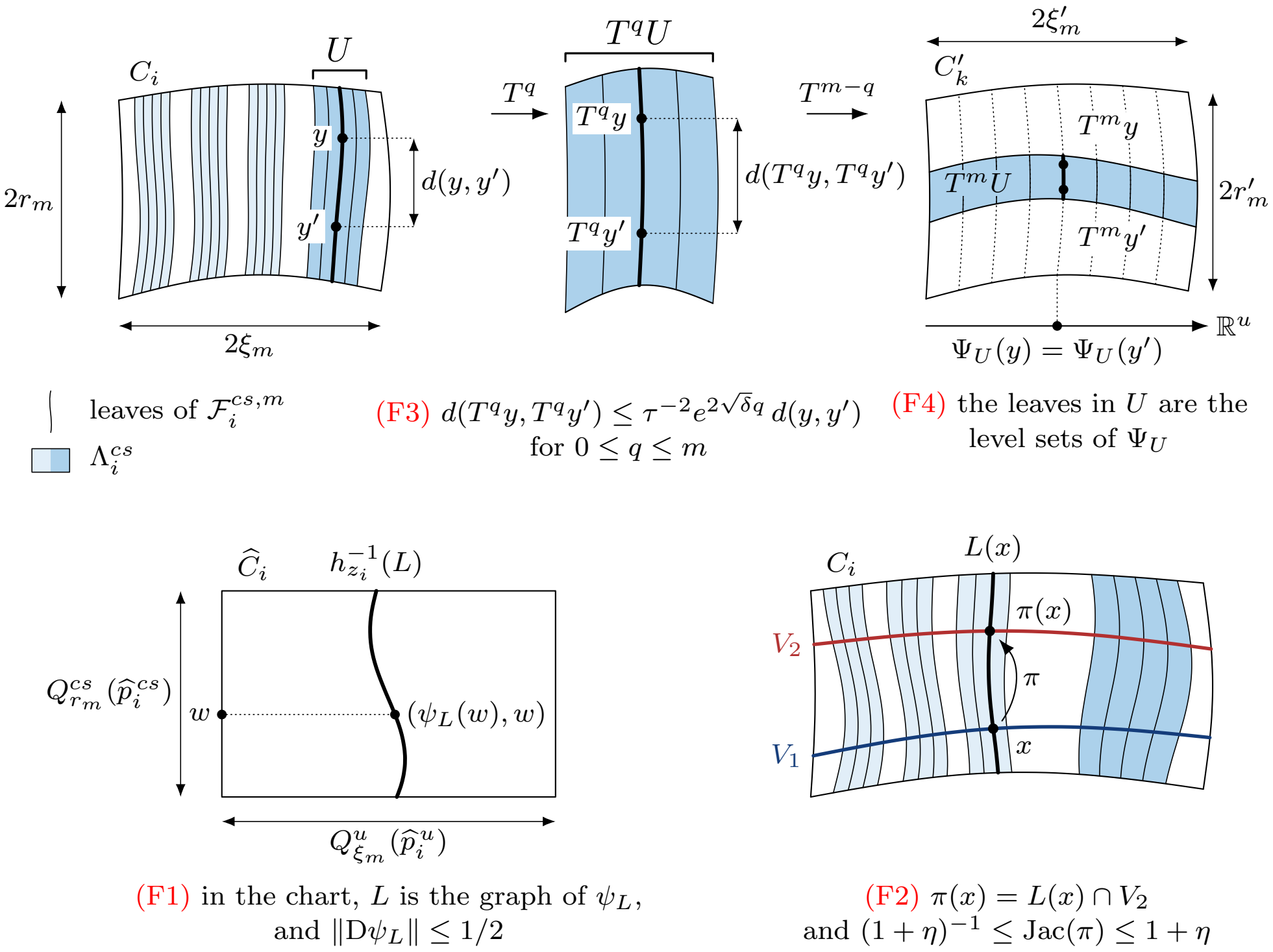

\centering

\caption{The properties \ref{it:F0}--\ref{it:F4} of the fake centre-stable leaves in Proposition~\ref{prop:M-fake}. The thick curve is a leaf $L$ which contains $y$ and $y'$, and $U$ and $\Psi_U$ are defined in \ref{it:F4}. The pictures are not drawn to the same scale.}
\label{fig:leaves}
\end{figure}

\begin{definition}
\label{def:holonomy}
Let $\mathcal F$ be a family of pairwise disjoint subsets of $M$, and let $V_1$ and $V_2$ be submanifolds of $M$ of the same dimension, such that every $L\in\mathcal F$ intersects $V_2$ in at most one point. We define the following objects:
\begin{itemize}[leftmargin=*]
\item The elements of $\mathcal F$ are called \emph{leaves}. For $x\in\bigcup_{L\in\mathcal F}L$, let $L(x)\in\mathcal F$ be the leaf which contains $x$.
\item The \emph{holonomy} from $V_1$ to $V_2$ along the leaves (see the picture labelled \ref{it:F2} in Figure~\ref{fig:leaves}) is the map
\begin{align*}
\pi:\Bigl\{x\in V_1\cap\bigcup_{L\in\mathcal F}L\ ;\ L(x)\cap V_2\ne\varnothing\Bigr\}&\to V_2\\
x&\mapsto L(x)\cap V_2 ,
\end{align*}
where, with a slight abuse of notation, we write $L(x)\cap V_2$ for the unique point of this set. We use this notation throughout the appendix.
\item We denote by $\mathrm{Jac}(\pi)$ the \emph{Jacobian} of $\pi$ with respect to the Riemannian volumes of $V_1$ and $V_2$.
\end{itemize}
\end{definition}

The next proposition gives, inside most of the good boxes, families of sets along which distances grow slowly under the iterates of $T$ (see Figure~\ref{fig:leaves}). These sets are the leaves of the fake centre-stable foliation.

\begin{proposition}[{\cite[Proposition~4.1]{Maldonado2025}}]
\label{prop:M-fake}
Suppose that $\eta$ is small enough. Let $(\xi_m)$, $(\ell_m)$, $(r_m)$, $(\xi'_m)$, $(\ell'_m)$ and $(r'_m)$ be sequences of positive numbers with
\begin{equation}
\label{eq:M41}
\begin{aligned}
e^{-cm}&\ll r_m^{4\mathrm{dim}(M)}\,\ell_m^{2}\ll\xi_m^{1+\alpha_0}\ll \ell_m\ll r_m\ll\xi_m,\\
e^{2\sqrt\delta m}\xi_m&\ll(\xi'_m)^{1+\alpha_0}\ll \ell'_m\ll r'_m\ll\xi'_m\ll e^{-\delta m},\\
e^{-\lambda m/2}&{}\ll\ell_m.
\end{aligned}
\end{equation}
Let $\tau$ be given by Lemma~\ref{lem:M-boxes} with $\kappa=\eta^{1000}$. For $m$ large, let
\begin{enumerate}[label=\textup{(\roman*)},leftmargin=3em]
\item $\mathcal C_m=\{C_i\}_{i\in I_m}$ be good boxes for $(\ell_m,r_m,\xi_m,\eta^{1000})$, where
$$
C_i=h_{z_i}(\widehat C_i)\quad\text{and}\quad\widehat C_i=Q^u_{\xi_m}(\widehat p_i^{\,u})\times Q^{cs}_{r_m}(\widehat p_i^{\,cs})
$$
as in \ref{it:P1}, and
\item $\mathcal C'_m=\{C'_k\}_{k\in I'_m}$ be good boxes for $(\ell'_m,r'_m,\xi'_m,\eta^{1000})$, where $h_{z'_k}$ is the chart of $C'_k$.
\end{enumerate}
Then there is $m_0$ such that, for every $m\ge m_0$, there is $\mathcal C_m^*\subset\mathcal C_m$ with the following properties:
\begin{itemize}[leftmargin=3em]
\item[(C1)]\namedlabel{it:C1}{(C1)} $\mu\bigl(\bigcup_{C_i\in\mathcal C_m^*}C_i\bigr)>1-\eta^{80}$.
\item[(C2)]\namedlabel{it:C2}{(C2)} Each $C_i\in\mathcal C_m^*$ contains a family $\mathcal F_i^{cs,m}$ of pairwise disjoint sets, called \emph{leaves}, whose union $\Lambda_i^{cs}:=\bigcup_{L\in\mathcal F_i^{cs,m}}L$ is open and satisfies $\mu(C_i\setminus \Lambda_i^{cs})\le\eta^2\mu(C_i)$.
\end{itemize}
For each $C_i\in\mathcal C_m^*$, these leaves satisfy:
\begin{itemize}[leftmargin=3em]
\item[(F0)]\namedlabel{it:F0}{(F0)} For every leaf $L\in\mathcal F_i^{cs,m}$ there is $k\in I'_m$ such that $L\subset C_i\cap T^{-m}(C'_k)$, and the $\R^u$-coordinate of $h_{z'_k}^{-1}(T^m y)$ is constant as $y$ varies in $L$.
\item[(F1)]\namedlabel{it:F1}{(F1)} For every leaf $L\in\mathcal F_i^{cs,m}$, the set $h_{z_i}^{-1}(L)$ is the graph of a $\mathcal C^1$ function $\psi_L:Q^{cs}_{r_m}(\widehat p_i^{\,cs})\to Q^u_{\xi_m}(\widehat p_i^{\,u})$ with $\norm{\mathrm D\psi_L}\le1/2$.
\item[(F2)]\namedlabel{it:F2}{(F2)} There is $\widetilde K=\widetilde K(\eta,\tau)\in(0,1]$ with the following property. Let $f_1,f_2:Q^u_{\xi_m}(\widehat p_i^{\,u})\to Q^{cs}_{r_m}(\widehat p_i^{\,cs})$ be $\mathcal C^{1+\alpha_0}$ functions with $\norm{\mathrm Df_j}_{\mathcal C^{\alpha_0}}\le1$ and $\norm{\mathrm Df_j}\le\widetilde K$ for $j\in\{1,2\}$, and let
$$
V_j:=h_{z_i}\Bigl(\bigl\{(v,f_j(v))\ ;\ v\in Q^u_{\xi_m}(\widehat p_i^{\,u})\bigr\}\Bigr)\subset C_i,\quad\text{where }j\in\{1,2\}.
$$
By \ref{it:F1}, every leaf of $C_i$ intersects $V_2$ in at most one point. The holonomy $\pi$ from $V_1$ to $V_2$ along the leaves of $C_i$ (see Definition~\ref{def:holonomy}) satisfies
$$
\frac1{1+\eta}\le\mathrm{Jac}(\pi)(x)\le1+\eta\quad\text{for every }x\in V_1\text{ at which }\pi\text{ is defined}.
$$
\item[(F3)]\namedlabel{it:F3}{(F3)} If $y$ and $y'$ lie on the same leaf and $0\le q\le m$, then $
d(T^qy,T^qy')\le\tau^{-2}e^{2\sqrt\delta q}d(y,y').$
\item[(F4)]\namedlabel{it:F4}{(F4)} The set $\Lambda_i^{cs}$ is a union of connected components of the sets $C_i\cap T^{-m}(C'_k)$, where $k\in I'_m$. If $U\subset C_i\cap T^{-m}(C'_k)$ is one of these components, then the leaves contained in $U$ are the level sets of the map
\begin{align*}
\Psi_U:U&\to\R^u\\
y&\mapsto\text{the }\R^u\text{-coordinate of }h_{z'_k}^{-1}(T^my).
\end{align*}
\end{itemize}
\end{proposition}

The family $\mathcal F_i^{cs,m}$ is the \emph{fake centre-stable foliation} of $C_i$ at time $m$, and its elements are the \emph{fake centre-stable leaves} of $C_i$.

\begin{remark}
\label{rem:fake-maldonado}
We compare Proposition~\ref{prop:M-fake} with \cite[Proposition~4.1]{Maldonado2025}.
\begin{itemize}[leftmargin=*]
\item Properties \ref{it:F1}, \ref{it:F2} and \ref{it:F3} are listed there with the same names. The submanifolds $V_1$ and $V_2$ in \ref{it:F2} are called \emph{mostly horizontal}.
\item Properties \ref{it:F0} and \ref{it:F4} come from the definition of the fake centre-stable leaves in the statement of \cite[Proposition~4.1]{Maldonado2025}. In our notation, the leaf which contains a point $y\in U$ is defined there as
$$
L(y)=\bigl\{y'\in U\ ;\ \Psi_U(y')=\Psi_U(y)\bigr\},
$$
where $U$ and $\Psi_U$ are as in \ref{it:F4}.
\item The condition $e^{-\lambda m/2}\ll\ell_m$ in \eqref{eq:M41} does not appear in \cite[(4.1)]{Maldonado2025}. Since $\sqrt\delta\le\lambda/2$ for $\eta$ small, it gives
$$
e^{-(\lambda-\sqrt\delta)m}\,\xi'_m\le e^{-\lambda m/2}\,\xi'_m\ll\ell_m\ll\xi_m .
$$
This is used implicitly in the proof of \cite[Proposition~4.1]{Maldonado2025}, just before the paragraph ``Components fully cross $C_j$'', to show that the fake centre-stable leaves fully cross $C_i$, as in \ref{it:F1}.
\end{itemize}
\end{remark}

\subsection{Properties of the conditional measures on unstable manifolds}
\label{sec:volumes}

In this subsection we prove that the conditional measures of $\mu$ on the unstable manifolds of good boxes are close to the normalised Riemannian volumes of these manifolds (Lemma~\ref{lem:volume-to-mu}). We first show that these volumes are almost preserved by the holonomies along the leaves of a fake centre-stable foliation (Lemma~\ref{lem:holonomy} and Figure~\ref{fig:holonomy}).

Let $(\xi_N)$, $(\ell_N)$, $(r_N)$, $(\xi'_N)$, $(\ell'_N)$ and $(r'_N)$ be sequences of positive numbers satisfying \eqref{eq:M41}. For $\eta$ small enough and $N$ large, we apply Proposition~\ref{prop:M-fake} at time $N$. We recall the objects that we use (see Figure~\ref{fig:holonomy}):
\begin{itemize}[leftmargin=*]
\item $\mathcal C_N^*$ is the family of the selected boxes $C_i=h_{z_i}(\widehat C_i)$ (see Proposition~\ref{prop:M-fake}). It is finite by \ref{it:P2}.
\item $\Lambda_i^{cs}$ is the union of the fake centre-stable leaves of $C_i$ (see \ref{it:C2}).
\item $\Lambda_i^u$ is the union of the unstable manifolds of $C_i$ (see \ref{it:P7} and Definition~\ref{def:M-goodbox}).
\end{itemize}
We also define the following objects:
\begin{itemize}[leftmargin=*]
\item $\Lambda^{cs}:=\bigcup_{C_i\in\mathcal C_N^*}\Lambda_i^{cs}$ and $\Lambda^u:=\bigcup_{C_i\in\mathcal C_N^*}\Lambda_i^u$.
\item $\mathcal V^u_N$ is the set of all the unstable manifolds of the boxes $C_i\in\mathcal C_N^*$.
\item $D_i^u:=h_{z_i}\bigl(Q^u_{\xi_N}(\widehat p_i^{\,u})\times\{\widehat p_i^{\,cs}\}\bigr)$ is a disc through the centre of $C_i$.
\item $m_V$ is the Riemannian volume of $V$ and $\widehat m_V:=m_V/m_V(V)$ is the normalised volume, where $V\in\mathcal V^u_N$.
\item $m_{D_i^u}$ is the Riemannian volume of $D_i^u$ and $\widehat m_i:=m_{D_i^u}(\,\cdot\cap\Lambda_i^{cs})/m_{D_i^u}(D_i^u\cap\Lambda_i^{cs})$ is the normalised volume of the part of $D_i^u$ covered by the fake centre-stable leaves.
\end{itemize}
All these objects depend on $N$.
By \ref{it:C1}, \ref{it:C2} and \ref{it:P7},
\begin{equation}
\label{eq:UV}
\mu(M\setminus \Lambda^{cs})\le\eta^{80}+\eta^2\quad\text{and}\quad\mu(M\setminus \Lambda^u)\le\eta^{80}+\eta^{1000}.
\end{equation}

\begin{figure}[t]
\centering

\caption{The objects defined at the beginning of Section~\ref{sec:volumes}, and the holonomy $\pi_V$ of Lemma~\ref{lem:holonomy} drawn in the chart $h_{z_i}$.}
\label{fig:holonomy}
\end{figure}

The next lemma compares the normalised volume $\widehat m_V$ of each unstable manifold $V$ of $C_i$ with the normalised volume $\widehat m_i$ on the disc $D_i^u$. To do so, we use the holonomy from $D_i^u$ to $V$ along the fake centre-stable leaves of $C_i$ (see Definition~\ref{def:holonomy}). We use this comparison in Step~\ref{step:volumes} of the proof of Theorem~\ref{thm:maldonado}.

\begin{lemma}
\label{lem:holonomy}
Suppose that $\eta$ is small enough. For every $N$ large enough, the following hold for every box $C_i\in\mathcal C_N^*$ and every unstable manifold $V$ of $C_i$:
\begin{enumerate}[label=\textup{(\roman*)},leftmargin=*]
\item\label{hol:size} $V$ is connected, and its intrinsic diameter (see Definition~\ref{def:unstable}) satisfies
$$
\sup_{y,y'\in V}d^u_x(y,y')\le4\tau^{-1}\xi_N\quad\text{for every }x\in V .
$$
Recall that $d^u_x(y,y')$ is the infimum of the lengths of the $\mathcal C^1$ curves in $V^u(x)$ from $y$ to $y'$.
\item\label{hol:point} Every fake centre-stable leaf of $C_i$ intersects $V$ in exactly one point, and it intersects $D_i^u$ in exactly one point. In particular, the holonomy along the leaves
\begin{align*}
\pi_V:D_i^u\cap \Lambda_i^{cs}&\to V\cap \Lambda_i^{cs}\\
y&\mapsto L(y)\cap V
\end{align*}
is well defined and bijective.
\item\label{hol:jac} There is a function $\widehat J_V:D_i^u\cap \Lambda_i^{cs}\to[(1+\eta)^{-2},(1+\eta)^2]$ such that, for every bounded Borel function $g:V\to\R$,
\begin{equation}
\label{eq:density-holonomy}
\int_{V\cap \Lambda_i^{cs}}g\,\mathrm d\widehat m_V=\widehat m_V(\Lambda_i^{cs})\int_{D_i^u\cap \Lambda_i^{cs}}(g\circ\pi_V)\,\widehat J_V\,\mathrm d\widehat m_i .
\end{equation}
\end{enumerate}
\end{lemma}

\begin{proof}
Let $C_i\in\mathcal C_N^*$ and let $V$ be an unstable manifold of $C_i$. By \ref{it:P7}, there is a point $z\in\mathcal P_\tau$ such that
$$
V=V^u_{\mathrm{loc},\tau}(z)\cap C_i\quad\text{and}\quad \widehat z:=h_{z_i}^{-1}(z)\in\widehat C_i\setminus\partial_{\ell_N}\widehat C_i .
$$
We fix this point $z$. By \ref{it:P6}, there is a $\mathcal C^1$ function $\phi_z:Q^u_{\xi_N}(\widehat p_i^{\,u})\to Q^{cs}_{r_N}(\widehat p_i^{\,cs})$ such that (see Figure~\ref{fig:goodbox})
$$
h_{z_i}^{-1}(V)=\bigl\{(v,\phi_z(v))\ ;\ v\in Q^u_{\xi_N}(\widehat p_i^{\,u})\bigr\}.
$$
Since $z\in V$, there is $v_0\in Q^u_{\xi_N}(\widehat p_i^{\,u})$ such that
$$
\widehat z=\bigl(v_0,\phi_z(v_0)\bigr).
$$

We start by proving \ref{hol:size}. Consider the parametrisation of $V$ given by
$$
\Phi_z:v\in Q^u_{\xi_N}(\widehat p_i^{\,u})\mapsto h_{z_i}\bigl(v,\phi_z(v)\bigr)\in V .
$$
Since $\Phi_z$ is continuous and surjective, $V$ is connected. By \eqref{eq:P6-bound}, $\norm{\mathrm D\phi_z}\le1$ for $N$ large. Since $h_{z_i}$ is $\tau^{-1}$-Lipschitz by Lemma~\ref{lem:M-charts}, $\Phi_z$ is $\sqrt2\,\tau^{-1}$-Lipschitz. Let $v,v'\in Q^u_{\xi_N}(\widehat p_i^{\,u})$. The curve $t\in[0,1]\mapsto\Phi_z(v+t(v'-v))$ is contained in $V$ and joins $\Phi_z(v)$ and $\Phi_z(v')$. Its length is
$$
\int_0^1\Bigl\|\frac{\mathrm d}{\mathrm dt}\Phi_z\bigl(v+t(v'-v)\bigr)\Bigr\|\,\mathrm dt\le\int_0^1\sqrt2\,\tau^{-1}\abs{v'-v}\,\mathrm dt=\sqrt2\,\tau^{-1}\abs{v'-v}\overset{\eqref{eq:cube-ball}}{\le}2\sqrt2\,\tau^{-1}\xi_N\le4\tau^{-1}\xi_N .
$$
This proves \ref{hol:size}.

We now prove \ref{hol:point}. Recall that $\partial_{\ell_N}\widehat C_i$ is the set of the points at distance less than $\ell_N$ from $\partial\widehat C_i$. Since $\widehat z=(v_0,\phi_z(v_0))\notin\partial_{\ell_N}\widehat C_i$ and $\{v_0\}\times\partial Q^{cs}_{r_N}(\widehat p_i^{\,cs})\subset\partial\widehat C_i$, for $N$ large and every $v\in Q^u_{\xi_N}(\widehat p_i^{\,u})$ we have
\begin{align*}
\mathrm{dist}\bigl(\phi_z(v),\partial Q^{cs}_{r_N}(\widehat p_i^{\,cs})\bigr)&\ge\mathrm{dist}\bigl(\phi_z(v_0),\partial Q^{cs}_{r_N}(\widehat p_i^{\,cs})\bigr)-\abs{\phi_z(v)-\phi_z(v_0)}\ge\ell_N-\abs{\phi_z(v)-\phi_z(v_0)}\\
&\overset{\eqref{eq:P6-bound}}{\ge}\ell_N-C_1(\tau)\,\xi_N^{\alpha_1}\abs{v-v_0}\overset{\eqref{eq:cube-ball}}{\ge}\ell_N-2C_1(\tau)\,\xi_N^{1+\alpha_1}\\
&\overset{\eqref{eq:alpha04}}{\ge}\ell_N-2C_1(\tau)\,\xi_N^{1+\alpha_0}=\ell_N\left(1-2C_1(\tau)\,\frac{\xi_N^{1+\alpha_0}}{\ell_N}\right)\ge\frac{\ell_N}2 ,
\end{align*}
where in the last inequality we have used that $\xi_N^{1+\alpha_0}/\ell_N\xrightarrow{N\to\infty}0$ by \eqref{eq:M41}.
Therefore $\phi_z$ extends continuously to the closed cube $\overline{Q^u_{\xi_N}(\widehat p_i^{\,u})}$ with values in $Q^{cs}_{r_N}(\widehat p_i^{\,cs})$.

Let $L$ be a fake centre-stable leaf of $C_i$. By \ref{it:F1}, $h_{z_i}^{-1}(L)$ is the graph of a function $\psi_L:Q^{cs}_{r_N}(\widehat p_i^{\,cs})\to Q^u_{\xi_N}(\widehat p_i^{\,u})$ with $\norm{\mathrm D\psi_L}\le1/2$. The points of $L\cap V$ are the points $\Phi_z(v)$ with $v=\psi_L(\phi_z(v))$. Since $\psi_L\circ\phi_z:\overline{Q^u_{\xi_N}(\widehat p_i^{\,u})}\to Q^u_{\xi_N}(\widehat p_i^{\,u})$ is a contraction, it has exactly one fixed point, so $L\cap V$ has exactly one point. The same argument with the constant function $\widehat p_i^{\,cs}$ in place of $\phi_z$ gives the claim for $D_i^u$.

Finally we prove \ref{hol:jac}. In the chart, $D_i^u$ and $V$ are the graphs of the constant function $\widehat p_i^{\,cs}$ and of $\phi_z$, respectively. For all $v,v'\in Q^u_{\xi_N}(\widehat p_i^{\,u})$, we have the following bounds:
\begin{itemize}[leftmargin=*]
\item $\norm{\mathrm D_v\phi_z}\le C_1(\tau)\,\xi_N^{\alpha_1}$ (see \eqref{eq:P6-bound}).
\item $\norm{\mathrm D_v\phi_z-\mathrm D_{v'}\phi_z}\le C(\tau)\abs{v-v'}^{\alpha_1}\le C(\tau)\,(2\xi_N)^{\alpha_1-\alpha_0}\abs{v-v'}^{\alpha_0}$ (see \eqref{eq:cube-ball}, \eqref{eq:psi-norm} and \eqref{eq:phi-psi}).
\end{itemize}
Since $\alpha_0<\alpha_1$, we obtain $\norm{\mathrm D\phi_z}\le\widetilde K$ and $\norm{\mathrm D\phi_z}_{\mathcal C^{\alpha_0}}\le1$ for $N$ large. Hence, by \ref{it:F2},
\begin{equation}
\label{eq:Jac-pi}
\frac1{1+\eta}\le\mathrm{Jac}(\pi_V)(y)\le1+\eta\quad\text{for every }y\in D_i^u\cap\Lambda_i^{cs} .
\end{equation}
The set $D_i^u\cap\Lambda_i^{cs}$ is open in $D_i^u$ by \ref{it:C2} and nonempty by \ref{hol:point}, so $\widehat m_i$ is well defined.

We start by checking \eqref{eq:density-holonomy}. By \ref{hol:point}, we can make the change of variables $y'=\pi_V(y)$. For every bounded Borel function $g:V\to\R$,
\begin{align*}
\int_{V\cap \Lambda_i^{cs}}g\,\mathrm d\widehat m_V&=\frac1{m_V(V)}\int_{V\cap \Lambda_i^{cs}}g\,\mathrm dm_V=\frac1{m_V(V)}\int_{D_i^u\cap \Lambda_i^{cs}}g(\pi_V(y))\,\mathrm{Jac}(\pi_V)(y)\,m_{D_i^u}(\mathrm dy)\\
&=\frac{m_V(V\cap\Lambda_i^{cs})}{m_V(V)}\int_{D_i^u\cap \Lambda_i^{cs}}g(\pi_V(y))\,\frac{m_{D_i^u}(D_i^u\cap\Lambda_i^{cs})}{m_V(V\cap\Lambda_i^{cs})}\,\mathrm{Jac}(\pi_V)(y)\,\frac{m_{D_i^u}(\mathrm dy)}{m_{D_i^u}(D_i^u\cap\Lambda_i^{cs})}\\
&=\widehat m_V(\Lambda_i^{cs})\int_{D_i^u\cap \Lambda_i^{cs}}g(\pi_V(y))\,\frac{m_{D_i^u}(D_i^u\cap\Lambda_i^{cs})}{m_V(V\cap\Lambda_i^{cs})}\,\mathrm{Jac}(\pi_V)(y)\,\widehat m_i(\mathrm dy).
\end{align*}
Hence, comparing with \eqref{eq:density-holonomy}, we obtain
$$
\widehat J_V(y)=\frac{m_{D_i^u}(D_i^u\cap\Lambda_i^{cs})}{m_V(V\cap\Lambda_i^{cs})}\,\mathrm{Jac}(\pi_V)(y)\quad\text{for every }y\in D_i^u\cap\Lambda_i^{cs}.
$$

We now bound $\widehat J_V$ from above and from below. By the same change of variables with $g=1$, we have $m_V(V\cap\Lambda_i^{cs})=\int_{D_i^u\cap\Lambda_i^{cs}}\mathrm{Jac}(\pi_V)\,\mathrm dm_{D_i^u}$. Hence, for every $y\in D_i^u\cap\Lambda_i^{cs}$,
\begin{align*}
\widehat J_V(y)&=\frac{m_{D_i^u}(D_i^u\cap\Lambda_i^{cs})}{\int_{D_i^u\cap\Lambda_i^{cs}}\mathrm{Jac}(\pi_V)\,\mathrm dm_{D_i^u}}\,\mathrm{Jac}(\pi_V)(y)\overset{\makebox[0pt]{\scriptsize\eqref{eq:Jac-pi}}}{\le}\frac{m_{D_i^u}(D_i^u\cap\Lambda_i^{cs})}{\int_{D_i^u\cap\Lambda_i^{cs}}(1+\eta)^{-1}\,\mathrm dm_{D_i^u}}\,(1+\eta)=(1+\eta)^2,\\
\widehat J_V(y)&=\frac{m_{D_i^u}(D_i^u\cap\Lambda_i^{cs})}{\int_{D_i^u\cap\Lambda_i^{cs}}\mathrm{Jac}(\pi_V)\,\mathrm dm_{D_i^u}}\,\mathrm{Jac}(\pi_V)(y)\overset{\makebox[0pt]{\scriptsize\eqref{eq:Jac-pi}}}{\ge}\frac{m_{D_i^u}(D_i^u\cap\Lambda_i^{cs})}{\int_{D_i^u\cap\Lambda_i^{cs}}(1+\eta)\,\mathrm dm_{D_i^u}}\,\frac1{1+\eta}=\frac1{(1+\eta)^2}.\qedhere
\end{align*}
\end{proof}

The set $\mathcal V^u_N$ is a measurable partition of $\Lambda^u$ subordinate to the unstable manifolds (see \cite[Lemma~3.1, (P8)]{Maldonado2025}). Let $\mu_V$, $V\in\mathcal V^u_N$, be the conditional measures and let $\zeta_N$ be the quotient measure on $\mathcal V^u_N$, so that
\begin{equation}
\label{eq:disint-boxes}
\mu(E\cap \Lambda^u)=\int_{\mathcal V^u_N}\mu_V(E)\,\zeta_N(\mathrm dV)\quad\text{for every Borel set }E\subset M .
\end{equation}
For two Borel probability measures $\nu_1$ and $\nu_2$ on $M$, let
$$
\norm{\nu_1-\nu_2}_{\mathrm{TV}}:=\sup\Bigl\{\Bigl|\int_Mg\,\mathrm d\nu_1-\int_Mg\,\mathrm d\nu_2\Bigr|\ ;\ g:M\to[-1,1]\text{ is Borel measurable}\Bigr\}.
$$
In the next lemma we use that the conditional measures of $\mu$ on the unstable manifolds are absolutely continuous.

\begin{lemma}
\label{lem:volume-to-mu}
Suppose that $\eta$ is small enough. The conditional measures $\mu_V$ and the normalised volumes $\widehat m_V$, $V\in\mathcal V^u_N$, satisfy
$$
\int_{\mathcal V^u_N}\norm{\mu_V-\widehat m_V}_{\mathrm{TV}}\,\zeta_N(\mathrm dV)\xrightarrow{N\to\infty}0 ,
$$
where we recall that $\zeta_N$ is the quotient measure of $\mu$ on $\mathcal V^u_N$ (see \eqref{eq:disint-boxes}).
\end{lemma}

\begin{proof}
Let $\mathcal Z$ be a measurable partition of a set of full $\mu$-measure which is subordinate to the unstable manifolds (see Definition~\ref{def:subordinate}). The partition $\mathcal Z$ is fixed and does not depend on $N$. For $Z\in\mathcal Z$, we use the following notation:
\begin{itemize}[leftmargin=*]
\item $\mu_Z$ is the conditional measure of $\mu$ on $Z$, and $\zeta_{\mathcal Z}$ is the quotient measure on $\mathcal Z$, so that $\mu=\int_{\mathcal Z}\mu_Z\,\zeta_{\mathcal Z}(\mathrm dZ)$.
\item $V^u_Z$ is the global unstable manifold which contains $Z$, and $m^u_Z$ is its Riemannian volume.
\item $\rho_Z\in L^1(m^u_Z)$ is the density of $\mu_Z$, that is, $\mathrm d\mu_Z=\rho_Z\,\mathrm dm^u_Z$. It exists for $\zeta_{\mathcal Z}$-almost every $Z\in\mathcal Z$ since $\mu$ is an SRB measure (see Definition~\ref{def:srb}), and it vanishes outside $Z$.
\item $\mathcal V^u_N(Z):=\{V\in\mathcal V^u_N\ ;\ V\subset V^u_Z\}$ is the set of the unstable manifolds $V\in\mathcal V^u_N$ which are contained in $V^u_Z$.
\end{itemize}

By \ref{it:P6}, the elements of $\mathcal V^u_N(Z)$ are connected components of the open subsets $V^u_Z\cap C_i$ of $V^u_Z$, where $C_i\in\mathcal C_N^*$. Hence $\mathcal V^u_N(Z)$ is countable and its elements are pairwise disjoint. Since two global unstable manifolds are equal or disjoint, every $V\in\mathcal V^u_N$ which intersects $V^u_Z$ is contained in $V^u_Z$. Recall that $\Lambda^u$ is the union of the elements of $\mathcal V^u_N$. Therefore
\begin{equation}
\label{eq:boxes-in-WV}
\Lambda^u\cap V^u_Z=\bigcup_{V\in\mathcal V^u_N(Z)}V .
\end{equation}
Define
$$
F_N(Z):=\sum_{V\in\mathcal V^u_N(Z)}\int_V\Bigl|\rho_Z-\int_V\rho_Z\,\mathrm d\widehat m_V\Bigr|\,\mathrm dm^u_Z .
$$

Since $\mu$ is an SRB measure, $\mu_V$ is absolutely continuous with respect to $\widehat m_V$ for $\zeta_N$-almost every $V\in\mathcal V^u_N$. Let $g_N:\Lambda^u\to\{-1,1\}$ be the measurable function given by
$$
g_N(y):=\begin{cases}
1,&\text{if }\dfrac{\mathrm d\mu_V}{\mathrm d\widehat m_V}(y)\ge1,\\[1.5ex]
-1,&\text{otherwise,}
\end{cases}
\quad\text{for }y\in V\in\mathcal V^u_N .
$$
Then, for $\zeta_N$-almost every $V\in\mathcal V^u_N$,
\begin{align}
&\norm{\mu_V-\widehat m_V}_{\mathrm{TV}}=\sup_{g:M\to[-1,1]}\left|\int_Vg\left(\frac{\mathrm d\mu_V}{\mathrm d\widehat m_V}-1\right)\mathrm d\widehat m_V\right|\le\int_V\left|\frac{\mathrm d\mu_V}{\mathrm d\widehat m_V}-1\right|\mathrm d\widehat m_V\notag\\
&\quad=\int_Vg_N\left(\frac{\mathrm d\mu_V}{\mathrm d\widehat m_V}-1\right)\mathrm d\widehat m_V=\int_Vg_N\,\mathrm d\mu_V-\int_Vg_N\,\mathrm d\widehat m_V\le\norm{\mu_V-\widehat m_V}_{\mathrm{TV}} ,\label{eq:TV-attained}
\end{align}
where the supremum is over the Borel functions $g$. Hence both inequalities in \eqref{eq:TV-attained} are equalities.

Let $\overline g_N:\Lambda^u\to[-1,1]$ be the function given by
$$
\overline g_N(y):=\int_Vg_N\,\mathrm d\widehat m_V\quad\text{for }y\in V\in\mathcal V^u_N .
$$
Let $Z\in\mathcal Z$ and $V\in\mathcal V^u_N(Z)$. Since $\overline g_N$ is constant on $V$,
\begin{equation}
\label{eq:av-density}
\int_V\overline g_N\,\rho_Z\,\mathrm dm^u_Z=\Bigl(\int_Vg_N\,\mathrm d\widehat m_V\Bigr)\int_V\rho_Z\,\mathrm dm^u_Z=\int_Vg_N\Bigl(\int_V\rho_Z\,\mathrm d\widehat m_V\Bigr)\,\mathrm dm^u_Z .
\end{equation}
Therefore
\begin{align*}
\int_{\mathcal V^u_N}\norm{\mu_V-\widehat m_V}_{\mathrm{TV}}\,\zeta_N(\mathrm dV)&\overset{\eqref{eq:TV-attained}}{=}\int_{\mathcal V^u_N}\int_V(g_N-\overline g_N)\,\mathrm d\mu_V\,\zeta_N(\mathrm dV)\overset{\eqref{eq:disint-boxes}}{=}\int_{\Lambda^u}(g_N-\overline g_N)\,\mathrm d\mu\\
&\overset{\eqref{eq:boxes-in-WV}}{=}\int_{\mathcal Z}\sum_{V\in\mathcal V^u_N(Z)}\int_V(g_N-\overline g_N)\,\rho_Z\,\mathrm dm^u_Z\,\zeta_{\mathcal Z}(\mathrm dZ)\\
&\overset{\eqref{eq:av-density}}{=}\int_{\mathcal Z}\sum_{V\in\mathcal V^u_N(Z)}\int_Vg_N\Bigl(\rho_Z-\int_V\rho_Z\,\mathrm d\widehat m_V\Bigr)\,\mathrm dm^u_Z\,\zeta_{\mathcal Z}(\mathrm dZ)\\
&\le\int_{\mathcal Z}F_N(Z)\,\zeta_{\mathcal Z}(\mathrm dZ).
\end{align*}
Since $F_N(Z)\le2\int_{V^u_Z}\rho_Z\,\mathrm dm^u_Z=2$, by dominated convergence it remains to prove that
$$
F_N(Z)\xrightarrow{N\to\infty}0\quad\text{for }\zeta_{\mathcal Z}\text{-almost every }Z\in\mathcal Z .
$$

Let $\varepsilon>0$ and let $\rho_\varepsilon:V^u_Z\to\R$ be a continuous function with compact support such that
$$
\int_{V^u_Z}\abs{\rho_Z-\rho_\varepsilon}\,\mathrm dm^u_Z\le\varepsilon .
$$
Let $d^u$ be the intrinsic distance of $V^u_Z$ (see Definition~\ref{def:unstable}). Since $V^u_Z$ is locally compact and $\mathrm{supp}(\rho_\varepsilon)$ is compact, we can fix $r_\varepsilon>0$ so small that the set
$$
K_\varepsilon:=\bigl\{y\in V^u_Z\ ;\ d^u(y,\mathrm{supp}(\rho_\varepsilon))\le r_\varepsilon\bigr\}
$$
is compact. Then, for $N$ large,
\begin{align*}
F_N(Z)&=\sum_{V\in\mathcal V^u_N(Z)}\int_V\Bigl|\rho_Z-\int_V\rho_Z\,\mathrm d\widehat m_V\Bigr|\,\mathrm dm^u_Z\\
&\le\sum_{V\in\mathcal V^u_N(Z)}\int_V\biggl(\Bigl|\rho_\varepsilon-\int_V\rho_\varepsilon\,\mathrm d\widehat m_V\Bigr|+\abs{\rho_Z-\rho_\varepsilon}+\int_V\abs{\rho_Z-\rho_\varepsilon}\,\mathrm d\widehat m_V\biggr)\,\mathrm dm^u_Z\\
&\le\sum_{V\in\mathcal V^u_N(Z)}\int_V\Bigl|\rho_\varepsilon-\int_V\rho_\varepsilon\,\mathrm d\widehat m_V\Bigr|\,\mathrm dm^u_Z+2\varepsilon\\
&\overset{\ref{osc:a}}{\le}m^u_Z(K_\varepsilon)\,\sup\bigl\{\abs{\rho_\varepsilon(y)-\rho_\varepsilon(y')}\ ;\ d^u(y,y')\le4\tau^{-1}\xi_N\bigr\}+2\varepsilon\xrightarrow[\ref{osc:b}]{N\to\infty}2\varepsilon .
\end{align*}
Since $\varepsilon>0$ is arbitrary, this proves the lemma. We now justify \ref{osc:a} and \ref{osc:b}.
\begin{enumerate}[label=\textup{(\alph*)},leftmargin=*]
\item\label{osc:a} By Lemma~\ref{lem:holonomy}\,\ref{hol:size}, for $N$ large and every $V\in\mathcal V^u_N(Z)$
$$
\sup_{y,y'\in V}d^u(y,y')\le4\tau^{-1}\xi_N\le r_\varepsilon .
$$
If $V$ intersects $\mathrm{supp}(\rho_\varepsilon)$, then $V\subset K_\varepsilon$ and, for every $x\in V$,
$$
\Bigl|\rho_\varepsilon(x)-\int_V\rho_\varepsilon\,\mathrm d\widehat m_V\Bigr|\le\sup\bigl\{\abs{\rho_\varepsilon(y)-\rho_\varepsilon(y')}\ ;\ d^u(y,y')\le4\tau^{-1}\xi_N\bigr\}.
$$
If $V$ does not intersect $\mathrm{supp}(\rho_\varepsilon)$, then $\rho_\varepsilon=0$ on $V$ and the integral over $V$ vanishes. Since the sets $V\in\mathcal V^u_N(Z)$ are pairwise disjoint, this gives \ref{osc:a}.
\item\label{osc:b} The function $\rho_\varepsilon$ is uniformly continuous, since it is continuous with compact support, and $\xi_N\to0$.\qedhere
\end{enumerate}
\end{proof}

\subsection{Proof of Theorem~\ref{thm:maldonado}}
\label{sec:maldonado-proof}

In this subsection we prove Theorem~\ref{thm:maldonado}, using Proposition~\ref{prop:M-fake} and Lemmas~\ref{lem:holonomy} and~\ref{lem:volume-to-mu}.

\begin{proof}[Proof of Theorem~\ref{thm:maldonado}]
\allowdisplaybreaks
Let $a$ be as in Theorem~\ref{thm:maldonado} and let $\varepsilon>0$ be small. Throughout the proof, we apply Proposition~\ref{prop:M-fake} and the results of Section~\ref{sec:volumes} with
$$
\eta=\varepsilon^3\quad\text{and}\quad\delta=\eta^{100^{100}}=\varepsilon^{3\cdot100^{100}}.
$$
For $n\ge1$ let $N:=n+\lfloor\varepsilon n\rfloor$. Since $n\mapsto N$ is injective, for these values of $N$ we can define
\begin{align*}
\xi_N&:=e^{-a\lfloor\varepsilon n\rfloor},&r_N&:=\frac{\xi_N}{N}=\frac{e^{-a\lfloor\varepsilon n\rfloor}}{N},&\ell_N&:=\frac{\xi_N}{N^2}=\frac{e^{-a\lfloor\varepsilon n\rfloor}}{N^2},\\*[4pt]
\xi'_N&:=e^{-\sqrt\delta N},&r'_N&:=\frac{\xi'_N}{N}=\frac{e^{-\sqrt\delta N}}{N},&\ell'_N&:=\frac{\xi'_N}{N^2}=\frac{e^{-\sqrt\delta N}}{N^2}.
\end{align*}
These sequences satisfy the first two lines of \eqref{eq:M41} for $\varepsilon$ small, since
$$
\frac{\lfloor\varepsilon n\rfloor}{N}=\frac{\lfloor\varepsilon n\rfloor}{n+\lfloor\varepsilon n\rfloor}\xrightarrow{n\to\infty}\frac{\varepsilon}{1+\varepsilon}\quad\text{and}\quad\sqrt\delta=\varepsilon^{\frac32\cdot100^{100}}.
$$
They also satisfy the last line of \eqref{eq:M41}, since $\lfloor\varepsilon n\rfloor\le N$ and $a<\lambda/4$ give
$$
\frac{e^{-\lambda N/2}}{\ell_N}=N^2e^{a\lfloor\varepsilon n\rfloor-\lambda N/2}\le N^2e^{-\lambda N/4}\xrightarrow{n\to\infty}0 .
$$

We use the notation of Section~\ref{sec:volumes} for these sequences, together with the following:
\begin{itemize}[leftmargin=*]
\item For $C_i\in\mathcal C_N^*$, $\mu_{C_i}$ is the normalised restriction of $\mu$ to $C_i$, that is,
\begin{equation}
\label{eq:mu-Ci}
\mu_{C_i}(E):=\frac{\mu(E\cap C_i)}{\mu(C_i)}\quad\text{for every Borel set }E\subset M.
\end{equation}
\item For $C_i\in\mathcal C_N^*$, $\mathcal F_i^{cs,N}$ is the fake centre-stable foliation of $C_i$ at time $N$ (see Proposition~\ref{prop:M-fake}). Its elements are the fake centre-stable leaves of $C_i$. In this proof a \emph{leaf} is always one of them, and never an unstable manifold.
\item $\mu_V$, $V\in\mathcal V^u_N$, and $\zeta_N$ are the conditional measures and the quotient measure in \eqref{eq:disint-boxes}.
\item For $V\in\mathcal V^u_N$, we define
\begin{equation}
\label{eq:box-of-W}
C_V:=C_i,\quad\text{where }C_i\in\mathcal C_N^*\text{ is the box which contains }V.
\end{equation}
\end{itemize}
We divide the proof into seven steps.

\begin{figure}[t]
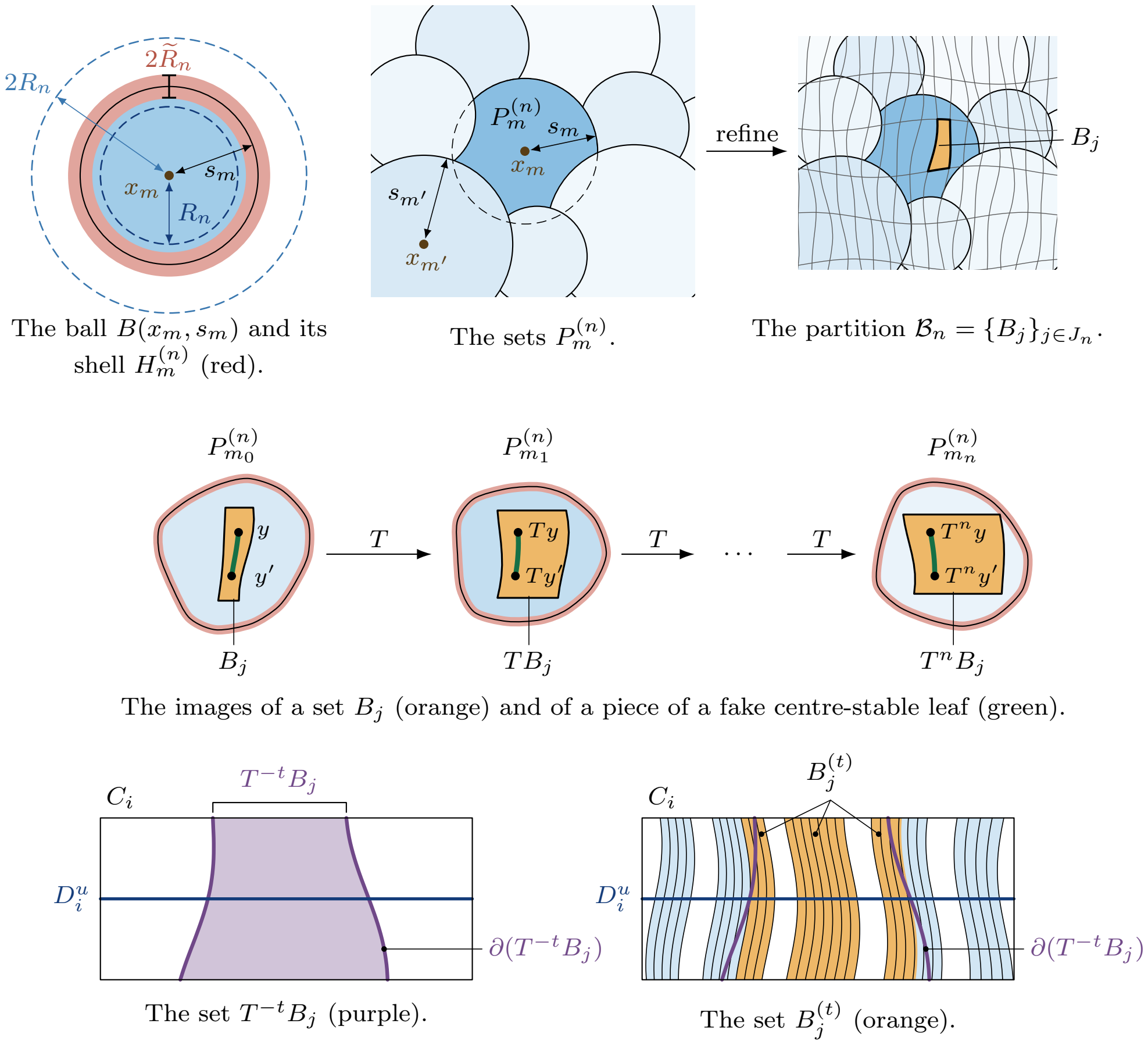

\centering

\caption{Visual representation of the sets in the proof of Theorem~\ref{thm:maldonado}. The sets $H_m^{(n)}$, $P_m^{(n)}$ and $B_j$ are defined in Step~\ref{step:partition} (see~\eqref{eq:Bj}) and the sets $B_j^{(t)}$ are defined in Step~\ref{step:volumes}.}
\label{fig:partition}
\end{figure}

\begin{step}[1]\label{step:partition}
Recall that $b=a/(4\mathrm{dim}(M)+4)<a/2$ (see Theorem~\ref{thm:maldonado}). We construct, for $n$ large (see Figure~\ref{fig:partition}), a finite Borel partition $\mathcal B_n=\{B_j\}_{j\in J_n}$ of $M$ and a Borel set $H^{(n)}\subset M$ with $\mu(H^{(n)})\xrightarrow{n\to\infty}0$ and the following properties:
\begin{enumerate}[label=\textup{(\roman*)},leftmargin=*]
\item\label{it:part-i} $d(T^ky,T^ky')\le4e^{-b\lfloor\varepsilon n\rfloor}$ for all $j\in J_n$, $y,y'\in B_j$ and $0\le k\le n$.
\item\label{it:part-ii} If $y,y'$ lie in the same fake centre-stable leaf of a box of $\mathcal C_N^*$ and $y\notin H^{(n)}$, then $y$ and $y'$ lie in the same set $B_j$, and $T^{\lfloor\varepsilon n\rfloor}y$ and $T^{\lfloor\varepsilon n\rfloor}y'$ lie in the same set $B_j$.
\end{enumerate}
\end{step}

\begin{stepproof}
Let $R_n:=e^{-b\lfloor\varepsilon n\rfloor}$ and $\widetilde R_n:=e^{-a\lfloor\varepsilon n\rfloor/2}$. We start by choosing balls
$$
B(x_1,R_n),\dots,B(x_{K_n},R_n)\quad\text{such that}\quad M=\bigcup_{m=1}^{K_n}B(x_m,R_n).
$$
By a standard volume argument (see \cite[Section~11.1, pp.~403--405]{Petersen2016}), they can be chosen so that
\begin{equation}
\label{eq:number-balls}
K_n\le C_M\,R_n^{-\mathrm{dim}(M)}=C_M\,e^{\mathrm{dim}(M)b\lfloor\varepsilon n\rfloor},\quad\text{where }C_M<\infty\text{ depends only on }M.
\end{equation}

We now choose the radii of the balls. For $1\le m\le K_n$,
\begin{align*}
\inf_{R_n\le s\le2R_n}\mu\bigl\{y\in M\ ;\ \abs{d(y,x_m)-s}\le \widetilde R_n\bigr\}&\le\frac1{R_n}\int_{R_n}^{2R_n}\mu\bigl\{y\in M\ ;\ \abs{d(y,x_m)-s}\le \widetilde R_n\bigr\}\,\mathrm ds\\
&\overset{\text{Fubini}}{\le}\frac{2\widetilde R_n}{R_n} .
\end{align*}
Hence there is $s_m\in[R_n,2R_n]$ such that the set
$$
H_m^{(n)}:=\bigl\{y\in M\ ;\ \abs{d(y,x_m)-s_m}\le \widetilde R_n\bigr\}
$$
satisfies
\begin{equation}
\label{eq:shell-measure}
\mu(H_m^{(n)})\le\frac{3\widetilde R_n}{R_n}=3e^{-\left(\frac a2-b\right)\lfloor\varepsilon n\rfloor}.
\end{equation}
The set $H_m^{(n)}$ contains the points which are close to the boundary of the ball $B(x_m,s_m)$. If $y$ is not in $H_m^{(n)}$ and $y'$ is at distance at most $\widetilde R_n$ from $y$, then either both points are in this ball or both are outside it. Explicitly, for $y\in M\setminus H_m^{(n)}$ and $y'\in M$ with $d(y,y')\le \widetilde R_n$,
\begin{equation}
\label{eq:not-separated}
y\in B(x_m,s_m)\iff y'\in B(x_m,s_m).
\end{equation}

We now define a partition of $M$. For $1\le m\le K_n$ let
$$
P_m^{(n)}:=B(x_m,s_m)\setminus\bigcup_{m'<m}B(x_{m'},s_{m'}).
$$
The sets $P_1^{(n)},\dots,P_{K_n}^{(n)}$ form a partition of $M$ into sets of diameter at most $4R_n$.

The partition $\mathcal B_n$ is defined by refining the partition $\{P_m^{(n)}\}_{m=1}^{K_n}$ by the dynamics. Explicitly, for $j=(m_0,\dots,m_n)\in\{1,\dots,K_n\}^{n+1}$ let
\begin{equation}
\label{eq:Bj}
B_j:=\bigcap_{k=0}^nT^{-k}P_{m_k}^{(n)}=\bigl\{y\in M\ ;\ T^ky\in P_{m_k}^{(n)}\text{ for every }0\le k\le n\bigr\},
\end{equation}
let $J_n:=\bigl\{j\in\{1,\dots,K_n\}^{n+1}\ ;\ B_j\ne\varnothing\bigr\}$ and let $\mathcal B_n:=\{B_j\}_{j\in J_n}$. If $y,y'\in B_j$ and $0\le k\le n$, then $T^ky$ and $T^ky'$ lie in $P_{m_k}^{(n)}$, so
$$
d(T^ky,T^ky')\le\operatorname{diam}(P_{m_k}^{(n)})\le4R_n=4e^{-b\lfloor\varepsilon n\rfloor},
$$
which proves \ref{it:part-i}.

We now define the set $H^{(n)}$. Recall that the sets $H_m^{(n)}$ contain the points which are close to the boundaries of the balls $B(x_m,s_m)$. Let $H^{(n)}$ be the set of the points whose orbit visits one of these sets at some time between $0$ and $N$, that is,
$$
H^{(n)}:=\bigcup_{q=0}^N\bigcup_{m=1}^{K_n}T^{-q}H_m^{(n)}=\bigl\{y\in M\ ;\ T^qy\in H_m^{(n)}\text{ for some }0\le q\le N\text{ and }1\le m\le K_n\bigr\}.
$$
Since $\mu$ is $T$-invariant,
\begin{align*}
\mu(H^{(n)})&\le(N+1)\sum_{m=1}^{K_n}\mu(H_m^{(n)})\overset{\eqref{eq:shell-measure}}{\le}3(N+1)K_n\,e^{-\left(\frac a2-b\right)\lfloor\varepsilon n\rfloor}\\
&\overset{\makebox[0pt]{\scriptsize\eqref{eq:number-balls}}}{\le}\;3C_M(N+1)\,e^{(\mathrm{dim}(M)+1)b\lfloor\varepsilon n\rfloor-\frac a2\lfloor\varepsilon n\rfloor}=3C_M(N+1)\,e^{-\frac a4\lfloor\varepsilon n\rfloor}\xrightarrow{n\to\infty}0 .
\end{align*}

We claim that, for $n$ large, if $y,y'$ lie in the same fake centre-stable leaf of a box of $\mathcal C_N^*$, then
\begin{equation}
\label{eq:leaf-distance}
d(T^qy,T^qy')\le \widetilde R_n\quad\text{for every }0\le q\le N .
\end{equation}
Indeed, let $C_i\in\mathcal C_N^*$ be the box which contains $y$ and $y'$. By Lemma~\ref{lem:M-charts}, $h_{z_i}$ is $\tau^{-1}$-Lipschitz, so
$$
d(y,y')\le\tau^{-1}\abs{h_{z_i}^{-1}(y)-h_{z_i}^{-1}(y')}\overset{\eqref{eq:cube-ball}}{\le}\tau^{-1}(2\xi_N+2r_N)\le4\tau^{-1}\xi_N .
$$
Hence, for $0\le q\le N$,
$$
d(T^qy,T^qy')\overset{\ref{it:F3}}{\le}\tau^{-2}e^{2\sqrt\delta q}d(y,y')\le4\tau^{-3}e^{2\sqrt\delta N}\xi_N=4\tau^{-3}e^{2\sqrt\delta N-a\lfloor\varepsilon n\rfloor}\le \widetilde R_n,
$$
where the last inequality holds for $n$ large since $2\sqrt\delta(1+\varepsilon)<a\varepsilon/2$.

We now prove \ref{it:part-ii}. Let $y,y'$ lie in the same fake centre-stable leaf of a box of $\mathcal C_N^*$ and suppose that $y\notin H^{(n)}$. Let $0\le q\le N$ and $1\le m\le K_n$. By the definition of $H^{(n)}$ we have $T^qy\notin H_m^{(n)}$. Since $d(T^qy,T^qy')\le \widetilde R_n$ by \eqref{eq:leaf-distance}, \eqref{eq:not-separated} gives that $T^qy\in B(x_m,s_m)$ if and only if $T^qy'\in B(x_m,s_m)$. Therefore, for every $0\le q\le N$, the points $T^qy$ and $T^qy'$ lie in the same set among $P_1^{(n)},\dots,P_{K_n}^{(n)}$. Hence, by the definition of $\mathcal B_n$ (see \eqref{eq:Bj}), $y$ and $y'$ lie in the same set $B_j\in\mathcal B_n$. Since $N=n+\lfloor\varepsilon n\rfloor$, the same holds for $T^{\lfloor\varepsilon n\rfloor}y$ and $T^{\lfloor\varepsilon n\rfloor}y'$.
\end{stepproof}

\begin{step}[2]\label{step:volumes}
For $t\in\{0,\lfloor\varepsilon n\rfloor\}$ and $j\in J_n$, let (see Figure~\ref{fig:partition})
$$
B_j^{(t)}:=\bigcup_{C_i\in\mathcal C_N^*}\bigcup\bigl\{L\in\mathcal F_i^{cs,N}\ ;\ L\cap D_i^u\cap T^{-t}B_j\ne\varnothing\bigr\},
$$
where $\mathcal F_i^{cs,N}$ is the family of the fake centre-stable leaves of $C_i$ (see \ref{it:C2}). We prove that, for $n$ large,
\begin{equation}
\label{eq:leaf-sets}
\sum_{j\in J_n}\bigl|\one_{T^{-t}B_j}-\one_{B_j^{(t)}}\bigr|\le2\cdot\one_{H^{(n)}}+\one_{M\setminus\Lambda^{cs}}
\end{equation}
and, for every $C_i\in\mathcal C_N^*$ and every unstable manifold $V$ of $C_i$,
\begin{equation}
\label{eq:volumes-one-box}
\sum_{j\in J_n}\bigl|\widehat m_V(B_j^{(t)})-\widehat m_i(B_j^{(t)})\bigr|\le2\varepsilon^3+\varepsilon^6+\widehat m_V(M\setminus\Lambda^{cs}),
\end{equation}
where $\Lambda^{cs}$, $D_i^u$, $\widehat m_V$ and $\widehat m_i$ are defined in Section~\ref{sec:volumes}.
\end{step}

\begin{stepproof}
By Lemma~\ref{lem:holonomy}\,\ref{hol:point} and \ref{it:F4}, the sets $B_j^{(t)}$, $j\in J_n$, are Borel measurable. Every fake centre-stable leaf of $C_i$ intersects $D_i^u$ in exactly one point. Since the sets $B_j$ form a partition of $M$, this point lies in exactly one of the sets $T^{-t}B_j$, so the leaf is contained in exactly one of the sets $B_j^{(t)}$. Hence the sets $B_j^{(t)}$, $j\in J_n$, are pairwise disjoint and their union is $\Lambda^{cs}$, that is,
\begin{equation}
\label{eq:leaf-sets-disjoint}
\sum_{j\in J_n}\one_{B_j^{(t)}}=\one_{\Lambda^{cs}} .
\end{equation}

We start with \eqref{eq:leaf-sets}. Let $y\in\Lambda_i^{cs}\setminus H^{(n)}$ and let $y':=L(y)\cap D_i^u$. By Step~\ref{step:partition}\,\ref{it:part-ii}, $T^ty$ and $T^ty'$ lie in the same set of the partition $\mathcal B_n$. Therefore, by the definition of $B_j^{(t)}$,
$$
y\in T^{-t}B_j\iff y'\in T^{-t}B_j\iff y\in B_j^{(t)}\quad\text{for every }j\in J_n ,
$$
so the sum in \eqref{eq:leaf-sets} vanishes on $\Lambda^{cs}\setminus H^{(n)}$. By \eqref{eq:leaf-sets-disjoint}, and since the sets $T^{-t}B_j$, $j\in J_n$, form a partition of $M$, this sum is at most $2$ on $\Lambda^{cs}$ and at most $1$ on $M\setminus\Lambda^{cs}$, which proves \eqref{eq:leaf-sets}.

We now prove \eqref{eq:volumes-one-box}. Let $\pi_V$ and $\widehat J_V$ be as in Lemma~\ref{lem:holonomy}. Since $y$ and $\pi_V(y)$ lie in the same fake centre-stable leaf, $\one_{B_j^{(t)}}\circ\pi_V=\one_{B_j^{(t)}}$ on $D_i^u\cap\Lambda_i^{cs}$. Hence, by \eqref{eq:density-holonomy} with $g=\one_{B_j^{(t)}}$,
$$
\widehat m_V(B_j^{(t)})=\widehat m_V(\Lambda_i^{cs})\int_{D_i^u\cap\Lambda_i^{cs}}\one_{B_j^{(t)}}\,\widehat J_V\,\mathrm d\widehat m_i .
$$
By Lemma~\ref{lem:holonomy}\,\ref{hol:jac} with $\eta=\varepsilon^3$ we have $(1+\varepsilon^3)^{-2}\le\widehat J_V\le(1+\varepsilon^3)^2$, and therefore
\begin{equation}
\label{eq:rho-close-one}
\abs{\widehat J_V-1}\le(1+\varepsilon^3)^2-1=2\varepsilon^3+\varepsilon^6\quad\text{on }D_i^u\cap\Lambda_i^{cs}.
\end{equation}
Moreover, $1-\widehat m_V(\Lambda_i^{cs})=\widehat m_V(M\setminus\Lambda^{cs})$, since $V\subset C_i$. Hence
\begin{align*}
\sum_{j\in J_n}\bigl|\widehat m_V(B_j^{(t)})-\widehat m_i(B_j^{(t)})\bigr|&\;=\;\sum_{j\in J_n}\Bigl|\int_{D_i^u\cap\Lambda_i^{cs}}\bigl(\widehat m_V(\Lambda_i^{cs})\,\widehat J_V-1\bigr)\,\one_{B_j^{(t)}}\,\mathrm d\widehat m_i\Bigr|\\
&\;\le\;\int_{D_i^u\cap\Lambda_i^{cs}}\bigl|\widehat m_V(\Lambda_i^{cs})\,\widehat J_V-1\bigr|\sum_{j\in J_n}\one_{B_j^{(t)}}\,\mathrm d\widehat m_i\\
&\;\overset{\makebox[0pt]{\scriptsize\eqref{eq:leaf-sets-disjoint}}}{=}\;\int_{D_i^u\cap\Lambda_i^{cs}}\bigl|\widehat m_V(\Lambda_i^{cs})\,\widehat J_V-1\bigr|\,\mathrm d\widehat m_i\\
&\;=\;\int_{D_i^u\cap\Lambda_i^{cs}}\bigl|\widehat m_V(\Lambda_i^{cs})\,(\widehat J_V-1)+\widehat m_V(\Lambda_i^{cs})-1\bigr|\,\mathrm d\widehat m_i\\
&\;\le\;\widehat m_V(\Lambda_i^{cs})\int_{D_i^u\cap\Lambda_i^{cs}}\abs{\widehat J_V-1}\,\mathrm d\widehat m_i+1-\widehat m_V(\Lambda_i^{cs})\\
&\;\overset{\makebox[0pt]{\scriptsize\eqref{eq:rho-close-one}}}{\le}\;2\varepsilon^3+\varepsilon^6+\widehat m_V(M\setminus\Lambda^{cs}).\qedhere
\end{align*}
\end{stepproof}

\begin{step}[3]\label{step:one-box}
We prove that, for $t\in\{0,\lfloor\varepsilon n\rfloor\}$,
\begin{equation}
\label{eq:one-box}
\limsup_{n\to\infty}\int_{\mathcal V^u_N}\sum_{j\in J_n}\bigl|\mu_V(T^{-t}B_j)-\mu_{C_V}(T^{-t}B_j)\bigr|\,\zeta_N(\mathrm dV)\le5\varepsilon^3 ,
\end{equation}
where $C_V$ is the box of $\mathcal C_N^*$ which contains $V$ (see \eqref{eq:box-of-W}).
\end{step}

\begin{stepproof}
We first compare $\mu_V$ and $\widehat m_i$. Let $V\in\mathcal V^u_N$. Since the sets $B_j^{(t)}$ of Step~\ref{step:volumes} are pairwise disjoint (see \eqref{eq:leaf-sets-disjoint}), by the definition of $\norm\cdot_{\mathrm{TV}}$
\begin{equation}
\label{eq:TV-sum}
\sum_{j\in J_n}\bigl|\mu_V(B_j^{(t)})-\widehat m_V(B_j^{(t)})\bigr|\le\norm{\mu_V-\widehat m_V}_{\mathrm{TV}} .
\end{equation}
Hence, for $n$ large, every $C_i\in\mathcal C_N^*$ and every unstable manifold $V$ of $C_i$,
\begin{align}
&\sum_{j\in J_n}\bigl|\mu_V(T^{-t}B_j)-\widehat m_i(B_j^{(t)})\bigr|\;\le\;\int_V\sum_{j\in J_n}\bigl|\one_{T^{-t}B_j}-\one_{B_j^{(t)}}\bigr|\,\mathrm d\mu_V+\sum_{j\in J_n}\bigl|\mu_V(B_j^{(t)})-\widehat m_i(B_j^{(t)})\bigr|\notag\\
&\quad\overset{\makebox[0pt]{\scriptsize\eqref{eq:leaf-sets}}}{\le}\;2\mu_V(H^{(n)})+\mu_V(M\setminus\Lambda^{cs})+\sum_{j\in J_n}\bigl|\mu_V(B_j^{(t)})-\widehat m_i(B_j^{(t)})\bigr|\notag\\
&\quad\overset{\makebox[0pt]{\scriptsize\eqref{eq:TV-sum}}}{\le}\;2\mu_V(H^{(n)})+\mu_V(M\setminus\Lambda^{cs})+\norm{\mu_V-\widehat m_V}_{\mathrm{TV}}+\sum_{j\in J_n}\bigl|\widehat m_V(B_j^{(t)})-\widehat m_i(B_j^{(t)})\bigr|\notag\\
&\quad\overset{\makebox[0pt]{\scriptsize\eqref{eq:volumes-one-box}}}{\le}\;2\mu_V(H^{(n)})+\mu_V(M\setminus\Lambda^{cs})+\norm{\mu_V-\widehat m_V}_{\mathrm{TV}}+\widehat m_V(M\setminus\Lambda^{cs})+2\varepsilon^3+\varepsilon^6\notag\\
&\quad\le\;2\mu_V(H^{(n)})+2\mu_V(M\setminus\Lambda^{cs})+2\norm{\mu_V-\widehat m_V}_{\mathrm{TV}}+2\varepsilon^3+\varepsilon^6 ,\label{eq:muW-one-box}
\end{align}
where in the last inequality we have used that $\widehat m_V(M\setminus\Lambda^{cs})\le\mu_V(M\setminus\Lambda^{cs})+\norm{\mu_V-\widehat m_V}_{\mathrm{TV}}$.

By Step~\ref{step:partition} and Lemma~\ref{lem:volume-to-mu}, $\mu(H^{(n)})$ and $\int_{\mathcal V^u_N}\norm{\mu_V-\widehat m_V}_{\mathrm{TV}}\,\zeta_N(\mathrm dV)$ converge to $0$ as $n\to\infty$. Hence, integrating \eqref{eq:muW-one-box} with respect to $\zeta_N$, we obtain
\begin{align}
&\limsup_{n\to\infty}\sum_{C_i\in\mathcal C_N^*}\int_{\{V\subset C_i\}}\sum_{j\in J_n}\bigl|\mu_V(T^{-t}B_j)-\widehat m_i(B_j^{(t)})\bigr|\,\zeta_N(\mathrm dV)\notag\\
&\quad\overset{\makebox[0pt]{\scriptsize\eqref{eq:disint-boxes}}}{\le}\;\limsup_{n\to\infty}\,2\mu(M\setminus\Lambda^{cs})+2\varepsilon^3+\varepsilon^6\;\overset{\makebox[0pt]{\scriptsize\eqref{eq:UV}}}{\le}\;2\varepsilon^3+3\varepsilon^6+2\varepsilon^{240}.\label{eq:mu-one-box}
\end{align}

We now compare $\mu_{C_i}$ (see \eqref{eq:mu-Ci}) and $\widehat m_i$. Recall that $t\in\{0,\lfloor\varepsilon n\rfloor\}$. For every $C_i\in\mathcal C_N^*$,
\begin{align}
&\mu(C_i)\sum_{j\in J_n}\bigl|\mu_{C_i}(T^{-t}B_j)-\widehat m_i(B_j^{(t)})\bigr|\;\overset{\makebox[0pt]{\scriptsize\eqref{eq:mu-Ci}}}{=}\;\sum_{j\in J_n}\bigl|\mu(C_i\cap T^{-t}B_j)-\mu(C_i)\,\widehat m_i(B_j^{(t)})\bigr|\notag\\
&\quad=\;\sum_{j\in J_n}\bigl|\mu(\Lambda_i^u\cap T^{-t}B_j)-\mu(\Lambda_i^u)\,\widehat m_i(B_j^{(t)})+\mu\bigl((C_i\setminus\Lambda_i^u)\cap T^{-t}B_j\bigr)-\mu(C_i\setminus\Lambda_i^u)\,\widehat m_i(B_j^{(t)})\bigr|\notag\\
&\quad\le\;\sum_{j\in J_n}\bigl|\mu(\Lambda_i^u\cap T^{-t}B_j)-\mu(\Lambda_i^u)\,\widehat m_i(B_j^{(t)})\bigr|+2\mu(C_i\setminus \Lambda_i^u)\notag\\
&\quad\overset{\makebox[0pt]{\scriptsize\eqref{eq:disint-boxes}}}{\le}\;\int_{\{V\subset C_i\}}\sum_{j\in J_n}\bigl|\mu_V(T^{-t}B_j)-\widehat m_i(B_j^{(t)})\bigr|\,\zeta_N(\mathrm dV)+2\mu(C_i\setminus \Lambda_i^u)\notag\\
&\quad\overset{\makebox[0pt]{\scriptsize\ref{it:P7}}}{\le}\;\int_{\{V\subset C_i\}}\sum_{j\in J_n}\bigl|\mu_V(T^{-t}B_j)-\widehat m_i(B_j^{(t)})\bigr|\,\zeta_N(\mathrm dV)+2\varepsilon^{3000}\mu(C_i).\label{eq:box-average}
\end{align}

Finally we prove \eqref{eq:one-box}. Since $\zeta_N\{V\subset C_i\}\le\mu(C_i)$ for every $C_i\in\mathcal C_N^*$,
\begin{align*}
&\int_{\mathcal V^u_N}\sum_{j\in J_n}\bigl|\mu_V(T^{-t}B_j)-\mu_{C_V}(T^{-t}B_j)\bigr|\,\zeta_N(\mathrm dV)\\
&=\;\sum_{C_i\in\mathcal C_N^*}\int_{\{V\subset C_i\}}\sum_{j\in J_n}\bigl|\mu_V(T^{-t}B_j)-\mu_{C_i}(T^{-t}B_j)\bigr|\,\zeta_N(\mathrm dV)\\
&\le\,\sum_{C_i\in\mathcal C_N^*}\bigl(\int_{\{V\subset C_i\}}\sum_{j\in J_n}\bigl|\mu_V(T^{-t}B_j)-\widehat m_i(B_j^{(t)})\bigr|\,\zeta_N(\mathrm dV)+\mu(C_i)\sum_{j\in J_n}\bigl|\mu_{C_i}(T^{-t}B_j)-\widehat m_i(B_j^{(t)})\bigr|\bigr)\\
&\overset{\makebox[0pt]{\scriptsize\eqref{eq:box-average}}}{\le}\;2\sum_{C_i\in\mathcal C_N^*}\int_{\{V\subset C_i\}}\sum_{j\in J_n}\bigl|\mu_V(T^{-t}B_j)-\widehat m_i(B_j^{(t)})\bigr|\,\zeta_N(\mathrm dV)+2\varepsilon^{3000}.
\end{align*}
By \eqref{eq:mu-one-box}, the upper limit of the right-hand side is at most $2(2\varepsilon^3+3\varepsilon^6+2\varepsilon^{240})+2\varepsilon^{3000}\le5\varepsilon^3$.
\end{stepproof}

\begin{step}[4]\label{step:mixing}
We prove that
\begin{equation}
\label{eq:mixing-boxes}
\limsup_{n\to\infty}\sum_{C_i,C_k\in\mathcal C_N^*}\bigl|\mu(T^{\lfloor\varepsilon n\rfloor}C_i\cap C_k)-\mu(C_i)\mu(C_k)\bigr|\le4\varepsilon^{3000}.
\end{equation}
\end{step}

\begin{stepproof}
For $C_i\in\mathcal C_N^*$ let $\chi_i:M\to[0,1]$ be the function which vanishes outside $C_i$ and is given by
$$
\chi_i(y):=\min\Bigl\{1,\frac{\operatorname{dist}\bigl(h_{z_i}^{-1}(y),\partial\widehat C_i\bigr)}{\ell_N}\Bigr\}\quad\text{for }y\in C_i .
$$
By Lemma~\ref{lem:M-charts}, $\chi_i$ is $\tau^{-1}\ell_N^{-1}$-Lipschitz. Since $\chi_i=1$ on $C_i\setminus h_{z_i}(\partial_{\ell_N}\widehat C_i)$,
\begin{equation}
\label{eq:cutoff}
\sum_{C_i\in\mathcal C_N^*}\int_M(\one_{C_i}-\chi_i)\,\mathrm d\mu\le\sum_{C_i\in\mathcal C_N^*}\mu\bigl(h_{z_i}(\partial_{\ell_N}\widehat C_i)\bigr)\overset{\ref{it:P4}}{\le}\varepsilon^{3000}\sum_{C_i\in\mathcal C_N^*}\mu(C_i)\le\varepsilon^{3000}.
\end{equation}

By the exponential mixing assumption in Theorem~\ref{thm:maldonado}, for all $C_i,C_k\in\mathcal C_N^*$,
\begin{align}
\bigl|\mu(\chi_i\cdot\chi_k\circ T^{\lfloor\varepsilon n\rfloor})-\mu(\chi_i)\mu(\chi_k)\bigr|&\le C_{\mathrm{Lip}}\,e^{-c\lfloor\varepsilon n\rfloor}\,\norm{\chi_i}_{\mathrm{Lip}}\norm{\chi_k}_{\mathrm{Lip}}\notag\\
&\le C_{\mathrm{Lip}}\,e^{-c\lfloor\varepsilon n\rfloor}\bigl(1+\tau^{-1}\ell_N^{-1}\bigr)^2\notag\\
&\le C_{\mathrm{Lip}}\bigl(1+\tau^{-1}\bigr)^2\,e^{-c\lfloor\varepsilon n\rfloor}\,\ell_N^{-2}.\label{eq:mixing-cutoff}
\end{align}
Moreover, since the boxes are pairwise disjoint, $\mathcal C_N^*$ has at most $c_\kappa^{-1}\xi_N^{-2\mathrm{dim}(M)}$ elements by \ref{it:P2}. Here $\kappa=\eta^{1000}=\varepsilon^{3000}$ is the parameter of the good boxes given by Proposition~\ref{prop:M-fake}. Hence
\begin{align*}
&\sum_{C_i,C_k\in\mathcal C_N^*}\bigl|\mu(T^{\lfloor\varepsilon n\rfloor}C_i\cap C_k)-\mu(C_i)\mu(C_k)\bigr|\;\overset{\makebox[0pt]{\scriptsize\eqref{eq:cutoff}}}{\le}\;\sum_{C_i,C_k\in\mathcal C_N^*}\bigl|\mu(\chi_i\cdot\chi_k\circ T^{\lfloor\varepsilon n\rfloor})-\mu(\chi_i)\mu(\chi_k)\bigr|+4\varepsilon^{3000}\\
&\qquad\overset{\makebox[0pt]{\scriptsize\eqref{eq:mixing-cutoff}}}{\le}\;\;C_{\mathrm{Lip}}\bigl(1+\tau^{-1}\bigr)^2\,(\#\mathcal C_N^*)^2\,e^{-c\lfloor\varepsilon n\rfloor}\,\ell_N^{-2}+4\varepsilon^{3000}\\
&\qquad\overset{\makebox[0pt]{\scriptsize\ref{it:P2}}}{\le}\;\;C_{\mathrm{Lip}}\bigl(1+\tau^{-1}\bigr)^2\,c_\kappa^{-2}\,\xi_N^{-4\mathrm{dim}(M)}\,e^{-c\lfloor\varepsilon n\rfloor}\,\ell_N^{-2}+4\varepsilon^{3000}\\
&\qquad=\;\;C_{\mathrm{Lip}}\bigl(1+\tau^{-1}\bigr)^2\,c_\kappa^{-2}\,N^4e^{-(c-(4\mathrm{dim}(M)+2)a)\lfloor\varepsilon n\rfloor}+4\varepsilon^{3000}\xrightarrow{n\to\infty}4\varepsilon^{3000},
\end{align*}
where we recall that $N=n+\lfloor\varepsilon n\rfloor$, and the limit holds since $a<c/(4\mathrm{dim}(M)+2)$.
\end{stepproof}

\begin{step}[5]\label{step:W-in-box}
We prove that most of the unstable manifolds $V\in\mathcal V^u_N$ are contained in one of the sets $T^{\lfloor\varepsilon n\rfloor}C_i$. Explicitly, for $n$ large,
\begin{equation}
\label{eq:W-in-box}
\zeta_N\bigl\{V\in\mathcal V^u_N\,;\,\mu_V(T^{\lfloor\varepsilon n\rfloor}C_i)<1\;\forall C_i\in\mathcal C_N^*\bigr\}\le\varepsilon^{240}+\varepsilon^{3000}.
\end{equation}
\end{step}

\begin{stepproof}
We start by observing that
\begin{equation}
\label{eq:bad-W-first}
\zeta_N\bigl\{V\in\mathcal V^u_N\,;\,\mu_V(T^{\lfloor\varepsilon n\rfloor}C_i)<1\;\forall C_i\in\mathcal C_N^*\bigr\}\le\zeta_N\bigl\{V\in\mathcal V^u_N\,;\,T^{-\lfloor\varepsilon n\rfloor}V\not\subset C_i\;\forall C_i\in\mathcal C_N^*\bigr\} .
\end{equation}

We now prove that, for $n$ large,
\begin{equation}
\label{eq:bad-W-inclusion}
\bigl\{V\in\mathcal V^u_N\,;\,T^{-\lfloor\varepsilon n\rfloor}V\not\subset C_i\;\forall C_i\in\mathcal C_N^*\bigr\}\subset\bigl\{V\in\mathcal V^u_N\,;\,T^{-\lfloor\varepsilon n\rfloor}V\subset E\bigr\} ,
\end{equation}
where
$$
E:=M\setminus\bigcup_{C_i\in\mathcal C_N^*}h_{z_i}(\widehat C_i\setminus\partial_{\ell_N}\widehat C_i) .
$$
We argue by contraposition. Let $V\in\mathcal V^u_N$ with $T^{-\lfloor\varepsilon n\rfloor}V\not\subset E$. We show that $T^{-\lfloor\varepsilon n\rfloor}V\subset C_i$ for some $C_i\in\mathcal C_N^*$. Since $T^{-\lfloor\varepsilon n\rfloor}V\not\subset E$, there are $C_i\in\mathcal C_N^*$ and $y\in T^{-\lfloor\varepsilon n\rfloor}V\cap h_{z_i}(\widehat C_i\setminus\partial_{\ell_N}\widehat C_i)$. By \ref{it:P7}, there is $z\in V\cap\mathcal P_\tau$ such that $V\subset V^u_{\mathrm{loc},\tau}(z)$. Hence, for $n$ large,
\begin{align*}
\operatorname{diam}(T^{-\lfloor\varepsilon n\rfloor}V)&\;\le\;2\sup_{x\in V}d\bigl(T^{-\lfloor\varepsilon n\rfloor}x,T^{-\lfloor\varepsilon n\rfloor}z\bigr)\;\overset{\makebox[0pt]{\scriptsize\eqref{eq:unstable-contraction}}}{\le}\;2\tau^{-1}e^{-(\lambda-\sqrt\delta)\lfloor\varepsilon n\rfloor}\sup_{x\in V}d(x,z)\\
&\;\le\;2\tau^{-1}\operatorname{diam}(M)\,e^{-\frac\lambda2\lfloor\varepsilon n\rfloor}<\tau\,\frac{e^{-a\lfloor\varepsilon n\rfloor}}{N^2}=\tau\ell_N,
\end{align*}
where we used that $\sqrt\delta\le\lambda/2$ for $\varepsilon$ small and that $a<\lambda/4$. Since $\partial C_i=h_{z_i}(\partial\widehat C_i)$ and $h_{z_i}^{-1}$ is $\tau^{-1}$-Lipschitz (see Lemma~\ref{lem:M-charts}),
$$
\operatorname{dist}(y,\partial C_i)\ge\tau\operatorname{dist}\bigl(h_{z_i}^{-1}(y),\partial\widehat C_i\bigr)\ge\tau\ell_N>\operatorname{diam}(T^{-\lfloor\varepsilon n\rfloor}V).
$$
Hence $T^{-\lfloor\varepsilon n\rfloor}V\cap\partial C_i=\varnothing$. Since $V$ is connected (see Lemma~\ref{lem:holonomy}\,\ref{hol:size}) and $y\in C_i$, we conclude that $T^{-\lfloor\varepsilon n\rfloor}V\subset C_i$, which proves \eqref{eq:bad-W-inclusion}.

Finally we prove \eqref{eq:W-in-box}. If $T^{-\lfloor\varepsilon n\rfloor}V\subset E$, then $\mu_V(T^{\lfloor\varepsilon n\rfloor}E)=1$. Hence
\begin{align*}
&\zeta_N\bigl\{V\in\mathcal V^u_N\,;\,\mu_V(T^{\lfloor\varepsilon n\rfloor}C_i)<1\;\forall C_i\in\mathcal C_N^*\bigr\}\overset{\eqref{eq:bad-W-first},\eqref{eq:bad-W-inclusion}}{\le}\zeta_N\bigl\{V\in\mathcal V^u_N\,;\,T^{-\lfloor\varepsilon n\rfloor}V\subset E\bigr\}\\
&\quad\le\;\int_{\mathcal V^u_N}\mu_V(T^{\lfloor\varepsilon n\rfloor}E)\,\zeta_N(\mathrm dV)\;\overset{\makebox[0pt]{\scriptsize\eqref{eq:disint-boxes}}}{\le}\;\mu(T^{\lfloor\varepsilon n\rfloor}E)=\mu(E)\\
&\quad\le\;\mu\Bigl(M\setminus\bigcup_{C_i\in\mathcal C_N^*}C_i\Bigr)+\sum_{C_i\in\mathcal C_N^*}\mu\bigl(h_{z_i}(\partial_{\ell_N}\widehat C_i)\bigr)\;\overset{\ref{it:C1},\ref{it:P4}}{\le}\;\varepsilon^{240}+\varepsilon^{3000}.\qedhere
\end{align*}
\end{stepproof}

\begin{step}[6]\label{step:all-boxes}
We prove that
\begin{equation}
\label{eq:all-boxes}
\limsup_{n\to\infty}\sum_{C_i\in\mathcal C_N^*}\mu(C_i)\sum_{j\in J_n}\bigl|\mu_{C_i}(T^{-\lfloor\varepsilon n\rfloor}B_j)-\mu(B_j)\bigr|\le7\varepsilon^3 .
\end{equation}
\end{step}

\begin{stepproof}
We first compare the sets $T^{\lfloor\varepsilon n\rfloor}C_i$ with the boxes. We show that
\begin{equation}
\label{eq:proportion-boxes}
\limsup_{n\to\infty}\sum_{C_i\in\mathcal C_N^*}\sum_{j\in J_n}\Bigl|\mu(T^{\lfloor\varepsilon n\rfloor}C_i\cap B_j)-\sum_{C_k\in\mathcal C_N^*}\mu(T^{\lfloor\varepsilon n\rfloor}C_i\cap C_k)\,\mu_{C_k}(B_j)\Bigr|\le6\varepsilon^3 .
\end{equation}
Let $V\in\mathcal V^u_N$ be such that $\mu_V(T^{\lfloor\varepsilon n\rfloor}C_i)=1$ for some $C_i\in\mathcal C_N^*$. Since the boxes are pairwise disjoint, $\mu_V(T^{\lfloor\varepsilon n\rfloor}C_k)=0$ for every other box $C_k\in\mathcal C_N^*$, and therefore
\begin{equation}
\label{eq:one-W}
\sum_{C_i\in\mathcal C_N^*}\sum_{j\in J_n}\bigl|\mu_V(T^{\lfloor\varepsilon n\rfloor}C_i\cap B_j)-\mu_V(T^{\lfloor\varepsilon n\rfloor}C_i)\,\mu_{C_V}(B_j)\bigr|=\sum_{j\in J_n}\bigl|\mu_V(B_j)-\mu_{C_V}(B_j)\bigr| ,
\end{equation}
where we recall that $C_V$ is the box which contains $V$ (see \eqref{eq:box-of-W}). For $V\in\mathcal V^u_N$ such that $\mu_V(T^{\lfloor\varepsilon n\rfloor}C_i)<1$ for every $C_i\in\mathcal C_N^*$, the left-hand side of \eqref{eq:one-W} is at most $2$.

We now integrate \eqref{eq:one-W} with respect to $\zeta_N$ to prove \eqref{eq:proportion-boxes}. We have
\begin{align*}
&\sum_{C_i\in\mathcal C_N^*}\sum_{j\in J_n}\Bigl|\mu(T^{\lfloor\varepsilon n\rfloor}C_i\cap B_j)-\sum_{C_k\in\mathcal C_N^*}\mu(T^{\lfloor\varepsilon n\rfloor}C_i\cap C_k)\,\mu_{C_k}(B_j)\Bigr|\\
&\quad\overset{\makebox[0pt]{\scriptsize\eqref{eq:disint-boxes}}}{\le}\;\;\,\int_{\mathcal V^u_N}\sum_{C_i\in\mathcal C_N^*}\sum_{j\in J_n}\bigl|\mu_V(T^{\lfloor\varepsilon n\rfloor}C_i\cap B_j)-\mu_V(T^{\lfloor\varepsilon n\rfloor}C_i)\,\mu_{C_V}(B_j)\bigr|\,\zeta_N(\mathrm dV)+2\mu(M\setminus \Lambda^u)\\
&\quad\overset{\makebox[0pt]{\scriptsize\eqref{eq:W-in-box},\eqref{eq:one-W}}}{\le}\;\;\,\int_{\mathcal V^u_N}\sum_{j\in J_n}\bigl|\mu_V(B_j)-\mu_{C_V}(B_j)\bigr|\,\zeta_N(\mathrm dV)+2(\varepsilon^{240}+\varepsilon^{3000})+2\mu(M\setminus \Lambda^u)\\
&\quad\overset{\makebox[0pt]{\scriptsize\eqref{eq:UV}}}{\le}\;\;\,\int_{\mathcal V^u_N}\sum_{j\in J_n}\bigl|\mu_V(B_j)-\mu_{C_V}(B_j)\bigr|\,\zeta_N(\mathrm dV)+4(\varepsilon^{240}+\varepsilon^{3000}).
\end{align*}
By \eqref{eq:one-box} with $t=0$, the upper limit of the right-hand side is at most $5\varepsilon^3+4(\varepsilon^{240}+\varepsilon^{3000})\le6\varepsilon^3$, which proves \eqref{eq:proportion-boxes}.

Finally we prove \eqref{eq:all-boxes}. By \eqref{eq:mu-Ci} and the $T$-invariance of $\mu$ we have $\mu(C_i)\,\mu_{C_i}(T^{-\lfloor\varepsilon n\rfloor}B_j)=\mu(T^{\lfloor\varepsilon n\rfloor}C_i\cap B_j)$. Hence, for $n$ large,
\begin{align*}
&\sum_{C_i\in\mathcal C_N^*}\mu(C_i)\sum_{j\in J_n}\bigl|\mu_{C_i}(T^{-\lfloor\varepsilon n\rfloor}B_j)-\mu(B_j)\bigr|=\sum_{C_i\in\mathcal C_N^*}\sum_{j\in J_n}\bigl|\mu(T^{\lfloor\varepsilon n\rfloor}C_i\cap B_j)-\mu(C_i)\mu(B_j)\bigr|\\
&\quad\le\;\sum_{C_i\in\mathcal C_N^*}\sum_{j\in J_n}\Bigl|\mu(T^{\lfloor\varepsilon n\rfloor}C_i\cap B_j)-\sum_{C_k\in\mathcal C_N^*}\mu(T^{\lfloor\varepsilon n\rfloor}C_i\cap C_k)\,\mu_{C_k}(B_j)\Bigr|\\*
&\qquad+\sum_{C_i,C_k\in\mathcal C_N^*}\bigl|\mu(T^{\lfloor\varepsilon n\rfloor}C_i\cap C_k)-\mu(C_i)\mu(C_k)\bigr|+\mu\Bigl(M\setminus\bigcup_{C_k\in\mathcal C_N^*}C_k\Bigr)\\
&\quad\overset{\eqref{eq:proportion-boxes},\eqref{eq:mixing-boxes},\ref{it:C1}}{\le}\;6\varepsilon^3+5\varepsilon^{3000}+\varepsilon^{240}\le7\varepsilon^3,
\end{align*}
where we used that $\sum_{j\in J_n}\mu_{C_k}(B_j)=1$ for every $C_k\in\mathcal C_N^*$ and that $\sum_{C_i\in\mathcal C_N^*}\mu(C_i)\le1$. This proves \eqref{eq:all-boxes}.
\end{stepproof}

\begin{step}[7]
We prove Theorem~\ref{thm:maldonado}.
\end{step}

\begin{stepproof}
Since $\zeta_N\{V\subset C_i\}\le\mu(C_i)$ for $C_i\in\mathcal C_N^*$, for $\varepsilon$ small there is $n_0$ such that, for every $n>n_0$,
\begin{align*}
&\int_{\mathcal V^u_N}\sum_{j\in J_n}\bigl|\mu_V(T^{-\lfloor\varepsilon n\rfloor}B_j)-\mu(B_j)\bigr|\,\zeta_N(\mathrm dV)\\
&\hspace{-9pt}=\int_{\mathcal V^u_N}\sum_{j\in J_n}\bigl|\mu_V(T^{-\lfloor\varepsilon n\rfloor}B_j)-\mu_{C_V}(T^{-\lfloor\varepsilon n\rfloor}B_j)+\mu_{C_V}(T^{-\lfloor\varepsilon n\rfloor}B_j)-\mu(B_j)\bigr|\,\zeta_N(\mathrm dV)\\
&\hspace{-9pt}\medmuskip=2mu\le\int_{\mathcal V^u_N}\sum_{j\in J_n}\bigl|\mu_V(T^{-\lfloor\varepsilon n\rfloor}B_j)-\mu_{C_V}(T^{-\lfloor\varepsilon n\rfloor}B_j)\bigr|\,\zeta_N(\mathrm dV)+\sum_{\makebox[0pt]{$\scriptstyle C_i\in\mathcal C_N^*$}}\;\mu(C_i)\sum_{\makebox[0pt]{$\scriptstyle j\in J_n$}}\bigl|\mu_{C_i}(T^{-\lfloor\varepsilon n\rfloor}B_j)-\mu(B_j)\bigr|\\
&\hspace{-9pt}\le\underbrace{6\varepsilon^3}_{\eqref{eq:one-box}}+\underbrace{8\varepsilon^3}_{\eqref{eq:all-boxes}}\le\frac{\varepsilon^2}2.
\end{align*}

Define
$$
\mathcal V^{u,*}_N:=\Bigl\{V\in\mathcal V^u_N\ ;\ \sum_{j\in J_n}\bigl|\mu_V(T^{-\lfloor\varepsilon n\rfloor}B_j)-\mu(B_j)\bigr|\le\varepsilon\Bigr\}\quad\text{and}\quad\calK_{\varepsilon,n}:=\bigcup_{V\in\mathcal V^{u,*}_N}V .
$$
By Markov's inequality,
$$
\zeta_N\bigl(\mathcal V^u_N\setminus\mathcal V^{u,*}_N\bigr)\le\frac1\varepsilon\int_{\mathcal V^u_N}\sum_{j\in J_n}\bigl|\mu_V(T^{-\lfloor\varepsilon n\rfloor}B_j)-\mu(B_j)\bigr|\,\zeta_N(\mathrm dV)\le\frac\varepsilon2 .
$$
Hence
$$
\mu(\calK_{\varepsilon,n})=\mu(\Lambda^u)-\zeta_N\bigl(\mathcal V^u_N\setminus\mathcal V^{u,*}_N\bigr)\ge\mu(\Lambda^u)-\frac\varepsilon2\overset{\eqref{eq:UV}}{>}1-\varepsilon ,
$$
which is \ref{it:U1}.

Let $\mathcal T_{\varepsilon,n}$ be the set of the points of $\calK_{\varepsilon,n}$ which lie in the sets $S_i$ of \ref{it:P7}, for the boxes of $\mathcal C_N^*$. It contains exactly one point of each $V\in\mathcal V^{u,*}_N$ (see \ref{it:P6} and \ref{it:P7}), and for $x\in\mathcal T_{\varepsilon,n}\cap V$ we define $V_n^u(x):=V$. This is a partition of $\calK_{\varepsilon,n}$ subordinate to the unstable manifolds, with conditional measures $\mu_V$, since $\calK_{\varepsilon,n}$ is a union of elements of $\mathcal V^u_N$.

By Lemma~\ref{lem:holonomy}\,\ref{hol:size}, each $V\in\mathcal V^{u,*}_N$ is connected and its intrinsic diameter is at most $4\tau^{-1}\xi_N=4\tau^{-1}e^{-a\lfloor\varepsilon n\rfloor}$, which gives \ref{it:U2}. Property \ref{it:B1} holds by the definition of $\mathcal V^{u,*}_N$, and \ref{it:B2} is Step~\ref{step:partition}\,\ref{it:part-i}. Hence the theorem holds with $C_\varepsilon:=\max\{4,4\tau^{-1}\}$.
\end{stepproof}
\end{proof}

\section*{Acknowledgements}
The author thanks Bernat Bassols Cornudella for discussions and Nicholas Fleming-V\'azquez for comments on an earlier version of the manuscript. The author is supported by the S\~ao Paulo Research Foundation (FAPESP, grant no. 2025/26997-9).

\bibliographystyle{abbrvnat}
\bibliography{refs}

@article{Birkhoff1931,
        AUTHOR = {Birkhoff, George D.},
         TITLE = {Proof of the Ergodic Theorem},
       JOURNAL = {Proc. Natl. Acad. Sci. USA},
        VOLUME = {17},
          YEAR = {1931},
        NUMBER = {12},
         PAGES = {656--660},
           DOI = {10.1073/pnas.17.12.656},
}

@book{Feller1971,
        AUTHOR = {Feller, William},
         TITLE = {An Introduction to Probability Theory and Its Applications},
        VOLUME = {2},
       EDITION = {Second},
     PUBLISHER = {John Wiley \& Sons},
       ADDRESS = {New York},
          YEAR = {1971},
      MRNUMBER = {0270403},
}

@article{FortetMourier1953,
        AUTHOR = {Fortet, Robert and Mourier, {\'E}dith},
         TITLE = {Convergence de la r{\'e}partition empirique vers la r{\'e}partition
                 th{\'e}orique},
       JOURNAL = {Ann. Sci. Ecole Norm. Sup. (3)},
        VOLUME = {70},
          YEAR = {1953},
        NUMBER = {3},
         PAGES = {267--285},
           DOI = {10.24033/asens.1013},
}

@article{Dudley1966,
        AUTHOR = {Dudley, R. M.},
         TITLE = {Convergence of {Baire} measures},
       JOURNAL = {Studia Math.},
        VOLUME = {27},
          YEAR = {1966},
        NUMBER = {3},
         PAGES = {251--268},
           DOI = {10.4064/sm-27-3-251-268},
}

@article{Lyapunov1901,
        AUTHOR = {Lyapunov, A. M.},
         TITLE = {Nouvelle forme du th{\'e}or{\`e}me sur la limite de probabilit{\'e}},
       JOURNAL = {M{\'e}moires de l'Acad{\'e}mie Imp{\'e}riale des Sciences de
                 St.-P{\'e}tersbourg, VIIIe s{\'e}rie, Classe physico-math{\'e}matique},
        VOLUME = {12},
          YEAR = {1901},
        NUMBER = {5},
         PAGES = {1--24},
}

@article{Lindeberg1922,
        AUTHOR = {Lindeberg, J. W.},
         TITLE = {{Eine neue Herleitung des Exponentialgesetzes in der
                 Wahrscheinlichkeitsrechnung}},
       JOURNAL = {Math. Z.},
        VOLUME = {15},
          YEAR = {1922},
         PAGES = {211--225},
           DOI = {10.1007/BF01494395},
}

@article{Nagaev1957,
        AUTHOR = {Nagaev, S. V.},
         TITLE = {Some Limit Theorems for Stationary {Markov} Chains},
       JOURNAL = {Theory Probab. Appl.},
        VOLUME = {2},
          YEAR = {1957},
        NUMBER = {4},
         PAGES = {378--406},
           DOI = {10.1137/1102029},
}

@article{Rosenblatt1956,
        AUTHOR = {Rosenblatt, Murray},
         TITLE = {A central limit theorem and a strong mixing condition},
       JOURNAL = {Proc. Natl. Acad. Sci. USA},
        VOLUME = {42},
          YEAR = {1956},
        NUMBER = {1},
         PAGES = {43--47},
           DOI = {10.1073/pnas.42.1.43},
           URL = {https://pmc.ncbi.nlm.nih.gov/articles/PMC534230/},
}

@article{Ibragimov1962,
        AUTHOR = {Ibragimov, Ildar A.},
         TITLE = {Some limit theorems for stationary processes},
       JOURNAL = {Theory Probab. Appl.},
        VOLUME = {7},
          YEAR = {1962},
        NUMBER = {4},
         PAGES = {349--382},
           DOI = {10.1137/1107036},
           URL = {https://www.mathnet.ru/eng/tvp4736},
}

@article{DMR,
        AUTHOR = {Doukhan, Paul and Massart, Pascal and Rio, Emmanuel},
         TITLE = {The functional central limit theorem for strongly mixing processes},
       JOURNAL = {Ann. Inst. H. Poincar{\'e} Probab. Statist.},
        VOLUME = {30},
          YEAR = {1994},
        NUMBER = {1},
         PAGES = {63--82},
      MRNUMBER = {1262892},
           URL = {https://www.numdam.org/item/AIHPB_1994__30_1_63_0/},
}

@article{Fortet1940,
        AUTHOR = {Fortet, Robert},
         TITLE = {Sur une suite {\'e}galement r{\'e}partie},
       JOURNAL = {Studia Math.},
        VOLUME = {9},
          YEAR = {1940},
        NUMBER = {1},
         PAGES = {54--70},
           DOI = {10.4064/sm-9-1-54-70},
}

@article{Kac1946,
        AUTHOR = {Kac, Mark},
         TITLE = {On the Distribution of Values of Sums of the Type {$\sum f(2^k t)$}},
       JOURNAL = {Ann. of Math. (2)},
        VOLUME = {47},
          YEAR = {1946},
        NUMBER = {1},
         PAGES = {33--49},
           DOI = {10.2307/1969033},
}

@article{Sinai1960,
        AUTHOR = {Sinai, Ya. G.},
         TITLE = {The central limit theorem for geodesic flows on manifolds of constant
                 negative curvature},
       JOURNAL = {Dokl. Akad. Nauk SSSR},
        VOLUME = {133},
          YEAR = {1960},
        NUMBER = {6},
         PAGES = {1303--1306},
      MRNUMBER = {0125607},
           URL = {https://www.mathnet.ru/eng/dan23940},
          NOTE = {In Russian},
}

@article{Leonov1960,
        AUTHOR = {Leonov, V. P.},
         TITLE = {On the central limit theorem for ergodic endomorphisms of compact
                 commutative groups},
       JOURNAL = {Dokl. Akad. Nauk SSSR},
        VOLUME = {135},
          YEAR = {1960},
        NUMBER = {2},
         PAGES = {258--261},
      MRNUMBER = {0171302},
           URL = {https://www.mathnet.ru/eng/dan24241},
          NOTE = {In Russian},
}

@book{Bowen1975,
        AUTHOR = {Bowen, Rufus},
         TITLE = {Equilibrium States and the Ergodic Theory of {Anosov} Diffeomorphisms},
        SERIES = {Lecture Notes in Mathematics},
        VOLUME = {470},
     PUBLISHER = {Springer},
          YEAR = {1975},
           DOI = {10.1007/BFb0081279},
}

@article{GuivarchHardy1988,
        AUTHOR = {Guivarc'h, Y. and Hardy, J.},
         TITLE = {Th{\'e}or{\`e}mes limites pour une classe de cha{\^\i}nes de {Markov} et
                 applications aux diff{\'e}omorphismes d'{Anosov}},
       JOURNAL = {Annales de l'Institut Henri Poincar{\'e}. Probabilit{\'e}s et
                 Statistiques},
        VOLUME = {24},
          YEAR = {1988},
        NUMBER = {1},
         PAGES = {73--98},
      MRNUMBER = {0937957},
           URL = {https://numdam.org/item/AIHPB_1988__24_1_73_0/},
}

@article{Liverani1995Expanding,
        AUTHOR = {Liverani, Carlangelo},
         TITLE = {Decay of correlations for piecewise expanding maps},
       JOURNAL = {J. Statist. Phys.},
        VOLUME = {78},
          YEAR = {1995},
        NUMBER = {3-4},
         PAGES = {1111--1129},
           DOI = {10.1007/BF02183704},
}

@incollection{Gouezel2015,
        AUTHOR = {Gou{\"e}zel, S{\'e}bastien},
         TITLE = {Limit theorems in dynamical systems using the spectral method},
     BOOKTITLE = {Hyperbolic Dynamics, Fluctuations and Large Deviations},
        SERIES = {Proceedings of Symposia in Pure Mathematics},
        VOLUME = {89},
     PUBLISHER = {American Mathematical Society},
          YEAR = {2015},
         PAGES = {161--193},
           DOI = {10.1090/pspum/089/01487},
}

@article{Young1998,
        AUTHOR = {Young, Lai-Sang},
         TITLE = {Statistical properties of dynamical systems with some hyperbolicity},
       JOURNAL = {Ann. of Math. (2)},
        VOLUME = {147},
          YEAR = {1998},
        NUMBER = {3},
         PAGES = {585--650},
           DOI = {10.2307/120960},
           URL = {https://annals.math.princeton.edu/articles/12940},
}

@article{Ratner1973,
        AUTHOR = {Ratner, Marina},
         TITLE = {The central limit theorem for geodesic flows on {$n$}-dimensional
                 manifolds of negative curvature},
       JOURNAL = {Israel J. Math.},
        VOLUME = {16},
          YEAR = {1973},
         PAGES = {181--197},
           DOI = {10.1007/BF02757869},
}

@article{Liverani2004,
        AUTHOR = {Liverani, Carlangelo},
         TITLE = {On contact {Anosov} flows},
       JOURNAL = {Ann. of Math. (2)},
        VOLUME = {159},
          YEAR = {2004},
        NUMBER = {3},
         PAGES = {1275--1312},
           DOI = {10.4007/annals.2004.159.1275},
}

@article{Denker1989,
        AUTHOR = {Denker, Manfred},
         TITLE = {The central limit theorem for dynamical systems},
       JOURNAL = {Banach Center Publ.},
        VOLUME = {23},
          YEAR = {1989},
        NUMBER = {1},
         PAGES = {33--62},
           DOI = {10.4064/-23-1-33-62},
}

@article{Gordin1969,
        AUTHOR = {Gordin, Mikhail I.},
         TITLE = {The central limit theorem for stationary processes},
       JOURNAL = {Soviet Math. Dokl.},
        VOLUME = {10},
          YEAR = {1969},
         PAGES = {1174--1176},
      MRNUMBER = {0251785},
           URL = {https://www.mathnet.ru/eng/dan34921},
          NOTE = {Russian original: Dokl. Akad. Nauk SSSR 188 (1969), no. 4, 739--741},
}

@incollection{Liverani1996,
        AUTHOR = {Liverani, Carlangelo},
         TITLE = {Central limit theorem for deterministic systems},
     BOOKTITLE = {International Conference on Dynamical Systems (Montevideo, 1995)},
        SERIES = {Pitman Research Notes in Mathematics Series},
        VOLUME = {362},
     PUBLISHER = {Longman},
       ADDRESS = {Harlow},
          YEAR = {1996},
         PAGES = {56--75},
}

@article{BjorklundGorodnik,
        AUTHOR = {Bj{\"o}rklund, Michael and Gorodnik, Alexander},
         TITLE = {Central limit theorems for group actions which are exponentially mixing of
                 all orders},
       JOURNAL = {J. Anal. Math.},
        VOLUME = {141},
          YEAR = {2020},
        NUMBER = {2},
         PAGES = {457--482},
           DOI = {10.1007/s11854-020-0106-7},
}

@article{DKRH2024,
        AUTHOR = {Dolgopyat, Dmitry and Kanigowski, Adam and Rodriguez-Hertz, Federico},
         TITLE = {Exponential mixing implies {Bernoulli}},
       JOURNAL = {Ann. of Math. (2)},
        VOLUME = {199},
          YEAR = {2024},
        NUMBER = {3},
         PAGES = {1225--1292},
      MRNUMBER = {4740539},
           DOI = {10.4007/annals.2024.199.3.5},
           URL = {https://annals.math.princeton.edu/2024/199-3/p05},
}

@misc{Maldonado2025,
        AUTHOR = {Maldonado, Amadeus},
         TITLE = {Exponentially mixing {SRB} measures are {Bernoulli}},
          YEAR = {2025},
           URL = {https://arxiv.org/abs/2504.04044v2},
        EPRINT = {2504.04044},
  ARCHIVEPREFIX = {arXiv},
  PRIMARYCLASS = {math.DS},
          NOTE = {Preprint, version 2, 5 June 2025},
}

@article{DDKN,
        AUTHOR = {Dolgopyat, Dmitry and Dong, Changguang and Kanigowski, Adam and N\'andori,
                 P\'eter},
         TITLE = {Flexibility of statistical properties for smooth systems satisfying the
                 central limit theorem},
       JOURNAL = {Invent. Math.},
        VOLUME = {230},
          YEAR = {2022},
         PAGES = {31--120},
           DOI = {10.1007/s00222-022-01121-0},
           URL = {https://doi.org/10.1007/s00222-022-01121-0},
}

@misc{BuzziCrovisierSarig2025,
        AUTHOR = {Buzzi, J{\'e}r{\^o}me and Crovisier, Sylvain and Sarig, Omri},
         TITLE = {Strong positive recurrence and exponential mixing for diffeomorphisms},
          YEAR = {2025},
           DOI = {10.48550/arXiv.2501.07455},
           URL = {https://arxiv.org/abs/2501.07455},
        EPRINT = {2501.07455},
  ARCHIVEPREFIX = {arXiv},
  PRIMARYCLASS = {math.DS},
          NOTE = {arXiv:2501.07455},
}

@misc{LuoYang2026,
        AUTHOR = {Luo, Chiyi and Yang, Dawei},
         TITLE = {Strong positive recurrence for potential and exponential mixing of
                 equilibrium states of surface diffeomorphisms},
          YEAR = {2026},
           DOI = {10.48550/arXiv.2602.04275},
           URL = {https://arxiv.org/abs/2602.04275},
        EPRINT = {2602.04275},
  ARCHIVEPREFIX = {arXiv},
  PRIMARYCLASS = {math.DS},
          NOTE = {arXiv:2602.04275},
}

@misc{BassolsCastro2026,
        AUTHOR = {Bassols Cornudella, Bernat and Castro, Matheus M.},
         TITLE = {Finite-order exponential mixing does not imply the central limit theorem},
          YEAR = {2026},
           URL = {https://doi.org/10.48550/arXiv.2610.17162},
        EPRINT = {2610.17162},
  ARCHIVEPREFIX = {arXiv},
  PRIMARYCLASS = {math.DS},
          NOTE = {arXiv preprint},
}

@article{Rokhlin1949,
        AUTHOR = {Rokhlin, Vladimir A.},
         TITLE = {On the fundamental ideas of measure theory},
       JOURNAL = {Mat. Sb. (N.S.)},
        VOLUME = {25},
          YEAR = {1949},
        NUMBER = {1},
         PAGES = {107--150},
      MRNUMBER = {0030584},
           URL = {https://www.mathnet.ru/eng/sm5995},
          NOTE = {English translation: Amer. Math. Soc. Translation No. 71 (1952)},
}

@article{Janson1988,
        AUTHOR = {Janson, Svante},
         TITLE = {Some pairwise independent sequences for which the central limit theorem
                 fails},
       JOURNAL = {Stochastics},
        VOLUME = {23},
          YEAR = {1988},
         PAGES = {439--448},
           DOI = {10.1080/17442508808833503},
}

@article{Bradley1989,
        AUTHOR = {Bradley, Richard C.},
         TITLE = {A stationary, pairwise independent, absolutely regular sequence for which
                 the central limit theorem fails},
       JOURNAL = {Probab. Theory Related Fields},
        VOLUME = {81},
          YEAR = {1989},
        NUMBER = {1},
         PAGES = {1--10},
           DOI = {10.1007/BF00343735},
}

@article{LedrappierYoung1985,
        AUTHOR = {Ledrappier, Fran{\c{c}}ois and Young, Lai-Sang},
         TITLE = {The metric entropy of diffeomorphisms. {P}art {I}: {C}haracterization of
                 measures satisfying {P}esin's entropy formula},
       JOURNAL = {Ann. of Math. (2)},
        VOLUME = {122},
          YEAR = {1985},
        NUMBER = {3},
         PAGES = {509--539},
           DOI = {10.2307/1971328},
}

@article{Pesin1977,
        AUTHOR = {Pesin, Yakov B.},
         TITLE = {Characteristic {L}yapunov exponents and smooth ergodic theory},
       JOURNAL = {Russian Math. Surveys},
        VOLUME = {32},
          YEAR = {1977},
        NUMBER = {4},
         PAGES = {55--114},
}

@book{BarreiraPesin2007,
        AUTHOR = {Barreira, Luis and Pesin, Yakov},
         TITLE = {Nonuniform hyperbolicity: dynamics of systems with nonzero {L}yapunov
                 exponents},
        SERIES = {Encyclopedia of Mathematics and its Applications},
        VOLUME = {115},
     PUBLISHER = {Cambridge University Press},
       ADDRESS = {Cambridge},
          YEAR = {2007},
}

@article{Oseledets1968,
        AUTHOR = {Oseledets, Valery I.},
         TITLE = {A multiplicative ergodic theorem. {L}yapunov characteristic numbers for
                 dynamical systems},
       JOURNAL = {Trans. Moscow Math. Soc.},
        VOLUME = {19},
          YEAR = {1968},
         PAGES = {197--231},
      MRNUMBER = {0240280},
           URL = {https://www.mathnet.ru/eng/mmo214},
}

@book{Billingsley1968,
        AUTHOR = {Billingsley, Patrick},
         TITLE = {Convergence of Probability Measures},
     PUBLISHER = {Wiley},
       ADDRESS = {New York},
          YEAR = {1968},
      MRNUMBER = {0233396},
}

@book{Billingsley1999,
        AUTHOR = {Billingsley, Patrick},
         TITLE = {Convergence of Probability Measures},
       EDITION = {Second},
     PUBLISHER = {Wiley},
       ADDRESS = {New York},
          YEAR = {1999},
      MRNUMBER = {1700749},
           DOI = {10.1002/9780470316962},
}

@article{DenkerPhilipp1984,
        AUTHOR = {Denker, Manfred and Philipp, Walter},
         TITLE = {Approximation by {Brownian} motion for {Gibbs} measures and flows under a
                 function},
       JOURNAL = {Ergodic Theory Dynam. Systems},
        VOLUME = {4},
          YEAR = {1984},
        NUMBER = {4},
         PAGES = {541--552},
           DOI = {10.1017/S0143385700002637},
}

@article{MelbourneNicol2005,
        AUTHOR = {Melbourne, Ian and Nicol, Matthew},
         TITLE = {Almost sure invariance principle for nonuniformly hyperbolic systems},
       JOURNAL = {Comm. Math. Phys.},
        VOLUME = {260},
          YEAR = {2005},
         PAGES = {131--146},
}

@article{Gouezel2010,
        AUTHOR = {Gou{\"e}zel, S{\'e}bastien},
         TITLE = {Almost sure invariance principle for dynamical systems by spectral
                 methods},
       JOURNAL = {Ann. Probab.},
        VOLUME = {38},
          YEAR = {2010},
        NUMBER = {4},
         PAGES = {1639--1671},
           DOI = {10.1214/10-AOP525},
}

@article{Dolgopyat2004,
        AUTHOR = {Dolgopyat, Dmitry},
         TITLE = {Limit theorems for partially hyperbolic systems},
       JOURNAL = {Trans. Amer. Math. Soc.},
        VOLUME = {356},
          YEAR = {2004},
        NUMBER = {4},
         PAGES = {1637--1689},
           DOI = {10.1090/S0002-9947-03-03335-X},
}

@article{Polya1923,
        AUTHOR = {P{\'o}lya, Georg},
         TITLE = {Herleitung des {G}au{\ss}schen {F}ehlergesetzes aus einer
                 {F}unktionalgleichung},
       JOURNAL = {Math. Z.},
        VOLUME = {18},
          YEAR = {1923},
         PAGES = {96--108},
           DOI = {10.1007/BF01192398},
}

@article{JonaLasinio1975,
        AUTHOR = {Jona-Lasinio, Giovanni},
         TITLE = {The renormalization group: a probabilistic view},
       JOURNAL = {Nuovo Cimento B (11)},
        VOLUME = {26},
          YEAR = {1975},
        NUMBER = {1},
         PAGES = {99--119},
           DOI = {10.1007/BF02755540},
}

@article{Sinai1976,
        AUTHOR = {Sinai, Yakov G.},
         TITLE = {Self-similar probability distributions},
       JOURNAL = {Theory Probab. Appl.},
        VOLUME = {21},
          YEAR = {1976},
        NUMBER = {1},
         PAGES = {64--80},
           DOI = {10.1137/1121005},
}

@article{GabettaToscaniWennberg1995,
        AUTHOR = {Gabetta, Ester and Toscani, Giuseppe and Wennberg, Bernt},
         TITLE = {Metrics for probability distributions and the trend to equilibrium for
                 solutions of the {B}oltzmann equation},
       JOURNAL = {J. Statist. Phys.},
        VOLUME = {81},
          YEAR = {1995},
        NUMBER = {5-6},
         PAGES = {901--934},
}

@book{Dudley2002,
        AUTHOR = {Dudley, Richard M.},
         TITLE = {Real Analysis and Probability},
        SERIES = {Cambridge Studies in Advanced Mathematics},
        VOLUME = {74},
     PUBLISHER = {Cambridge University Press},
       ADDRESS = {Cambridge},
          YEAR = {2002},
}

@article{DiazEspinosaDeLaLlave2007,
        AUTHOR = {D{\'i}az-Espinosa, Oliver and de la Llave, Rafael},
         TITLE = {Renormalization and central limit theorem for critical dynamical systems
                 with weak external noise},
       JOURNAL = {J. Mod. Dyn.},
        VOLUME = {1},
          YEAR = {2007},
        NUMBER = {3},
         PAGES = {477--543},
           DOI = {10.3934/jmd.2007.1.477},
}

@article{Smale1967,
        AUTHOR = {Smale, Stephen},
         TITLE = {Differentiable dynamical systems},
       JOURNAL = {Bull. Amer. Math. Soc.},
        VOLUME = {73},
          YEAR = {1967},
        NUMBER = {6},
         PAGES = {747--817},
           DOI = {10.1090/S0002-9904-1967-11798-1},
}

@book{Chung2001,
        AUTHOR = {Chung, Kai Lai},
         TITLE = {A Course in Probability Theory},
       EDITION = {Third},
     PUBLISHER = {Academic Press},
          YEAR = {2001},
}

@article{Williams1967,
        AUTHOR = {Williams, R. F.},
         TITLE = {One-dimensional non-wandering sets},
       JOURNAL = {Topology},
        VOLUME = {6},
          YEAR = {1967},
         PAGES = {473--487},
           DOI = {10.1016/0040-9383(67)90005-5},
}

@misc{Sinai2007,
        AUTHOR = {Sinai, Yakov G.},
         TITLE = {Renormalization group method in probability theory and theory of dynamical
                 systems},
          YEAR = {2007},
         MONTH = jan,
           URL = {https://web.math.princeton.edu/facultypapers/Sinai/KolmogorovLec07.pdf},
          NOTE = {Kolmogorov Lecture, Royal Holloway, University of London, 29 January
                 2007},
}

@article{Young2002,
        AUTHOR = {Young, Lai-Sang},
         TITLE = {What are {SRB} measures, and which dynamical systems have them?},
       JOURNAL = {J. Statist. Phys.},
        VOLUME = {108},
          YEAR = {2002},
        NUMBER = {5-6},
         PAGES = {733--754},
           DOI = {10.1023/A:1019762724717},
}

@misc{Ott2023,
        AUTHOR = {Ott, S{\'e}bastien},
         TITLE = {A note on the renormalization group approach to the central limit
                 theorem},
          YEAR = {2023},
           URL = {https://arxiv.org/abs/2303.13905v3},
        EPRINT = {2303.13905},
  ARCHIVEPREFIX = {arXiv},
  PRIMARYCLASS = {math.PR},
          NOTE = {Preprint, version 3},
}

@article{CarrilloToscani2007,
        AUTHOR = {Carrillo, Jos{\'e} A. and Toscani, Giuseppe},
         TITLE = {Contractive probability metrics and asymptotic behavior of dissipative
                 kinetic equations},
       JOURNAL = {Rivista di Matematica della Universit{\`a} di Parma. Serie 7},
        VOLUME = {6},
          YEAR = {2007},
         PAGES = {75--198},
}

@article{Leonov1961,
        AUTHOR = {Leonov, V. P.},
         TITLE = {On the dispersion of time-dependent means of a stationary stochastic
                 process},
       JOURNAL = {Theory Probab. Appl.},
        VOLUME = {6},
          YEAR = {1961},
        NUMBER = {1},
         PAGES = {87--93},
           DOI = {10.1137/1106007},
          NOTE = {Russian original: Teor. Veroyatnost. i Primenen. \textbf{6} (1961),
                 93--101},
}

@misc{Castro2026Equilibrium,
        AUTHOR = {Castro, Matheus M.},
         TITLE = {Finite-order exponential mixing does not imply the central limit theorem
                 for unique equilibrium states},
          YEAR = {2026},
           URL = {https://doi.org/10.48550/arXiv.2611.20966},
        EPRINT = {2611.20966},
  ARCHIVEPREFIX = {arXiv},
  PRIMARYCLASS = {math.DS},
          NOTE = {arXiv preprint},
}

@misc{Auer2026,
        AUTHOR = {Auer, Max},
         TITLE = {Quenched limit theorems via mixing of all orders for random dynamical
                 systems},
          YEAR = {2026},
           URL = {https://doi.org/10.48550/arXiv.2605.30964},
        EPRINT = {2605.30964},
  ARCHIVEPREFIX = {arXiv},
  PRIMARYCLASS = {math.DS},
          NOTE = {arXiv preprint},
}

@article{Donsker1951,
        AUTHOR = {Donsker, Monroe D.},
         TITLE = {An invariance principle for certain probability limit theorems},
       JOURNAL = {Mem. Amer. Math. Soc.},
        VOLUME = {6},
          YEAR = {1951},
         PAGES = {1--12},
      MRNUMBER = {0040613},
}

@article{LeBorgne1999,
        AUTHOR = {Le Borgne, St{\'e}phane},
         TITLE = {Limit theorems for non-hyperbolic automorphisms of the torus},
       JOURNAL = {Israel J. Math.},
        VOLUME = {109},
          YEAR = {1999},
         PAGES = {61--73},
           DOI = {10.1007/BF02775027},
}

@article{Bradley2010,
        AUTHOR = {Bradley, Richard C.},
         TITLE = {A strictly stationary, ``causal,'' 5-tuplewise independent counterexample
                 to the central limit theorem},
       JOURNAL = {ALEA Lat. Am. J. Probab. Math. Stat.},
        VOLUME = {7},
          YEAR = {2010},
         PAGES = {377--450},
}

@article{Rokhlin1949Endomorphisms,
        AUTHOR = {Rokhlin, Vladimir A.},
         TITLE = {On endomorphisms of compact commutative groups},
       JOURNAL = {Izv. Akad. Nauk SSSR Ser. Mat.},
        VOLUME = {13},
          YEAR = {1949},
        NUMBER = {4},
         PAGES = {329--340},
      MRNUMBER = {0030709},
           URL = {https://www.mathnet.ru/eng/im3198},
          NOTE = {In Russian},
}

@misc{ConsideraMailybaev2026,
        AUTHOR = {Considera, Andr{\'e} L. P. and Mailybaev, Alexei A.},
         TITLE = {Renormalization group on {W}iener space: spectral theory and
                 universality},
          YEAR = {2026},
           URL = {https://doi.org/10.48550/arXiv.2609.06183},
        EPRINT = {2609.06183},
  ARCHIVEPREFIX = {arXiv},
          NOTE = {arXiv preprint},
}

@article{Bernstein1927,
        AUTHOR = {Bernstein, Serge},
         TITLE = {Sur l'extension du th{\'e}or{\`e}me limite du calcul des probabilit{\'e}s
                 aux sommes de quantit{\'e}s d{\'e}pendantes},
       JOURNAL = {Math. Ann.},
        VOLUME = {97},
          YEAR = {1927},
         PAGES = {1--59},
           DOI = {10.1007/BF01447859},
}

@book{Jakubowski1991,
        AUTHOR = {Jakubowski, Adam},
         TITLE = {Asymptotic independent representations for sums and order statistics of
                 stationary sequences},
     PUBLISHER = {Uniwersytet Miko{\l}aja Kopernika},
       ADDRESS = {Toru{\'n}},
          YEAR = {1991},
}

@article{Klokov2000,
        AUTHOR = {Klokov, S. A.},
         TITLE = {Asymptotic representation for the distributions of sums of weakly
                 dependent variables},
       JOURNAL = {Siberian Adv. Math.},
        VOLUME = {10},
          YEAR = {2000},
        NUMBER = {4},
         PAGES = {68--104},
}

@book{MortersPeres2010,
        AUTHOR = {M{\"o}rters, Peter and Peres, Yuval},
         TITLE = {Brownian Motion},
        SERIES = {Cambridge Series in Statistical and Probabilistic Mathematics},
        VOLUME = {30},
     PUBLISHER = {Cambridge University Press},
       ADDRESS = {Cambridge},
          YEAR = {2010},
           DOI = {10.1017/CBO9780511750489},
}

@article{FlemingVazquez2022,
        AUTHOR = {Fleming-V{\'a}zquez, Nicholas},
         TITLE = {Functional correlation bounds and optimal iterated moment bounds for
                 slowly-mixing nonuniformly hyperbolic maps},
       JOURNAL = {Comm. Math. Phys.},
        VOLUME = {391},
          YEAR = {2022},
        NUMBER = {1},
         PAGES = {173--198},
           DOI = {10.1007/s00220-022-04325-w},
}

@article{RousseauEgele1983,
        AUTHOR = {Rousseau-Egele, Jacques},
         TITLE = {Un th{\'e}or{\`e}me de la limite locale pour une classe de transformations
                 dilatantes et monotones par morceaux},
       JOURNAL = {Ann. Probab.},
        VOLUME = {11},
          YEAR = {1983},
        NUMBER = {3},
         PAGES = {772--788},
           DOI = {10.1214/aop/1176993522},
}

@incollection{Broise1996,
        AUTHOR = {Broise, Anne},
         TITLE = {Transformations dilatantes de l'intervalle et th{\'e}or{\`e}mes limites},
     BOOKTITLE = {{\'E}tudes spectrales d'op{\'e}rateurs de transfert et applications},
        SERIES = {Ast{\'e}risque},
     PUBLISHER = {Soci{\'e}t{\'e} Math{\'e}matique de France},
          YEAR = {1996},
        NUMBER = {238},
         PAGES = {1--109},
      MRNUMBER = {1634271},
           URL = {https://www.numdam.org/item/AST_1996__238__R1_0/},
}

@article{Gouezel2004,
        AUTHOR = {Gou{\"e}zel, S{\'e}bastien},
         TITLE = {Central limit theorem and stable laws for intermittent maps},
       JOURNAL = {Probab. Theory Related Fields},
        VOLUME = {128},
          YEAR = {2004},
        NUMBER = {1},
         PAGES = {82--122},
           DOI = {10.1007/s00440-003-0300-4},
}

@article{MelbourneTorok2002,
        AUTHOR = {Melbourne, Ian and T{\"o}r{\"o}k, Andrew},
         TITLE = {Central limit theorems and invariance principles for time-one maps of
                 hyperbolic flows},
       JOURNAL = {Comm. Math. Phys.},
        VOLUME = {229},
          YEAR = {2002},
         PAGES = {57--71},
}

@article{FieldMelbourneTorok2003,
        AUTHOR = {Field, Michael and Melbourne, Ian and T{\"o}r{\"o}k, Andrew},
         TITLE = {Decay of correlations, central limit theorems and approximation by
                 {Brownian} motion for compact {Lie} group extensions},
       JOURNAL = {Ergodic Theory Dynam. Systems},
        VOLUME = {23},
          YEAR = {2003},
        NUMBER = {1},
         PAGES = {87--110},
           DOI = {10.1017/S0143385702000901},
}

@article{Young1999,
        AUTHOR = {Young, Lai-Sang},
         TITLE = {Recurrence times and rates of mixing},
       JOURNAL = {Israel J. Math.},
        VOLUME = {110},
          YEAR = {1999},
         PAGES = {153--188},
           DOI = {10.1007/BF02808180},
}

@article{HofbauerKeller1982,
        AUTHOR = {Hofbauer, Franz and Keller, Gerhard},
         TITLE = {Ergodic properties of invariant measures for piecewise monotonic
                 transformations},
       JOURNAL = {Math. Z.},
        VOLUME = {180},
          YEAR = {1982},
         PAGES = {119--140},
}

@article{CoelhoParry1990,
        AUTHOR = {Coelho, Zaqueu and Parry, William},
         TITLE = {Central limit asymptotics for shifts of finite type},
       JOURNAL = {Israel J. Math.},
        VOLUME = {69},
          YEAR = {1990},
        NUMBER = {2},
         PAGES = {235--249},
}

@article{GouezelLiverani2006,
        AUTHOR = {Gou{\"e}zel, S{\'e}bastien and Liverani, Carlangelo},
         TITLE = {Banach spaces adapted to {Anosov} systems},
       JOURNAL = {Ergodic Theory Dynam. Systems},
        VOLUME = {26},
          YEAR = {2006},
        NUMBER = {1},
         PAGES = {189--217},
           DOI = {10.1017/S0143385705000374},
}

@article{DemersZhang2011,
        AUTHOR = {Demers, Mark F. and Zhang, Hong-Kun},
         TITLE = {Spectral analysis of the transfer operator for the {Lorentz} gas},
       JOURNAL = {J. Mod. Dyn.},
        VOLUME = {5},
          YEAR = {2011},
        NUMBER = {4},
         PAGES = {665--709},
           DOI = {10.3934/jmd.2011.5.665},
}

@article{Chernov1999,
        AUTHOR = {Chernov, Nikolai},
         TITLE = {Decay of correlations and dispersing billiards},
       JOURNAL = {J. Statist. Phys.},
        VOLUME = {94},
          YEAR = {1999},
         PAGES = {513--556},
}

@incollection{BenedicksYoung2000,
        AUTHOR = {Benedicks, Michael and Young, Lai-Sang},
         TITLE = {Markov extensions and decay of correlations for certain {H}{\'e}non maps},
     BOOKTITLE = {G{\'e}om{\'e}trie complexe et syst{\`e}mes dynamiques (Orsay, 1995)},
        EDITOR = {Flexor, Marguerite and Sentenac, Pierrette and Yoccoz, Jean-Christophe},
        SERIES = {Ast{\'e}risque},
     PUBLISHER = {Soci{\'e}t{\'e} Math{\'e}matique de France},
          YEAR = {2000},
        NUMBER = {261},
         PAGES = {13--56},
      MRNUMBER = {1755436},
           URL = {https://www.numdam.org/item/AST_2000__261__13_0/},
}

@article{AlvesLuzzattoPinheiro2005,
        AUTHOR = {Alves, Jos{\'e} F. and Luzzatto, Stefano and Pinheiro, Vilton},
         TITLE = {Markov structures and decay of correlations for non-uniformly expanding
                 dynamical systems},
       JOURNAL = {Ann. Inst. H. Poincar{\'e} C Anal. Non Lin{\'e}aire},
        VOLUME = {22},
          YEAR = {2005},
        NUMBER = {6},
         PAGES = {817--839},
           DOI = {10.1016/j.anihpc.2004.12.002},
}

@article{HollandMelbourne2007,
        AUTHOR = {Holland, Mark and Melbourne, Ian},
         TITLE = {Central limit theorems and invariance principles for {Lorenz} attractors},
       JOURNAL = {J. Lond. Math. Soc. (2)},
        VOLUME = {76},
          YEAR = {2007},
        NUMBER = {2},
         PAGES = {345--364},
           DOI = {10.1112/jlms/jdm060},
}

@article{BalintMelbourne2008,
        AUTHOR = {B{\'a}lint, P{\'e}ter and Melbourne, Ian},
         TITLE = {Decay of correlations and invariance principles for dispersing billiards
                 with cusps, and related planar billiard flows},
       JOURNAL = {J. Statist. Phys.},
        VOLUME = {133},
          YEAR = {2008},
        NUMBER = {3},
         PAGES = {435--447},
}

@article{AaronsonDenker2001,
        AUTHOR = {Aaronson, Jon and Denker, Manfred},
         TITLE = {Local limit theorems for partial sums of stationary sequences generated by
                 {Gibbs}--{Markov} maps},
       JOURNAL = {Stoch. Dyn.},
        VOLUME = {1},
          YEAR = {2001},
        NUMBER = {2},
         PAGES = {193--237},
           DOI = {10.1142/S0219493701000114},
}

@article{MelbourneTorok2004,
        AUTHOR = {Melbourne, Ian and T{\"o}r{\"o}k, Andrew},
         TITLE = {Statistical limit theorems for suspension flows},
       JOURNAL = {Israel J. Math.},
        VOLUME = {144},
          YEAR = {2004},
         PAGES = {191--209},
}

@article{KorepanovKosloffMelbourne2018,
        AUTHOR = {Korepanov, A. and Kosloff, Z. and Melbourne, I.},
         TITLE = {Martingale--coboundary decomposition for families of dynamical systems},
       JOURNAL = {Ann. Inst. H. Poincar{\'e} C Anal. Non Lin{\'e}aire},
        VOLUME = {35},
          YEAR = {2018},
        NUMBER = {4},
         PAGES = {859--885},
           DOI = {10.1016/j.anihpc.2017.08.005},
}

@article{BruinLuzzattoVanStrien2003,
        AUTHOR = {Bruin, Henk and Luzzatto, Stefano and van Strien, Sebastian},
         TITLE = {Decay of correlations in one-dimensional dynamics},
       JOURNAL = {Ann. Sci. Ecole Norm. Sup. (4)},
        VOLUME = {36},
          YEAR = {2003},
        NUMBER = {4},
         PAGES = {621--646},
      MRNUMBER = {2013929},
           DOI = {10.1016/S0012-9593(03)00025-9},
}

@article{Holland2005,
        AUTHOR = {Holland, Mark},
         TITLE = {Slowly mixing systems and intermittency maps},
       JOURNAL = {Ergodic Theory Dynam. Systems},
        VOLUME = {25},
          YEAR = {2005},
         PAGES = {133--159},
}

@article{Gouezel2006,
        AUTHOR = {Gou{\"e}zel, S{\'e}bastien},
         TITLE = {Decay of correlations for nonuniformly expanding systems},
       JOURNAL = {Bulletin de la Soci{\'e}t{\'e} Math{\'e}matique de France},
        VOLUME = {134},
          YEAR = {2006},
         PAGES = {1--31},
}

@article{AlvesPinheiro2008,
        AUTHOR = {Alves, Jos{\'e} F. and Pinheiro, Vilton},
         TITLE = {Slow rates of mixing for dynamical systems with hyperbolic structures},
       JOURNAL = {J. Statist. Phys.},
        VOLUME = {131},
          YEAR = {2008},
         PAGES = {505--534},
}

@article{MelbourneNicol2009,
        AUTHOR = {Melbourne, Ian and Nicol, Matthew},
         TITLE = {A vector-valued almost sure invariance principle for hyperbolic dynamical
                 systems},
       JOURNAL = {Ann. Probab.},
        VOLUME = {37},
          YEAR = {2009},
        NUMBER = {2},
         PAGES = {478--505},
           DOI = {10.1214/08-AOP410},
}

@article{ButzerWestphal1971,
        AUTHOR = {Butzer, P. L. and Westphal, U.},
         TITLE = {The mean ergodic theorem and saturation},
       JOURNAL = {Indiana Univ. Math. J.},
        VOLUME = {20},
          YEAR = {1971},
        NUMBER = {12},
         PAGES = {1163--1174},
           DOI = {10.1512/iumj.1971.20.20107},
}

@article{DolgopyatFayadLiu2022,
        AUTHOR = {Dolgopyat, Dmitry and Fayad, Bassam and Liu, Sixu},
         TITLE = {Multiple {B}orel--{C}antelli lemma in dynamics and {M}ulti{L}og law for
                 recurrence},
       JOURNAL = {J. Mod. Dyn.},
        VOLUME = {18},
          YEAR = {2022},
         PAGES = {209--289},
      MRNUMBER = {4447598},
           DOI = {10.3934/jmd.2022009},
}

@book{Baladi2000,
        AUTHOR = {Baladi, Viviane},
         TITLE = {Positive Transfer Operators and Decay of Correlations},
        SERIES = {Advanced Series in Nonlinear Dynamics},
        VOLUME = {16},
     PUBLISHER = {World Scientific Publishing Co., Inc., River Edge, NJ},
          YEAR = {2000},
           DOI = {10.1142/9789812813633},
}

@book{Baladi2018,
        AUTHOR = {Baladi, Viviane},
         TITLE = {Dynamical zeta functions and dynamical determinants for hyperbolic maps},
        SERIES = {Ergebnisse der Mathematik und ihrer Grenzgebiete. 3. Folge},
        VOLUME = {68},
     PUBLISHER = {Springer, Cham},
          YEAR = {2018},
      MRNUMBER = {3837132},
           DOI = {10.1007/978-3-319-77661-3},
          NOTE = {A functional approach},
}

@article{KellerLiverani1999,
        AUTHOR = {Keller, Gerhard and Liverani, Carlangelo},
         TITLE = {Stability of the spectrum for transfer operators},
       JOURNAL = {Ann. Scuola Norm. Sup. Pisa Cl. Sci. (4)},
        VOLUME = {28},
          YEAR = {1999},
        NUMBER = {1},
         PAGES = {141--152},
      MRNUMBER = {1679080},
           URL = {https://www.numdam.org/item/ASNSP_1999_4_28_1_141_0/},
}

@article{BlankKellerLiverani2002,
        AUTHOR = {Blank, Michael and Keller, Gerhard and Liverani, Carlangelo},
         TITLE = {{Ruelle}--{Perron}--{Frobenius} spectrum for {Anosov} maps},
       JOURNAL = {Nonlinearity},
        VOLUME = {15},
          YEAR = {2002},
        NUMBER = {6},
         PAGES = {1905--1973},
           DOI = {10.1088/0951-7715/15/6/309},
}

@article{BaladiTsujii2007,
        AUTHOR = {Baladi, Viviane and Tsujii, Masato},
         TITLE = {Anisotropic {H}{\"o}lder and {S}obolev spaces for hyperbolic
                 diffeomorphisms},
       JOURNAL = {Ann. Inst. Fourier (Grenoble)},
        VOLUME = {57},
          YEAR = {2007},
        NUMBER = {1},
         PAGES = {127--154},
      MRNUMBER = {2313087},
           DOI = {10.5802/aif.2253},
}

@article{DemersLiverani2008,
        AUTHOR = {Demers, Mark F. and Liverani, Carlangelo},
         TITLE = {Stability of statistical properties in two-dimensional piecewise
                 hyperbolic maps},
       JOURNAL = {Trans. Amer. Math. Soc.},
        VOLUME = {360},
          YEAR = {2008},
        NUMBER = {9},
         PAGES = {4777--4814},
           DOI = {10.1090/S0002-9947-08-04464-4},
}

@article{AiminoNicolVaienti2015,
        AUTHOR = {Aimino, Romain and Nicol, Matthew and Vaienti, Sandro},
         TITLE = {Annealed and quenched limit theorems for random expanding dynamical
                 systems},
       JOURNAL = {Probab. Theory Related Fields},
        VOLUME = {162},
          YEAR = {2015},
        NUMBER = {1-2},
         PAGES = {233--274},
           DOI = {10.1007/s00440-014-0571-y},
}

@article{Zweimuller2007,
        AUTHOR = {Zweim{\"u}ller, Roland},
         TITLE = {Mixing limit theorems for ergodic transformations},
       JOURNAL = {J. Theoret. Probab.},
        VOLUME = {20},
          YEAR = {2007},
        NUMBER = {4},
         PAGES = {1059--1071},
           DOI = {10.1007/s10959-007-0085-y},
}

@article{MelbourneZweimuller2015,
        AUTHOR = {Melbourne, Ian and Zweim{\"u}ller, Roland},
         TITLE = {Weak convergence to stable {L}{\'e}vy processes for nonuniformly
                 hyperbolic dynamical systems},
       JOURNAL = {Ann. Inst. Henri Poincar{\'e} Probab. Stat.},
        VOLUME = {51},
          YEAR = {2015},
        NUMBER = {2},
         PAGES = {545--556},
      MRNUMBER = {3335015},
           DOI = {10.1214/13-AIHP586},
}

@article{AaronsonDenkerSarigZweimuller2004,
        AUTHOR = {Aaronson, Jon and Denker, Manfred and Sarig, Omri and Zweim{\"u}ller,
                 Roland},
         TITLE = {Aperiodicity of cocycles and conditional local limit theorems},
       JOURNAL = {Stoch. Dyn.},
        VOLUME = {4},
          YEAR = {2004},
        NUMBER = {1},
         PAGES = {31--62},
           DOI = {10.1142/S0219493704000936},
}

@article{BradleyPruss2009,
        AUTHOR = {Bradley, Richard C. and Pruss, Alexander R.},
         TITLE = {A strictly stationary, {$N$}-tuplewise independent counterexample to the
                 central limit theorem},
       JOURNAL = {Stochastic Process. Appl.},
        VOLUME = {119},
          YEAR = {2009},
        NUMBER = {10},
         PAGES = {3300--3318},
           DOI = {10.1016/j.spa.2009.05.009},
}

@article{Dolgopyat2005Averaging,
        AUTHOR = {Dolgopyat, Dmitry},
         TITLE = {Averaging and invariant measures},
       JOURNAL = {Mosc. Math. J.},
        VOLUME = {5},
          YEAR = {2005},
        NUMBER = {3},
         PAGES = {537--576},
           DOI = {10.17323/1609-4514-2005-5-3-537-576},
}

@book{ChernovDolgopyat2009,
        AUTHOR = {Chernov, Nikolai and Dolgopyat, Dmitry},
         TITLE = {Brownian {B}rownian motion. {I}},
        SERIES = {Mem. Amer. Math. Soc.},
        VOLUME = {198},
          NOTE = {No.~927},
     PUBLISHER = {Amer. Math. Soc., Providence, RI},
          YEAR = {2009},
           DOI = {10.1090/memo/0927},
}

@article{Serfling1970,
        AUTHOR = {Serfling, R. J.},
         TITLE = {Moment inequalities for the maximum cumulative sum},
       JOURNAL = {Ann. Math. Statist.},
        VOLUME = {41},
          YEAR = {1970},
        NUMBER = {4},
         PAGES = {1227--1234},
           DOI = {10.1214/aoms/1177696898},
}

@article{Wu2007,
        AUTHOR = {Wu, Wei Biao},
         TITLE = {Strong invariance principles for dependent random variables},
       JOURNAL = {Ann. Probab.},
        VOLUME = {35},
          YEAR = {2007},
        NUMBER = {6},
         PAGES = {2294--2320},
           DOI = {10.1214/009117907000000060},
}

@book{Petersen2016,
        AUTHOR = {Petersen, Peter},
         TITLE = {Riemannian Geometry},
       EDITION = {Third},
        SERIES = {Graduate Texts in Mathematics},
        VOLUME = {171},
     PUBLISHER = {Springer, Cham},
          YEAR = {2016},
           DOI = {10.1007/978-3-319-26654-1},
}

@article{BurnsWilkinson2010,
        AUTHOR = {Burns, Keith and Wilkinson, Amie},
         TITLE = {On the ergodicity of partially hyperbolic systems},
       JOURNAL = {Ann. of Math. (2)},
        VOLUME = {171},
          YEAR = {2010},
        NUMBER = {1},
         PAGES = {451--489},
           DOI = {10.4007/annals.2010.171.451},
           URL = {https://annals.math.princeton.edu/2010/171-1/p09},
}

\end{document}